\documentclass{amsart}[12pt]
\usepackage{amsmath}
\usepackage{amsfonts}
\usepackage{amssymb}
\usepackage{color}
\usepackage{graphicx}
\usepackage{blkarray}
\usepackage{subfigure}
\usepackage[margin=1.2in]{geometry}

\usepackage[numbers]{natbib} \setcitestyle{open={},close={}}

\usepackage{tikz}
\usetikzlibrary{matrix,arrows,decorations.pathmorphing}

\usepackage{bm}
 
 \usepackage{stmaryrd}
 
\allowdisplaybreaks[4]
\usepackage[all]{xy}
\newtheorem{theorem}{Theorem}[section]
\newtheorem{proposition}[theorem]{Proposition}
\newtheorem{lemma}[theorem]{Lemma}
\newtheorem{remark}[theorem]{Remark}

\newtheorem{definition}[theorem]{Definition}
\newtheorem{corollary}[theorem]{Corollary}
\newtheorem{example}[theorem]{Example}
\newtheorem{conjecture}[theorem]{Conjecture}

\newcommand{\be}{\begin{equation}}
\newcommand{\ee}{\end{equation}}
\newcommand{\bea}{\begin{eqnarray}}
\newcommand{\eea}{\end{eqnarray}}
\newcommand{\ben}{\begin{eqnarray*}}
	\newcommand{\een}{\end{eqnarray*}}

\begin{document}

\title{On the  DT/PT $\mathbb{Z}_2\times\mathbb{Z}_2$-vertex correspondence}

\author[Yijie Lin]{Yijie Lin}
\address{School of Mathematics and Statistics\\Key Laboratory of Analytical Mathematics and Applications (Ministry of Education)\\Fujian Normal University\\350117 Fuzhou, P.R. China}
\email{yjlin12@163.com}

\maketitle

\begin{abstract}
We introduce a new type of restricted pyramid configurations  for computing 1-leg PT $\mathbb{Z}_2\times\mathbb{Z}_2$-vertex.   We  
present the restricted area for those pyramid partitions used in constructing this type  of restricted pyramid configurations %with the prescribed 1-leg partitions, 
where we find a unique class of them with symmetric interlacing property. % through studying  their antidiagonal-diagonal correspondence. 
For this  class with  the nonmultiregular 1-leg partitions, we obtain  an explicit formula for 1-leg PT $\mathbb{Z}_2\times\mathbb{Z}_2$-vertex via  establishing the connection between 1-leg PT $\mathbb{Z}_2\times\mathbb{Z}_2$-vertex and 1-leg PT $\mathbb{Z}_4$-vertex. In the multiregular case, we figure out  a class of 1-leg DT/PT $\mathbb{Z}_2\times\mathbb{Z}_2$-vertex in which we  relate 1-leg DT $\mathbb{Z}_2\times\mathbb{Z}_2$-vertex to  2-leg DT $\mathbb{Z}_4$-vertex for the first time. This allows us to derive  1-leg DT/PT  $\mathbb{Z}_2\times\mathbb{Z}_2$-vertex correspondence in the above two special cases and propose some conjectures for the DT/PT  $\mathbb{Z}_2\times\mathbb{Z}_2$-vertex correspondence. 
\end{abstract}

%{\bf Keywords:} 

%{\bf MSC(2010):} 14N35.

%\date{\today}

\tableofcontents

\section{Introduction}
The topological vertex formalism is an effective method  for calculating 
enumerative invariants of toric Calabi-Yau 3-folds by gluing local contributions at the torus fixed points [\cite{AKMV,LLZ2,LLLZ,MOOP,ORV,PT2}]. Here the local contribution at each torus fixed point is indexed by the topological vertex.
The orbifold topological vertex formalism is first developed by Bryan-Cadman-Young for computing the  Donaldson-Thomas invariants of toric Calabi-Yau 3-orbifolds [\cite{BCY}]. They  introduce the orbifold DT $G$-vertex $V_{\lambda\mu\nu}^G$ where $G$ is a finite Abelian subgroup in $SL(3,\mathbb{C})$. On the other hand, we also have  the analogous  orbifold Pandharipande-Thomas topological vertex formalism  [\cite{Lin0,Zhang}]. The corresponding orbifold PT $G$-vertex is  $W_{\lambda\mu\nu}^G$ (see Definition \ref{orbifoldPT-vertex} or [\cite{Lin0}, Section 3.1]).
Let $G\subset SO(3)$. It is shown in [\cite{BG1}, Lemma 24] that the local Calabi-Yau orbifold $[\mathbb{C}^3/G]$ satisfies the hard Lefschetz condition (see [\cite{Fer}] or [\cite{BG2}, Definition 1.1]). It is well known that the Abelian polyhedral group $G$ is either $\mathbb{Z}_n$ $(n\geq1)$ or $\mathbb{Z}_2\times\mathbb{Z}_2$. Notice that the explicit formulas for 1-leg DT/PT $\mathbb{Z}_n$-vertex and their correspondence have been presented in [\cite{BCY}, Theorem 12] and [\cite{Zhang}, Theorem 5.22]. 
Recently, the author obtains an explicit formula for a special class of 1-leg DT $\mathbb{Z}_2\times\mathbb{Z}_2$-vertex [\cite{Lin}] by introducing a new  notion called restricted pyramid configurations which generalize the notion of pyramid partitions, see Definition \ref{PP-generalize-RPC}.
However, it is still largely open for the explicit formulas for  1-leg DT and PT $\mathbb{Z}_2\times\mathbb{Z}_2$-vertex  $V_{\lambda\mu\nu}^{\mathbb{Z}_2\times\mathbb{Z}_2}$ and $W_{\lambda\mu\nu}^{\mathbb{Z}_2\times\mathbb{Z}_2}$ where  only one of  partitions $\lambda,\mu,\nu$ is not empty.

We will continue to concentrate on studying  1-leg DT/PT $\mathbb{Z}_2\times\mathbb{Z}_2$-vertex and exploring their correspondence  in this paper. Let us   recall  the  computation of  1-leg DT $\mathbb{Z}_2\times\mathbb{Z}_2$-vertex in [\cite{Lin}] as follows. Due to the symmetries of the DT $\mathbb{Z}_2\times\mathbb{Z}_2$-vertex (see Remark \ref{DT-vertex-symmetry}), we will restrict ourselves to 1-leg DT $\mathbb{Z}_2\times\mathbb{Z}_2$-vertex $V_{\emptyset\emptyset\nu}^{\mathbb{Z}_2\times\mathbb{Z}_2}$ with $\nu\neq\emptyset$. Let $\mathfrak{P}$ be the set of all pyramid partitions  and $Z_\mathfrak{P}$ be the generating function of pyramid partitions. Using the  vertex operator method of Okounkov-Reshetikhin-Vafa [\cite{ORV}], Bryan-Young  [\cite{BY}] obtain the explicit formula for the 0-leg DT $\mathbb{Z}_2\times\mathbb{Z}_2$-vertex $V_{\emptyset\emptyset\emptyset}^{\mathbb{Z}_2\times\mathbb{Z}_2}$ by computing $Z_\mathfrak{P}$  along  diagonal slices of pyramid partitions directly and then relating $V_{\emptyset\emptyset\emptyset}^{\mathbb{Z}_2\times\mathbb{Z}_2}$ to  $Z_\mathfrak{P}$ counted along antidiagonal slices  where the  interlacing property and color assignments of pyramid partitions play a crucial role. Since  $Z_\mathfrak{P}$ can be computed along antidiagonal or diagonal  slices,  we call these two equivalent ways of counting $Z_\mathfrak{P}$
the antidiagonal-diagonal correspondence for pyramid partitions. 
It is observed in [\cite{Lin}] that one can alternatively compute $Z_\mathfrak{P}$ via
relating $Z_\mathfrak{P}$  counted along  diagonal slices to the 0-leg DT $\mathbb{Z}_4$-vertex $V_{\emptyset\emptyset\emptyset}^{\mathbb{Z}_4}$ whose explicit formula is shown in [\cite{BY}, Theorem 1.4]. One can interpret the derivation of the explicit formula for  $V_{\emptyset\emptyset\emptyset}^{\mathbb{Z}_2\times\mathbb{Z}_2}$ by Bryan-Young as  establishing the  connection between $V_{\emptyset\emptyset\emptyset}^{\mathbb{Z}_2\times\mathbb{Z}_2}$ and $V_{\emptyset\emptyset\emptyset}^{\mathbb{Z}_4}$ via 
 the antidiagonal-diagonal correspondence for pyramid partitions. 
 According to the desired interlacing property induced by  1-leg partition $\nu$, we construct a class of restricted pyramid configurations of antidiagonal type $\nu$, denoted by
 \ben
 \mathfrak{RP}_{+}(\nu)=\left\{\widetilde{\bm{\wp}}_{\pi}(\nu)\;\big| \;\pi\in\mathfrak{P}\right\}
 \een
 see Definition \ref{Two classes of RPC} and Lemma \ref{RPC-interlacing1}. Let $Z_{\mathfrak{RP}_{+}(\nu)}$ be the generating function of restricted pyramid configurations  in $\mathfrak{RP}_{+}(\nu)$, see Definition \ref{GF-RPC}. Following the method of Bryan-Young, one can establish the connection between $Z_{\mathfrak{RP}_{+}(\nu)}$ and   $V_{\emptyset\emptyset\nu}^{\mathbb{Z}_2\times\mathbb{Z}_2}$, that is,  $V_{\emptyset\emptyset\nu}^{\mathbb{Z}_2\times\mathbb{Z}_2}$ can be computed  from $Z_{\mathfrak{RP}_{+}(\nu)}$ using the vertex operator method, see [\cite{Lin}, Remark 4.6]. For the further calculation of  $Z_{\mathfrak{RP}_{+}(\nu)}$, one should investigate the antidiagonal-diagonal correspondence for $\widetilde{\bm{\wp}}_{\pi}(\nu)$ in $\mathfrak{RP}_{+}(\nu)$. To achieve progress in this correspondence, we find a unique class of restricted pyramid configurations $\widetilde{\bm{\wp}}_{\pi}(\nu)$ with symmetric interlacing property of  type $\nu$,  that is,  
 \ben
\widetilde{\bm{\wp}}_{\pi}(\nu)=\bm{\wp}_{\pi}(\nu) \mbox{ holds for any }  \pi\in\mathfrak{P}  \mbox{ if and only if }\nu=(m,m-1,\cdots,2,1)  \mbox{ with } m\in\mathbb{Z}_{\geq1}
\een
 where $\bm{\wp}_{\pi}(\nu)$ is a restricted pyramid configuration of diagonal type $\nu$, see Definition \ref{dfn-symmetric-interlacing}, Lemma \ref{RPC-interlacing1} and Proposition \ref{unique symmetric interlacing}. Under these special partitions $\nu$, we have $Z_{\mathfrak{RP}_{+}(\nu)}=Z_{\mathfrak{RP}_{-}(\nu)}$ where $Z_{\mathfrak{RP}_{-}(\nu)}$ with  $\mathfrak{RP}_{-}(\nu)=\left\{\bm{\wp}_{\pi}(\nu)\;\big| \;\pi\in\mathfrak{P}\right\}$ is the generating function in  Definition \ref{GF-RPC}. Furthermore, by establishing the relation beween $Z_{\mathfrak{RP}_{-}(\nu)}$ and 1-leg DT $\mathbb{Z}_4$-vertex $V_{\emptyset\emptyset\nu}^{\mathbb{Z}_4}$ via the vertex operator method as above, we derive the explicit formula for $V_{\emptyset\emptyset\nu}^{\mathbb{Z}_2\times\mathbb{Z}_2}$
when $\nu=(m,m-1,\cdots,2,1)$ with $m\in\mathbb{Z}_{\geq1}$, see Theorem \ref{DT-Z2Z2-1-leg-special case}.  It is expected to figure out an  explicit formula for 1-leg PT $\mathbb{Z}_2\times\mathbb{Z}_2$-vertex   together with  1-leg DT/PT $\mathbb{Z}_2\times\mathbb{Z}_2$-vertex correspondence at least in the above $\mathbb{Z}_2\times\mathbb{Z}_2$-nonmultiregular case (see Definition \ref{Z2Z2-multiregular} and Example \ref{Z2Z2-multi-nonmulti-partition}).

We start with the 1-leg case of PT $\mathbb{Z}_2\times\mathbb{Z}_2$-vertex, i.e., $W_{\emptyset\emptyset\nu}^{\mathbb{Z}_2\times\mathbb{Z}_2}$ with $\nu\neq\emptyset$ and other cases via the symmetries for the $\mathrm{PT}$ $\mathbb{Z}_2\times\mathbb{Z}_2$-vertex in Remark \ref{PT-vertex-symmetry}. In the following, we will follow the strategy for computing the 1-leg DT $\mathbb{Z}_2\times\mathbb{Z}_2$-vertex. Roughly speaking, the vertex $W_{\emptyset\emptyset\nu}^{\mathbb{Z}_2\times\mathbb{Z}_2}$ counts the contribution of   reverse plane partitions  of shape $\nu$ with $\mathbb{Z}_2\times\mathbb{Z}_2$-coloring, see Definition \ref{coloring} and Definition \ref{PT-1-leg-Z2Z2}.  It is a well known fact that all diagonal slices of boxes in a reverse plane partition of shape $\nu$ satisfy the interlacing property of the first reverse type $\nu$, see Definition \ref{reverse-interlacing} and Remark \ref{equivalent-dfn-RPP}. Combined with the $\mathbb{Z}_2\times\mathbb{Z}_2$-coloring for reverse plane partitions of shape $\nu$, one can formulate a vertex operator product for  $W_{\emptyset\emptyset\nu}^{\mathbb{Z}_2\times\mathbb{Z}_2}$, see Lemma \ref{PT-Z2Z2}. As in the  DT case, one may pick out some  restricted pyramid configurations such that the  generating function of them can be employed to compute $W_{\emptyset\emptyset\nu}^{\mathbb{Z}_2\times\mathbb{Z}_2}$. 
To achieve this goal, we introduce a new type of restricted pyramid configurations $\underline{\widetilde{\bm{\wp}}}_{\pi}(\nu)$ of reverse antidiagonal type $\nu$:
\ben
\underline{\mathfrak{RP}}_{+}(\nu)=\left\{\underline{\widetilde{\bm{\wp}}}_{\pi}(\nu)\;\bigg| \;\pi\in\widetilde{\mathfrak{P}}(\nu)\right\}
\een
where $\widetilde{\mathfrak{P}}(\nu)=\left\{\pi=\bigcup\limits_{k\in\mathbb{Z}}\widetilde{\pi}_k\in\mathfrak{P}\;\bigg| \;  \widetilde{\pi}_{-\nu^0}\cap \underline{\widetilde{\mathcal{S}}}_{-\nu^0}(\nu)=\emptyset,\;\; \widetilde{\pi}_{\nu_0}\cap \underline{\widetilde{\mathcal{S}}}_{\nu_0}(\nu)=\emptyset\right\}\subseteq\mathfrak{P}$, see Definition \ref{sets-RPC} and  Lemma \ref{reverse-RPC1}. Now one can establish the connection between $W_{\emptyset\emptyset\nu}^{\mathbb{Z}_2\times\mathbb{Z}_2}$ and the generating function $Z_{\underline{\mathfrak{RP}}_{+}(\nu)}$ of restricted pyramid configurations in $\underline{\mathfrak{RP}}_{+}(\nu)$,
see Remark \ref{general-Z2Z2-reverse-RPC+}.

Next, we study the antidiagonal-diagonal correspondence for $\underline{\widetilde{\bm{\wp}}}_{\pi}(\nu)$ in $\underline{\mathfrak{RP}}_{+}(\nu)$ to calculate $Z_{\underline{\mathfrak{RP}}_{+}(\nu)}$. Different from the DT side, we find  the following equivalent condition (see Proposition \ref{S-symmetry}):
\ben
\underline{\widetilde{\bm{\wp}}}_{\pi}(\nu)=\underline{\bm{\wp}}_{\pi}(\nu) \mbox{ holds for any  $\pi\in\mathfrak{P}$  if and only if $\nu$ is of the form \eqref{pre-symmetry1} or \eqref{pre-symmetry2} }
\een
where $\underline{\bm{\wp}}_{\pi}(\nu)$ is a restricted pyramid configuration in Definition \ref{dfn-reverse-antidiag-diag-RPC}  and   $\nu$ is either of the form 
\bea\label{pre-symmetry1}
 \quad \quad\;
 \nu=(\underbrace{m,m,\cdots,m}_{l_0},\underbrace{m,m-1,\cdots,m-l_1+1}_{l_1},\underbrace{m-l_1,m-l_1-1,\cdots,m-l_1-l_2+1}_{l_2})
\eea
with $l_0,l_1,l_2,m\in\mathbb{Z}_{\geq0}$ satisfying both $m-l_1-l_2\geq0$ and $m-l_0=2l_1$,
or of the form
\bea\label{pre-symmetry2}
\nu=(\underbrace{m,m,\cdots,m}_{m-2l-1},\underbrace{m,m-1,\cdots,m-l+1}_{l},\underbrace{m-l,m-l-1,\cdots,m-2l+1}_{l},m-2l)
\eea
with $l,m\in\mathbb{Z}_{\geq0}$ satisfying $m-2l\geq1$.
If $\nu$ is a partition of the form \eqref{pre-symmetry1} or \eqref{pre-symmetry2}, we have $\underline{\widetilde{\bm{\wp}}}_{\pi}(\nu)=\underline{\bm{\wp}}_{\pi}(\nu)$ for any $\pi\in\widetilde{\mathfrak{P}}(\nu)$, i.e., 
$\underline{\mathfrak{RP}}_{+}(\nu)=\widetilde{\underline{\mathfrak{RP}}}_{-}(\nu)$, see Definition \ref{sets-RPC} and  Corollary \ref{presymmetric-RPC+-}. But the restricted pyramid configuration $\underline{\widetilde{\bm{\wp}}}_{\pi}(\nu)=\underline{\bm{\wp}}_{\pi}(\nu)$ does not necessarily satisfy $\underline{\bm{\wp}}_{\pi}(\nu)_{-\nu^0}=\underline{\bm{\wp}}_{\pi}(\nu)_{\nu_0}=\emptyset$, i.e., $\pi\in\mathfrak{P}(\nu)=\left\{\pi=\bigcup\limits_{k\in\mathbb{Z}}\pi_k\in\mathfrak{P}\;\bigg| \;  \pi_{-\nu^0}\cap \underline{\mathcal{S}}_{-\nu^0}(\nu)=\emptyset,\;\; \pi_{\nu_0}\cap \underline{\mathcal{S}}_{\nu_0}(\nu)=\emptyset\right\}$ or equivalently $\underline{\bm{\wp}}_{\pi}(\nu)\in\underline{\mathfrak{RP}}_{-}(\nu)$, see Definition \ref{sets-RPC}. This lead to a problem whether there is a partition $\nu\neq\emptyset$ such that $\underline{\widetilde{\bm{\wp}}}_{\pi}(\nu)=\underline{\bm{\wp}}_{\pi}(\nu)$ with $\underline{\bm{\wp}}_{\pi}(\nu)_{-\nu^0}=\underline{\bm{\wp}}_{\pi}(\nu)_{\nu_0}=\emptyset$  holds for any  $\pi\in\widetilde{\mathfrak{P}}(\nu)$.
In other words, as in the DT side, it is natural to find whether there is a class of restricted pyramid configurations satisfying the symmetric interlacing property of reverse type $\nu$, see Definition \ref{dfn-symmetric-interlacing-reverse}. To solve this problem, we introduce a restricted area of bricks $\{(\widetilde{\mathcal{T}}_{k}(\nu))^c\,|\,k\in\mathbb{Z}\}$ (resp. $\left\{(\mathcal{T}_{k}(\nu))^c\,|\,k\in\mathbb{Z}\right\}$)  for any pyramid partition in $\widetilde{\mathfrak{P}}(\nu)$ (resp. $\mathfrak{P}(\nu)$), see  Section 3.2 and  Lemma \ref{restricted area1}.
More precisely, we also present the description of  $\widetilde{\mathfrak{P}}(\nu)$ (resp. $\mathfrak{P}(\nu)$) by the restricted area, see Lemma \ref{PT-restricted-area}.
By investigating the antidiagonal-diagonal correspondence for bricks in 
the above restricted areas, we show the following equivalent condition:
\ben
\;\;\underline{\widetilde{\bm{\wp}}}_{\pi}(\nu)=\underline{\bm{\wp}}_{\pi}(\nu)\mbox{ with } \underline{\bm{\wp}}_{\pi}(\nu)_{-\nu^0}=\underline{\bm{\wp}}_{\pi}(\nu)_{\nu_0}=\emptyset \mbox{  holds for any  } \pi\in \widetilde{\mathfrak{P}}(\nu)\Longleftrightarrow \nu=(m,m-1,\cdots,2,1)
\een
where $m$ is the length of $\nu$, see Proposition \ref{unique reverse symmetric interlacing}. As in the DT side, we find a unique class of restricted pyramid configurations satisfying the symmetric interlacing property of reverse type $\nu$ only when $\nu=(m,m-1,\cdots,2,1)$ with $m\in\mathbb{Z}_{\geq1}$. In such a case, we have $\widetilde{\mathfrak{P}}(\nu)=\mathfrak{P}(\nu)$,  $\underline{\mathfrak{RP}}_{+}(\nu)=\underline{\mathfrak{RP}}_{-}(\nu)$ and hence $Z_{\underline{\mathfrak{RP}}_{+}(\nu)}=Z_{\underline{\mathfrak{RP}}_{-}(\nu)}$, see Corollary \ref{sets-RPC-equal} and Definition \ref{GFs-RPC}.

We focus on the special 1-leg partitions $\nu=(m,m-1,\cdots,2,1)$ with  $m\in\mathbb{Z}_{\geq1}$, in which one can establish connection between  $Z_{\underline{\mathfrak{RP}}_{-}(\nu)}$ and 1-leg PT $\mathbb{Z}_4$-vertex $W^{\mathbb{Z}_4}_{\emptyset\emptyset\nu}$, see Lemma \ref{PT-Z4-RPC-relation}. Then we can  establish the connection between 
$W_{\emptyset\emptyset\nu}^{\mathbb{Z}_2\times\mathbb{Z}_2}$ and $W^{\mathbb{Z}_4}_{\emptyset\emptyset\nu}$, and derive the explicit formula for  $W_{\emptyset\emptyset\nu}^{\mathbb{Z}_2\times\mathbb{Z}_2}$ if $\nu=(m,m-1,\cdots,2,1)$ with  $m\in\mathbb{Z}_{\geq1}$ using the explicit formula of 1-leg PT $\mathbb{Z}_4$-vertex in [\cite{Zhang}, Theorem 5.22].  To state these results  explicitly,  we employ the following notations in [\cite{Lin}]. Let
 \ben
 &&\mathbf{M}(x,q)=\prod_{n=1}^\infty\frac{1}{(1-xq^n)^n},\\
 &&\mathbf{M}_2(x,q;l)=\frac{\mathbf{M}(xq^l,q)}{\mathbf{M}(x,q)\cdot(x;q)_{\infty}^l},\\
 &&\widehat{\mathbf{M}}_2(x,q;l)=\mathbf{M}_2(x,q;l)\cdot\mathbf{M}_2(-x,q;l),
 \een
 where $\mathbf{M}(x,q)$ is the MacMahon function, $l\in\mathbb{Z}$, and $x,q$ are commutative variables.  Let $\mathbb{Z}_2\times\mathbb{Z}_2=\{0,b,c,a\}$. We  have the following connection between  1-leg PT $\mathbb{Z}_2\times\mathbb{Z}_2$-vertex and 1-leg PT $\mathbb{Z}_4$-vertex.

\begin{theorem}(see Theorem \ref{PT-Z2Z2-Z4-relation})
	Assume  $\nu=(m,m-1,\cdots,2,1)$ with $m\in\mathbb{Z}_{\geq1}$. Let $q=q_aq_bq_cq_0$. Then we have  \\
	(i) if $m\equiv0\; \mbox{(mod 4)}$,
	\ben
	&&W_{\nu\emptyset\emptyset}^{\mathbb{Z}_{2}\times\mathbb{Z}_{2}}(q_0,q_b,q_c,q_a)=
	W^{\mathbb{Z}_4}_{\emptyset\emptyset\nu}(q_0,q_c,q_a,q_b)\cdot\Phi_1(q_0,q_c,q_a,q_b;m),\\
	&&W_{\emptyset\nu\emptyset}^{\mathbb{Z}_{2}\times\mathbb{Z}_{2}}(q_0,q_b,q_c,q_a)= W^{\mathbb{Z}_4}_{\emptyset\emptyset\nu}(q_0,q_a,q_b,q_c)\cdot\Phi_1(q_0,q_a,q_b,q_c;m),\\
	&&W_{\emptyset\emptyset\nu}^{\mathbb{Z}_{2}\times\mathbb{Z}_{2}}(q_0,q_b,q_c,q_a)
	= W^{\mathbb{Z}_4}_{\emptyset\emptyset\nu}(q_0,q_b,q_c,q_a)
	\cdot\Phi_1(q_0,q_b,q_c,q_a;m),
	\een	
	(ii) if $m\equiv1\; \mbox{(mod 4)}$,
	\ben
	&&W_{\nu\emptyset\emptyset}^{\mathbb{Z}_{2}\times\mathbb{Z}_{2}}(q_0,q_b,q_c,q_a)=W^{\mathbb{Z}_4}_{\emptyset\emptyset\nu}(q_a,q_b,q_0,q_c)\cdot\Phi_2(q_0,q_c,q_a,q_b;m),\\
	&&W_{\emptyset\nu\emptyset}^{\mathbb{Z}_{2}\times\mathbb{Z}_{2}}(q_0,q_b,q_c,q_a)=W^{\mathbb{Z}_4}_{\emptyset\emptyset\nu}(q_b,q_c,q_0,q_a)\cdot\Phi_2(q_0,q_a,q_b,q_c;m),\\
	&&W_{\emptyset\emptyset\nu}^{\mathbb{Z}_{2}\times\mathbb{Z}_{2}}(q_0,q_b,q_c,q_a)=W^{\mathbb{Z}_4}_{\emptyset\emptyset\nu}(q_c,q_a,q_0,q_b)\cdot\Phi_2(q_0,q_b,q_c,q_a;m),
	\een	
	(iii) if $m\equiv2\; \mbox{(mod 4)}$,
	\ben
	&&W_{\nu\emptyset\emptyset}^{\mathbb{Z}_{2}\times\mathbb{Z}_{2}}(q_0,q_b,q_c,q_a)=
	W^{\mathbb{Z}_4}_{\emptyset\emptyset\nu}(q_a,q_b,q_0,q_c)\cdot\Phi_1(q_0,q_c,q_a,q_b;m),\\
	&&W_{\emptyset\nu\emptyset}^{\mathbb{Z}_{2}\times\mathbb{Z}_{2}}(q_0,q_b,q_c,q_a)= W^{\mathbb{Z}_4}_{\emptyset\emptyset\nu}(q_b,q_c,q_0,q_a)\cdot\Phi_1(q_0,q_a,q_b,q_c;m),\\
	&&W_{\emptyset\emptyset\nu}^{\mathbb{Z}_{2}\times\mathbb{Z}_{2}}(q_0,q_b,q_c,q_a)
	= W^{\mathbb{Z}_4}_{\emptyset\emptyset\nu}(q_c,q_a,q_0,q_b)
	\cdot\Phi_1(q_0,q_b,q_c,q_a;m),
	\een	
	(iv) if $m\equiv3\; \mbox{(mod 4)}$,
	\ben
	&&W_{\nu\emptyset\emptyset}^{\mathbb{Z}_{2}\times\mathbb{Z}_{2}}(q_0,q_b,q_c,q_a)=W^{\mathbb{Z}_4}_{\emptyset\emptyset\nu}(q_0,q_c,q_a,q_b)\cdot\Phi_2(q_0,q_c,q_a,q_b;m),\\
	&&W_{\emptyset\nu\emptyset}^{\mathbb{Z}_{2}\times\mathbb{Z}_{2}}(q_0,q_b,q_c,q_a)=W^{\mathbb{Z}_4}_{\emptyset\emptyset\nu}(q_0,q_a,q_b,q_c)\cdot\Phi_2(q_0,q_a,q_b,q_c;m),\\
	&&W_{\emptyset\emptyset\nu}^{\mathbb{Z}_{2}\times\mathbb{Z}_{2}}(q_0,q_b,q_c,q_a)=W^{\mathbb{Z}_4}_{\emptyset\emptyset\nu}(q_0,q_b,q_c,q_a)\cdot\Phi_2(q_0,q_b,q_c,q_a;m),
	\een	
	where 
	\ben
	&&\Phi_1(q_0,q_b,q_c,q_a;m)=\frac{\mathbf{M}_2(q_{a}q_{b},q;m)}{\widehat{\mathbf{M}}_2\left(q_{a},q;\frac{m}{2}\right)\cdot\widehat{\mathbf{M}}_2\left(q_{b},q;\frac{m}{2}\right)\cdot\widehat{\mathbf{M}}_2\left(qq_{0}^{-1},q;\frac{m}{2}\right)\cdot\widehat{\mathbf{M}}_2\left(qq_{c}^{-1},q;\frac{m}{2}-1\right)},\\
	&&\Phi_2(q_0,q_b,q_c,q_a;m)=\frac{\mathbf{M}_2(q_{0}q_{c},q;m)}{\widehat{\mathbf{M}}_2\left(qq_{a}^{-1},q;\frac{m-1}{2}\right)\cdot\widehat{\mathbf{M}}_2\left(qq_{b}^{-1},q;\frac{m-1}{2}\right)\cdot\widehat{\mathbf{M}}_2\left(q_{0},q;\frac{m-1}{2}\right)\cdot\widehat{\mathbf{M}}_2\left(q_{c},q;\frac{m+1}{2}\right)}.
	\een
\end{theorem}
And we have the following explicit formula for a class of  1-leg PT $\mathbb{Z}_2\times\mathbb{Z}_2$-vertex.
\begin{theorem}(see Theorem \ref{PT-Z2Z2-1-leg-special case})
	Assume  $\nu=(m,m-1,\cdots,2,1)$ with $m\in\mathbb{Z}_{\geq1}$. Let $q=q_aq_bq_cq_0$.  Then we have
	\\
	(i) if $m\equiv0\; \mbox{(mod 2)}$,
	\ben
	&&W_{\nu\emptyset\emptyset}^{\mathbb{Z}_{2}\times\mathbb{Z}_{2}}(q_0,q_b,q_c,q_a)=\Upsilon_1(q_0,q_c,q_a,q_b;m),\\
	&&W_{\emptyset\nu\emptyset}^{\mathbb{Z}_{2}\times\mathbb{Z}_{2}}(q_0,q_b,q_c,q_a)=\Upsilon_1(q_0,q_a,q_b,q_c;m),\\ 
	&&W_{\emptyset\emptyset\nu}^{\mathbb{Z}_{2}\times\mathbb{Z}_{2}}(q_0,q_b,q_c,q_a)=\Upsilon_1(q_0,q_b,q_c,q_a;m),
	\een	
	(ii) if $m\equiv1\; \mbox{(mod 2)}$,
	\ben
	&&W_{\nu\emptyset\emptyset}^{\mathbb{Z}_{2}\times\mathbb{Z}_{2}}(q_0,q_b,q_c,q_a)=\Upsilon_2(q_0,q_c,q_a,q_b;m),\\
	&&W_{\emptyset\nu\emptyset}^{\mathbb{Z}_{2}\times\mathbb{Z}_{2}}(q_0,q_b,q_c,q_a)=\Upsilon_2(q_0,q_a,q_b,q_c;m),\\ 
	&&W_{\emptyset\emptyset\nu}^{\mathbb{Z}_{2}\times\mathbb{Z}_{2}}(q_0,q_b,q_c,q_a)=\Upsilon_2(q_0,q_b,q_c,q_a;m),
	\een	
	where 
	\ben
	&&\Upsilon_1(q_0,q_b,q_c,q_a;m)=\frac{\mathbf{M}_2(q_{a}q_{b},q;m)}{\mathbf{M}_2\left(-q_{a},q;\frac{m}{2}\right)\cdot\mathbf{M}_2\left(-q_{b},q;\frac{m}{2}\right)\cdot\mathbf{M}_2\left(-qq_{0}^{-1},q;\frac{m}{2}\right)\cdot\mathbf{M}_2\left(-qq_{c}^{-1},q;\frac{m}{2}-1\right)},\\
	&&\Upsilon_2(q_0,q_b,q_c,q_a;m)=\frac{\mathbf{M}_2(q_{0}q_{c},q;m)}{\mathbf{M}_2\left(-qq_{a}^{-1},q;\frac{m-1}{2}\right)\cdot\mathbf{M}_2\left(-qq_{b}^{-1},q;\frac{m-1}{2}\right)\cdot\mathbf{M}_2\left(-q_{0},q;\frac{m-1}{2}\right)\cdot\mathbf{M}_2\left(-q_{c},q;\frac{m+1}{2}\right)}.
	\een	
\end{theorem}

Combined with the explicit formula for  this  class of   1-leg DT $\mathbb{Z}_2\times\mathbb{Z}_2$-vertex in Theorem \ref{DT-Z2Z2-1-leg-special case},  we have  a class of  1-leg DT/PT $\mathbb{Z}_2\times\mathbb{Z}_2$-vertex  correspondence in the $\mathbb{Z}_2\times\mathbb{Z}_2$-nonmultiregular case.

\begin{theorem}\label{mainresult3}(see Theorem \ref{DT-PT-Z2Z2-relation1})
	Assume  $\nu=(m,m-1,\cdots,2,1)$ with $m\in\mathbb{Z}_{\geq1}$. Let $q=q_aq_bq_cq_0$.  Then we have
	\ben
	&&\frac{V_{\nu\emptyset\emptyset}^{\mathbb{Z}_2\times\mathbb{Z}_2}(q_0,q_b,q_c,q_a)}{V_{\emptyset\emptyset\emptyset}^{\mathbb{Z}_2\times\mathbb{Z}_2}(q_0,q_b,q_c,q_a)}=W_{\nu\emptyset\emptyset}^{\mathbb{Z}_2\times\mathbb{Z}_2}(q_0,q_b,q_c,q_a)\cdot\widetilde{\mathcal{O}}(q_0,q_c,q_a,q_b;m),\\
	&&\frac{V_{\emptyset\nu\emptyset}^{\mathbb{Z}_2\times\mathbb{Z}_2}(q_0,q_b,q_c,q_a)}{V_{\emptyset\emptyset\emptyset}^{\mathbb{Z}_2\times\mathbb{Z}_2}(q_0,q_b,q_c,q_a)}=W_{\emptyset\nu\emptyset}^{\mathbb{Z}_2\times\mathbb{Z}_2}(q_0,q_b,q_c,q_a)\cdot\widetilde{\mathcal{O}}(q_0,q_a,q_b,q_c;m),\\
	&&\frac{V_{\emptyset\emptyset\nu}^{\mathbb{Z}_2\times\mathbb{Z}_2}(q_0,q_b,q_c,q_a)}{V_{\emptyset\emptyset\emptyset}^{\mathbb{Z}_2\times\mathbb{Z}_2}(q_0,q_b,q_c,q_a)}=W_{\emptyset\emptyset\nu}^{\mathbb{Z}_2\times\mathbb{Z}_2}(q_0,q_b,q_c,q_a)\cdot\widetilde{\mathcal{O}}(q_0,q_b,q_c,q_a;m),
	\een
	where 
	\ben
	\widetilde{\mathcal{O}}(q_0,q_b,q_c,q_a;m)=\left(\frac{V_{\emptyset\emptyset\emptyset}^{\mathbb{Z}_2\times\mathbb{Z}_2}(q_0,q_b,q_c,q_a)\cdot V_{\emptyset\emptyset\emptyset}^{\mathbb{Z}_2\times\mathbb{Z}_2}(q_c,q_a,q_0,q_b)}{V_{\emptyset\emptyset\emptyset}^{\mathbb{Z}_2\times\mathbb{Z}_2}(q_b,q_c,q_a,q_0)\cdot V_{\emptyset\emptyset\emptyset}^{\mathbb{Z}_2\times\mathbb{Z}_2}(q_a,q_0,q_b,q_c)}\right)^{(-1)^m\cdot\lceil\frac{m}{2}\rceil}.
	\een	
\end{theorem}

Notice that  1-leg partitions $\nu=(m,m-1,\cdots,2,1)$ with $m\in\mathbb{Z}_{\geq1}$ are $\mathbb{Z}_2\times\mathbb{Z}_2$-nonmultiregular, in which case we employ the symmetric interlacing property for restricted pyramid configurations through the antidiagonal-diagonal correspondence.
To extract more  information for 1-leg DT/PT $\mathbb{Z}_2\times\mathbb{Z}_2$-vertex correspondence, we will additionally figure out the following class of  $\mathbb{Z}_2\times\mathbb{Z}_2$-multiregular 1-leg partition $\nu$ (see Example \ref{Z2Z2-multi-nonmulti-partition}):
\ben
\nu=(m^m)=(\underbrace{m,m,\cdots,m}_m),\;\;\;\;\mbox{with } m\in2\mathbb{Z}_{\geq1},
\een
which is a special case belonging to the form \eqref{pre-symmetry1} or \eqref{pre-symmetry2}. 
To state the results in this case, we introduce the following notations.
Assume $q=q_aq_bq_cq_0$ and define   four infinite sequences of variables:
\ben
&&\mathbf{x}_1=q_0\cdot\left(q_b, q_aq_bq_c, qq_b, qq_aq_bq_c, q^2q_b, q^2q_aq_bq_c,\cdots\right),\\
&&\mathbf{y}_1=-q_0\cdot\left(1, q_bq_c, q, qq_bq_c, q^2, q^2q_bq_c,\cdots\right),\\
&&\mathbf{x}_2=\left(1, q_aq_c, q, qq_aq_c, q^2, q^2q_aq_c,\cdots\right),\\
&&\mathbf{y}_2=-\left(q_a, q_aq_bq_c, qq_a, qq_aq_bq_c, q^2q_a, q^2q_aq_bq_c,\cdots\right).
\een

In the PT side, when $\nu=(m^m)$ with $m\in2\mathbb{Z}_{\geq1}$, we first establish the connection between 1-leg PT $\mathbb{Z}_2\times\mathbb{Z}_2$-vertex $W_{\emptyset\emptyset\nu}^{\mathbb{Z}_2\times\mathbb{Z}_2}$ and  $Z_{\underline{\mathfrak{RP}}_{+}(\nu)}$, see Lemma  \ref{PT-Z2Z2-RPC+relation2}. In such a case, one has $\underline{\widetilde{\bm{\wp}}}_{\pi}(\nu)=\underline{\bm{\wp}}_{\pi}(\nu)=\pi$ and hence  $\underline{\mathfrak{RP}}_{+}(\nu)=\widetilde{\underline{\mathfrak{RP}}}_{-}(\nu)=\widetilde{\mathfrak{P}}(\nu)$, see Remark \ref{specialcase-set}. Further by studying the antidiagonal-diagonal correspondence for the restricted area in the description of $\widetilde{\mathfrak{P}}(\nu)$ (see  Lemma \ref{PT-RPC+specialcase2}),  one can  compute  $Z_{\underline{\mathfrak{RP}}_{+}(\nu)}$  using the vertex operator method, see Lemma \ref{RPC+special case2}. Notice that here we do not   relate 1-leg PT $\mathbb{Z}_2\times\mathbb{Z}_2$-vertex to the PT $\mathbb{Z}_4$-vertex, see Section 6 for more discussions. Actually we have
\begin{theorem}\label{mainresult4}(see Theorem \ref{PT-Z2Z2-1-leg-specialcase2})
	Assume $\nu=(m^m)$ with  $\bar{m}=\frac{m}{2}\in \mathbb{Z}_{\geq1}$. Let  $q=q_aq_bq_cq_0$. Then  
	\ben
	\;\;W_{\emptyset\emptyset\nu}^{\mathbb{Z}_{2}\times\mathbb{Z}_{2}}(q_0,q_b,q_c,q_a)
	=\left(\prod_{i=0}^{\bar{m}-1}\prod_{j=0}^{\bar{m}-1}\frac{1}{1-q^{i+j+1}q_aq_b}\cdot\frac{1}{1-q^{i+j}q_0q_c}\right)\sum_{\eta\subseteq(\bar{m}^{\bar{m}})} s_{\eta}(\mathbf{x}_{1}/\mathbf{y}_1)\cdot s_{\eta}(\mathbf{x}_{2}/\mathbf{y}_2).
	\een
	where the symmetric functions $s_{\eta}(\mathbf{x}_{i}/\mathbf{y}_i)$ $($$i=1, 2$$)$ are defined in Section 5.2.
\end{theorem}

In the DT side, when $\nu=(m^m)$ with $m\in2\mathbb{Z}_{\geq1}$, one  can establish the conection between 1-leg DT $\mathbb{Z}_2\times\mathbb{Z}_2$-vertex $V_{\emptyset\emptyset\nu}^{\mathbb{Z}_{2}\times\mathbb{Z}_{2}}$  and $Z_{\mathfrak{RP}_{+}(\nu)}$, see Lemma \ref{DT-Z2Z2-RPC+relation2}. By the antidiagonal-diagonal correspondence, we show $Z_{\mathfrak{RP}_{+}((m^m))}=Z_{\widetilde{\mathfrak{RP}}_{-}((\bar{m}^{\bar{m}}),(\bar{m}^{\bar{m}}),\emptyset)}$ with $\mathfrak{RP}_{+}((m^m))=\widetilde{\mathfrak{RP}}_{-}((\bar{m}^{\bar{m}}),(\bar{m}^{\bar{m}}),\emptyset)$  where the latter is a set of restricted pyramid configurations with respect to the 2-leg partition $((\bar{m}^{\bar{m}}),(\bar{m}^{\bar{m}}),\emptyset)$ where $\bar{m}=\frac{m}{2}$, see Equation \eqref{RPC-2-leg} and Lemma \ref{RPC+RPC-relation-special case2}. By the similar argument in [\cite{BCY}, Proposition 8], one can  relate $Z_{\widetilde{\mathfrak{RP}}_{-}((\bar{m}^{\bar{m}}),(\bar{m}^{\bar{m}}),\emptyset)}$ to 2-leg DT $\mathbb{Z}_4$-vertex, see Lemma \ref{RPC-Z4-2-legs}. In summary, one can establish the following connection between 1-leg DT $\mathbb{Z}_2\times\mathbb{Z}_2$-vertex and 2-leg DT $\mathbb{Z}_4$-vertex for the first time.

\begin{theorem}(see Theorem \ref{DT-Z2Z2-1leg-Z4-2leg} and Remark \ref{DT-Z2Z2-1leg-Z4-2leg-reduced})
	Assume $\nu=(m^m)$   with  $\bar{m}=\frac{m}{2}\in \mathbb{Z}_{\geq1}$.  \\ Let  $q=q_aq_bq_cq_0$. Then we have
	\ben
	\frac{V_{\emptyset\emptyset\nu}^{\mathbb{Z}_{2}\times\mathbb{Z}_{2}}(q_0,q_b,q_c,q_a)}{V_{\emptyset\emptyset\emptyset}^{\mathbb{Z}_{2}\times\mathbb{Z}_{2}}(q_0,q_b,q_c,q_a)}
	&=&\prod_{i=0}^{\bar{m}-1}\prod_{j=0}^{\bar{m}-1}\frac{1}{1-q^{i+j+1}q_aq_b}\cdot\frac{1}{1-q^{i+j}q_0q_c}\\
	&&\cdot\sum_{\eta_1,\eta_2}s_{(\bar{m}^{\bar{m}})/\eta_1^\prime}(\mathbf{x}_{1}, -\mathbf{x}_1)\cdot s_{(\bar{m}^{\bar{m}})/\eta_2^\prime}(\mathbf{x}_{2},-\mathbf{x}_2)\cdot q^{A_{\eta_2^\prime}}\cdot \overline{q^{A_{\eta_1^\prime}}}\cdot q_0^{|\eta_1|}\\
	&&\cdot \frac{V_{\eta_2^\prime\eta_1\emptyset}^{\mathbb{Z}_{4}}(q_0,q_b,q_c,q_a)}{V^{\mathbb{Z}_4}_{\emptyset\emptyset\emptyset}(q_0,q_b,q_c,q_a)}.
	\een
	where  $s_{(\bar{m}^{\bar{m}})/\eta_i^\prime}(\mathbf{x}_{i}, -\mathbf{x}_i)$ $($$i=1, 2$$)$ are the skew Schur functions (see other notations in Section 5.2).
\end{theorem}
And we also have the following explicit formula for 1-leg DT $\mathbb{Z}_2\times\mathbb{Z}_2$-vertex.
\begin{theorem}\label{mainresult6}(see Theorem \ref{DT-Z2Z2-1-leg-specialcase2})
	Assume $\nu=(m^m)$   with  $\bar{m}=\frac{m}{2}\in \mathbb{Z}_{\geq1}$.   Let  $q=q_aq_bq_cq_0$.  Then 
	\ben
	\frac{V_{\emptyset\emptyset\nu}^{\mathbb{Z}_{2}\times\mathbb{Z}_{2}}(q_0,q_b,q_c,q_a)}{V_{\emptyset\emptyset\emptyset}^{\mathbb{Z}_{2}\times\mathbb{Z}_{2}}(q_0,q_b,q_c,q_a)}=\left(\prod_{i=0}^{\bar{m}-1}\prod_{j=0}^{\bar{m}-1}\frac{1}{1-q^{i+j+1}q_aq_b}\cdot\frac{1}{1-q^{i+j}q_0q_c}\right)\sum_{\eta} s_{(\bar{m}^{\bar{m}})/\eta}(\mathbf{x}_{1}/\mathbf{y}_1)\cdot s_{(\bar{m}^{\bar{m}})/\eta}(\mathbf{x}_{2}/\mathbf{y}_2)
	\een		
 where  the symmetric functions $s_{(\bar{m}^{\bar{m}})/\eta}(\mathbf{x}_{i}/\mathbf{y}_i)$ $($$i=1, 2$$)$ are defined in Section 5.2.
\end{theorem}
Combining Theorem \ref{mainresult4} and Theorem \ref{mainresult6},  we have  another class of  1-leg DT/PT $\mathbb{Z}_2\times\mathbb{Z}_2$-vertex  correspondence in  the $\mathbb{Z}_2\times\mathbb{Z}_2$-multiregular case.
\begin{theorem}\label{mainresult7}(see Theorem \ref{DT-PT-Z2Z2-relation2})
	Assume $\nu=(m^m)$ with  $m\in 2\mathbb{Z}_{\geq1}$. Then we have
	\ben
	&&\frac{V_{\nu\emptyset\emptyset}^{\mathbb{Z}_2\times\mathbb{Z}_2}(q_0,q_b,q_c,q_a)}{V_{\emptyset\emptyset\emptyset}^{\mathbb{Z}_2\times\mathbb{Z}_2}(q_0,q_b,q_c,q_a)}=W_{\nu\emptyset\emptyset}^{\mathbb{Z}_2\times\mathbb{Z}_2}(q_0,q_b,q_c,q_a),\\
	&&\frac{V_{\emptyset\nu\emptyset}^{\mathbb{Z}_2\times\mathbb{Z}_2}(q_0,q_b,q_c,q_a)}{V_{\emptyset\emptyset\emptyset}^{\mathbb{Z}_2\times\mathbb{Z}_2}(q_0,q_b,q_c,q_a)}=W_{\emptyset\nu\emptyset}^{\mathbb{Z}_2\times\mathbb{Z}_2}(q_0,q_b,q_c,q_a),\\
	&&
	\frac{V_{\emptyset\emptyset\nu}^{\mathbb{Z}_{2}\times\mathbb{Z}_{2}}(q_0,q_b,q_c,q_a)}{V_{\emptyset\emptyset\emptyset}^{\mathbb{Z}_{2}\times\mathbb{Z}_{2}}(q_0,q_b,q_c,q_a)}=W_{\emptyset\emptyset\nu}^{\mathbb{Z}_{2}\times\mathbb{Z}_{2}}(q_0,q_b,q_c,q_a).
	\een
\end{theorem}

Based on the above two classes of 1-leg DT/PT $\mathbb{Z}_2\times\mathbb{Z}_2$-vertex  correspondence in the multiregular and nonmultiregular case,  we propose the following two  conjectures in the 1-leg case, which is analogous to the 1-leg DT/PT $\mathbb{Z}_n$-vertex  correspondence from [\cite{BCY}, Theorem 12] and [\cite{Zhang}, Theorem 5.22].

\begin{conjecture}\label{mainconj1}(see Conjecture \ref{conj1})
	Given any partition $\nu\neq\emptyset$,  we have 
	\ben
	&&\frac{V_{\nu\emptyset\emptyset}^{\mathbb{Z}_2\times\mathbb{Z}_2}(q_0,q_b,q_c,q_a)}{V_{\emptyset\emptyset\emptyset}^{\mathbb{Z}_2\times\mathbb{Z}_2}(q_0,q_b,q_c,q_a)}=W_{\nu\emptyset\emptyset}^{\mathbb{Z}_2\times\mathbb{Z}_2}(q_0,q_b,q_c,q_a)\cdot\widetilde{\mathcal{O}}_{\nu^\prime}(q_0,q_c,q_a,q_b),\\
	&&\frac{V_{\emptyset\nu\emptyset}^{\mathbb{Z}_2\times\mathbb{Z}_2}(q_0,q_b,q_c,q_a)}{V_{\emptyset\emptyset\emptyset}^{\mathbb{Z}_2\times\mathbb{Z}_2}(q_0,q_b,q_c,q_a)}=W_{\emptyset\nu\emptyset}^{\mathbb{Z}_2\times\mathbb{Z}_2}(q_0,q_b,q_c,q_a)\cdot\widetilde{\mathcal{O}}_{\nu^\prime}(q_0,q_a,q_b,q_c),\\
	&&\frac{V_{\emptyset\emptyset\nu}^{\mathbb{Z}_2\times\mathbb{Z}_2}(q_0,q_b,q_c,q_a)}{V_{\emptyset\emptyset\emptyset}^{\mathbb{Z}_2\times\mathbb{Z}_2}(q_0,q_b,q_c,q_a)}=W_{\emptyset\emptyset\nu}^{\mathbb{Z}_2\times\mathbb{Z}_2}(q_0,q_b,q_c,q_a)\cdot\widetilde{\mathcal{O}}_{\nu^\prime}(q_0,q_b,q_c,q_a),
	\een
where for any partition $\eta$,
\ben
\widetilde{\mathcal{O}}_{\eta}(q_0,q_b,q_c,q_a)=\prod_{k=0}^3\left(V_{\emptyset\emptyset\emptyset}^{\mathbb{Z}_2\times\mathbb{Z}_2}\left(\tilde{q}_{k},\tilde{q}_{k+1},\tilde{q}_{k+2},\tilde{q}_{k+3}\right)\right)^{-\llbracket\eta\rrbracket_{k}+\llbracket\eta\rrbracket_{k+1}-\llbracket\eta\rrbracket_{k+2}+\llbracket\eta\rrbracket_{k+3}}
\een	
with  the subscripts of $\llbracket\eta\rrbracket_\bullet$ and  $\tilde{q}_\bullet$  belonging to $\mathbb{Z}_4=\{0,1,2,3\}$ such that $\tilde{q}_0=q_0,\; \tilde{q}_1=q_b, \;  \tilde{q}_2=q_c$,\; $\tilde{q}_3=q_a$ and  $\llbracket\eta\rrbracket_0=|\eta|_{0},\; \llbracket\eta\rrbracket_1=|\eta|_{b},\;\llbracket\eta\rrbracket_2=|\eta|_{c},\; \llbracket\eta\rrbracket_3=|\eta|_{a}$.
\end{conjecture}

\begin{conjecture}\label{mainconj2}(see Conjecture \ref{conj2})
	If  $\nu\neq\emptyset$ is  $\mathbb{Z}_2\times\mathbb{Z}_2$-multiregular, we have 
	\ben
	&&\frac{V_{\nu\emptyset\emptyset}^{\mathbb{Z}_2\times\mathbb{Z}_2}(q_0,q_b,q_c,q_a)}{V_{\emptyset\emptyset\emptyset}^{\mathbb{Z}_2\times\mathbb{Z}_2}(q_0,q_b,q_c,q_a)}=W_{\nu\emptyset\emptyset}^{\mathbb{Z}_2\times\mathbb{Z}_2}(q_0,q_b,q_c,q_a),\\
	&&\frac{V_{\emptyset\nu\emptyset}^{\mathbb{Z}_2\times\mathbb{Z}_2}(q_0,q_b,q_c,q_a)}{V_{\emptyset\emptyset\emptyset}^{\mathbb{Z}_2\times\mathbb{Z}_2}(q_0,q_b,q_c,q_a)}=W_{\emptyset\nu\emptyset}^{\mathbb{Z}_2\times\mathbb{Z}_2}(q_0,q_b,q_c,q_a),\\
	&&\frac{V_{\emptyset\emptyset\nu}^{\mathbb{Z}_2\times\mathbb{Z}_2}(q_0,q_b,q_c,q_a)}{V_{\emptyset\emptyset\emptyset}^{\mathbb{Z}_2\times\mathbb{Z}_2}(q_0,q_b,q_c,q_a)}=W_{\emptyset\emptyset\nu}^{\mathbb{Z}_2\times\mathbb{Z}_2}(q_0,q_b,q_c,q_a).
	\een
\end{conjecture}
Then we have  evidences for Conjecture \ref{mainconj1} and Conjecture \ref{mainconj2} in this paper, see Corollary \ref{Evidences}.
Since the full 3-leg DT/PT $\mathbb{Z}_2\times\mathbb{Z}_2$-vertex satisfies the symmetry property with respect to 3 leg partitions (see Remark \ref{DT-vertex-symmetry} and Remark \ref{PT-vertex-symmetry}), we further propose the following  DT/PT $\mathbb{Z}_2\times\mathbb{Z}_2$-vertex correspondence conjectures in the general case.

\begin{conjecture}(see Conjecture \ref{conj3})
	For any triple of partitions $(\lambda_1,\lambda_2,\lambda_3)\neq(\emptyset,\emptyset,\emptyset)$,  we have 
	\ben
	\frac{V_{\lambda\mu\nu}^{\mathbb{Z}_2\times\mathbb{Z}_2}(q_0,q_b,q_c,q_a)}{V_{\emptyset\emptyset\emptyset}^{\mathbb{Z}_2\times\mathbb{Z}_2}(q_0,q_b,q_c,q_a)}=W_{\lambda\mu\nu}^{\mathbb{Z}_2\times\mathbb{Z}_2}(q_0,q_b,q_c,q_a)\cdot\widetilde{\mathcal{O}}_{\lambda\mu\nu}(q_0,q_b,q_c,q_a)
	\een
	where 
	\ben
	\widetilde{\mathcal{O}}_{\lambda\mu\nu}(q_0,q_b,q_c,q_a)=\widetilde{\mathcal{O}}_{\lambda^\prime}(q_0,q_c,q_a,q_b)\cdot\widetilde{\mathcal{O}}_{\mu^\prime}(q_0,q_a,q_b,q_c)\cdot\widetilde{\mathcal{O}}_{\nu^\prime}(q_0,q_b,q_c,q_a).
	\een
	with the notation $\widetilde{\mathcal{O}}_{\eta}(q_0,q_b,q_c,q_a)$ defined in Conjecture \ref{mainconj1}.
\end{conjecture}

\begin{conjecture}(see Conjecture \ref{conj4})
	Let $\lambda,\mu,\nu$ be three $\mathbb{Z}_2\times\mathbb{Z}_2$-multiregular partitions with $(\lambda,\mu,\nu)\neq(\emptyset,\emptyset,\emptyset)$. Then we have 
	\ben
	\frac{V_{\lambda\mu\nu}^{\mathbb{Z}_2\times\mathbb{Z}_2}(q_0,q_b,q_c,q_a)}{V_{\emptyset\emptyset\emptyset}^{\mathbb{Z}_2\times\mathbb{Z}_2}(q_0,q_b,q_c,q_a)}=W_{\lambda\mu\nu}^{\mathbb{Z}_2\times\mathbb{Z}_2}(q_0,q_b,q_c,q_a).
	\een
\end{conjecture}

This paper is organized as follows. We begin in Section 2 with recollecting vertex operators and restricted  pyramid configurations together with their  properties, which are useful for computing and formulating the 1-leg DT/PT $\mathbb{Z}_2\times\mathbb{Z}_2$-vertex. Here we also recall the definition of the PT $\mathbb{Z}_2\times\mathbb{Z}_2$-vertex and the known explicit formulas for some DT $\mathbb{Z}_2\times\mathbb{Z}_2$-vertex. In Section 3, according to the interlacing property of reverse plane partitions in the definition of 1-leg PT $\mathbb{Z}_2\times\mathbb{Z}_2$-vertex, we introduce a new type of restricted pyramid configurations  and study their antidiagonal-diagonal correspondence for computing 1-leg PT $\mathbb{Z}_2\times\mathbb{Z}_2$-vertex. Different from the DT side, we need to find and show the exact restricted area of bricks for those pyramid partitions used to construct this type of restricted pyramid configurations. By investigating the antidiagonal-diagonal correspondence for the desired restricted area, we
find a unique class of restricted pyramid configurations with the symmetric interlacing property of reverse type $\nu$ where $\nu=(m,m-1,\cdots,2,1)$ with $m\in\mathbb{Z}_{\geq1}$. In Section 4, 
with this special class of $\mathbb{Z}_2\times\mathbb{Z}_2$-nonmultiregular 1-leg partitions, as in the DT side we establish a connection between 1-leg PT $\mathbb{Z}_2\times\mathbb{Z}_2$-vertex  and 1-leg PT $\mathbb{Z}_4$-vertex in order to obtain an explicit formula for this class of 1-leg PT $\mathbb{Z}_2\times\mathbb{Z}_2$-vertex. In Section 5, we  first present a class of 1-leg DT/PT $\mathbb{Z}_2\times\mathbb{Z}_2$-vertex correspondence in the above nonmultiregular case, and then figure out another class of  1-leg DT/PT $\mathbb{Z}_2\times\mathbb{Z}_2$-vertex correspondence where 1-leg partitions are chosen to be $\nu=(m^m)$ with $m\in2\mathbb{Z}_{\geq1}$ in the $\mathbb{Z}_2\times\mathbb{Z}_2$-multiregular case. Here, we establish the relation between 1-leg DT $\mathbb{Z}_2\times\mathbb{Z}_2$-vertex and 2-leg DT $\mathbb{Z}_4$-vertex in the latter case for the first time. Based on these two classes of 1-leg DT/PT $\mathbb{Z}_2\times\mathbb{Z}_2$-vertex correspondence, we propose some conjectures for the DT/PT $\mathbb{Z}_2\times\mathbb{Z}_2$-vertex correspondence.
In Section 6, we discuss  the calculation of  the 1-leg DT/PT $\mathbb{Z}_2\times\mathbb{Z}_2$-vertex and their correspondence together with some natural applications.

{\bf Acknowledgements.} This work is supported by the National Natural Science Foundation of China (Grant No. 12671080).

\section{Preliminaries}
We will first  recollect vertex operators and their relevant properties which are useful for the computation in Section 4 and Section 5. Next we  recall the notion of restricted pyramid configurations and their relevant results, where the antidiagonal-diagonal correspondence for restriced pyramid configurations plays an  important role in computing  1-leg DT  $\mathbb{Z}_2\times\mathbb{Z}_2$-vertex. And we recall the known explicit formulas for some
DT $\mathbb{Z}_2\times\mathbb{Z}_2$-vertex  and the definition of PT $\mathbb{Z}_2\times\mathbb{Z}_2$-vertex.
\subsection{Vertex operators}
Let $\lambda\subset(\mathbb{Z}_{\geq0})^2$ be a partition (or a 2D Young diagram) with its conjugate denoted by $\lambda^\prime$. For any two partitions $\lambda=(\lambda_0,\lambda_1,\cdots)$ and $\mu=(\mu_0,\mu_1,\cdots)$, we say that $\lambda$ interlaces with $\mu$, denoted by  $\lambda\succ\mu$ or $\mu\prec\lambda$, if the row lengths $\lambda_i$, $\mu_i$ ($i\geq1$) satisfy
\ben
\lambda_0\geq\mu_0\geq\lambda_1\geq\mu_1\geq\cdots.
\een
Denote  $\lambda^\prime\succ\mu^\prime$ by $\lambda\succ^\prime\mu$ or $\mu\prec^\prime\lambda$, i.e., the column lengths $\lambda_i^\prime$, $\mu_i^\prime$ ($i\geq1$)  satisfy
\ben
\lambda_0^\prime\geq\mu_0^\prime\geq\lambda_1^\prime\geq\mu_1^\prime\geq\cdots.
\een

A plane partition (or 3D Young diagram) has the following important description.
\begin{lemma}([\cite{BY}, Definition 6])\label{interlacing}
	The following are equivalent:\\
	$(i)$ $\lambda\succ\mu$;\\
	$(ii)$ $\lambda_i^\prime-\mu_i^\prime=0\mbox{ or }1$, for any $i\geq1$\\
	$(iii)$ $\lambda$ and $\mu$ are two adjacent diagonal slices of some 3D Young diagram.
\end{lemma}
Let $\mathcal{Y}$ be the free $R$ module generated by the set $\left\{|\,\lambda\rangle \,\big|\, \lambda \mbox{ is any partition}\right\}$ where $R$ is a ring of formal Laurent series in some variables. We will introduce some vertex operators  with their action on elements in $\mathcal{Y}$ as follows.
For any variable $x$, set 
\ben
&&\Gamma_{\pm}(x)=\exp\left(\sum_{k\geq1}\frac{x^k}{k}\alpha_{\pm k}\right),\\
&&\Gamma^\prime_{\pm}(x)=\exp\left(\sum_{k\geq1}\frac{(-1)^{k-1}x^k}{k}\alpha_{\pm k}\right),\\
&&E_{\pm}(x)=\exp\left(\sum_{k\geq1}\frac{x^{2k}}{k}\alpha_{\pm 2k}\right),
\een
where one can refer to [\cite{Okounkov}, Appendix A] for the definition and property of  operators $\alpha_{\pm k}$ for $k\geq1$. 
The operators $\Gamma_{\pm}(x)$ and $\Gamma^\prime_{\pm}(x)$ have the following properties.
\begin{lemma}(see [\cite{BY}, Section 3])\label{Gamma-action}
For any variable $x$, we have
\ben
&&\Gamma_{+}(x)\bigg|\,\lambda\bigg\rangle=\sum_{\eta\prec\lambda}s_{\lambda/\eta}(x)\bigg|\,\eta\bigg\rangle,\;\;\;\;\;\; \Gamma_{-}(x)\bigg|\,\lambda\bigg\rangle=\sum_{\lambda\prec\eta}s_{\eta/\lambda}(x)\bigg|\,\eta\bigg\rangle\\
&&\Gamma^\prime_{+}(x)\bigg|\,\lambda\bigg\rangle=\sum_{\eta\prec^\prime\lambda}s_{\lambda^\prime/\eta^\prime}(x)\bigg|\,\eta\bigg\rangle,\;\;\;\;\;\; \Gamma^\prime_{-}(x)\bigg|\,\lambda\bigg\rangle=\sum_{\lambda\prec^\prime\eta}s_{\eta^\prime/\lambda^\prime}(x)\bigg|\,\eta\bigg\rangle.
\een
where  $s_{\lambda/\mu}(x):=s_{\lambda/\mu}(x,0,0,\cdots)$ is the skew Schur function with respect to variables $(x,0,0,\cdots)$.
\end{lemma}

The  operators $E_{\pm}(x)$ are first introduced in [\cite{BY}, Definition 7.4] and satisfy the following properties:
\bea\label{E-left/right}
\bigg\langle\emptyset\,\bigg|E_{-}(x)=\bigg\langle\emptyset\,\bigg|\quad\quad\quad\quad\mbox{and}\quad\quad\quad\quad E_{+}(x)\bigg|\,\emptyset\bigg\rangle=\bigg|\,\emptyset\bigg\rangle.
\eea
The weight operators are defined by the following action.
\begin{definition}([\cite{BY}, Definitions 3.4 and 7.1])
	For $g\in\mathbb{Z}_n$ and  $h, h_1,h_2\in\mathbb{Z}_2\times\mathbb{Z}_2$, define
	\ben
	&&Q_{g}\bigg|\,\lambda\bigg\rangle=\tilde{q}_{g}^{|\lambda|}\bigg|\,\lambda\bigg\rangle,\;\;\;\;\;\; Q_{h}\bigg|\,\lambda\bigg\rangle=q_{h}^{|\lambda|}\bigg|\,\lambda\bigg\rangle,\\
	&&Q_{h_1h_2}\bigg|\,\lambda\bigg\rangle=q_{h_1}^{|\{(i,j)\in\lambda\,|\,i\equiv j(\mathrm{mod}\; 2)\}|}\cdot q_{h_2}^{|\{(i,j)\in\lambda\,|\,i\not\equiv j(\mathrm{mod}\; 2)\}|}\bigg|\,\lambda\bigg\rangle,
	\een
	where $q_h, q_{h_1},q_{h_2}$  and $\tilde{q}_{g}$ are variables corresponding to colors $h, h_1,h_2\in\mathbb{Z}_2\times\mathbb{Z}_2$ and  $g\in\mathbb{Z}_n$.
\end{definition}
The  vertex operators mentioned above satisfy the following properties.
\begin{lemma}([\cite{BY}, Lemma 7.5]) \label{vertex-exchange1}
	Let $x$ and $y$ be two commuting variables, then we have 
	\ben
	&&\Gamma_{\pm}(x)=\Gamma_{\pm}^\prime(x)E_{\pm}(x),\\
	&&\left[E_{\pm}(x),E_{\pm}(y)\right]=0,\\
	&&\left[E_{\pm}(x),\Gamma_{\pm}(y)\right]=0,\\
	&&\left[E_{\pm}(x),\Gamma_{\pm}^\prime(y)\right]=0,\\
	&&E_{+}(x)\Gamma_{-}(y)=\frac{1}{1-(xy)^2}\Gamma_{-}(y)E_{+}(x),\\
	&&\Gamma_{+}(x)E_{-}(y)=\frac{1}{1-(xy)^2}E_{-}(y)\Gamma_{+}(x),\\
	&&E_{+}(x)\Gamma^\prime_{-}(y)=(1-(xy)^2)\Gamma^\prime_{-}(y)E_{+}(x),\\
	&&\Gamma^\prime_{+}(x)E_{-}(y)=(1-(xy)^2)E_{-}(y)\Gamma^\prime_{+}(x).
	\een
\end{lemma}

\begin{lemma}(see [\cite{BY}, Lemma 7.6] or [\cite{Lin}, Lemmas 2.7 and 2.8]) \label{vertex-exchange2}
	For any  $h_1,h_2\in\mathbb{Z}_2\times\mathbb{Z}_2$ and  any variable $x$, we have
	\ben
	&&E_{-}(x\sqrt{q_{h_1}q_{h_2}})Q_{h_1h_2}=Q_{h_1h_2}E_{-}(x);\\
	&&Q_{h_1h_2}E_{+}(x\sqrt{q_{h_1}q_{h_2}})=E_{+}(x)Q_{h_1h_2}.
	\een
	For any $g\in\mathbb{Z}_n$ and   any variable $y$,  we have 
	\ben
	&&E_{-}(x\tilde{q}_g)Q_{g}=Q_{g}E_{-}(x);\\
	&&Q_{g}E_{+}(x\tilde{q}_g)=E_{+}(x)Q_{g}.
	\een
\end{lemma}
By Lemma \ref{vertex-exchange1}  and [\cite{BY}, Corollary 2.3], we have
\bea\label{E-operators-1}
(E_{\pm}(x))^{-1}=(\Gamma_{\pm}(x))^{-1}\Gamma_{\pm}^\prime(x)=\exp\left(-\sum_{k\geq1}\frac{x^k}{k}\alpha_{\pm k}\right)\cdot\Gamma_{\pm}^\prime(x)=\Gamma^\prime_{\pm}(-x)\Gamma_{\pm}^\prime(x).
\eea

\begin{lemma}\label{vertex-operator-action1}
For any variable $x$, we have
\ben
&&\left(E_{+}(x)\right)^{-1}\bigg|\,\lambda\bigg\rangle=\sum_{\eta}s_{\lambda^\prime/\eta^\prime}(x,-x)\bigg|\,\eta\bigg\rangle,\\
&&\bigg\langle \lambda\,\bigg|\left(E_{-}(x)\right)^{-1}=\sum_{\eta}s_{\lambda^\prime/\eta^\prime}(x,-x)\bigg\langle \eta\,\bigg|,
\een
where $s_{\lambda/\mu}(x,-x):=s_{\lambda/\mu}(x,-x,0,\cdots)$ is the skew Schur function with respect to variables $(x,-x,0,\cdots)$.
\end{lemma}	
\begin{proof}
We will show the first equation, the second equation is similar. It follows from Equation \eqref{E-operators-1} and  Lemma \ref{Gamma-action} that
\ben
\left(E_{+}(x)\right)^{-1}\bigg|\,\lambda\bigg\rangle=\sum_{\eta\prec^\prime\mu\prec^\prime\lambda}s_{\lambda^\prime/\mu^\prime}(x)s_{\mu^\prime/\eta^\prime}(-x)\bigg|\,\eta\bigg\rangle=\sum_{\eta}s_{\lambda^\prime/\eta^\prime}(x,-x)\bigg|\,\eta\bigg\rangle
\een
where the last equation holds by [\cite{Mac}, I-(5.11)].
\end{proof}	
 
\begin{corollary}\label{vertex-operator-action2}
	Let $\mathbf{x}=(x_1, x_2, x_3,\cdots)$ and  $\mathbf{y}=(y_1, y_2, y_3,\cdots)$ be two infinite sequences of variables. Then
	\ben
	&&\prod_{i=1}^\infty\left(E_{+}(x_i)\right)^{-1}\left(E_{+}(y_i)\right)^{-1}\bigg|\,\lambda\bigg\rangle=\sum_{\eta}s_{\lambda^\prime/\eta^\prime}(\mathbf{x},\mathbf{y},-\mathbf{x},-\mathbf{y})\bigg|\,\eta\bigg\rangle,\\
	&&\bigg\langle \lambda\,\bigg|\prod_{i=1}^{\infty}\left(E_{-}(x_i)\right)^{-1}\left(E_{-}(y_i)\right)^{-1}=\sum_{\eta}s_{\lambda^\prime/\eta^\prime}(\mathbf{x},\mathbf{y},-\mathbf{x},-\mathbf{y})\bigg\langle \eta\,\bigg|.
	\een	
\end{corollary}	
\begin{proof}
It follows from Lemma \ref{vertex-operator-action1} and [\cite{Mac}, I-(5.11)] together with symmetric   skew Schur functions.	
\end{proof}	 
 
\subsection{Restricted pyramid configurations}
We will  briefly recollect the definition of pyramid partitions and  restricted pyramid configurations together with their relevant results, see  [\cite{BY}, Section 5] and  [\cite{Lin}, Sections 3 and 4] for more details. Let $\mathbb{Z}_2\times\mathbb{Z}_2=\{0,a,b,c\}$.
Let $P$ be a quiver with vertices  $\{0,a,b,c\}$ and  edges labelled by $\{v_1,w_1,v_2,w_2\}$ as follow.
\begin{displaymath}
\xymatrix@=2cm{
	*+[o][F]{0} \ar@<.5ex>[r]^{v_1} \ar@<.5ex>[d]^{v_2} & *+[o][F]{a} \ar@<.5ex>[l]^{w_1} \ar@<.5ex>[d]^{w_2} \\
	*+[o][F]{b} \ar@<.5ex>[r]^{w_1} \ar@<.5ex>[u]^{w_2} & *+[o][F]{c} \ar@<.5ex>[l]^{v_1} \ar@<.5ex>[u]^{v_2}	
}
\end{displaymath}
A  word in $P$ is  defined to be the concatenation of the  edge labels of some directed path in $P$. The multiplication $B_1B_2$  of two words $B_1$ and $B_2$ is defined  by concatenating $B_1$ and $B_2$
if the result is also a word in $P$, otherwise  $B_1B_2$ is defined to be 0.
  Let $\mathbb{C}P$ be the path algebra spanned by  all words in $P$.  
Let $\mathcal{I}=\left\langle \upsilon_1\omega_i\upsilon_2-\upsilon_2\omega_i\upsilon_1, \omega_1\upsilon_j\omega_2-\omega_2\upsilon_j\omega_1\,|\,i,j\in\{1,2\}\right\rangle.$ A brick is an element   $[B]$ in $\mathbb{C}P/\mathcal{I}$, where $B$ is a word in $\mathbb{C}P$ with the starting vertex  $0$. Let $\mathfrak{B}$ be the set of all bricks. 
\begin{definition} \label{PP-generalize-RPC}(see [\cite{BY}, Definition 5.6] and [\cite{Lin}, Definition 3.1])
A pyramid partition $\pi$ is  a finite subset of $\mathfrak{B}$ such that if $[B]\in\pi$, then every prefix of $B$ also represents a brick in $\pi$. Let $\mathfrak{P}$ be the set of all pyramid partitions.  For any pyramid partition $\pi\in\mathfrak{P}$,  any finite subset $\bm{\wp}\subseteq\pi$ is called a restricted pyramid configuration.
\end{definition}	
\begin{remark}
The notion of restricted pyramid configurations  generalizes that of pyramid partitions.
\end{remark}	

The color of any brick in  a restricted pyramid configuration  is defined by
\begin{definition}([\cite{BY}, Definition 5.5])\label{color-brick-RPC}
	The coloring for any brick in  $\mathfrak{B}$  is define as the map 
	\ben
	K_{\mathfrak{P}}:\mathfrak{B}\to \mathbb{Z}_2\times\mathbb{Z}_2
	\een
	where $K_{\mathfrak{P}}([B])$ is the final vertex of any path whose word is $B$. We call $K_{\mathfrak{P}}([B])$ the color of   $[B]$. 
\end{definition}

The position of any brick in  $\mathfrak{B}$ is described as follows.
\begin{definition} ([\cite{BY}, Definition 5.4]) 
Let the edge labels be interpreted as vectors in $\mathbb{Z}^{3}$ by setting
\ben
\upsilon_1=(-1,0,1),\;\;\upsilon_2=(1,0,1),\;\;\omega_1=(0,-1,1),\;\;\omega_2=(0,1,1).
\een
The position of a brick $[B]$ in $\mathbb{Z}^3$ is defined to be the sum of vectors corresponding to the edge labels in $[B]$. The position of the brick corresponding to the empty word $[\,]$ is defined as  $(0,0,0)$. 
\end{definition}
For any pyramid partition $\pi$, let $\pi_k$ be  the $k$-th diagonal slice of $\pi$, i.e. the set of all bricks in $\pi$ whose position $(x,y,z)$ satisfying $x-y=k$ and let $\widetilde{\pi}_k$ be  the $k$-th antidiagonal slice of $\pi$, i.e. the set of all bricks in $\pi$ whose position $(x,y,z)$ satisfying $x+y=k$. Similarly, for any restricted pyramid configuration $\bm{\wp}\subseteq\pi$ for  some  $\pi\in\mathfrak{P}$, let 
$
\bm{\wp}_k:=\bm{\wp}\cap\pi_k
$
be  the $k$-th diagonal slice of $\bm{\wp}$  and  let 
$
\widetilde{\bm{\wp}}_k:=\bm{\wp}\cap\widetilde{\pi}_k
$
be  the $k$-th antidiagonal slice of $\bm{\wp}$. It is shown in [\cite{BY}, Lemma 5.8 and Section 7]  that any $k$-th diagonal slice $\pi_k$ is colored by $0, b, c, a$ if $k\equiv0, 1, 2, 3\; (\mbox{mod } 4) $ respectively,  and any $k$-th antidiagonal slice $\widetilde{\pi}_k$ is checkerborder colored by $0, c$ or $a, b$, see  [\cite{BY}, Figure 6] .

The edge sequence of $\nu$ is defined  in [\cite{BCY}, Section 7.1] that for $t\in\mathbb{Z}$ by 
\ben
\nu(t)=\left\{
\begin{aligned}
	&+1 ,\;\;\;\;\;\; \mbox{if $t\in\mathit{S}(\nu)$}, \\
	& -1 ,\;\;\;\;\;\; \mbox{if $t\notin\mathit{S}(\nu)$}.
\end{aligned}
\right.
\een
where 
$
\mathit{S}(\nu)=\{\nu_j-j-1\,|\,j\geq0\}\subset\mathbb{Z}.
$
\begin{definition}([\cite{BCY}, Definition 31])
	Let $\xi_1$ and $\xi_2$ be two partitions and $\tau=\pm1$, define
	\ben
	\xi_1\underset{\tau}{\prec\succ}\xi_2=\left\{
	\begin{aligned}
		&\xi_1\prec\xi_2 ,\;\;\;\;\;\; \mbox{if $\tau=+1$}, \\
		&\xi_1\succ\xi_2 ,\;\;\;\;\;\; \mbox{if $\tau=-1$}.
	\end{aligned}
	\right.
	\een
	and 
	\ben
	\xi_1\underset{\tau}{\prec\succ^\prime}\xi_2=\left\{
	\begin{aligned}
		&\xi_1\prec^\prime\xi_2 ,\;\;\;\;\;\; \mbox{if $\tau=+1$}, \\
		&\xi_1\succ^\prime\xi_2 ,\;\;\;\;\;\; \mbox{if $\tau=-1$}.
	\end{aligned}
	\right.
	\een
\end{definition}
Now we have the following description of interlacing properties.

\begin{definition}([\cite{Lin}, Definition 3.4])\label{dfn-interlacing}
	Let $\nu$ be a partition. We say that a sequence of partitions $\{\eta_k\}_{k\in\mathbb{Z}}$ satisfies the interlacing property of the first type $\nu$ if the following interlacing relations hold:
	\ben
	\cdots\underset{\nu^\prime(-5)}{\prec\succ}\eta_4\underset{\nu^\prime(-4)}{\prec\succ}\eta_3\underset{\nu^\prime(-3)}{\prec\succ}\eta_2\underset{\nu^\prime(-2)}{\prec\succ}\eta_1\underset{\nu^\prime(-1)}{\prec\succ}\eta_0\underset{\nu^\prime(0)}{\prec\succ}\eta_{-1}\underset{\nu^\prime(1)}{\prec\succ}\eta_{-2}\underset{\nu^\prime(2)}{\prec\succ}\eta_{-3}\underset{\nu^\prime(3)}{\prec\succ}\eta_{-4}\underset{\nu^\prime(4)}{\prec\succ}\cdots
	\een
	or equivalently 
	\ben
	\eta_{k}\underset{\nu^\prime(-k)}{\prec\succ}\eta_{k-1},\;\;\;\;\;\; \forall\, k\in\mathbb{Z}.
	\een

	We say that a sequence of partitions $\{\eta_k\}_{k\in\mathbb{Z}}$ satisfies the interlacing property of the second type $\nu$ if the following interlacing relations hold:
	\ben
	\cdots\underset{\nu^\prime(-5)}{\prec\succ}\eta_4\underset{\nu^\prime(-4)}{\prec\succ^\prime}\eta_3\underset{\nu^\prime(-3)}{\prec\succ}\eta_2\underset{\nu^\prime(-2)}{\prec\succ^\prime}\eta_1\underset{\nu^\prime(-1)}{\prec\succ}\eta_0\underset{\nu^\prime(0)}{\prec\succ^\prime}\eta_{-1}\underset{\nu^\prime(1)}{\prec\succ}\eta_{-2}\underset{\nu^\prime(2)}{\prec\succ^\prime}\eta_{-3}\underset{\nu^\prime(3)}{\prec\succ}\eta_{-4}\underset{\nu^\prime(4)}{\prec\succ^\prime}\cdots
	\een
	or equivalently 
	\ben
	\eta_{2k}\underset{\nu^\prime(-2k)}{\prec\succ^\prime}\eta_{2k-1}\;\;\mbox{and}\;\;\;\eta_{2k+1}\underset{\nu^\prime(-2k-1)}{\prec\succ}\eta_{2k},\;\;\;\;\;\; \forall\, k\in\mathbb{Z}.
	\een
	
	Here we use the edge sequence of $\nu^\prime$.
\end{definition}
\begin{definition}([\cite{Lin}, Definition 3.5])\label{interlacing-second-type}
	Let $\nu$ be a partition.  For any pyramid partition $\pi\in\mathfrak{P}$, we say that a restricted pyramid configuration $\bm{\wp}\subseteq\pi$  is of antidiagonal $($resp. diagonal$)$ type $\nu$ if the induced sequence $\{\widetilde{\bm{\wp}}_k\}_{k\in\mathbb{Z}}$  $($resp. $\{\bm{\wp}_k\}_{k\in\mathbb{Z}}$$)$ 
	satisfies the interlacing property of the second type $\nu$.
\end{definition}
\begin{definition}([\cite{Lin}, Definition 3.6])\label{dfn-symmetric-interlacing}
	We say that a restricted pyramid configuration $\bm{\wp}$ has the symmetric interlacing property of type $\nu$ if $\bm{\wp}$ is  both  of antidiagonal  type $\nu$ and of  diagonal type $\nu$.
\end{definition}
It is shown in [\cite{BY}, Section 5] that a pyramid partition $\pi=\bigcup\limits_{k\in\mathbb{Z}}\pi_k=\bigcup\limits_{k\in\mathbb{Z}}\widetilde{\pi}_k$ has  the following interlacing properties
\bea\label{diagonal-interlacing}
&&\cdots\prec\pi_{-5}\prec^\prime\pi_{-4}\prec\pi_{-3}\prec^\prime\pi_{-2}\prec\pi_{-1}\prec^\prime\pi_0\succ\pi_1\succ^\prime\pi_2\succ\pi_3\succ^\prime\pi_4\succ\pi_5\succ^\prime\cdots,\\
&&\label{antidiagonal-interlacing}
\cdots\prec\widetilde{\pi}_{-5}\prec^\prime\widetilde{\pi}_{-4}\prec\widetilde{\pi}_{-3}\prec^\prime\widetilde{\pi}_{-2}\prec\widetilde{\pi}_{-1}\prec^\prime\widetilde{\pi}_0\succ\widetilde{\pi}_1\succ^\prime\widetilde{\pi}_2\succ\widetilde{\pi}_3\succ^\prime\widetilde{\pi}_4\succ\widetilde{\pi}_5\succ^\prime\cdots.
\eea
or equivalently 
\ben
&&\pi_{2k}\succ\pi_{2k+1},\;\;\pi^\prime_{-2k}\succ\pi^\prime_{-2k-1},\;\;\pi_{2k+1}^\prime\succ\pi_{2k+2}^\prime,\;\;\pi_{-2k-1}\succ\pi_{-2k-2},\\
&&\widetilde{\pi}_{2k}\succ\widetilde{\pi}_{2k+1},\;\;\widetilde{\pi}^\prime_{-2k}\succ\widetilde{\pi}^\prime_{-2k-1},\;\;\widetilde{\pi}_{2k+1}^\prime\succ\widetilde{\pi}_{2k+2}^\prime,\;\;\widetilde{\pi}_{-2k-1}\succ\widetilde{\pi}_{-2k-2}.
\een
That is, any pyramid partition has the symmetric interlacing property of type $\emptyset$. We simplify the notation for  bricks in  antidiagonal or diagonal slices as follows. For $i,j\in\mathbb{Z}_{\geq0}$ and $k\in\mathbb{Z}$,
\ben
&&\widetilde{\mathbf{S}}_{2k}(i,j)=\left\{
\begin{aligned}
	& \left[(\upsilon_{1}\omega_1)^{-k}(\upsilon_1\omega_2)^j(\upsilon_2\omega_1)^i\right]\, \;\;\;\;\;\;\; \quad\quad \mbox{if  $k\leq 0$},\\
	& \left[(\upsilon_{2}\omega_2)^k(\upsilon_1\omega_2)^j(\upsilon_2\omega_1)^i\right], \;\;\;\;\;\;\;\;\quad\quad \mbox{if  $k>0$}.
\end{aligned}
\right.\\
&&\widetilde{\mathbf{S}}_{2k-1}(i,j)=\left\{
\begin{aligned}
	& \left[(\upsilon_{1}\omega_1)^{-k}\upsilon_1(\omega_2\upsilon_1)^j(\omega_1\upsilon_2)^i\right],  \;\;\;\;\;\; \mbox{if  $k\leq0$},\\
	& \left[(\upsilon_{2}\omega_2)^{k-1}\upsilon_2(\omega_2\upsilon_1)^j(\omega_1\upsilon_2)^i\right],\;\;\;\;\; \mbox{if  $k>0$}.
\end{aligned}
\right.\\
&&\mathbf{S}_{2k}(i,j)=\left\{
\begin{aligned}
	& \left[(\upsilon_{1}\omega_2)^{-k}(\upsilon_1\omega_1)^j(\upsilon_2\omega_2)^i\right],  \;\;\;\;\;\;\quad\quad\mbox{if  $k\leq0$},\\
	& \left[(\upsilon_{2}\omega_1)^k(\upsilon_1\omega_1)^j(\upsilon_2\omega_2)^i\right],\;\;\;\;\;\;\;\; \quad\quad\mbox{if  $k>0$}.
\end{aligned}
\right.\\
&&\mathbf{S}_{2k-1}(i,j)=\left\{
\begin{aligned}
	& \left[(\upsilon_{1}\omega_2)^{-k}\upsilon_1(\omega_1\upsilon_1)^j(\omega_2\upsilon_2)^i\right],  \;\;\;\;\;\;\mbox{if  $k\leq0$},\\
	& \left[(\upsilon_{2}\omega_1)^{k-1}\upsilon_2(\omega_1\upsilon_1)^j(\omega_2\upsilon_2)^i\right],\;\;\;\;\; \mbox{if  $k>0$}.
\end{aligned}
\right.
\een
The antidiagonal-diagonal correspondence for bricks depends on the following result.
\begin{lemma}([\cite{Lin}, Lemma 3.8])\label{antidiagonal-diagonal}
	If $k\leq0$, we have
	\ben
	\widetilde{\mathbf{S}}_{2k}(i,j)=\left\{
	\begin{aligned}
		& \mathbf{S}_{-2(j-i)}(i,i-k),  \;\;\;\;\;\;\; \mbox{if  $j\geq i\geq0$},\\
		& \mathbf{S}_{2(i-j)}(j,j-k),\;\;\;\;\;\;\;\;\; \mbox{if  $i\geq j\geq0$}.
	\end{aligned}
	\right.
	\een
	and 
	\ben
	\widetilde{\mathbf{S}}_{2k-1}(i,j)=\left\{
	\begin{aligned}
		& \mathbf{S}_{-2(j-i)-1}(i,i-k),  \;\;\;\;\;\;\;\;\;\;\;\;\;\, \mbox{if  $j\geq i\geq0$},\\
		& \mathbf{S}_{2(i-j)-1}(j,j-k+1),\;\;\;\;\;\;\;\;\; \mbox{if  $i> j\geq0$}.
	\end{aligned}
	\right.
	\een
	If $k>0$, we have
	\ben
	\widetilde{\mathbf{S}}_{2k}(i,j)=\left\{
	\begin{aligned}
		& \mathbf{S}_{-2(j-i)}(i+k,i),  \;\;\;\;\;\;\; \mbox{if  $j\geq i\geq0$},\\
		& \mathbf{S}_{2(i-j)}(j+k,j),\;\;\;\;\;\;\;\;\; \mbox{if  $i\geq j\geq0$}.
	\end{aligned}
	\right.
	\een
	and 
	\ben
	\widetilde{\mathbf{S}}_{2k-1}(i,j)=\left\{
	\begin{aligned}
		& \mathbf{S}_{-2(j-i-1)-1}(i+k,i),   \;\;\;\;\;\;\;\;\;\;\;\;\;\, \mbox{if  $j> i\geq0$},\\
		& \mathbf{S}_{2(i-j+1)-1}(j+k-1,j),\;\;\;\;\;\;\;\;\; \mbox{if  $i\geq j\geq0$}.
	\end{aligned}
	\right.
	\een
\end{lemma}
Similarly, we have the following diagonal-antidiagonal correspondence for bricks.
\begin{lemma}\label{diagonal-antidiagonal}
	If $k\leq0$, we have
	\ben
	\mathbf{S}_{2k}(i,j)=\left\{
	\begin{aligned}
		& 	\widetilde{\mathbf{S}}_{-2(j-i)}(i,i-k),  \;\;\;\;\;\;\; \mbox{if  $j\geq i\geq0$},\\
		& \widetilde{\mathbf{S}}_{2(i-j)}(j,j-k),\;\;\;\;\;\;\;\;\; \mbox{if  $i\geq j\geq0$}.
	\end{aligned}
	\right.
	\een
	and 
	\ben
	\mathbf{S}_{2k-1}(i,j)=\left\{
	\begin{aligned}
		& \widetilde{\mathbf{S}}_{-2(j-i)-1}(i,i-k),  \;\;\;\;\;\;\;\;\;\;\;\;\;\, \mbox{if  $j\geq i\geq0$},\\
		& \widetilde{\mathbf{S}}_{2(i-j)-1}(j,j-k+1),\;\;\;\;\;\;\;\;\; \mbox{if  $i> j\geq0$}.
	\end{aligned}
	\right.
	\een
	If $k>0$, we have
	\ben
	\mathbf{S}_{2k}(i,j)=\left\{
	\begin{aligned}
		& \widetilde{\mathbf{S}}_{-2(j-i)}(i+k,i),  \;\;\;\;\;\;\; \mbox{if  $j\geq i\geq0$},\\
		& \widetilde{\mathbf{S}}_{2(i-j)}(j+k,j),\;\;\;\;\;\;\;\;\; \mbox{if  $i\geq j\geq0$}.
	\end{aligned}
	\right.
	\een
	and 
	\ben
	\mathbf{S}_{2k-1}(i,j)=\left\{
	\begin{aligned}
		& \widetilde{\mathbf{S}}_{-2(j-i-1)-1}(i+k,i),   \;\;\;\;\;\;\;\;\;\;\;\;\;\, \mbox{if  $j> i\geq0$},\\
		& \widetilde{\mathbf{S}}_{2(i-j+1)-1}(j+k-1,j),\;\;\;\;\;\;\;\;\; \mbox{if  $i\geq j\geq0$}.
	\end{aligned}
	\right.
	\een
\end{lemma}
We employ the following notations to construct restricted pyramid configurations  of antidiagonal $($resp. diagonal$)$ type $\nu$.
For any fixed partition $\nu$, set 
\ben
&&\varepsilon_1(\nu;\imath)=\sum_{t=0}^\imath\frac{\nu^\prime(2t)+1}{2},\;\;\;\;\;\;\;\;
\varepsilon_2(\nu;\imath)=\sum_{t=0}^\imath\frac{\nu^\prime(2t+1)+1}{2},\\
&&\varepsilon_3(\nu;\jmath)=\sum_{t=1}^\jmath\frac{1-\nu^\prime(-2t)}{2},\;\;\;\;\;
\varepsilon_4(\nu;\jmath)=\sum_{t=1}^\jmath\frac{1-\nu^\prime(-2t+1)}{2},
\een
where  if $\imath<0$, define $\varepsilon_i(\nu;\imath)=0$  for $i=1,2$ and if $\jmath<1$, define $\varepsilon_j(\nu;\jmath)=0$  for $j=3,4$. Since it is clear that $\nu^\prime(t)=-1$  for $t\gg0$ and $\nu^\prime(t)=1$ for $t\ll0$ for any given partition $\nu$, we define
\ben
&&\rho_1(\nu)=\max\left\{\varepsilon_2(\nu;+\infty),\; \varepsilon_4(\nu;+\infty)\right\};\\
&&\rho_2(\nu)=\max\left\{\varepsilon_1(\nu;+\infty),\; \varepsilon_3(\nu;+\infty)\right\}.
\een
where $\varepsilon_i(\nu;+\infty)=\max\{\varepsilon_i(\nu;\imath)\,|\,\imath\geq0\}$ and $\varepsilon_j(\nu;+\infty)=\max\{\varepsilon_j(\nu;\jmath)\,|\,\jmath\geq0\}$  for $i=1,2$ and $j=3,4$.
For a given partition $\nu$, we set
\ben
&&\widetilde{\mathcal{S}}_{2k}(\nu)=\left\{
\begin{aligned}
	&\left\{ \widetilde{\mathbf{S}}_{2k}(i,j)\,\bigg|\,i\geq\rho_{1}(\nu)-\varepsilon_2(\nu;-k-1),\; j\geq \rho_{2}(\nu)-\varepsilon_1(\nu;-k-1) \right\},  \;\; \mbox{if  $k\leq 0$},\\
	&\left\{ \widetilde{\mathbf{S}}_{2k}(i,j)\,\bigg|\,i\geq\rho_{1}(\nu)-\varepsilon_4(\nu;k),\; j\geq\rho_{2}(\nu)- \varepsilon_3(\nu;k)\right\},  \;\; \;\; \;\; \;\; \;\; \;\; \;\; \;\; \;\; \;\; \mbox{if  $k> 0$}.
\end{aligned}
\right.
\\
&&\widetilde{\mathcal{S}}_{2k-1}(\nu)=\left\{
\begin{aligned}
	&\left\{ \widetilde{\mathbf{S}}_{2k-1}(i,j)\,\bigg|\,i\geq\rho_{1}(\nu)- \varepsilon_2(\nu;-k-1),\; j\geq \rho_{2}(\nu)-\varepsilon_1(\nu;-k) \right\},  \;\; \mbox{if  $k\leq 0$},\\
	&\left\{ \widetilde{\mathbf{S}}_{2k-1}(i,j)\,\bigg|\,i\geq\rho_{1}(\nu)-\varepsilon_4(\nu;k),\; j\geq\rho_{2}(\nu)- \varepsilon_3(\nu;k-1) \right\},  \;\;\;\; \;\; \;\, \mbox{if  $k> 0$}.
\end{aligned}
\right.
\een
and 
\ben
&&\mathcal{S}_{2k}(\nu)=\left\{
\begin{aligned}
	&\left\{ \mathbf{S}_{2k}(i,j)\,\bigg|\,i\geq\rho_{1}(\nu)-\varepsilon_2(\nu;-k-1),\; j\geq \rho_{2}(\nu)-\varepsilon_1(\nu;-k-1) \right\},  \;\; \mbox{if  $k\leq 0$},\\
	&\left\{ \mathbf{S}_{2k}(i,j)\,\bigg|\,i\geq\rho_{1}(\nu)- \varepsilon_4(\nu;k),\; j\geq\rho_{2}(\nu)- \varepsilon_3(\nu;k)\right\},  \;\; \;\; \;\; \;\; \;\; \;\; \;\; \;\; \;\; \;\; \mbox{if  $k> 0$}.
\end{aligned}
\right.
\\
&&\mathcal{S}_{2k-1}(\nu)=\left\{
\begin{aligned}
	&\left\{ \mathbf{S}_{2k-1}(i,j)\,\bigg|\,i\geq\rho_{1}(\nu)- \varepsilon_2(\nu;-k-1),\; j\geq \rho_{2}(\nu)-\varepsilon_1(\nu;-k)  \right\},  \;\; \mbox{if  $k\leq 0$},\\
	&\left\{ \mathbf{S}_{2k-1}(i,j)\,\bigg|\,i\geq\rho_{1}(\nu)-\varepsilon_4(\nu;k),\; j\geq\rho_{2}(\nu)- \varepsilon_3(\nu;k-1) \right\},  \;\;\;\; \;\; \;\, \mbox{if  $k> 0$}.
\end{aligned}
\right.
\een
\begin{definition}([\cite{Lin}, Definition 3.11])\label{dfn-antidiag-diag-RPC}
	Let $\nu$ be a partition. For any pyramid partition $\pi\in\mathfrak{P}$, set
	\ben
	\widetilde{\bm{\wp}}_{\pi}(\nu)=\bigcup_{k\in\mathbb{Z}}\widetilde{\mathcal{S}}_{k}(\nu)\cap\widetilde{\pi}_{k};\;\;\;\;
	\bm{\wp}_{\pi}(\nu)=\bigcup_{k\in\mathbb{Z}}\mathcal{S}_{k}(\nu)\cap\pi_{k}.
	\een
\end{definition}
\begin{lemma}([\cite{Lin}, Lemma 3.12])\label{RPC-interlacing1}
	Let $\nu$ be a partition. For any pyramid partition $\pi\in\mathfrak{P}$, the restricted pyramid configuration $\widetilde{\bm{\wp}}_{\pi}(\nu)$ $($resp. $\bm{\wp}_{\pi}(\nu)$$)$ is of antidiagonal $($resp. diagonal$)$ type $\nu$.
\end{lemma}

\begin{definition}([\cite{Lin}, Definition 3.14]) \label{Two classes of RPC}
	Let $\nu$ be a partition. Define the following two sets of restricted pyramid configurations
	\ben
	\mathfrak{RP}_{+}(\nu)=\left\{\widetilde{\bm{\wp}}_{\pi}(\nu)\;\bigg| \;\pi\in\mathfrak{P}\right\},\;\;\;\;\;\;
	\mathfrak{RP}_{-}(\nu)=\left\{\bm{\wp}_{\pi}(\nu)\;\bigg| \;\pi\in\mathfrak{P}\right\}.
	\een
\end{definition}

\begin{definition}([\cite{Lin}, Definition 4.2])\label{GF-RPC}
	For any partition $\nu$, define	
	\ben
	&&Z_{\mathfrak{RP}_{+}(\nu)}=\sum_{\bm{\wp}\in\mathfrak{RP}_{+}(\nu)}\prod_{g\in\mathbb{Z}_2\times\mathbb{Z}_2}q_{g}^{|\bm{\wp}|_g},\;\;\;\;\;\;\;
	Z_{\mathfrak{RP}_{-}(\nu)}=\sum_{\bm{\wp}\in\mathfrak{RP}_{-}(\nu)}\prod_{g\in\mathbb{Z}_2\times\mathbb{Z}_2}q_{g}^{|\bm{\wp}|_g}
	\een
	where $|\bm{\wp}|_g:=|K_{\mathfrak{P}}^{-1}(g)\cap\bm{\wp}|$ is the number of bricks colored $g$ in $\bm{\wp}$.
\end{definition}
\begin{proposition}([\cite{Lin}, Proposition 3.27])\label{unique symmetric interlacing}
	Let $\nu\neq\emptyset$ be a  partition. Then  $\widetilde{\bm{\wp}}_{\pi}(\nu)=\bm{\wp}_{\pi}(\nu)$ holds for any pyramid  partition $\pi\in\mathfrak{P}$ if and only if $\nu=(m,m-1,\cdots,2,1)$ where  $m$ is the length of $\nu$. In particular, we have 
	$\mathfrak{RP}_{+}(\nu)=\mathfrak{RP}_{-}(\nu)$  for  $\nu=(m,m-1,\cdots,2,1)$ with $m\in\mathbb{Z}_{\geq1}$. 
\end{proposition}
When $\nu=(m,m-1,\cdots,2,1)$ with $m\in\mathbb{Z}_{\geq1}$, the antidiagonal-diagonal correspondence $\mathfrak{RP}_{+}(\nu)=\mathfrak{RP}_{-}(\nu)$ plays a crucial role in   relating  1-leg DT $\mathbb{Z}_2\times\mathbb{Z}_2$-vertex $V_{\emptyset\emptyset\nu}^{\mathbb{Z}_2\times\mathbb{Z}_2}$ to   1-leg DT $\mathbb{Z}_4$-vertex $V_{\emptyset\emptyset\nu}^{\mathbb{Z}_4}$ since one can establish the connection between $V_{\emptyset\emptyset\nu}^{\mathbb{Z}_2\times\mathbb{Z}_2}$ (resp. $V_{\emptyset\emptyset\nu}^{\mathbb{Z}_4}$)   and $Z_{\mathfrak{RP}_{+}(\nu)}$ (resp. $	Z_{\mathfrak{RP}_{-}(\nu)}$).

For any   $A\subseteq(\mathbb{Z}_{\geq0})^2$ and $\mathcal{A}=\{a(i,j)\,|\,(i,j)\in A\}$, we define
\ben
\mathcal{A}^c=\left\{a(i,j)\,|\,(i,j)\in (\mathbb{Z}_{\geq0})^2\setminus A\right\}
\een
where $a(i,j)$ is defined for any $(i,j)\in(\mathbb{Z}_{\geq0})^2$.

Next, we show the following antidiagonal-diagonal correspondence for subsequent use in Section 3.
\begin{lemma}\label{antidiagonal-diagonal-set}
	Let $l_1, l_2\in\mathbb{Z}_{\geq0}$. If $k\leq0$, then 
	\ben
	\quad\left\{ \widetilde{\mathbf{S}}_{2k}(i,j)\,\bigg|\,i\geq l_1,\, j\geq l_2  \right\}^c
	=\left\{
	\begin{aligned}
		&\left(\bigcup_{i=0}^{l_2-1}\bigcup_{l\in\mathbb{Z}}\mathbf{S}_{2l}(i,i-k)\right)\bigcup\left(\bigcup_{i=l_2}^{l_1-1}\bigcup_{l=-\infty}^{l_1-i-1}\mathbf{S}_{2l}(i,i-k)\right),  \;\;\;\; \mbox{if  $l_1\geq l_2$},\\
		&\left(\bigcup_{i=0}^{l_1-1}\bigcup_{l\in\mathbb{Z}}\mathbf{S}_{2l}(i,i-k)\right)\bigcup\left(\bigcup_{i=l_1}^{l_2-1}\bigcup_{l=-\infty}^{l_2-i-1}\mathbf{S}_{-2l}(i,i-k)\right) ,  \;\; \mbox{if  $l_2\geq l_1$},
	\end{aligned}
	\right.
	\een
	and 
	\ben
	&&\left\{ \widetilde{\mathbf{S}}_{2k-1}(i,j)\,\bigg|\,i\geq l_1,\, j\geq l_2  \right\}^c\\
	&=&\left\{
	\begin{aligned}
		&\left(\bigcup_{i=0}^{l_1-1}\bigcup_{l=-\infty}^{-1}\mathbf{S}_{2l+1}(i,i-k)\right)\bigcup\left(\bigcup_{i=0}^{l_2-1}\bigcup_{l=0}^{\infty}\mathbf{S}_{2l+1}(i,i-k+1)\right)\bigcup\left(\bigcup_{i=l_2}^{l_1-2}\bigcup_{l=0}^{l_1-i-2}\mathbf{S}_{2l+1}(i,i-k+1)\right),  \\ & \quad\quad\quad\quad\quad\quad \quad\quad\quad\quad\quad\quad \quad\quad\quad\quad\quad\quad \quad\quad\quad\quad\quad\quad \quad\quad\quad\quad\quad\quad \quad\quad\quad\quad\quad\quad \mbox{if  $l_1\geq l_2$},\\
		&\left(\bigcup_{i=0}^{l_2-1}\bigcup_{l=0}^{\infty}\mathbf{S}_{2l+1}(i,i-k+1)\right)\bigcup\left(\bigcup_{i=0}^{l_1-1}\bigcup_{l=-\infty}^{-1}\mathbf{S}_{2l+1}(i,i-k)\right)\bigcup\left(\bigcup_{i=l_1}^{l_2-1}\bigcup_{l=1}^{l_2-i}\mathbf{S}_{-2l+1}(i,i-k)\right), \\ & \quad\quad\quad\quad\quad\quad \quad\quad\quad\quad\quad\quad \quad\quad\quad\quad\quad\quad \quad\quad\quad\quad\quad\quad \quad\quad\quad\quad\quad\quad \quad\quad\quad\quad\quad\quad \mbox{if  $l_2\geq l_1$}.
	\end{aligned}
	\right.
	\een
		If $k>0$, then 
	\ben
	\quad\left\{ \widetilde{\mathbf{S}}_{2k}(i,j)\,\bigg|\,i\geq l_1,\, j\geq l_2  \right\}^c
	=\left\{
	\begin{aligned}
		&\left(\bigcup_{i=0}^{l_2-1}\bigcup_{l\in\mathbb{Z}}\mathbf{S}_{2l}(i+k,i)\right)\bigcup\left(\bigcup_{i=l_2}^{l_1-1}\bigcup_{l=-\infty}^{l_1-i-1}\mathbf{S}_{2l}(i+k,i)\right),  \;\;\;\; \mbox{if  $l_1\geq l_2$},\\
		&\left(\bigcup_{i=0}^{l_1-1}\bigcup_{l\in\mathbb{Z}}\mathbf{S}_{2l}(i+k,i)\right)\bigcup\left(\bigcup_{i=l_1}^{l_2-1}\bigcup_{l=-\infty}^{l_2-i-1}\mathbf{S}_{-2l}(i+k,i)\right) ,  \;\; \mbox{if  $l_2\geq l_1$},
	\end{aligned}
	\right.
	\een
	and 
	\ben
	&&\left\{ \widetilde{\mathbf{S}}_{2k-1}(i,j)\,\bigg|\,i\geq l_1,\, j\geq l_2  \right\}^c\\
	&=&\left\{
	\begin{aligned}
		&\left(\bigcup_{i=0}^{l_1-1}\bigcup_{l=-\infty}^{-1}\mathbf{S}_{2l+1}(i+k,i)\right)\bigcup\left(\bigcup_{i=0}^{l_2-1}\bigcup_{l=0}^{\infty}\mathbf{S}_{2l+1}(i+k-1,i)\right)\bigcup\left(\bigcup_{i=l_2}^{l_1-1}\bigcup_{l=0}^{l_1-i-1}\mathbf{S}_{2l+1}(i+k-1,i)\right), \\ & \quad\quad\quad\quad\quad\quad \quad\quad\quad\quad\quad\quad \quad\quad\quad\quad\quad\quad \quad\quad\quad\quad\quad\quad \quad\quad\quad\quad\quad\quad \quad\quad\quad\quad\quad\quad  \mbox{if  $l_1\geq l_2$},\\
		&\left(\bigcup_{i=0}^{l_2-1}\bigcup_{l=0}^{\infty}\mathbf{S}_{2l+1}(i+k-1,i)\right)\bigcup\left(\bigcup_{i=0}^{l_1-1}\bigcup_{l=-\infty}^{-1}\mathbf{S}_{2l+1}(i+k,i)\right)\bigcup\left(\bigcup_{i=l_1}^{l_2-2}\bigcup_{l=1}^{l_2-i-1}\mathbf{S}_{-2l+1}(i+k,i)\right),\\ & \quad\quad\quad\quad\quad\quad \quad\quad\quad\quad\quad\quad \quad\quad\quad\quad\quad\quad \quad\quad\quad\quad\quad\quad \quad\quad\quad\quad\quad\quad \quad\quad\quad\quad\quad\quad  \mbox{if  $l_2\geq l_1$}.
	\end{aligned}
	\right.
	\een
	
\end{lemma}
\begin{proof}
We will show the case when $l_2\geq l_1\geq0$, the other cases are similar. Since for $k\in\mathbb{Z}$, we have 
\ben
\left\{ \widetilde{\mathbf{S}}_{2k}(i,j)\,\bigg|\,i\geq l_1,\, j\geq l_2  \right\}^c
&=&\left[\left(\bigcup_{i=0}^{l_1-1}\bigcup_{j=i}^{\infty} \widetilde{\mathbf{S}}_{2k}(i,j)\right)\bigcup\left(\bigcup_{j=0}^{l_1-1}\bigcup_{i= j+1}^{\infty}\widetilde{\mathbf{S}}_{2k}(i,j)\right)\right]\\
&&\bigcup\left[\left(\bigcup_{
	j=l_1}^{l_2-1}\bigcup_{i= j}^{\infty} \widetilde{\mathbf{S}}_{2k}(i,j)\right)\bigcup\left(\bigcup_{i=l_1}^{l_2-2}\bigcup_{j= i+1}^{l_2-1}\widetilde{\mathbf{S}}_{2k}(i,j)\right)\right].
\een
On the other hand, we have for $k\leq0$, 
\ben
\left\{ \widetilde{\mathbf{S}}_{2k-1}(i,j)\,\bigg|\,i\geq l_1,\, j\geq l_2  \right\}^c&=&\left[\left(\bigcup_{i=0}^{l_1-1}\bigcup_{j= i}^{\infty} \widetilde{\mathbf{S}}_{2k-1}(i,j)\right)\bigcup\left(\bigcup_{j=0}^{l_1-1}\bigcup_{i= j+1}^{\infty}\widetilde{\mathbf{S}}_{2k-1}(i,j)\right)\right]\\
&&\bigcup\left[\left(\bigcup_{
	j=l_1}^{l_2-1}\bigcup_{i= j+1}^{\infty} \widetilde{\mathbf{S}}_{2k-1}(i,j)\right)\bigcup\left(\bigcup_{i=l_1}^{l_2-1}\bigcup_{j= i}^{l_2-1}\widetilde{\mathbf{S}}_{2k-1}(i,j)\right)\right].
\een
and for  $k>0$, 
\ben
\left\{ \widetilde{\mathbf{S}}_{2k-1}(i,j)\,\bigg|\,i\geq l_1,\, j\geq l_2  \right\}^c&=&\left[\left(\bigcup_{i=0}^{l_1-1}\bigcup_{j= i+1}^{\infty} \widetilde{\mathbf{S}}_{2k-1}(i,j)\right)\bigcup\left(\bigcup_{j=0}^{l_1-1}\bigcup_{i= j}^\infty\widetilde{\mathbf{S}}_{2k-1}(i,j)\right)\right]\\
&&\bigcup\left[\left(\bigcup_{
	j=l_1}^{l_2-1}\bigcup_{i= j}^{\infty} \widetilde{\mathbf{S}}_{2k-1}(i,j)\right)\bigcup\left(\bigcup_{i=l_1}^{l_2-2}\bigcup_{j= i+1}^{l_2-1}\widetilde{\mathbf{S}}_{2k-1}(i,j)\right)\right].
\een
Then the proof follows from Lemma \ref{antidiagonal-diagonal}.	
\end{proof}

\subsection{The  DT/PT $\mathbb{Z}_2\times\mathbb{Z}_2$-vertex}
Let $\mathcal{P}(\lambda,\mu,\nu)$ be the set of all 3D partitions $\pi\subseteq(\mathbb{Z}_{\geq0})^3$ asymptotic to $(\lambda,\mu,\nu)$, where 3 legs of $\pi$ are defined with respect to   $\lambda,\mu,\nu$ respectively  by
\ben
\{(i,j,k)\,|\,(j,k)\in\lambda\}\subset\pi,\;\;\;
\{(i,j,k)\,|\,(k,i)\in\mu\}\subset\pi,\;\;\;
\{(i,j,k)\,|\,(i,j)\in\nu\}\subset\pi,
\een
see [\cite{BCY}, Definition 4] for more details. Here  $\lambda,\mu,\nu$ are called leg partitions. Let $\mathbb{Z}_2\times\mathbb{Z}_2=\{0,b,c,a\}$.
\begin{definition}([\cite{BY}, Section 1])\label{coloring}
	The $\mathbb{Z}_n$-coloring is defined by a homomorphism of additive monoids $K_{\mathbb{Z}_n}: (\mathbb{Z}_{\geq0})^3\to\mathbb{Z}_n$ such that
	\ben
	K_{\mathbb{Z}_n}(1,0,0)=1,\;\;\;\;\;\;\;
	K_{\mathbb{Z}_n}(0,1,0)=-1,\;\;\;\;\;\;\;
	K_{\mathbb{Z}_n}(0,0,1)=0.
	\een
	Similarly, we define the $\mathbb{Z}_2\times\mathbb{Z}_2$-coloring  by a homomorphism  $K_{\mathbb{Z}_2\times\mathbb{Z}_2}: (\mathbb{Z}_{\geq0})^3\to\mathbb{Z}_2\times\mathbb{Z}_2$ such that
	\ben
	K_{\mathbb{Z}_2\times\mathbb{Z}_2}(1,0,0)=a,\;\;\;\;\;\;\;
	K_{\mathbb{Z}_2\times\mathbb{Z}_2}(0,1,0)=b,\;\;\;\;\;\;\;
	K_{\mathbb{Z}_2\times\mathbb{Z}_2}(0,0,1)=c.
	\een
\end{definition}	

Let $\pi\in\mathcal{P}(\lambda,\mu,\nu)$.
For any $l\in\{0,b,c,a\}$,  define  the renormalized number of boxes $(i,j,k)\in\pi$ with color $l$ by
	\ben
	\Vert\pi\Vert_{l}=\sum_{\substack{(i,j,k)\in\pi\\ ia+jb+kc=l} }\xi_{\pi}(i,j,k)
	\een
	where for any $(i,j,k)\in\pi$, we have $
	\xi_{\pi}(i,j,k)=1- \mbox{the number of legs containing $(i,j,k)$}
	$.

\begin{definition}([\cite{BCY}, Equation (3)])\label{Z2Z2-vertex}
	The $\mathrm{DT}$ $\mathbb{Z}_{2}\times\mathbb{Z}_{2}$-vertex is defined by
	\ben
	V_{\lambda\mu\nu}^{\mathbb{Z}_{2}\times\mathbb{Z}_{2}}(q_0,q_b,q_c,q_a)=\sum_{\pi\in\mathcal{P}(\lambda,\mu,\nu)}q_{0}^{\Vert\pi\Vert_{0}}q_{b}^{\Vert\pi\Vert_{b}}q_{c}^{\Vert\pi\Vert_{c}}q_{a}^{\Vert\pi\Vert_{a}}.
	\een
\end{definition}
\begin{remark}\label{DT-vertex-symmetry}
We reorder the positions of 4 variables  $\{q_0,q_a,q_b,q_c\}$ in the function $	V_{\lambda\mu\nu}^{\mathbb{Z}_{2}\times\mathbb{Z}_{2}}$ from [\cite{Lin}, Definition 2.18]. And we have the following  symmetries for the $\mathrm{DT}$ $\mathbb{Z}_2\times\mathbb{Z}_2$-vertex,
	\ben
	V_{\lambda\mu\nu}^{\mathbb{Z}_{2}\times\mathbb{Z}_{2}}(q_0,q_b,q_c,q_a)=V_{\nu\lambda\mu}^{\mathbb{Z}_{2}\times\mathbb{Z}_{2}}(q_0,q_a,q_b,q_c)=V_{\mu\nu\lambda}^{\mathbb{Z}_{2}\times\mathbb{Z}_{2}}(q_0,q_c,q_a,q_b).
	\een
\end{remark}
As in [\cite{BCY}, Definition 9], we introduce the following multiregular condition.
\begin{definition}\label{Z2Z2-multiregular}
A 2D partition $\lambda$ is called $\mathbb{Z}_2\times\mathbb{Z}_2$-multiregular if 	
\ben
|\lambda|_0=|\lambda|_a=|\lambda|_b=|\lambda|_c=\frac{1}{4}|\lambda|
\een
where $|\lambda|_l=|\{(i,j)\in\lambda\,|\,ia+jb=l\}|$ for $l=0,b,c,a$. Otherwise, $\lambda$ is called $\mathbb{Z}_2\times\mathbb{Z}_2$-nonmultiregular.
\end{definition}	
\begin{example}\label{Z2Z2-multi-nonmulti-partition}
The partitions $\nu=(m,m-1,\cdots,2,1)$ with  $m\in\mathbb{Z}_{\geq1}$ and  $\nu=(m^m)$ with $m\in\mathbb{Z}_{\geq0}\setminus2\mathbb{Z}_{\geq0}$ are  $\mathbb{Z}_2\times\mathbb{Z}_2$-nonmultiregular, while $\nu=(m^m)$ with $m\in2\mathbb{Z}_{\geq0}$ are  $\mathbb{Z}_2\times\mathbb{Z}_2$-multiregular.
\end{example}	
To state the explicit formula for 0-leg DT $\mathbb{Z}_2\times\mathbb{Z}_2$-vertex and a special  class of  1-leg DT $\mathbb{Z}_2\times\mathbb{Z}_2$-vertex, we  introduce the following notations. Let
\ben
&&\widetilde{\mathbf{M}}(x,q)=\mathbf{M}(x,q)\cdot\mathbf{M}(x^{-1},q),\\
%&&\widehat{\mathbf{M}}(x,q)=\frac{1}{\widetilde{\mathbf{M}}(x,q)\cdot\widetilde{\mathbf{M}}(-x,q)},\\
 &&\widetilde{\mathbf{M}}_{0}(x,q;l)=\frac{\mathbf{M}(xq^l,q)}{\mathbf{M}(x,q)\cdot(qx^{-1};q)_{\infty}^l},\\
&&\widetilde{\mathbf{M}}_{1}(x,q;l)=\frac{\mathbf{M}(x^{-1}q^l,q)}{\mathbf{M}(x^{-1},q)\cdot(x;q)_{\infty}^l},
%&&\widehat{\mathbf{M}}_0(x,q;l)=\widetilde{\mathbf{M}}_{0}(x,q;l)\cdot\widetilde{\mathbf{M}}_{0}(-x,q;l),\\
%&&\widehat{\mathbf{M}}_1(x,q;l)=\widetilde{\mathbf{M}}_{1}(x,q;l)\cdot\widetilde{\mathbf{M}}_{1}(-x,q;l),
\een
where
we employ the following standard $q$-series   for any variable $a$,
\ben
(a;q)_{\infty}=\prod_{k=0}^\infty(1-aq^{k}).
\een

\begin{theorem}([\cite{BY}, Theorem 1.5]) \label{Z2Z2-nolegs}
	Let $q=q_aq_bq_cq_0$. Then  
	\ben
	V_{\emptyset\emptyset\emptyset}^{\mathbb{Z}_{2}\times\mathbb{Z}_{2}}(q_0,q_b,q_c,q_a)=\mathbf{M}(1,q)^4\cdot\frac{\widetilde{\mathbf{M}}(q_aq_b,q)\cdot\widetilde{\mathbf{M}}(q_aq_c,q)\cdot\widetilde{\mathbf{M}}(q_bq_c,q)}{\widetilde{\mathbf{M}}(-q_a,q)\cdot\widetilde{\mathbf{M}}(-q_b,q)\cdot\widetilde{\mathbf{M}}(-q_c,q)\cdot\widetilde{\mathbf{M}}(-q_aq_bq_c,q)}.
	\een	
\end{theorem}

\begin{theorem}([\cite{Lin}, Theorem 1.2])\label{DT-Z2Z2-1-leg-special case}
	Assume  $\nu=(m,m-1,\cdots,2,1)$ with $m\in\mathbb{Z}_{\geq1}$. Let $q=q_aq_bq_cq_0$.  Then we have
	\ben
	&&V_{\nu\emptyset\emptyset}^{\mathbb{Z}_{2}\times\mathbb{Z}_{2}}(q_0,q_b,q_c,q_a)=V_{\emptyset\emptyset\emptyset}^{\mathbb{Z}_{2}\times\mathbb{Z}_{2}}(q_0,q_c,q_a,q_b)\cdot\Upsilon_0(q_0,q_c,q_a,q_b;m),\\
	&&V_{\emptyset\nu\emptyset}^{\mathbb{Z}_{2}\times\mathbb{Z}_{2}}(q_0,q_b,q_c,q_a)=V_{\emptyset\emptyset\emptyset}^{\mathbb{Z}_{2}\times\mathbb{Z}_{2}}(q_0,q_a,q_b,q_c)\cdot\Upsilon_0(q_0,q_a,q_b,q_c;m),\\ 
	&&V_{\emptyset\emptyset\nu}^{\mathbb{Z}_{2}\times\mathbb{Z}_{2}}(q_0,q_b,q_c,q_a)=V_{\emptyset\emptyset\emptyset}^{\mathbb{Z}_{2}\times\mathbb{Z}_{2}}(q_0,q_b,q_c,q_a)\cdot\Upsilon_0(q_0,q_b,q_c,q_a;m),
	\een	
	where 
	\ben
	&&\Upsilon_0(q_0,q_b,q_c,q_a;m)\\
	&=&\frac{\widetilde{\mathbf{M}}_{2\{\frac{m}{2}\}}\left(q_aq_b,q;2\lfloor\frac{m+1}{2}\rfloor\right)}{\widetilde{\mathbf{M}}_{2\{\frac{m}{2}\}}(-q_a,q;\lfloor\frac{m+1}{2}\rfloor)\cdot\widetilde{\mathbf{M}}_{2\lbrace\frac{m}{2}\rbrace}(-q_b,q;\lfloor\frac{m+1}{2}\rfloor)\cdot\widetilde{\mathbf{M}}_{1-2\{\frac{m}{2}\}}(-q_c,q;\lfloor\frac{m+1}{2}\rfloor)\cdot\widetilde{\mathbf{M}}_{2\{\frac{m}{2}\}}(-qq_0^{-1},q;\lfloor\frac{m+1}{2}\rfloor)}.
	\een	
\end{theorem}

Assume $(\lambda,\mu,\nu)\neq(\emptyset,\emptyset,\emptyset)$.
Let  $\widetilde{\pi}$ be  a labelled box configuration with outgoing partitions $(\lambda,\mu,\nu)$ defined in [\cite{PT2}, Section 2.5]. Let $\underline{\widetilde{\pi}}$ be the set of underlying boxes of $\widetilde{\pi}$ by forgetting its labellings. And $\widetilde{\pi}$ is called  a labelling of $\underline{\widetilde{\pi}}$.
Let $\widetilde{\mathcal{P}}(\lambda,\mu,\nu)$ be the set of components of the moduli space of  labelled box configurations with outgoing partitions $(\lambda,\mu,\nu)$. It is shown in [\cite{PT2}, Proposition 3] that any component $[\widetilde{\pi}]\in\widetilde{\mathcal{P}}(\lambda,\mu,\nu)$ corresponding to a component of moduli space of certain $(\mathbb{C}^*)^3$-fixed $\mathbb{C}[x_{1},x_{2},x_{3}]$-submodule  is a product of $\mathbb{P}^{1}$'s, where $[\widetilde{\pi}]$ is the component of the moduli space of labellings of $\underline{\widetilde{\pi}}$ containing $\widetilde{\pi}$.   Assume that $\pi_{\mathrm{min}}(\lambda,\mu,\nu)$ is the minimal 3D partition asymptotic to $(\lambda,\mu,\nu)$. Let $[\widetilde{\pi}]\in\widetilde{\mathcal{P}}(\lambda,\mu,\nu)$.
For any $l\in\{0,b,c,a\}=\mathbb{Z}_2\times\mathbb{Z}_2$,  define  the length of boxes  $(i,j,k)\in\widetilde{\pi}$ with color $l$ by
\ben
\ell(\widetilde{\pi})_{l}=\sum_{\substack{(i,j,k)\in\widetilde{\pi}\\ ia+jb+kc=l}}\eta_{\widetilde{\pi}}(i,j,k).
\een
See  [\cite{Lin0}, Section 3.1] for the definition of  $\eta_{\widetilde{\pi}}(i,j,k)$ for any box $(i,j,k)\in\widetilde{\pi}$.

\begin{definition}(see [\cite{Lin0}, Section 3.1]) \label{orbifoldPT-vertex}
	The $\mathrm{PT}$ $\mathbb{Z}_{2}\times\mathbb{Z}_{2}$-vertex is defined by 
	\ben
	W^{\mathbb{Z}_{2}\times\mathbb{Z}_{2}}_{\lambda\mu\nu}(q_0,q_b,q_c,q_a)=\sum_{[\widetilde{\pi}]\in\widetilde{\mathcal{P}}(\lambda,\mu,\nu)}\chi_{\mathrm{top}}([\widetilde{\pi}])\prod_{l\in\{0,b,c,a\}} q_{l}^{\ell(\widetilde{\pi})_{l}+\Vert\pi_{\mathrm{min}}(\lambda,\mu,\nu)\Vert_{l}} 
	\een
	where  $\chi_{\mathrm{top}}([\widetilde{\pi}])$ is topological Euler characteristic of   $[\widetilde{\pi}]$.
\end{definition}

\begin{remark}\label{PT-vertex-symmetry}
	As in DT case, we have the following symmetries for the $\mathrm{PT}$ $\mathbb{Z}_2\times\mathbb{Z}_2$-vertex,
	\ben
	W_{\lambda\mu\nu}^{\mathbb{Z}_2\times\mathbb{Z}_2}(q_{0},q_{b},q_c,q_{a})=W^{\mathbb{Z}_2\times\mathbb{Z}_2}_{\nu\lambda\mu}(q_0,q_a,q_b,q_c)=W_{\mu\nu\lambda}^{\mathbb{Z}_{2}\times\mathbb{Z}_{2}}(q_0,q_c,q_a,q_b).
	\een
\end{remark}

When $\lambda=\mu=\emptyset$ and $\nu\neq\emptyset$, every component $[\widetilde{\pi}]\in\widetilde{\mathcal{P}}(\emptyset,\emptyset,\nu)$ is exactly a point, which is a box configuration without labelling, see [\cite{PT2}, Section 2.5]. In this case, we also denote $[\widetilde{\pi}]$ simply by $\widetilde{\pi}$, and we have  $\chi_{\mathrm{top}}([\widetilde{\pi}])=1$, $\Vert\pi_{\mathrm{min}}(\emptyset,\emptyset,\nu)\Vert_{l}=0$ and $\eta_{\widetilde{\pi}}(i,j,k)=1$ for any $l$ and any box $(i,j,k)\in\widetilde{\pi}$. Then 
\ben
\ell(\widetilde{\pi})_{l}+\Vert\pi_{\mathrm{min}}(\emptyset,\emptyset,\nu)\Vert_{l}=\big|\{(i,j,k)\in\widetilde{\pi}\,|\,i a+j b+k c=l\}\big|,\;\;\;\;\forall\, l\in
\{0,b,c,a\}=\mathbb{Z}_2\times\mathbb{Z}_2.
\een
 Since the $\mathbb{Z}_2\times\mathbb{Z}_2$-coloring of boxes $(i,j,k)\in\mathbb{Z}^3$ defined by $i a+j b+k c$  is symmetric with respect to the $(i,j)$-plane, one can interprete each point $[\widetilde{\pi}]\in\widetilde{\mathcal{P}}(\emptyset,\emptyset,\nu)$ with $\mathbb{Z}_2\times\mathbb{Z}_2$-coloring as a reverse plane partition of shape $\nu$  with $\mathbb{Z}_2\times\mathbb{Z}_2$-coloring through reflection with respect to the $(i,j)$-plane, see also [\cite{Zhang}, Section 5]. Here a reverse plane partition $\widetilde{\pi}$ of shape $\nu$ is defined to be a weak  semistandard Young tableau of shape $\nu$, which is an array
 $\{\widetilde{\pi}_{ij}\}$ of nonnegative integers of shape $\nu$ that is weakly increasing in every row and every column. Explicitly, a reverse plane partition $\widetilde{\pi}$ of shape $\nu$ is 
 \ben
 \widetilde{\pi}=\left\{(i,j,k)\in\mathbb{Z}_{\geq0}^3\,\big|\,(i,j)\in\nu,\; 0\leq k\leq \widetilde{\pi}_{ij} \right\}
 \een
 where $\widetilde{\pi}_{ij}\leq\widetilde{\pi}_{i,j+1}$ and $\widetilde{\pi}_{ij}\leq\widetilde{\pi}_{i+1,j}$.
 Let $\mathcal{RP}(\nu)$ be the set of all reverse plane partitions of shape $\nu$.
Due to the symmetries in Remark \ref{PT-vertex-symmetry}, we will focus on the following  1-leg case of PT $\mathbb{Z}_2\times\mathbb{Z}_2$-vertex.

\begin{definition}\label{PT-1-leg-Z2Z2}
The 1-leg PT $\mathbb{Z}_2\times\mathbb{Z}_2$-vertex $W_{\emptyset\emptyset\nu}^{\mathbb{Z}_2\times\mathbb{Z}_2}$ is defined by 
\ben
W_{\emptyset\emptyset\nu}^{\mathbb{Z}_2\times\mathbb{Z}_2}(q_0,q_b,q_c,q_a)=
\sum_{\widetilde{\pi}\in\mathcal{RP}(\nu)}q_0^{|\widetilde{\pi}|_0}q_b^{|\widetilde{\pi}|_b}q_c^{|\widetilde{\pi}|_c}q_a^{|\widetilde{\pi}|_a}
\een
where $\nu\neq\emptyset$ and for any $l\in\{0,b,c,a\}=\mathbb{Z}_2\times\mathbb{Z}_2$,
\ben
|\widetilde{\pi}|_l=\big|\{(i,j,k)\in\widetilde{\pi}\,|\,i a+j b+k c=l\}\big|.
\een

\end{definition}

\section{Restricted pyramid configurations for the 1-leg PT $\mathbb{Z}_2\times\mathbb{Z}_2$-vertex}
Let $\nu\neq\emptyset$ be a partition. Notice that the 1-leg PT $\mathbb{Z}_2\times\mathbb{Z}_2$-vertex $W_{\emptyset\emptyset\nu}^{\mathbb{Z}_2\times\mathbb{Z}_2}$ is a generating function of $\mathbb{Z}_2\times\mathbb{Z}_2$-colored reverse plane partitions of shape $\nu$ whose diagonal slices satisfying the interlacing property of the first reverse type $\nu$, see Definition \ref{PT-1-leg-Z2Z2} and Remark \ref{equivalent-dfn-RPP}.
We introduce a new type of restricted pyramid configurations $\underline{\widetilde{\bm{\wp}}}_{\pi}(\nu)$ (with $\pi\in\widetilde{\mathfrak{P}}(\nu)$) of reverse antidiagonal type $\nu$ (see Lemma \ref{reverse-RPC1}), and their generating function  $Z_{\underline{\mathfrak{RP}}_{+}(\nu)}$ (see Definition \ref{sets-RPC}) can be used to compute  $W_{\emptyset\emptyset\nu}^{\mathbb{Z}_2\times\mathbb{Z}_2}$, see Remark \ref{general-Z2Z2-reverse-RPC+}. During the study of the antidiagonal-diagonal correspondence for  $\underline{\widetilde{\bm{\wp}}}_{\pi}(\nu)$ in $\underline{\mathfrak{RP}}_{+}(\nu)$, we introduce the intrinsic restricted area for $\pi\in\widetilde{\mathfrak{P}}(\nu)$ and find a unique class of  those $\underline{\widetilde{\bm{\wp}}}_{\pi}(\nu)$ satisfying the symmetric interlacing property of reverse type $\nu$ when $\nu=(m,m-1,\cdots,2,1)$ with $m\in\mathbb{Z}_{\geq1}$, see Definition \ref{dfn-symmetric-interlacing-reverse} and Proposition \ref{unique reverse symmetric interlacing}. Here  $\nu=(m,m-1,\cdots,2,1)$ with $m\in\mathbb{Z}_{\geq1}$ are $\mathbb{Z}_2\times\mathbb{Z}_2$-nonmultiregular. We also include  the study of another class of restricted pyramid configurations in $\underline{\mathfrak{RP}}_{+}(\nu)$ with $\mathbb{Z}_2\times\mathbb{Z}_2$-multiregular   partitions $\nu=(m^m)$ with $m\in\mathbb{Z}_{\geq1}$.

\subsection{Restricted pyramid configurations and colored reverse plane partitions}
Let $\nu$ be a partition.
Let $\nu_0$ be the length of  $0$-th row  of $\nu$
and $\nu^0$ be the  length of $0$-th column of $\nu$.  To describe the correct interlacing property for $\mathbb{Z}_2\times\mathbb{Z}_2$-colored reverse plane partitions of shape $\nu$ and the desired type of restricted pyramid configurations, we introduce the following modified edge sequence of $\nu$, that is,  for any $t\in\mathbb{Z}$, define
\ben
\underline{\nu}(t)=\left\{
\begin{aligned}
	&-1 ,\;\;\;\;\;\; \mbox{if $t\in\mathit{S}(\nu)\cap\{k\in\mathbb{Z}\,|\,-\nu^0\leq k\leq\nu_0-1\}$ or $t\in\{k\in\mathbb{Z}\,|\, k\geq\nu_0\}$}, \\
	& +1 ,\;\;\;\;\;\; \mbox{if $t\in\{k\in\mathbb{Z}\,|\,-\nu^0\leq k\leq\nu_0-1\}\setminus \mathit{S}(\nu)$ or  $t\in\{k\in\mathbb{Z}\,|\, k<-\nu^0\}$}.
\end{aligned}
\right.
\een
where 
$
\mathit{S}(\nu)=\{\nu_j-j-1\,|\,j\geq0\}\subset\mathbb{Z}.
$
\begin{remark}\label{specialvalue}
Notice that  $(\nu^\prime)_0=\nu^0$ and $(\nu^\prime)^0=\nu_0$, and  we have $\underline{\nu}(\nu_0-1)=-1$ and $\underline{\nu}(-\nu^0)=1$, or equivalently $\underline{\nu^\prime}(\nu^0-1)=-1$ and $\underline{\nu^\prime}(-\nu_0)=1$.
\end{remark}

 Now we introduce  the following interlacing property for  a finite sequence of partitions.
\begin{definition}\label{reverse-interlacing}
	Let $\nu$ be a partition. We say that a finite sequence of partitions $\{\eta_k\,|\,-\nu^0\leq k\leq\nu_0\}$ satisfies the interlacing property of the first reverse type $\nu$ if $\eta_{-\nu^0}=\eta_{\nu_0}=\emptyset$ and
	\ben
	\emptyset=\eta_{\nu_0}\underset{\underline{\nu^\prime}(-\nu_0)}{\prec\succ}\eta_{\nu_0-1}\underset{\underline{\nu^\prime}(-\nu_0+1)}{\prec\succ}\cdots\underset{\underline{\nu^\prime}(-2)}{\prec\succ}\eta_1\underset{\underline{\nu^\prime}(-1)}{\prec\succ}\eta_0\underset{\underline{\nu^\prime}(0)}{\prec\succ}\eta_{-1}\underset{\underline{\nu^\prime}(1)}{\prec\succ}\cdots\underset{\underline{\nu^\prime}(\nu^0-2)}{\prec\succ}\eta_{-\nu^0+1}\underset{\underline{\nu^\prime}(\nu^0-1)}{\prec\succ}\eta_{-\nu^0}=\emptyset
	\een
	or equivalently 
	\ben
	\eta_{k}\underset{\underline{\nu^\prime}(-k)}{\prec\succ}\eta_{k-1},\;\;\;\; \forall\, -\nu^0+1\leq k\leq\nu_0.
	\een

	We say that a finite sequence of partitions $\{\eta_k\,|\,-\nu^0\leq k\leq\nu_0\}$ satisfies the interlacing property of the second reverse type $\nu$ if $	\eta_{-\nu^0}=\eta_{\nu_0}=\emptyset$ and 
	%\ben
	%\cdots\underset{\nu^\prime(-5)}{\prec\succ}\eta_4\underset{\nu^\prime(-4)}{\prec\succ^\prime}\eta_3\underset{\nu^\prime(-3)}{\prec\succ}\eta_2\underset{\nu^\prime(-2)}{\prec\succ^\prime}\eta_1\underset{\nu^\prime(-1)}{\prec\succ}\eta_0\underset{\nu^\prime(0)}{\prec\succ^\prime}\eta_{-1}\underset{\nu^\prime(1)}{\prec\succ}\eta_{-2}\underset{\nu^\prime(2)}{\prec\succ^\prime}\eta_{-3}\underset{\nu^\prime(3)}{\prec\succ}\eta_{-4}\underset{\nu^\prime(4)}{\prec\succ^\prime}\cdots
	%\een
	%or equivalently 
	\ben
\eta_{2k}\underset{\underline{\nu^\prime}(-2k)}{\prec\succ^\prime}\eta_{2k-1},\;\; \forall\, -\nu^0+1\leq 2k\leq\nu_0,\;\;\;\mbox{and}\;\;\;\eta_{2k+1}\underset{\underline{\nu^\prime}(-2k-1)}{\prec\succ}\eta_{2k},\;\;\; \forall\, -\nu^0\leq 2k\leq\nu_0-1.
	\een
	
	Here we use the modified edge sequence of $\nu^\prime$.
\end{definition}
\begin{remark}\label{equivalent-dfn-RPP}
 It is well known that  a  reverse plane partition $\widetilde{\pi}$ of shape $\nu$ is equivalent to a  finite sequence of  partitions $\{\eta_k\,|\,-\nu^0\leq k\leq\nu_0\}$   satisfying the interlacing property of the first reverse type $\nu$,
 where $\eta_k$ is the  $k$-th slice of boxes in $\widetilde{\pi}$ (as a Young diagram)  along the diagonal direction.
\end{remark}

\begin{definition}\label{interlacing-second-reverse-type}
	Let $\nu$ be a partition.  For any  $\pi\in\mathfrak{P}$, we say that  a restricted pyramid configuration $\bm{\wp}\subseteq\pi$  is of reverse antidiagonal $($resp. diagonal$)$ type $\nu$ if the induced sequence $\{\widetilde{\bm{\wp}}_k|-\nu^0\leq k\leq\nu_0\}$  $($resp. $\{\bm{\wp}_k|-\nu^0\leq k\leq\nu_0\}$$)$ 
	satisfies the interlacing property of the second  reverse  type $\nu$.
\end{definition}

\begin{definition}\label{dfn-symmetric-interlacing-reverse}
	We say that a restricted pyramid configuration $\bm{\wp}$ has the symmetric interlacing property of  reverse type $\nu$ if $\bm{\wp}$ is  both  of reverse antidiagonal   type $\nu$ and of  reverse diagonal type $\nu$.
\end{definition}
To  construct the expected restricted pyramid configurations as in the DT side, we also introduce the following notations.
For a fixed partition $\nu$, let 
\ben
&&\underline{\varepsilon}_1(\nu;\imath)=\sum_{t=0}^\imath\frac{\underline{\nu^\prime}(2t)+1}{2},\\ %\;\;\;\;\;\;\;\;\;\;\;\;\;\;\; \imath \leq \left\lceil\frac{\nu^0}{2}\right\rceil-1,\\
&&\underline{\varepsilon}_2(\nu;\imath)=\sum_{t=0}^\imath\frac{\underline{\nu^\prime}(2t+1)+1}{2}, \\\ %\;\;\;\;\;\;\;\;\; \imath \leq \left\lfloor\frac{\nu^0}{2}\right\rfloor-1,\\
&&\underline{\varepsilon}_3(\nu;\jmath)=\sum_{t=1}^\jmath\frac{1-\underline{\nu^\prime}(-2t)}{2}, \\ %\;\;\;\;\;\;\;\;\;\;\;\; \jmath \leq \left\lfloor\frac{\nu_0}{2}\right\rfloor,\\
&&\underline{\varepsilon}_4(\nu;\jmath)=\sum_{t=1}^\jmath\frac{1-\underline{\nu^\prime}(-2t+1)}{2}, \\ %\;\;\;\;\;\; \jmath \leq \left\lceil\frac{\nu_0}{2}\right\rceil,
\een
where  if $\imath<0$, define $\underline{\varepsilon}_i(\nu;\imath)=0$  for $i=1,2$ and if $\jmath<1$, define $\underline{\varepsilon}_j(\nu;\jmath)=0$  for $j=3,4$. It is easy to show that for $i=1,2$ and $j=3,4$,  we have
\ben
&&0\leq\underline{\varepsilon}_i(\nu;\imath+1)-\underline{\varepsilon}_i(\nu;\imath)\leq1, \;\;\;\forall\;\imath\in\mathbb{Z},\\
&&0\leq\underline{\varepsilon}_j(\nu;\jmath+1)-\underline{\varepsilon}_j(\nu;\jmath)\leq1, \;\;\forall\;\jmath\in\mathbb{Z}
\een
and
\ben
&&0\leq\underline{\varepsilon}_1(\nu;\imath)\leq\underline{\varepsilon}_1\left(\nu;\left\lceil\frac{\nu^0}{2}\right\rceil-1\right), \;\;\forall\;\imath\in\mathbb{Z},\\
&&0\leq\underline{\varepsilon}_2(\nu;\imath)\leq\underline{\varepsilon}_2\left(\nu;\left\lfloor\frac{\nu^0}{2}\right\rfloor-1\right), \;\;\forall\;\imath\in\mathbb{Z},\\
&&0\leq\underline{\varepsilon}_3(\nu;\jmath)\leq\underline{\varepsilon}_3\left(\nu;\left\lfloor\frac{\nu_0}{2}\right\rfloor\right), \;\;\;\;\;\;\;\;\;\;\forall\;\jmath\in\mathbb{Z},\\
&&0\leq\underline{\varepsilon}_4(\nu;\jmath)\leq\underline{\varepsilon}_4\left(\nu;\left\lceil\frac{\nu_0}{2}\right\rceil\right), \;\;\;\;\;\;\;\;\;\;\forall\;\jmath\in\mathbb{Z}.
\een
Let
\ben
&&\underline{\rho}_1(\nu)=\max\left\{\underline{\varepsilon}_2(\nu;+\infty),\; \underline{\varepsilon}_4(\nu;+\infty)\right\};\\
&&\underline{\rho}_2(\nu)=\max\left\{\underline{\varepsilon}_1(\nu;+\infty),\; \underline{\varepsilon}_3(\nu;+\infty)\right\}.
\een
where
\ben
&&\underline{\varepsilon}_1(\nu;+\infty)=\underline{\varepsilon}_1\left(\nu;\left\lceil\frac{\nu^0}{2}\right\rceil-1\right),\\ &&\underline{\varepsilon}_2(\nu;+\infty)=\underline{\varepsilon}_2\left(\nu;\left\lfloor\frac{\nu^0}{2}\right\rfloor-1\right),\\ &&\underline{\varepsilon}_3(\nu;+\infty)=\underline{\varepsilon}_3\left(\nu;\left\lfloor\frac{\nu_0}{2}\right\rfloor\right),\\ &&\underline{\varepsilon}_4(\nu;+\infty)=\underline{\varepsilon}_4\left(\nu;\left\lceil\frac{\nu_0}{2}\right\rceil\right).
\een 

\begin{remark}\label{bounded}
It is easy to show that	
\ben
&&0\leq\underline{\varepsilon}_1(\nu;+\infty)\leq \left\lceil\frac{\nu^0}{2}\right\rceil; \quad\quad 0\leq\underline{\varepsilon}_2(\nu;+\infty)\leq\left\lfloor\frac{\nu^0}{2}\right\rfloor;\\
&&0\leq\underline{\varepsilon}_3(\nu;+\infty)\leq \left\lfloor\frac{\nu_0}{2}\right\rfloor; \quad\quad 0\leq\underline{\varepsilon}_4(\nu;+\infty)\leq \left\lceil\frac{\nu_0}{2}\right\rceil.
\een
 By Remark \ref{specialvalue}, we further have
\ben
&&0\leq\underline{\varepsilon}_1(\nu;+\infty)\leq \frac{\nu^0-1}{2}, \quad\quad \mbox{if $\nu^0\equiv1$ (mod 2)};\\
&&0\leq\underline{\varepsilon}_2(\nu;+\infty)\leq \frac{\nu^0}{2}-1, \quad\quad \mbox{if $\nu^0\equiv0$ (mod 2)};\\
&&0\leq\underline{\varepsilon}_3(\nu;+\infty)\leq  \frac{\nu_0}{2}-1, \quad\quad \mbox{if $\nu_0\equiv0$ (mod 2)};\\
&&0\leq\underline{\varepsilon}_4(\nu;+\infty)\leq  \frac{\nu_0-1}{2}, \quad\quad \mbox{if $\nu_0\equiv1$ (mod 2)}.
\een
\end{remark}	

For any $\imath,\jmath\in\mathbb{Z}\cup\{+\infty\}$, set %$\imath \leq \left\lceil\frac{\nu^0}{2}\right\rceil-1$ and $\jmath \leq \left\lceil\frac{\nu_0}{2}\right\rceil$, set 
\bea\label{notations-interlacing1}
&&\underline{\widehat{\varepsilon}}_1(\nu;\imath)=\underline{\rho}_{2}(\nu)-\underline{\varepsilon}_1(\nu;\imath);\quad\quad\quad \underline{\widehat{\varepsilon}}_2(\nu;\imath)=\underline{\rho}_{1}(\nu)-\underline{\varepsilon}_2(\nu;\imath);\\
\label{notations-interlacing2}
&&\underline{\widehat{\varepsilon}}_3(\nu;\jmath)=\underline{\rho}_{2}(\nu)-\underline{\varepsilon}_3(\nu;\jmath);\quad\quad\quad
\underline{\widehat{\varepsilon}}_4(\nu;\jmath)=\underline{\rho}_{1}(\nu)-\underline{\varepsilon}_4(\nu;\jmath).
\eea
 It is obvious that $\underline{\widehat{\varepsilon}}_i(\nu;k)\geq0$ and  $\underline{\widehat{\varepsilon}}_i(\nu;+\infty)\geq0$ for any  $k\in\mathbb{Z}$ and  $1\leq i\leq 4$ . 
\begin{remark}\label{specialcase1}
It is easy to show that  $\nu=(m^m)$ with $m\in\mathbb{Z}_{\geq0}$ if and only if $\underline{\varepsilon}_1(\nu;+\infty)=\underline{\varepsilon}_2(\nu;+\infty)=\underline{\varepsilon}_3(\nu;+\infty)=\underline{\varepsilon}_4(\nu;+\infty)=0$, if and only if  $\underline{\rho}_1(\nu)=\underline{\rho}_2(\nu)=0$, where we define
 $(0^0)=\emptyset$.
\end{remark}

Given a partition $\nu$, we set
 \ben
 &&\underline{\widetilde{\mathcal{S}}}_{2k}(\nu)=\left\{
 \begin{aligned}
 	&\left\{ \widetilde{\mathbf{S}}_{2k}(i,j)\,\bigg|\,i\geq\underline{\rho}_{1}(\nu)-\underline{\varepsilon}_2(\nu;-k-1),\; j\geq \underline{\rho}_{2}(\nu)-\underline{\varepsilon}_1(\nu;-k-1) \right\},  \;\; \mbox{if  $k\leq 0$},\\
 	&\left\{ \widetilde{\mathbf{S}}_{2k}(i,j)\,\bigg|\,i\geq\underline{\rho}_{1}(\nu)-\underline{\varepsilon}_4(\nu;k),\; j\geq\underline{\rho}_{2}(\nu)- \underline{\varepsilon}_3(\nu;k)\right\},  \;\; \;\; \;\; \;\; \;\; \;\; \;\; \;\; \;\; \;\; \mbox{if  $k>0$}.
 \end{aligned}
 \right.
 \\
 &&\underline{\widetilde{\mathcal{S}}}_{2k-1}(\nu)=\left\{
 \begin{aligned}
 	&\left\{ \widetilde{\mathbf{S}}_{2k-1}(i,j)\,\bigg|\,i\geq\underline{\rho}_{1}(\nu)- \underline{\varepsilon}_2(\nu;-k-1),\; j\geq \underline{\rho}_{2}(\nu)-\underline{\varepsilon}_1(\nu;-k) \right\},  \;\; \mbox{if  $k\leq 0$},\\
 	&\left\{ \widetilde{\mathbf{S}}_{2k-1}(i,j)\,\bigg|\,i\geq\underline{\rho}_{1}(\nu)-\underline{\varepsilon}_4(\nu;k),\; j\geq\underline{\rho}_{2}(\nu)- \underline{\varepsilon}_3(\nu;k-1) \right\},  \;\;\;\; \;\; \;\, \mbox{if  $k>0$}.
 \end{aligned}
 \right.
 \een
 and
  \ben
  &&\underline{\mathcal{S}}_{2k}(\nu)=\left\{
  \begin{aligned}
  	&\left\{ \mathbf{S}_{2k}(i,j)\,\bigg|\,i\geq\underline{\rho}_{1}(\nu)-\underline{\varepsilon}_2(\nu;-k-1),\; j\geq \underline{\rho}_{2}(\nu)-\underline{\varepsilon}_1(\nu;-k-1) \right\},  \;\; \mbox{if  $k\leq 0$},\\
  	&\left\{ \mathbf{S}_{2k}(i,j)\,\bigg|\,i\geq\underline{\rho}_{1}(\nu)-\underline{\varepsilon}_4(\nu;k),\; j\geq\underline{\rho}_{2}(\nu)- \underline{\varepsilon}_3(\nu;k)\right\},  \;\; \;\; \;\; \;\; \;\; \;\; \;\; \;\; \;\; \;\; \mbox{if  $k>0$}.
  \end{aligned}
  \right.
  \\
  &&\underline{\mathcal{S}}_{2k-1}(\nu)=\left\{
  \begin{aligned}
  	&\left\{ \mathbf{S}_{2k-1}(i,j)\,\bigg|\,i\geq\underline{\rho}_{1}(\nu)- \underline{\varepsilon}_2(\nu;-k-1),\; j\geq \underline{\rho}_{2}(\nu)-\underline{\varepsilon}_1(\nu;-k) \right\},  \;\; \mbox{if  $k\leq 0$},\\
  	&\left\{ \mathbf{S}_{2k-1}(i,j)\,\bigg|\,i\geq\underline{\rho}_{1}(\nu)-\underline{\varepsilon}_4(\nu;k),\; j\geq\underline{\rho}_{2}(\nu)- \underline{\varepsilon}_3(\nu;k-1) \right\},  \;\;\;\; \;\; \;\, \mbox{if  $k>0$}.
  \end{aligned}
  \right.
  \een
\begin{remark}\label{specialcase2}
If $\nu=(m^m)$ with $m\in\mathbb{Z}_{\geq0}$, by Remark \ref{specialcase1}, we have for any $k\in\mathbb{Z}$,
	\ben
	\underline{\widetilde{\mathcal{S}}}_{k}((m^m))=\left\{ \widetilde{\mathbf{S}}_{k}(i,j)\,\bigg|\,i\geq0,\; j\geq 0 \right\}\quad\mbox{and}\quad
	\underline{\mathcal{S}}_{k}((m^m))=\left\{ \mathbf{S}_{k}(i,j)\,\bigg|\,i\geq0,\; j\geq 0 \right\}.
	\een
\end{remark}
We will construct  restricted pyramid configurations from the following two subsets of $\mathfrak{P}$.
\begin{definition}
For  any partition $\nu$, 
define the following two subsets of $\mathfrak{P}$  with respect to $\nu$ by
\ben
&&\widetilde{\mathfrak{P}}(\nu)=\left\{\pi=\bigcup\limits_{k\in\mathbb{Z}}\widetilde{\pi}_k\in\mathfrak{P}\;\bigg| \;  \widetilde{\pi}_{-\nu^0}\cap \underline{\widetilde{\mathcal{S}}}_{-\nu^0}(\nu)=\emptyset,\;\; \widetilde{\pi}_{\nu_0}\cap \underline{\widetilde{\mathcal{S}}}_{\nu_0}(\nu)=\emptyset\right\},\\
&&\mathfrak{P}(\nu)=\left\{\pi=\bigcup\limits_{k\in\mathbb{Z}}\pi_k\in\mathfrak{P}\;\bigg| \;  \pi_{-\nu^0}\cap \underline{\mathcal{S}}_{-\nu^0}(\nu)=\emptyset,\;\; \pi_{\nu_0}\cap \underline{\mathcal{S}}_{\nu_0}(\nu)=\emptyset\right\}.
\een
\end{definition}

They have the following property.
\begin{lemma}\label{both-end-empty}
For  any partition $\nu$, if $\pi\in\widetilde{\mathfrak{P}}(\nu)$, then we have 
\ben
\widetilde{\pi}_{k}\cap \underline{\widetilde{\mathcal{S}}}_{k}(\nu)=\emptyset,\;\;\;\;\forall\,k\leq-\nu^0;\;\;\;\;\widetilde{\pi}_{k}\cap \underline{\widetilde{\mathcal{S}}}_{k}(\nu)=\emptyset,\;\;\;\;\forall\,k\geq\nu_0.
\een
Similarly, if  $\pi\in\mathfrak{P}(\nu)$, then we have 
\ben
\pi_{k}\cap \underline{\mathcal{S}}_{k}(\nu)=\emptyset,\;\;\;\;\forall\,k\leq-\nu^0;\;\;\;\;\pi_{k}\cap \underline{\mathcal{S}}_{k}(\nu)=\emptyset,\;\;\;\;\forall\,k\geq\nu_0.
\een

\end{lemma}
\begin{proof}
We will show the first case, the second case is similar.  If $\pi\in\widetilde{\mathfrak{P}}(\nu)$, then we have 
\ben
&& \widetilde{\pi}_{-\nu^0}\cap \underline{\widetilde{\mathcal{S}}}_{-\nu^0}(\nu)=\emptyset\Longleftrightarrow \widetilde{\pi}_{-\nu^0}\subseteq\left(\underline{\widetilde{\mathcal{S}}}_{-\nu^0}(\nu)\right)^c, \\
&&\widetilde{\pi}_{\nu_0}\cap \underline{\widetilde{\mathcal{S}}}_{\nu_0}(\nu)=\emptyset\Longleftrightarrow \widetilde{\pi}_{\nu_0}\subseteq\left(\underline{\widetilde{\mathcal{S}}}_{\nu_0}(\nu)\right)^c.
\een
If $\nu=\emptyset$, then  $\widetilde{\pi}_{0}=\emptyset$ and hence $\pi=\emptyset$ by the interlacing property of  $\{\widetilde{\pi}_k\,|\,k\in\mathbb{Z}\}$ in \eqref{antidiagonal-interlacing}.
Then the proof is completed in this case. If $\nu\neq\emptyset$,  one can show
\ben
&&\left(\underline{\widetilde{\mathcal{S}}}_{k}(\nu)\right)^c=
\left\{
\begin{aligned}
	& \left\{ \widetilde{\mathbf{S}}_{k}(i,j)\,\bigg|\,i\geq\underline{\widehat{\varepsilon}}_2(\nu;+\infty),\; j\geq \underline{\widehat{\varepsilon}}_1(\nu;+\infty) \right\}^c, \;\;\;\;\;\;\;\;\;\;\;  \mbox{if  $k\leq -\nu^0$},\\
	&\left\{ \widetilde{\mathbf{S}}_{k}(i,j)\,\bigg|\,i\geq\underline{\widehat{\varepsilon}}_4(\nu;+\infty),\; j\geq \underline{\widehat{\varepsilon}}_3(\nu;+\infty)\right\}^c,  \;\; \;\; \;\; \;\; \;\; \;\, \mbox{if  $k\geq\nu_0$}.
\end{aligned}
\right.
\een
Combined with the interlacing property of $\{\widetilde{\pi}_k\,|\,k\in\mathbb{Z}\}$ in \eqref{antidiagonal-interlacing} for any $\pi\in\widetilde{\mathfrak{P}}(\nu)\subseteq\mathfrak{P}$,  we have 
\ben
\widetilde{\pi}_k\subseteq\left(\underline{\widetilde{\mathcal{S}}}_{k}(\nu)\right)^c,\;\;\;\;\forall\,k\leq-\nu^0;\;\;\;\;\;\;\;\;     \widetilde{\pi}_{k}\subseteq \left(\underline{\widetilde{\mathcal{S}}}_{k}(\nu)\right)^c,\;\;\;\;\forall\,k\geq\nu_0.
\een
Now the proof is completed.
\end{proof}
As in the DT side, we construct the following two types of restricted pyramid configurations.
\begin{definition}\label{dfn-reverse-antidiag-diag-RPC}
	Let $\nu$ be a partition. For any pyramid partition $\pi\in\mathfrak{P}$, define
\ben
\underline{\widetilde{\bm{\wp}}}_{\pi}(\nu)=\bigcup_{k\in\mathbb{Z}}\underline{\widetilde{\mathcal{S}}}_{k}(\nu)\cap\widetilde{\pi}_k;\;\;\;\;\quad \underline{\bm{\wp}}_{\pi}(\nu)=\bigcup_{k\in\mathbb{Z}}\underline{\mathcal{S}}_{k}(\nu)\cap\pi_k.
\een
\end{definition}

%Given any $\pi\in\widetilde{\mathfrak{P}}(\nu)$, define 
%\ben
%\underline{\widetilde{\bm{\wp}}}_{\pi}(\nu)=\bigcup_{k\in\mathbb{Z}}\underline{\widetilde{\mathcal{S}}}_{k}(\nu)\cap\widetilde{\pi}_k
%\een
%For any $\pi\in\mathfrak{P}(\nu)$, define 
%\ben
%\underline{\bm{\wp}}_{\pi}(\nu)=\bigcup_{k\in\mathbb{Z}}\underline{\mathcal{S}}_{k}(\nu)\cap\pi_k
%\een
By Lemma \ref{both-end-empty}, we have  for any $\pi\in\widetilde{\mathfrak{P}}(\nu)$, 
\ben
\underline{\widetilde{\bm{\wp}}}_{\pi}(\nu)=\bigcup\limits_{k=-\nu^0}^{\nu_0}\underline{\widetilde{\mathcal{S}}}_{k}(\nu)\cap\widetilde{\pi}_k
\een
and for any $\pi\in\mathfrak{P}(\nu)$,
\ben
\underline{\bm{\wp}}_{\pi}(\nu)=\bigcup\limits_{k=-\nu^0}^{\nu_0}\underline{\mathcal{S}}_{k}(\nu)\cap\widetilde{\pi}_k.
\een
For any $\pi\in\mathfrak{P}$ and  any $k\in\mathbb{Z}$, set 
\ben
&&\underline{\widetilde{\bm{\wp}}}_{\pi}(\nu)_k:=\underline{\widetilde{\bm{\wp}}}_{\pi}(\nu)\cap\widetilde{\pi}_{k}=\underline{\widetilde{\mathcal{S}}}_{k}(\nu)\cap\widetilde{\pi}_{k},\\
&&\underline{\bm{\wp}}_{\pi}(\nu)_k:=\underline{\bm{\wp}}_{\pi}(\nu)\cap\pi_{k}=\underline{\mathcal{S}}_{k}(\nu)\cap\pi_{k}.
\een

Now we have the following  restricted pyramid configurations with the desired interlacing property.
\begin{lemma}\label{reverse-RPC1}
	Let $\nu$ be a partition. For any pyramid partition $\pi\in\widetilde{\mathfrak{P}}(\nu)$, the restricted pyramid configuration $\underline{\widetilde{\bm{\wp}}}_{\pi}(\nu)$    is of reverse antidiagonal type $\nu$. Similarly, for any pyramid partition $\pi\in\mathfrak{P}(\nu)$, the restricted pyramid configuration  $\underline{\bm{\wp}}_{\pi}(\nu)$  is of reverse  diagonal  type $\nu$.
\end{lemma}
\begin{proof}
We follow the same argument in [\cite{Lin}, Lemma 3.12].
We will show $\widetilde{\bm{\wp}}_{\pi}(\nu)$ is of reverse antidiagonal type $\nu$,  the other case is similar.
Since $\underline{\widetilde{\bm{\wp}}}_{\pi}(\nu)_{-\nu^0}=\emptyset=\underline{\widetilde{\bm{\wp}}}_{\pi}(\nu)_{\nu_0}$ by Lemma \ref{both-end-empty},
it remains to show 
\ben
\underline{\widetilde{\bm{\wp}}}_{\pi}(\nu)_{2k}\underset{\underline{\nu^\prime}(-2k)}{\prec\succ^\prime}\underline{\widetilde{\bm{\wp}}}_{\pi}(\nu)_{2k-1},\;\; \forall\, -\nu^0+1\leq 2k\leq\nu_0,
\een
and
\ben
\underline{\widetilde{\bm{\wp}}}_{\pi}(\nu)_{2k+1}\underset{\underline{\nu^\prime}(-2k-1)}{\prec\succ}\underline{\widetilde{\bm{\wp}}}_{\pi}(\nu)_{2k},\;\;\; \forall\, -\nu^0\leq 2k\leq\nu_0-1.
\een

Let $\underline{\widetilde{R}}_k^j$ and $\underline{\widetilde{R}}_{k,i}$ be the set of bricks in the $j$-th column and $i$-th row of $\widetilde{\pi}_{k}$ respectively. Set $\left|\underline{\widetilde{R}}_k^j\right|=\underline{\widetilde{\ell}}_{k}^j$ and $\left|\underline{\widetilde{R}}_{k,i}\right|=\underline{\widetilde{\ell}}_{k,i}$. That is, for any $i,j\geq0$ and any $-\nu^0\leq k\leq\nu_0$, we have 
\ben
&&\underline{\widetilde{R}}_k^j=\left\{\widetilde{\mathbf{S}}_{k}(i,j)\;\bigg|\;0\leq i< \underline{\widetilde{\ell}}_{k}^j\right\},\\
&&\underline{\widetilde{R}}_{k,i}=\left\{\widetilde{\mathbf{S}}_{k}(i,j)\;\bigg|\;0\leq j<\underline{\widetilde{\ell}}_{k,i}\right\}.
\een
If $0<2k\leq\nu_0$,  we have
\ben
\underline{\widetilde{\bm{\wp}}}_{\pi}(\nu)_{2k}&=&\left\{ \widetilde{\mathbf{S}}_{2k}(i,j)\,\bigg|\,i\geq \underline{\widehat{\varepsilon}}_4(\nu;k),\; j\geq  \underline{\widehat{\varepsilon}}_3(\nu;k) \right\}\bigcap\widetilde{\pi}_{2k}\\
&=&\left\{ \widetilde{\mathbf{S}}_{2k}(i,j)\,\bigg|\,i\geq \underline{\widehat{\varepsilon}}_4(\nu;k),\; \underline{\widehat{\varepsilon}}_3(\nu;k)\leq j< \underline{\widetilde{\ell}}_{2k,i}\right\},\\
\underline{\widetilde{\bm{\wp}}}_{\pi}(\nu)_{2k-1}&=&\left\{ \widetilde{\mathbf{S}}_{2k-1}(i,j)\,\bigg|\,i\geq \underline{\widehat{\varepsilon}}_4(\nu;k),\; j\geq \underline{\widehat{\varepsilon}}_3(\nu;k-1) \right\}\bigcap\widetilde{\pi}_{2k-1}\\
&=&\left\{ \widetilde{\mathbf{S}}_{2k-1}(i,j)\,\bigg|\,i\geq \underline{\widehat{\varepsilon}}_4(\nu;k),\;  \underline{\widehat{\varepsilon}}_3(\nu;k-1)\leq j< \underline{\widetilde{\ell}}_{2k-1,i} \right\}.
\een
Since we have $\widetilde{\pi}_{2k}\prec^\prime\widetilde{\pi}_{2k-1}$ by \eqref{antidiagonal-interlacing}, which means that $\underline{\widetilde{\ell}}_{2k-1,i}-\underline{\widetilde{\ell}}_{2k,i}\in\{0,1\}$ for any $i\geq0$.

For any $i\geq \underline{\widehat{\varepsilon}}_4(\nu;k)$, if $\underline{\nu^\prime}(-2k)=1$, then we have 
\ben
&&\left[\underline{\widetilde{\ell}}_{2k-1,i}-\underline{\widehat{\varepsilon}}_3(\nu;k-1)\right]-\left[\underline{\widetilde{\ell}}_{2k,i}-\underline{\widehat{\varepsilon}}_3(\nu;k)\right]\\
&=&\left(\underline{\widetilde{\ell}}_{2k-1,i}-\underline{\widetilde{\ell}}_{2k,i}\right)-\frac{1-\underline{\nu^\prime}(-2k)}{2}\\
&=&\left(\underline{\widetilde{\ell}}_{2k-1,i}-\underline{\widetilde{\ell}}_{2k,i}\right)\in\{0,1\}.
\een
Notice that $\underline{\widetilde{\bm{\wp}}}_{\pi}(\nu)_{2k-1}=\emptyset$ if $\underline{\widetilde{\ell}}_{2k-1,i}-\underline{\widehat{\varepsilon}}_3(\nu;k-1)\leq0$, and $\underline{\widetilde{\bm{\wp}}}_{\pi}(\nu)_{2k}=\emptyset$ if $\underline{\widetilde{\ell}}_{2k,i}-\underline{\widehat{\varepsilon}}_3(\nu;k)\leq0$.
This implies that $\underline{\widetilde{\bm{\wp}}}_{\pi}(\nu)_{2k}\prec^\prime\underline{\widetilde{\bm{\wp}}}_{\pi}(\nu)_{2k-1}$ by Lemma \ref{interlacing}. If $\underline{\nu^\prime}(-2k)=-1$, then we have 
\ben
\left[\underline{\widetilde{\ell}}_{2k,i}-\underline{\widehat{\varepsilon}}_3(\nu;k)\right]-\left[\underline{\widetilde{\ell}}_{2k-1,i}-\underline{\widehat{\varepsilon}}_3(\nu;k-1)\right]=1-\left(\underline{\widetilde{\ell}}_{2k-1,i}-\underline{\widetilde{\ell}}_{2k,i}\right)\in\{0,1\}.
\een
Now we have  $\underline{\widetilde{\bm{\wp}}}_{\pi}(\nu)_{2k}\succ^\prime\underline{\widetilde{\bm{\wp}}}_{\pi}(\nu)_{2k-1}$.
Then we  prove $\underline{\widetilde{\bm{\wp}}}_{\pi}(\nu)_{2k}\underset{\nu^\prime(-2k)}{\prec\succ^\prime}\underline{\widetilde{\bm{\wp}}}_{\pi}(\nu)_{2k-1}$ for $0<2k\leq\nu_0$.

Similarly, if $0<2k\leq\nu_0-1$, we also have 
\ben
\underline{\widetilde{\bm{\wp}}}_{\pi}(\nu)_{2k}&=&\left\{ \widetilde{\mathbf{S}}_{2k}(i,j)\,\bigg|\, \underline{\widehat{\varepsilon}}_4(\nu;k)\leq i<\underline{\widetilde{\ell}}_{2k}^j, \; j\geq  \underline{\widehat{\varepsilon}}_3(\nu;k) \right\},\\
\underline{\widetilde{\bm{\wp}}}_{\pi}(\nu)_{2k+1}
&=&\left\{ \widetilde{\mathbf{S}}_{2k+1}(i,j)\,\bigg|\, \underline{\widehat{\varepsilon}}_4(\nu;k+1)\leq i<\underline{\widetilde{\ell}}_{2k+1}^j,\; j\geq \underline{\widehat{\varepsilon}}_3(\nu;k)\right\}.
\een
Since we have $\widetilde{\pi}_{2k+1}\prec\widetilde{\pi}_{2k}$ by \eqref{antidiagonal-interlacing}, which means that $\underline{\widetilde{\ell}}_{2k}^j-\underline{\widetilde{\ell}}_{2k+1}^j\in\{0,1\}$ for any $j\geq0$.

For any $j\geq \underline{\widehat{\varepsilon}}_3(\nu;k)$, if $\underline{\nu^\prime}(-2k-1)=1$, then 
\ben
\left[\underline{\widetilde{\ell}}_{2k}^j- \underline{\widehat{\varepsilon}}_4(\nu;k)\right]-\left[\underline{\widetilde{\ell}}_{2k+1}^j- \underline{\widehat{\varepsilon}}_4(\nu;k+1)\right]
=\left(\underline{\widetilde{\ell}}_{2k}^j-\underline{\widetilde{\ell}}_{2k+1}^j\right)\in\{0,1\}.
\een
Hence $\underline{\widetilde{\bm{\wp}}}_{\pi}(\nu)_{2k+1}\prec\underline{\widetilde{\bm{\wp}}}_{\pi}(\nu)_{2k}$. If $\underline{\nu^\prime}(-2k-1)=-1$, then 
\ben
\left[\underline{\widetilde{\ell}}_{2k+1}^j- \underline{\widehat{\varepsilon}}_4(\nu;k+1)\right]-\left[\underline{\widetilde{\ell}}_{2k}^j- \underline{\widehat{\varepsilon}}_4(\nu;k)\right]=1-\left(\underline{\widetilde{\ell}}_{2k}^j-\underline{\widetilde{\ell}}_{2k+1}^j\right)\in\{0,1\}.
\een
Now we have $\underline{\widetilde{\bm{\wp}}}_{\pi}(\nu)_{2k+1}\succ\underline{\widetilde{\bm{\wp}}}_{\pi}(\nu)_{2k}$. Then  $\underline{\widetilde{\bm{\wp}}}_{\pi}(\nu)_{2k+1}\underset{\nu^\prime(-2k-1)}{\prec\succ}\underline{\widetilde{\bm{\wp}}}_{\pi}(\nu)_{2k}$ holds for $0<2k\leq\nu_0-1$.

The other cases  are similar.
\end{proof}
\begin{definition}\label{sets-RPC}
	Let $\nu$ be a partition. Define three sets of restricted pyramid configurations by
	\ben
	&&\underline{\mathfrak{RP}}_{+}(\nu)=\left\{\underline{\widetilde{\bm{\wp}}}_{\pi}(\nu)\;\bigg| \;\pi\in\widetilde{\mathfrak{P}}(\nu)\right\},\\
	&&\underline{\mathfrak{RP}}_{-}(\nu)=\left\{\underline{\bm{\wp}}_{\pi}(\nu)\;\bigg| \;\pi\in\mathfrak{P}(\nu)\right\},\\
	&&\widetilde{\underline{\mathfrak{RP}}}_{-}(\nu)=\left\{\underline{\bm{\wp}}_{\pi}(\nu)\;\bigg| \;\pi\in\widetilde{\mathfrak{P}}(\nu)\right\}.
	\een
\end{definition}

\begin{remark}\label{specialcase-set}
	If $\nu=(m^m)$ with $m\in\mathbb{Z}_{\geq0}$,  we have $\underline{\widetilde{\bm{\wp}}}_{\pi}(\nu)=\underline{\bm{\wp}}_{\pi}(\nu)=\pi$ and hence  $\underline{\mathfrak{RP}}_{+}(\nu)=\widetilde{\underline{\mathfrak{RP}}}_{-}(\nu)=\widetilde{\mathfrak{P}}(\nu)$ by Remark \ref{specialcase2}.
	
\end{remark}
To formulate the vertex operator product for the generating function of restricted pyramid configurations  in $\underline{\mathfrak{RP}}_{+}(\nu)$ or $\underline{\mathfrak{RP}}_{-}(\nu)$ used in Section 4, we need the following 
\begin{lemma}\label{PT-RPC-interlacing}
	Let $\nu$ be a partition. Let $\{\eta_k\,|\,-\nu^0\leq k\leq\nu_0\}$  be any sequence  of partitions  satisfying  the interlacing property of the second reverse type $\nu$, then there exists a pyramid partition $\pi\in\widetilde{\mathfrak{P}}(\nu)$ such that  $\eta_k=\underline{\widetilde{\bm{\wp}}}_{\pi}(\nu)_k$ $($as the same 2D Young diagrams$)$ for any  $-\nu^0\leq k\leq\nu_0$. Similarly, there exists a  pyramid partition $\vartheta\in\mathfrak{P}(\nu)$ such that $\eta_k=\underline{\bm{\wp}}_{\vartheta}(\nu)_k$ for any  $-\nu^0\leq k\leq\nu_0$.
\end{lemma}

\begin{proof}
 For $k>\nu_0$ and $k<-\nu^0$, define $\eta_k=\emptyset$. Then the sequence of partitions $\{\eta_k\,|\,k\in\mathbb{Z}\}$ satisfies
\ben
\cdots\underset{\underline{\nu^\prime}(-5)}{\prec\succ}\eta_4\underset{\underline{\nu^\prime}(-4)}{\prec\succ^\prime}\eta_3\underset{\underline{\nu^\prime}(-3)}{\prec\succ}\eta_2\underset{\underline{\nu^\prime}(-2)}{\prec\succ^\prime}\eta_1\underset{\underline{\nu^\prime}(-1)}{\prec\succ}\eta_0\underset{\underline{\nu^\prime}(0)}{\prec\succ^\prime}\eta_{-1}\underset{\underline{\nu^\prime}(1)}{\prec\succ}\eta_{-2}\underset{\underline{\nu^\prime}(2)}{\prec\succ^\prime}\eta_{-3}\underset{\underline{\nu^\prime}(3)}{\prec\succ}\eta_{-4}\underset{\underline{\nu^\prime}(4)}{\prec\succ^\prime}\cdots
\een
or equivalently 
\ben
\eta_{2k}\underset{\underline{\nu^\prime}(-2k)}{\prec\succ^\prime}\eta_{2k-1}\;\;\mbox{and}\;\;\;\eta_{2k+1}\underset{\underline{\nu^\prime}(-2k-1)}{\prec\succ}\eta_{2k},\;\;\;\;\;\; \forall\, k\in\mathbb{Z}.
\een
 For the convenience of readers,  in the following we will construct the  desired pyramid partition $\pi\in\mathfrak{P}$ satisfying $\eta_k=\underline{\widetilde{\bm{\wp}}}_{\pi}(\nu)_k$ $($as the same 2D Young diagrams$)$ for any  $-\nu^0\leq k\leq\nu_0$ by the similar argument in the proof of [\cite{Lin}, Lemma 3.17].
Then $\pi\in\mathfrak{P}(\nu)$ and hence the  proof is completed.

 Let 
 \ben
 &&\underline{\Theta}_{\{\eta_\star\}}:=\max\left\{(\eta_k)^0\,|\,k\in\mathbb{Z}\right\},\\
 &&\underline{\Xi}_{\{\eta_\star\}}:=\max\left\{(\eta_k)_0\,|\,k\in\mathbb{Z}\right\},
 \een
 where  for any $k\in\mathbb{Z}$ and $i, j\in\mathbb{Z}_{\geq0}$, $(\eta_k)_i$ is the length of $i$-th row of $\eta_k$ and $(\eta_k)^j$ is the   length of $j$-th column of $\eta_k$. Set $\hbar=\max\{\lceil\frac{\nu^0}{2}\rceil, \lceil\frac{\nu_0}{2}\rceil\}$. Then $\eta_{k}=\emptyset$ for $|k|\geq2\hbar$. Now we define the desired pyramid partition $\pi$ by  constructing  its $k$-th antidiagonal slices for all $k\in\mathbb{Z}$ and then verifying the corresponding interlacing property as follows.  \\
 (i) If $-\hbar\leq k\leq0$, set
 \ben
 \widetilde{\underline{\pi}}_{2k}(\nu):&=&\left\{ \widetilde{\mathbf{S}}_{2k}(i,j)\,\bigg|\,0\leq i<\underline{\widehat{\varepsilon}}_2(\nu;-k-1),\; 0\leq j< \underline{\widehat{\varepsilon}}_1(\nu;-k-1)+\underline{\Xi}_{\{\eta_\star\}} \right\}\\
 &\bigcup&\left\{\widetilde{\mathbf{S}}_{2k}(i,j)\,\bigg|\,0\leq i-\underline{\widehat{\varepsilon}}_2(\nu;-k-1)<\underline{\Theta}_{\{\eta_\star\}},\; 0\leq j< \underline{\widehat{\varepsilon}}_1(\nu;-k-1)+(\eta_{2k})_{i-\underline{\widehat{\varepsilon}}_2(\nu;-k-1)}\right\},\\
 \widetilde{\underline{\pi}}_{2k-1}(\nu):&=&\left\{ \widetilde{\mathbf{S}}_{2k-1}(i,j)\,\bigg|\,0\leq i<\underline{\widehat{\varepsilon}}_2(\nu;-k-1),\; 0\leq j< \underline{\widehat{\varepsilon}}_1(\nu;-k)+\underline{\Xi}_{\{\eta_\star\}} \right\}\\
 &\bigcup&\left\{\widetilde{\mathbf{S}}_{2k-1}(i,j)\,\bigg|\,0\leq i-\underline{\widehat{\varepsilon}}_2(\nu;-k-1)<\underline{\Theta}_{\{\eta_\star\}},\; 0\leq j< \underline{\widehat{\varepsilon}}_1(\nu;-k)+(\eta_{2k-1})_{i-\underline{\widehat{\varepsilon}}_2(\nu;-k-1)}\right\}.
 \een
 (ii) If  $-\hbar-\underline{\Xi}_{\{\eta_\star\}}\leq k<-\hbar$, set
 \ben
 \widetilde{\underline{\pi}}_{2k}(\nu):&=&\left\{ \widetilde{\mathbf{S}}_{2k}(i,j)\,\bigg|\,0\leq i<\underline{\widehat{\varepsilon}}_2\left(\nu;\hbar-1\right),\; 0\leq j< \underline{\widehat{\varepsilon}}_1\left(\nu;\hbar-1\right)+\underline{\Xi}_{\{\eta_\star\}}+k+\hbar+1\right\}\\
 &\bigcup&\left\{\widetilde{\mathbf{S}}_{2k}(i,j)\,\bigg|\,0\leq i-\underline{\widehat{\varepsilon}}_2\left(\nu;\hbar-1\right)<\underline{\Theta}_{\{\eta_\star\}},\; 0\leq j< \underline{\widehat{\varepsilon}}_1\left(\nu;\hbar-1\right)\right\},\\
 \widetilde{\underline{\pi}}_{2k-1}(\nu):&=&\left\{ \widetilde{\mathbf{S}}_{2k-1}(i,j)\,\bigg|\,0\leq i<\underline{\widehat{\varepsilon}}_2\left(\nu;\hbar-1\right),\; 0\leq j< \underline{\widehat{\varepsilon}}_1\left(\nu;\hbar-1\right)+\underline{\Xi}_{\{\eta_\star\}}+k+\hbar \right\}\\
 &\bigcup&\left\{\widetilde{\mathbf{S}}_{2k-1}(i,j)\,\bigg|\,0\leq i-\underline{\widehat{\varepsilon}}_2\left(\nu;\hbar-1\right)<\underline{\Theta}_{\{\eta_\star\}},\; 0\leq j< \underline{\widehat{\varepsilon}}_1\left(\nu;\hbar-1\right)\right\}.
 \een
 (iii) If  $-\hbar-\underline{\Xi}_{\{\eta_\star\}}-\underline{\widehat{\varepsilon}}_1\left(\nu;\hbar-1\right)\leq k<-\hbar-\underline{\Xi}_{\{\eta_\star\}}$, set
 \ben
 \widetilde{\underline{\pi}}_{2k}(\nu):&=&\left\{\widetilde{\mathbf{S}}_{2k}(i,j)\,\bigg|\,0\leq i<\underline{\widehat{\varepsilon}}_2\left(\nu;\hbar-1\right)+\underline{\Theta}_{\{\eta_\star\}},\; 0\leq j< \underline{\widehat{\varepsilon}}_1\left(\nu;\hbar-1\right)+k+\hbar+\underline{\Xi}_{\{\eta_\star\}}+1\right\},\\
 \widetilde{\underline{\pi}}_{2k-1}(\nu):&=&\left\{\widetilde{\mathbf{S}}_{2k-1}(i,j)\,\bigg|\,0\leq i<\underline{\widehat{\varepsilon}}_2\left(\nu;\hbar-1\right)+\underline{\Theta}_{\{\eta_\star\}},\; 0\leq j< \underline{\widehat{\varepsilon}}_1\left(\nu;\hbar-1\right)+k+\hbar+\underline{\Xi}_{\{\eta_\star\}}\right\}.
 \een
 (iv) If  $k<-\hbar-\underline{\Xi}_{\{\eta_\star\}}-\underline{\widehat{\varepsilon}}_1\left(\nu;\hbar-1\right)$, set 
 $\widetilde{\underline{\pi}}_{2k-1}(\nu)=\widetilde{\underline{\pi}}_{2k}(\nu):=\emptyset$.\\
 (v) If  $0< k\leq\hbar$, set
 \ben
 \widetilde{\underline{\pi}}_{2k}(\nu):&=&\left\{ \widetilde{\mathbf{S}}_{2k}(i,j)\,\bigg|\,0\leq i<\underline{\widehat{\varepsilon}}_4(\nu;k),\; 0\leq j< \underline{\widehat{\varepsilon}}_3(\nu;k)+\underline{\Xi}_{\{\eta_\star\}} \right\}\\
 &\bigcup&\left\{\widetilde{\mathbf{S}}_{2k}(i,j)\,\bigg|\,0\leq i-\underline{\widehat{\varepsilon}}_4(\nu;k)<\underline{\Theta}_{\{\eta_\star\}},\; 0\leq j< \underline{\widehat{\varepsilon}}_3(\nu;k)+(\eta_{2k})_{i-\underline{\widehat{\varepsilon}}_4(\nu;k)}\right\},\\
 \widetilde{\underline{\pi}}_{2k-1}(\nu):&=&\left\{ \widetilde{\mathbf{S}}_{2k-1}(i,j)\,\bigg|\,0\leq i<\underline{\widehat{\varepsilon}}_4(\nu;k),\; 0\leq j< \underline{\widehat{\varepsilon}}_3(\nu;k-1) +\underline{\Xi}_{\{\eta_\star\}} \right\}\\
 &\bigcup&\left\{\widetilde{\mathbf{S}}_{2k-1}(i,j)\,\bigg|\,0\leq i-\underline{\widehat{\varepsilon}}_4(\nu;k)<\underline{\Theta}_{\{\eta_\star\}},\; 0\leq j< \underline{\widehat{\varepsilon}}_3(\nu;k-1)+(\eta_{2k-1})_{i-\underline{\widehat{\varepsilon}}_4(\nu;k)}\right\}.
 \een
 (vi) If  $\hbar<k\leq\hbar+\underline{\Theta}_{\{\eta_\star\}}$, set 
 \ben
 \widetilde{\underline{\pi}}_{2k}(\nu)&:=&\left\{ \widetilde{\mathbf{S}}_{2k}(i,j)\,\bigg|\,0\leq i<\underline{\widehat{\varepsilon}}_4\left(\nu;\hbar\right),\; 0\leq j< \underline{\widehat{\varepsilon}}_3\left(\nu;\hbar\right)+\underline{\Xi}_{\{\eta_\star\}}  \right\}\\
 &\bigcup&\left\{\widetilde{\mathbf{S}}_{2k}(i,j)\,\bigg|\,0\leq i-\underline{\widehat{\varepsilon}}_4\left(\nu;\hbar\right)<\underline{\Theta}_{\{\eta_\star\}}-k+\hbar,\; 0\leq j< \underline{\widehat{\varepsilon}}_3\left(\nu;\hbar\right)\right\}\\
 \widetilde{\underline{\pi}}_{2k-1}(\nu)&:=&\left\{ \widetilde{\mathbf{S}}_{2k-1}(i,j)\,\bigg|\,0\leq i<\underline{\widehat{\varepsilon}}_4\left(\nu;\hbar\right),\; 0\leq j< \underline{\widehat{\varepsilon}}_3\left(\nu;\hbar\right)+\underline{\Xi}_{\{\eta_\star\}} \right\}\\
 &\bigcup&\left\{\widetilde{\mathbf{S}}_{2k-1}(i,j)\,\bigg|\,0\leq i-\underline{\widehat{\varepsilon}}_4\left(\nu;\hbar\right)<\underline{\Theta}_{\{\eta_\star\}}-k+\hbar,\; 0\leq j< \underline{\widehat{\varepsilon}}_3\left(\nu;\hbar\right)\right\}.
 \een
 (vii) If  $\hbar+\underline{\Theta}_{\{\eta_\star\}}<k\leq\hbar+\underline{\Theta}_{\{\eta_\star\}}+\underline{\widehat{\varepsilon}}_4\left(\nu;\hbar\right)$, set 
 \ben
 \widetilde{\underline{\pi}}_{2k}(\nu)&:=&\left\{ \widetilde{\mathbf{S}}_{2k}(i,j)\,\bigg|\,0\leq i<\underline{\widehat{\varepsilon}}_4\left(\nu;\hbar\right)-k+\hbar+\underline{\Theta}_{\{\eta_\star\}},\; 0\leq j< \underline{\widehat{\varepsilon}}_3\left(\nu;\hbar\right)+\underline{\Xi}_{\{\eta_\star\}}  \right\},\\
 \widetilde{\underline{\pi}}_{2k-1}(\nu):&=&\left\{ \widetilde{\mathbf{S}}_{2k-1}(i,j)\,\bigg|\,0\leq i<\underline{\widehat{\varepsilon}}_4\left(\nu;\hbar\right)-k+\hbar+\underline{\Theta}_{\{\eta_\star\}},\; 0\leq j< \underline{\widehat{\varepsilon}}_3\left(\nu;\hbar\right)+\underline{\Xi}_{\{\eta_\star\}} \right\}.
 \een
 (viii) If  $k>\hbar+\underline{\Theta}_{\{\eta_\star\}}+\underline{\widehat{\varepsilon}}_4\left(\nu;\hbar\right)$, set
 $
 \widetilde{\underline{\pi}}_{2k-1}(\nu)=\widetilde{\underline{\pi}}_{2k}(\nu):=\emptyset.
 $\\

 Let $\pi=\bigcup\limits_{k\in\mathbb{Z}}\widetilde{\underline{\pi}}_k(\nu)$. It is clear that  $\widetilde{\underline{\pi}}_k(\nu)$ is a partition for any $k\in\mathbb{Z}$. To show $\pi$ is  a pyramid partition, by [\cite{Lin}, Remark 2.16], one  needs to show  the following interlacing property:
 \bea\label{interlacing<=0}
 &&\widetilde{\underline{\pi}}_{2k}(\nu)\succ^\prime\widetilde{\underline{\pi}}_{2k-1}(\nu)\;\;\mbox{and}\;\;\;\widetilde{\underline{\pi}}_{2k-1}(\nu)\succ\widetilde{\underline{\pi}}_{2k-2}(\nu),\;\;\;\;\;\; \forall\, k\in\mathbb{Z}_{\leq0},\\
 \label{interlacing>0}
 &&\widetilde{\underline{\pi}}_{2k}(\nu)\prec^\prime\widetilde{\underline{\pi}}_{2k-1}(\nu)\;\;\mbox{and}\;\;\;\widetilde{\underline{\pi}}_{2k-1}(\nu)\prec\widetilde{\underline{\pi}}_{2k-2}(\nu),\;\;\;\;\;\;\, \forall\, k\in\mathbb{Z}_{>0}.
 \eea
% By assumption, we have 
% \ben
 %\eta_{2k}\underset{\nu^\prime(-2k)}{\prec\succ^\prime}\eta_{2k-1}\;\;\mbox{and}\;\;\;\eta_{2k+1}\underset{\nu^\prime(-2k-1)}{\prec\succ}\eta_{2k},\;\;\;\;\;\; \forall\, k\in\mathbb{Z}.
 %\een
 Let  $\widetilde{\underline{R}}_k^j(\nu)$  (resp. $\widetilde{\underline{R}}_{k,i}(\nu)$) be the set of bricks in the $j$-th column  (resp. $i$-th row) of $\widetilde{\underline{\pi}}_{k}(\nu)$, and set  $\widetilde{\underline{\ell}}_{k}^j(\nu)=\left|\widetilde{\underline{R}}_k^j(\nu)\right|$ (resp. $\widetilde{\underline{\ell}}_{k,i}(\nu)=\left|\widetilde{\underline{R}}_{k,i}(\nu)\right|$).
 That is,  for any $i,j\geq0$ and $k\in\mathbb{Z}$, we have 
 \ben
 \widetilde{\underline{R}}_k^j(\nu)=\left\{\widetilde{\mathbf{S}}_{k}(i,j)\;\bigg|\;0\leq i< \widetilde{\underline{\ell}}_{k}^j(\nu)\right\},\;\;\;\;\;\;\; \widetilde{\underline{R}}_{k,i}(\nu)=\left\{\widetilde{\mathbf{S}}_{k}(i,j)\;\bigg|\;0\leq j<\widetilde{\underline{\ell}}_{k,i}(\nu)\right\}.
 \een

 If $0< k\leq\hbar$,  we have
 \ben
 \widetilde{\underline{\ell}}_{2k,i}(\nu)=\left\{
 \begin{aligned}
 	&\underline{\widehat{\varepsilon}}_3(\nu;k)+\underline{\Xi}_{\{\eta_\star\}},   \;\;  \;\;  \;\;  \;\;  \;\;  \;\;  \;\;  \;\;  \;\;  \;\;  \;\;  \;\, \mbox{if  $0\leq i< \underline{\widehat{\varepsilon}}_4(\nu;k)$},\\
 	&\underline{\widehat{\varepsilon}}_3(\nu;k)+(\eta_{2k})_{i-\underline{\widehat{\varepsilon}}_4(\nu;k)}, \;\; \;\;\;\;\;\; \;\; \;\;  \mbox{if  $\underline{\widehat{\varepsilon}}_4(\nu;k)\leq i< \underline{\widehat{\varepsilon}}_4(\nu;k)+\underline{\Theta}_{\{\eta_\star\}}$},
 \end{aligned}
 \right.
 \een
 and 
 \ben
 \widetilde{\underline{\ell}}_{2k-1,i}(\nu)=\left\{
 \begin{aligned}
 	&\underline{\widehat{\varepsilon}}_3(\nu;k-1)+\underline{\Xi}_{\{\eta_\star\}},   \;\;  \;\;  \;\;  \;\;  \;\;  \;\;  \;\;  \;\;  \;\;  \;\;  \;\;  \;\;\; \;\; \mbox{if  $0\leq i< \underline{\widehat{\varepsilon}}_4(\nu;k)$},\\
 	&\underline{\widehat{\varepsilon}}_3(\nu;k-1)+(\eta_{2k-1})_{i-\underline{\widehat{\varepsilon}}_4(\nu;k)}, \;\; \;\; \;\; \;\;\;\;\;\,   \mbox{if  $\underline{\widehat{\varepsilon}}_4(\nu;k)\leq i< \underline{\widehat{\varepsilon}}_4(\nu;k)+\underline{\Theta}_{\{\eta_\star\}}$}.
 \end{aligned}
 \right.
 \een
 Using $\eta_{2k}\underset{\underline{\nu^\prime}(-2k)}{\prec\succ^\prime}\eta_{2k-1}$, one can show that $\widetilde{\underline{\ell}}_{2k-1,i}(\nu)-\widetilde{\underline{\ell}}_{2k,i}(\nu)\in\{0,1\}$ for any $0\leq i< \underline{\widehat{\varepsilon}}_4(\nu;k)+\underline{\Theta}_{\{\eta_\star\}}$, which implies $\widetilde{\underline{\pi}}_{2k}(\nu)\prec^\prime\widetilde{\underline{\pi}}_{2k-1}(\nu)$. On the other hand, one can show  for $0< k\leq\hbar$ that
 \ben
 \widetilde{\underline{\pi}}_{2k}(\nu):&=&\left\{ \widetilde{\mathbf{S}}_{2k}(i,j)\,\bigg|\,0\leq j<\underline{\widehat{\varepsilon}}_3(\nu;k),\; 0\leq i< \underline{\widehat{\varepsilon}}_4(\nu;k)+\underline{\Theta}_{\{\eta_\star\}} \right\}\\
 &\bigcup&\left\{\widetilde{\mathbf{S}}_{2k}(i,j)\,\bigg|\,0\leq j-\underline{\widehat{\varepsilon}}_3(\nu;k)<\underline{\Xi}_{\{\eta_\star\}},\; 0\leq i< \underline{\widehat{\varepsilon}}_4(\nu;k)+(\eta_{2k})^{j-\underline{\widehat{\varepsilon}}_3(\nu;k)}\right\},\\
 \widetilde{\underline{\pi}}_{2k-1}(\nu):&=&\left\{ \widetilde{\mathbf{S}}_{2k-1}(i,j)\,\bigg|\,0\leq j<\underline{\widehat{\varepsilon}}_3(\nu;k-1),\; 0\leq i< \underline{\widehat{\varepsilon}}_4(\nu;k)+\underline{\Theta}_{\{\eta_\star\}} \right\}\\
 &\bigcup&\left\{\widetilde{\mathbf{S}}_{2k-1}(i,j)\,\bigg|\,0\leq j-\underline{\widehat{\varepsilon}}_3(\nu;k-1)<\underline{\Xi}_{\{\eta_\star\}},\; 0\leq i< \underline{\widehat{\varepsilon}}_4(\nu;k)+(\eta_{2k-1})^{j-\underline{\widehat{\varepsilon}}_3(\nu;k-1)}\right\}.
 \een
 Then if $1< k\leq\hbar$, we have 
 \ben
 \widetilde{\underline{\ell}}_{2k-2}^j(\nu)=\left\{
 \begin{aligned}
 	&\underline{\widehat{\varepsilon}}_4(\nu;k-1)+\underline{\Theta}_{\{\eta_\star\}} ,   \;\;  \;\;  \;\;  \;\;  \;\;  \;\;  \;\; \;\; \;\;  \;\;  \;\;  \;\;  \;\; \; \;\, \mbox{if  $0\leq j< \underline{\widehat{\varepsilon}}_3(\nu;k-1)$},\\
 	&\underline{\widehat{\varepsilon}}_4(\nu;k-1)+(\eta_{2k-2})^{j-\underline{\widehat{\varepsilon}}_3(\nu;k-1)}, \;\; \;\; \;\; \;\; \;\, \mbox{if  $\underline{\widehat{\varepsilon}}_3(\nu;k-1)\leq j< \underline{\widehat{\varepsilon}}_3(\nu;k-1)+\underline{\Xi}_{\{\eta_\star\}}$},
 \end{aligned}
 \right.
 \een
 and 
 \ben
 \widetilde{\underline{\ell}}_{2k-1}^j(\nu)=\left\{
 \begin{aligned}
 	&\underline{\widehat{\varepsilon}}_4(\nu;k)+\underline{\Theta}_{\{\eta_\star\}},   \;\;  \;\;  \;\;  \;\;  \;\;  \;\;\;\; \;\;  \;\;  \;\;  \;\; \;\; \;\;  \;\;  \;\;  \;\;  \;\; \; \;\, \mbox{if  $0\leq j< \underline{\widehat{\varepsilon}}_3(\nu;k-1)$},\\
 	&\underline{\widehat{\varepsilon}}_4(\nu;k)+(\eta_{2k-1})^{j-\underline{\widehat{\varepsilon}}_3(\nu;k-1)}, \;\; \;\; \;\;  \;\; \;\; \;\;\;\; \;\; \;\, \mbox{if  $\underline{\widehat{\varepsilon}}_3(\nu;k-1)\leq j< \underline{\widehat{\varepsilon}}_3(\nu;k-1)+\underline{\Xi}_{\{\eta_\star\}}$}.
 \end{aligned}
 \right.
 \een
 Combined with $\eta_{2k-1}\underset{\underline{\nu^\prime}(-2k+1)}{\prec\succ}\eta_{2k-2}$, one can show that $\widetilde{\underline{\ell}}_{2k-2}^j(\nu)-\widetilde{\underline{\ell}}_{2k-1}^j(\nu)\in\{0,1\}$ for any $0\leq j< \underline{\widehat{\varepsilon}}_3(\nu;k-1)+\underline{\Xi}_{\{\eta_\star\}}$. Then 
 $\widetilde{\underline{\pi}}_{2k-1}(\nu)\prec\widetilde{\underline{\pi}}_{2k-2}(\nu)$. Now the interlacing property $\eqref{interlacing>0}$ holds  for  $\widetilde{\underline{\pi}}_k(\nu)$ when $1\leq k\leq2\hbar$.
 
 Similary, one can show the interlacing property $\eqref{interlacing>0}$ of  $\widetilde{\underline{\pi}}_k(\nu)$ holds for the following cases:\\
 $(a)$ $2\hbar+1\leq k\leq 2\hbar+2\underline{\Theta}_{\{\eta_\star\}}$,\\
 $(b)$ $2\hbar+2\underline{\Theta}_{\{\eta_\star\}}+1\leq k\leq2\hbar+2\underline{\Theta}_{\{\eta_\star\}}+2\underline{\widehat{\varepsilon}}_4\left(\nu;\hbar\right)$,\\ 
 $(c)$ $k\geq 2\hbar+2\underline{\Theta}_{\{\eta_\star\}}+2\underline{\widehat{\varepsilon}}_4\left(\nu;\hbar\right)+1$,\\ 
 and the interlacing property $\eqref{interlacing<=0}$ of  $\widetilde{\underline{\pi}}_k(\nu)$ holds for the following cases:\\
 $(d)$ $-2\hbar-1\leq k\leq 0$,\\
 $(e)$ $-2\hbar-2\underline{\Xi}_{\{\eta_\star\}}-1\leq k\leq-2\hbar-2$,\\
 $(f)$ $-2\hbar-2\underline{\Xi}_{\{\eta_\star\}}-2\underline{\widehat{\varepsilon}}_1\left(\nu;\hbar-1\right)-1\leq k\leq-2\hbar-2\underline{\Xi}_{\{\eta_\star\}}-2$,\\
 $(g)$ $k\leq-2\hbar-2\underline{\Xi}_{\{\eta_\star\}}-2\underline{\widehat{\varepsilon}}_1\left(\nu;\hbar-1\right)-2$.
 
 To show that $\pi$ is a pyramid partition, it remains to prove the following interlacing relations:\\
 $(A)$
 $\widetilde{\underline{\pi}}_0(\nu)\succ\widetilde{\underline{\pi}}_1(\nu)$;
 $\widetilde{\underline{\pi}}_{2\hbar}(\nu)\succ\widetilde{\underline{\pi}}_{2\hbar+1}(\nu)$; $\widetilde{\underline{\pi}}_{2\hbar+2\underline{\Theta}_{\{\eta_\star\}}}(\nu)\succ\widetilde{\underline{\pi}}_{2\hbar+2\underline{\Theta}_{\{\eta_\star\}}+1}(\nu)$; $\widetilde{\underline{\pi}}_{2\hbar+2\underline{\Theta}_{\{\eta_\star\}}+2\underline{\widehat{\varepsilon}}_4\left(\nu;\hbar\right)}(\nu)\succ\emptyset$;\\
 $(B)$
 $\widetilde{\underline{\pi}}_{-2\hbar-1}(\nu)\succ\widetilde{\underline{\pi}}_{-2\hbar-2}(\nu)$; $\widetilde{\underline{\pi}}_{-2\hbar-2\underline{\Xi}_{\{\eta_\star\}}-1}(\nu)\succ\widetilde{\underline{\pi}}_{-2\hbar-2\underline{\Xi}_{\{\eta_\star\}}-2}(\nu)$; $\widetilde{\underline{\pi}}_{-2\hbar-2\underline{\Xi}_{\{\eta_\star\}}-2\underline{\widehat{\varepsilon}}_1\left(\nu;\hbar-1\right)-1}(\nu)\succ\emptyset$.

 We will prove $\widetilde{\underline{\pi}}_{2\hbar}(\nu)\succ\widetilde{\underline{\pi}}_{2\hbar+1}(\nu)$, the other cases are similar. It can  be shown that
 \ben
 &&\widetilde{\underline{\ell}}_{2\hbar}^j(\nu)=\left\{
 \begin{aligned}
 	&\underline{\widehat{\varepsilon}}_4\left(\nu;\hbar\right)+\underline{\Theta}_{\{\eta_\star\}},   \;\;  \;\;  \;\;  \;\;  \;\;  \;\;  \;\;  \;\;  \;\;  \;\;  \;\;  \;\, \mbox{if  $0\leq j< \underline{\widehat{\varepsilon}}_3(\nu;\hbar)$},\\
 	&\underline{\widehat{\varepsilon}}_4\left(\nu;\hbar\right)+(\eta_{2\hbar})^{j-\underline{\widehat{\varepsilon}}_3(\nu;\hbar)}, \;\;  \;\;  \;\; \;\;\; \;\;\,   \mbox{if  $\underline{\widehat{\varepsilon}}_3(\nu;\hbar)\leq j< \underline{\widehat{\varepsilon}}_3(\nu;\hbar)+\underline{\Xi}_{\{\eta_\star\}}$},
 \end{aligned}
 \right.\\
 &&\widetilde{\underline{\ell}}_{2\hbar+1}^j(\nu)=\left\{
 \begin{aligned}
 	&\underline{\widehat{\varepsilon}}_4\left(\nu;\hbar\right)+\underline{\Theta}_{\{\eta_\star\}}-1,   \;\;  \;\;  \;\;  \;\;  \;\;  \;\;  \;\;  \;\;  \;\;  \;\;  \;\;  \;\, \mbox{if  $0\leq j< \underline{\widehat{\varepsilon}}_3(\nu;\hbar)$},\\
 	&\underline{\widehat{\varepsilon}}_4\left(\nu;\hbar\right), \;\; \;\; \;\;  \;\; \;\; \;\;  \;\; \;\; \;\;  \;\; \;\; \;\;  \;\; \;\; \;\;  \;\; \;\;  \;\; \;\;\; \;\; \;  \, \mbox{if  $\underline{\widehat{\varepsilon}}_3(\nu;\hbar)\leq j< \underline{\widehat{\varepsilon}}_3(\nu;\hbar)+\underline{\Xi}_{\{\eta_\star\}}$}.
 \end{aligned}
 \right.
 \een
 Then  $\widetilde{\underline{\ell}}_{2\hbar}^j(\nu)-\widetilde{\underline{\ell}}_{2\hbar+1}^j(\nu)\in\{0,1\}$ for any $0\leq j< \underline{\widehat{\varepsilon}}_3(\nu;\hbar)+\underline{\Xi}_{\{\eta_\star\}}$ due to $\eta_{2\hbar}=\emptyset$. This implies that $\widetilde{\underline{\pi}}_{2\hbar}(\nu)\succ\widetilde{\underline{\pi}}_{2\hbar+1}(\nu)$. 
 Then $\pi$ is  a pyramid partition.
 
Now it suffices to verify that $\eta_k=\underline{\widetilde{\bm{\wp}}}_{\pi}(\nu)_k$ for  any  $-\nu^0\leq k\leq\nu_0$. 	 With the pyramid partition $\pi=\bigcup\limits_{k\in\mathbb{Z}}\widetilde{\underline{\pi}}_k(\nu)$, we have if $0<k\leq\hbar=\max\{\lceil\frac{\nu^0}{2}\rceil, \lceil\frac{\nu_0}{2}\rceil\}$,
 \ben
 \underline{\widetilde{\bm{\wp}}}_{\pi}(\nu)_{2k}&=&\underline{\widetilde{\mathcal{S}}}_{2k}(\nu)\cap\widetilde{\underline{\pi}}_{2k}(\nu)\\
 &=&\left\{\widetilde{\mathbf{S}}_{2k}(i,j)\,\bigg|\,0\leq i-\underline{\widehat{\varepsilon}}_4(\nu;k)<\underline{\Theta}_{\{\eta_\star\}},\; 0\leq j-\underline{\widehat{\varepsilon}}_3(\nu;k)< (\eta_{2k})_{i-\underline{\widehat{\varepsilon}}_4(\nu;k)}\right\}
 \een
 which has the same 2D Young diagram as $\eta_{2k}$, that is, $\eta_{2k}=\widetilde{\bm{\wp}}_{\pi}(\nu)_{2k}$. The other cases are similar.
\end{proof}

\subsection{Restricted pyramid configurations with symmetric interlacing property}
To study the antidiagonal-diagonal correspondence for restricted pyramid configurations $\underline{\widetilde{\bm{\wp}}}_{\pi}(\nu)=\bigcup\limits_{k\in\mathbb{Z}}\underline{\widetilde{\mathcal{S}}}_{k}(\nu)\cap\widetilde{\pi}_k$ in $\underline{\mathfrak{RP}}_{+}(\nu)$, we first 
show that  $\bigcup\limits_{k\in\mathbb{Z}}\left(\underline{\widetilde{\mathcal{S}}}_{k}(\nu)\right)^c=\bigcup\limits_{k\in\mathbb{Z}}\left(\underline{\mathcal{S}}_{k}(\nu)\right)^c$ if and only if $\nu$ is of the form \eqref{presymmetry1} or \eqref{presymmetry2}, which is different from the DT side. On the  one hand, we have 
\begin{lemma}\label{S-symmetry1}
	Assume 
	  \bea\label{presymmetry1}
	  \quad \quad\;
	  \nu=(\underbrace{m,m,\cdots,m}_{l_0},\underbrace{m,m-1,\cdots,m-l_1+1}_{l_1},\underbrace{m-l_1,m-l_1-1,\cdots,m-l_1-l_2+1}_{l_2}),
	  \eea
	  where $l_0,l_1,l_2,m\in\mathbb{Z}_{\geq0}$ satisfy   $m-l_1-l_2\geq0$ and $m-l_0=2l_1$.
	  Then we  have 
	\ben
	\bigcup_{k\in\mathbb{Z}}\left(\underline{\widetilde{\mathcal{S}}}_{k}(\nu)\right)^c=\bigcup_{k\in\mathbb{Z}}\left(\underline{\mathcal{S}}_{k}(\nu)\right)^c.
	\een
\end{lemma}
\begin{proof}
We will prove the case when $l_1\geq l_2\geq0$, the other case is similar. It is easy to show that
\ben
\left\{
\begin{aligned}
	&\underline{\nu^\prime}(2t)=1,\; \quad\quad\quad \,0\leq t\leq l_{2}-1 \\
	&\underline{\nu^\prime}(2t)=-1,\; \quad\quad\;\, t\geq l_2\\
	&\underline{\nu^\prime}(2t+1)=-1,  \quad t\geq0\\
	&\underline{\nu^\prime}(-2t)=1, \;\quad\quad\;\; t\geq1\\
	&\underline{\nu^\prime}(-2t+1)=-1,\; 1\leq t\leq l_1\\
	&\underline{\nu^\prime}(-2t+1)=1,\; \quad t\geq l_1+1\\
\end{aligned}
\right. \;\;\; \Longrightarrow
\left\{
\begin{aligned}
	&\underline{\varepsilon}_1\left(\nu;\imath-1\right)=\imath, \;\;\;\forall\; 1\leq\imath\leq l_2=\underline{\rho}_{2}(\nu) \\
	&\underline{\varepsilon}_2\left(\nu;+\infty\right)=0, \\
	&\underline{\varepsilon}_3(\nu;+\infty)=0, \\
	&\underline{\varepsilon}_4\left(\nu;\jmath\right)=\jmath,\;\;\;\;\;\;\;\;\;\forall\; 1\leq\jmath\leq l_1=\underline{\rho}_{1}(\nu).
\end{aligned}
\right.
\een
We will show $	\bigcup\limits_{k\in\mathbb{Z}}\left(\underline{\widetilde{\mathcal{S}}}_{2k}(\nu)\right)^c=\bigcup\limits_{k\in\mathbb{Z}}\left(\underline{\mathcal{S}}_{2k}(\nu)\right)^c$ as follows, the proof of $	\bigcup\limits_{k\in\mathbb{Z}}\left(\underline{\widetilde{\mathcal{S}}}_{2k-1}(\nu)\right)^c=\bigcup\limits_{k\in\mathbb{Z}}\left(\underline{\mathcal{S}}_{2k-1}(\nu)\right)^c$ is similar. By Lemma \ref{antidiagonal-diagonal-set}, we have 
\ben
\left(\underline{\widetilde{\mathcal{S}}}_{2k}(\nu)\right)^c=\left\{
\begin{aligned}
	&\bigcup_{i=0}^{l_1-1}\bigcup_{\ell=-\infty}^{l_1-i-1}\mathbf{S}_{2\ell}(i,i-k),  \quad\quad\qquad\qquad\qquad\qquad\qquad\qquad\qquad\; \mbox{if  $k\leq -l_2-1$},\\
	&\left(\bigcup_{i=0}^{l_2+k-1}\bigcup_{\ell\in\mathbb{Z}}\mathbf{S}_{2\ell}(i,i-k)\right)\bigcup\left(\bigcup_{i=l_2+k}^{l_1-1}\bigcup_{\ell=-\infty}^{l_1-i-1}\mathbf{S}_{2\ell}(i,i-k)\right) ,  \;\;\;\; \mbox{if  $-l_2\leq k\leq 0$},\\
	&\left(\bigcup_{i=0}^{l_2-1}\bigcup_{\ell\in\mathbb{Z}}\mathbf{S}_{2\ell}(i+k,i)\right)\bigcup\left(\bigcup_{i=l_2}^{l_1-k-1}\bigcup_{\ell=-\infty}^{l_1-k-i-1}\mathbf{S}_{2\ell}(i+k,i)\right) ,  \;\;\;\, \mbox{if  $0< k\leq l_1-l_2$},\\
	&\left(\bigcup_{i=0}^{l_1-k-1}\bigcup_{\ell\in\mathbb{Z}}\mathbf{S}_{2\ell}(i+k,i)\right)\bigcup\left(\bigcup_{i=l_1-k}^{l_2-1}\bigcup_{\ell=-\infty}^{l_2-i-1}\mathbf{S}_{-2\ell}(i+k,i)\right) ,  \;\; \mbox{if  $l_1-l_2< k\leq l_1$},\\
	&\bigcup_{i=0}^{l_2-1}\bigcup_{\ell=-\infty}^{l_2-i-1}\mathbf{S}_{-2\ell}(i+k,i),  \quad\quad\qquad\qquad\qquad\qquad\qquad\qquad\qquad \mbox{if  $k> l_1$},
\end{aligned}
\right.
\een
Then we have 
\ben
\bigcup\limits_{k\in\mathbb{Z}}\left(\underline{\widetilde{\mathcal{S}}}_{2k}(\nu)\right)^c&=&\left(\bigcup_{\ell\in\mathbb{Z}}A_{\ell,1}(\nu)  \right)\bigcup\left(\bigcup_{\ell=-\infty}^{-1}A_{\ell,2}(\nu) \right)\bigcup\left(\bigcup_{\ell=1}^{\infty}A_{\ell,3}(\nu) \right)\bigcup\left(\bigcup_{k=-l_2}^{0}\widehat{A}_{k,1}(\nu) \right)\\
&\displaystyle\bigcup&\left(\bigcup_{k=-\infty}^{-l_2-1}\widehat{A}_{k,2}(\nu) \right)\bigcup\left(\bigcup_{k=1}^{l_1-l_2}\widehat{A}_{k,3}(\nu) \right)\bigcup\left(\bigcup_{k=l_1-l_2+1}^{l_1}\widehat{A}_{k,4}(\nu) \right)\bigcup\left(\bigcup_{k=l_1+1}^{\infty}\widehat{A}_{k,5}(\nu) \right)
\een
where 
\ben
&&A_{\ell,1}(\nu)=\left(\bigcup_{k=-l_2}^{0}\bigcup_{i=0}^{l_2+k-1} \mathbf{S}_{2\ell}(i,i-k)\right)\bigcup\left(\bigcup_{k=1}^{l_1-l_2}\bigcup_{i=0}^{l_2-1} \mathbf{S}_{2\ell}(i+k,i)\right)\bigcup\left(\bigcup_{k=l_1-l_2+1}^{l_1}\bigcup_{i=0}^{l_1-k-1} \mathbf{S}_{2\ell}(i+k,i)\right),\\
&&A_{\ell,2}(\nu)=\left(\bigcup_{k=-\infty}^{-l_2-1}\bigcup_{i=0}^{l_1-1} \mathbf{S}_{2\ell}(i,i-k)\right)\bigcup\left(\bigcup_{k=-l_2}^{0}\bigcup_{i=l_2+k}^{l_1-1} \mathbf{S}_{2\ell}(i,i-k)\right)\bigcup\left(\bigcup_{k=1}^{l_1-l_2}\bigcup_{i=l_2}^{l_1-k-1} \mathbf{S}_{2\ell}(i+k,i)\right),\\
&&A_{\ell,3}(\nu)=\left(\bigcup_{k=l_1-l_2+1}^{l_1}\bigcup_{i=l_1-k}^{l_2-1} \mathbf{S}_{2\ell}(i+k,i)\right)\bigcup\left(\bigcup_{k=l_1+1}^{\infty}\bigcup_{i=0}^{l_2-1} \mathbf{S}_{2\ell}(i+k,i)\right),
\een
and 
\ben
&&\widehat{A}_{k,1}(\nu)=\bigcup_{i=l_2+k}^{l_1-1}\bigcup_{\ell=0}^{l_1-i-1} \mathbf{S}_{2\ell}(i,i-k),\;\;\; \widehat{A}_{k,2}(\nu)=\bigcup_{i=0}^{l_1-1}\bigcup_{\ell=0}^{l_1-i-1} \mathbf{S}_{2\ell}(i,i-k),\\
&&\widehat{A}_{k,3}(\nu)=\bigcup_{i=l_2}^{l_1-k-1}\bigcup_{\ell=0}^{l_1-k-i-1} \mathbf{S}_{2\ell}(i+k,i),\;\; \widehat{A}_{k,4}(\nu)=\bigcup_{i=l_1-k}^{l_2-1}\bigcup_{\ell=0}^{l_2-i-1} \mathbf{S}_{-2\ell}(i+k,i),\\
&&\widehat{A}_{k,5}(\nu)=\bigcup_{i=0}^{l_2-1}\bigcup_{\ell=0}^{l_2-i-1} \mathbf{S}_{-2\ell}(i+k,i).\\
\een
It can be shown that 
\ben
&&\bigcup_{k=-l_2}^{0}\widehat{A}_{k,1}(\nu)=\bigcup_{\ell=0}^{l_1-1}A_{\ell,4}(\nu); \;\;\bigcup_{k=-\infty}^{-l_2-1}\widehat{A}_{k,2}(\nu) =\bigcup_{\ell=0}^{l_1-1}A_{\ell,5}(\nu);\;\;\bigcup_{k=1}^{l_1-l_2}\widehat{A}_{k,3}(\nu)=\bigcup_{\ell=0}^{l_1-l_2-2}A_{\ell,6}(\nu);\\
&&\bigcup_{k=l_1-l_2+1}^{l_1}\widehat{A}_{k,4}(\nu)=\bigcup_{\ell=-l_2+1}^{0}A_{\ell,7}(\nu);\;\;\bigcup_{k=l_1+1}^{\infty}\widehat{A}_{k,5}(\nu)=\bigcup_{\ell=-l_2+1}^{0}A_{\ell,8}(\nu)
\een
where 
\ben
&&A_{\ell,4}(\nu)=\left\{
\begin{aligned}
	&\left(\bigcup_{i=0}^{l_2}\bigcup_{j=l_2}^{l_2+i}\mathbf{S}_{2\ell}(i,j)\right)\bigcup\left(\bigcup_{i=l_2+1}^{l_1-\ell-1}\bigcup_{j=i}^{l_2+i}\mathbf{S}_{2\ell}(i,j)\right),  \;\; \mbox{if  $0\leq \ell\leq l_1-l_2-2$},\\
	&\bigcup_{i=0}^{l_1-\ell-1}\bigcup_{j=l_2}^{l_2+i}\mathbf{S}_{2\ell}(i,j),  \;\;\qquad\qquad\qquad\qquad\qquad\qquad \mbox{if  $ l_1-l_2-1\leq\ell\leq l_1-1$},
\end{aligned}
\right.\\
&&A_{\ell,5}(\nu)=\bigcup_{k=-\infty}^{-l_2-1}\bigcup_{i=0}^{l_1-\ell-1} \mathbf{S}_{2\ell}(i,i-k);\;\;\;\; A_{\ell,6}(\nu)=\bigcup_{j=l_2}^{l_1-\ell-2}\bigcup_{i=j+1}^{l_1-\ell-1}\mathbf{S}_{2\ell}(i,j);\\
&&A_{\ell,7}(\nu)=\bigcup_{j=0}^{l_2+\ell-1}\bigcup_{i=l_1}^{l_1+j}\mathbf{S}_{2\ell}(i,j);\;\;\;\;\qquad\;
A_{\ell,8}(\nu)=\bigcup_{k=l_1+1}^{\infty}\bigcup_{i=0}^{l_2+\ell-1}\mathbf{S}_{2\ell}(i+k,i).
\een
Now we have 
\ben
\bigcup\limits_{k\in\mathbb{Z}}\left(\underline{\widetilde{\mathcal{S}}}_{2k}(\nu)\right)^c&=&\left(\bigcup_{\ell\in\mathbb{Z}}A_{\ell,1}(\nu)  \right)\bigcup\left(\bigcup_{\ell=-\infty}^{-1}A_{\ell,2}(\nu) \right)\bigcup\left(\bigcup_{\ell=1}^{\infty}A_{\ell,3}(\nu) \right)\bigcup\left(\bigcup_{\ell=0}^{l_1-1}A_{\ell,4}(\nu)\bigcup A_{\ell,5}(\nu) \right)\\
&&\displaystyle\bigcup\left(\bigcup_{\ell=0}^{l_1-l_2-2}A_{\ell,6}(\nu) \right)\bigcup\left(\bigcup_{\ell=-l_2+1}^{0}A_{\ell,7}(\nu)\bigcup A_{\ell,8}(\nu) \right).
\een
By verifying the following equalities
\ben
&&\bigcup_{\ell=-\infty}^{-l_2}A_{\ell,1}(\nu)\bigcup A_{\ell,2}(\nu)=\bigcup_{\ell=-\infty}^{-l_2}\left(\underline{\mathcal{S}}_{2\ell}(\nu)\right)^c,\\
&&\bigcup_{\ell=-l_2+1}^{-1}A_{\ell,1}(\nu)\bigcup A_{\ell,2}(\nu)\bigcup A_{\ell,7}(\nu)\bigcup A_{\ell,8}(\nu)=\bigcup_{\ell=-l_2+1}^{-1}\left(\underline{\mathcal{S}}_{2\ell}(\nu)\right)^c,\\
&&A_{0,1}(\nu)\bigcup A_{0,4}(\nu)\bigcup A_{0,5}(\nu)\bigcup A_{0,6}(\nu)\bigcup A_{0,7}(\nu)\bigcup A_{0,8}(\nu)=\left(\underline{\mathcal{S}}_{0}(\nu)\right)^c,\\
&&\bigcup_{\ell=1}^{l_1-l_2-2}A_{\ell,1}(\nu) \bigcup A_{\ell,3}(\nu) \bigcup A_{\ell,4}(\nu)  \bigcup A_{\ell,5}(\nu) \bigcup A_{\ell,6}(\nu)=\bigcup_{\ell=1}^{l_1-l_2-2}\left(\underline{\mathcal{S}}_{2\ell}(\nu)\right)^c,\\
&&\bigcup_{\ell=l_1-l_2-1}^{l_1-1}A_{\ell,1}(\nu) \bigcup A_{\ell,3}(\nu) \bigcup A_{\ell,4}(\nu)  \bigcup A_{\ell,5}(\nu) =\bigcup_{\ell=l_1-l_2-1}^{l_1-1}\left(\underline{\mathcal{S}}_{2\ell}(\nu)\right)^c,\\
&&\bigcup_{\ell=l_1}^{\infty}A_{\ell,1}(\nu) \bigcup A_{\ell,3}(\nu) =\bigcup_{\ell=l_1}^{\infty}\left(\underline{\mathcal{S}}_{2\ell}(\nu)\right)^c,
\een
we have 
\ben
\bigcup\limits_{k\in\mathbb{Z}}\left(\underline{\widetilde{\mathcal{S}}}_{2k}(\nu)\right)^c=\bigcup\limits_{k\in\mathbb{Z}}\left(\underline{\mathcal{S}}_{2k}(\nu)\right)^c.
\een
Now the proof is completed.
\end{proof}

\begin{lemma}\label{S-symmetry2}
	Assume  
	\bea\label{presymmetry2}
	\nu=(\underbrace{m,m,\cdots,m}_{m-2l-1},\underbrace{m,m-1,\cdots,m-l+1}_{l},\underbrace{m-l,m-l-1,\cdots,m-2l+1}_{l},m-2l),
	\eea
	where $l,m\in\mathbb{Z}_{\geq0}$ satisfy $m-2l\geq1$.
	 Then we  have 
	\ben
	\bigcup_{k\in\mathbb{Z}}\left(\underline{\widetilde{\mathcal{S}}}_{k}(\nu)\right)^c=\bigcup_{k\in\mathbb{Z}}\left(\underline{\mathcal{S}}_{k}(\nu)\right)^c.
	\een
\end{lemma}
\begin{proof}
It can be  shown that 
 \ben
 \left\{
 \begin{aligned}
 	&\underline{\nu^\prime}(2t)=-1,\;\quad\quad  t\geq0 \\
 	&\underline{\nu^\prime}(2t+1)=1,\;\quad 0\leq t\leq l-1\\
 	&\underline{\nu^\prime}(2t+1)=-1, \;\; t\geq l\\
 	&\underline{\nu^\prime}(-2t)=-1, \; \quad\, 1\leq t\leq l\\
 	&\underline{\nu^\prime}(-2t)=1,\;\quad\quad t\geq l+1\\
 	&\underline{\nu^\prime}(-2t+1)=1,\;\; t\geq 1\\
 \end{aligned}
 \right.
  \Longrightarrow
 \left\{
 \begin{aligned}
 	&\underline{\varepsilon}_1(\nu;+\infty)=0,  \\
 	&\underline{\varepsilon}_2(\nu;\imath-1)=\imath, \\
 	&\underline{\varepsilon}_3(\nu;\jmath)=\jmath,\\
 	&\underline{\varepsilon}_4(\nu;+\infty)=0.
 \end{aligned}
 \right.\;\;\;\forall\;1\leq \imath, \jmath \leq l=\underline{\rho}_{1}(\nu)=\underline{\rho}_{2}(\nu).
 \een
In the following, we will show $	\bigcup\limits_{k\in\mathbb{Z}}\left(\underline{\widetilde{\mathcal{S}}}_{2k-1}(\nu)\right)^c=\bigcup\limits_{k\in\mathbb{Z}}\left(\underline{\mathcal{S}}_{2k-1}(\nu)\right)^c$, the argument for  $	\bigcup\limits_{k\in\mathbb{Z}}\left(\underline{\widetilde{\mathcal{S}}}_{2k}(\nu)\right)^c=\bigcup\limits_{k\in\mathbb{Z}}\left(\underline{\mathcal{S}}_{2k}(\nu)\right)^c$ is similar. By Lemma \ref{antidiagonal-diagonal-set}, we have 
\ben
&&\left(\underline{\widetilde{\mathcal{S}}}_{2k-1}(\nu)\right)^c\\&=&\left\{
\begin{aligned}
	&\left(\bigcup_{i=0}^{l-1}\bigcup_{\ell=0}^{\infty}\mathbf{S}_{2\ell+1}(i,i-k+1)\right)\bigcup\left(\bigcup_{i=0}^{l-1}\bigcup_{\ell=1}^{l-i}\mathbf{S}_{-2\ell+1}(i,i-k)\right),  \qquad\qquad\qquad\; \mbox{if  $k\leq -l-1$},\\
	&\left(\bigcup_{i=0}^{l-1}\bigcup_{\ell=0}^{\infty}\mathbf{S}_{2\ell+1}(i,i-k+1)\right)\bigcup\left(\bigcup_{i=0}^{l+k-1}\bigcup_{\ell=-\infty}^{-1}\mathbf{S}_{2\ell+1}(i,i-k)\right)\bigcup\left(\bigcup_{i=l+k}^{l-1}\bigcup_{\ell=1}^{l-i}\mathbf{S}_{-2\ell+1}(i,i-k)\right), \\ &\qquad\qquad \qquad\qquad \qquad\qquad \qquad\qquad \qquad\qquad \qquad\qquad \qquad\qquad \qquad\qquad \mbox{if  $-l\leq k\leq 0$},\\
	&\left(\bigcup_{i=0}^{l-1}\bigcup_{\ell=-\infty}^{-1}\mathbf{S}_{2\ell+1}(i+k,i)\right)\bigcup\left(\bigcup_{i=0}^{l-k}\bigcup_{\ell=0}^{\infty}\mathbf{S}_{2\ell+1}(i+k-1,i)\right)\bigcup\left(\bigcup_{i=l-k+1}^{l-1}\bigcup_{\ell=0}^{l-i-1}\mathbf{S}_{2\ell+1}(i+k-1,i)\right), \\
	&\qquad\qquad \qquad\qquad \qquad\qquad \qquad\qquad \qquad\qquad \qquad\qquad \qquad\qquad \qquad\qquad \mbox{if  $0< k\leq l$},\\
	&\left(\bigcup_{i=0}^{l-1}\bigcup_{\ell=-\infty}^{-1}\mathbf{S}_{2\ell+1}(i+k,i)\right)\bigcup\left(\bigcup_{i=0}^{l-1}\bigcup_{\ell=0}^{l-i-1}\mathbf{S}_{2\ell+1}(i+k-1,i)\right),  \quad\quad\qquad \;\;\;   \mbox{if  $k\geq l+1$}.
\end{aligned}
\right.
\een
Then we have
\ben
\bigcup\limits_{k\in\mathbb{Z}}\left(\underline{\widetilde{\mathcal{S}}}_{2k-1}(\nu)\right)^c&=&\left(\bigcup_{\ell=0}^{\infty}  B_{\ell,1}(\nu)\right)\bigcup\left(\bigcup_{\ell=-\infty}^{-1}  B_{\ell,2}(\nu)\right)\bigcup\left(\bigcup_{k=-l}^{0}  \widehat{B}_{k,1}(\nu)\right)\\
&&\bigcup\left(\bigcup_{k=-\infty}^{-l-1}  \widehat{B}_{k,2}(\nu)\right)\bigcup\left(\bigcup_{k=0}^{l-1}  \widehat{B}_{k,3}(\nu)\right)\bigcup\left(\bigcup_{k=l}^{\infty}  \widehat{B}_{k,4}(\nu)\right).
\een
where
\ben
&&B_{\ell,1}(\nu)=\left(\bigcup_{k=-\infty}^{-l-2}\bigcup_{i=0}^{l-1}\mathbf{S}_{2\ell+1}(i,i-k)\right)\bigcup\left(\bigcup_{k=-l-1}^{-1}\bigcup_{i=0}^{l-1}\mathbf{S}_{2\ell+1}(i,i-k)\right)\bigcup\left(\bigcup_{k=0}^{l-1}\bigcup_{i=0}^{l-k-1}\mathbf{S}_{2\ell+1}(i+k,i)\right),  \\
&&B_{\ell,2}(\nu)=\left(\bigcup_{k=-l}^{0}\bigcup_{i=0}^{l+k-1}\mathbf{S}_{2\ell+1}(i,i-k)\right)\bigcup\left(\bigcup_{k=1}^{l}\bigcup_{i=0}^{l-1}\mathbf{S}_{2\ell+1}(i+k,i)\right)\bigcup\left(\bigcup_{k=l+1}^{\infty}\bigcup_{i=0}^{l-1}\mathbf{S}_{2\ell+1}(i+k,i)\right),  \\
\een
and 
\ben
&&\widehat{B}_{k,1}(\nu)=\bigcup_{i=l+k}^{l-1}\bigcup_{\ell=1}^{l-i}\mathbf{S}_{-2\ell+1}(i,i-k),\;\;\;\; \widehat{B}_{k,2}(\nu)=\bigcup_{i=0}^{l-1}\bigcup_{\ell=1}^{l-i}\mathbf{S}_{-2\ell+1}(i,i-k),\\
&&\widehat{B}_{k,3}(\nu)=\bigcup_{i=l-k}^{l-1}\bigcup_{\ell=0}^{l-i-1}\mathbf{S}_{2\ell+1}(i+k,i),\;\;\;\; \widehat{B}_{k,4}(\nu)=\bigcup_{i=0}^{l-1}\bigcup_{\ell=0}^{l-i-1}\mathbf{S}_{2\ell+1}(i+k,i)
\een
One can show 
\ben
&&\bigcup_{k=-l}^{0}  \widehat{B}_{k,1}(\nu)=\bigcup_{\ell=-l}^{-1}B_{\ell,3}(\nu);\;\;\;\; \bigcup_{k=-\infty}^{-l-1}  \widehat{B}_{k,2}(\nu)=\bigcup_{\ell=-l}^{-1}B_{\ell,4}(\nu);\\
&&\bigcup_{k=0}^{l-1}  \widehat{B}_{k,3}(\nu)=\bigcup_{\ell=0}^{l-1}B_{\ell,5}(\nu);\;\;\;\;\;\;\;\;\;\bigcup_{k=l}^{\infty}  \widehat{B}_{k,4}(\nu)=\bigcup_{\ell=0}^{l-1}B_{\ell,6}(\nu),
\een
where 
\ben
&&B_{\ell,3}(\nu)=\bigcup_{i=0}^{l+\ell}\bigcup_{j=l}^{l+i}\mathbf{S}_{2\ell+1}(i,j);\;\;\;\;\;\;\;\;\;\;\;\; B_{\ell,4}(\nu)=\bigcup_{k=-\infty}^{-l-1}\bigcup_{i=0}^{l+\ell}\mathbf{S}_{2\ell+1}(i,i-k);\\
&&B_{\ell,5}(\nu)=\bigcup_{j=1}^{l-\ell-1}\bigcup_{i=l}^{l+j-1}\mathbf{S}_{2\ell+1}(i,j);\;\;\;\;\;B_{\ell,6}(\nu)=\bigcup_{k=l}^{\infty}\bigcup_{i=0}^{l-\ell-1}\mathbf{S}_{2\ell+1}(i+k,i).
\een 
Then we have 
\ben
&&\bigcup\limits_{k\in\mathbb{Z}}\left(\underline{\widetilde{\mathcal{S}}}_{2k-1}(\nu)\right)^c\\
&=&\left(\bigcup_{\ell=0}^{\infty}  B_{\ell,1}(\nu)\right)\bigcup\left(\bigcup_{\ell=-\infty}^{-1}  B_{\ell,2}(\nu)\right)\left(\bigcup_{\ell=-l}^{-1}B_{\ell,3}(\nu)\bigcup B_{\ell,4}(\nu)\right)\bigcup\left(\bigcup_{\ell=0}^{l-1}B_{\ell,5}(\nu)\bigcup B_{\ell,6}(\nu)\right).
\een
Moreover, one can verify that
\ben
&&\bigcup_{\ell=l}^{\infty}  B_{\ell,1}(\nu)=\bigcup_{\ell=l+1}^{\infty}\left(\underline{\mathcal{S}}_{2\ell-1}(\nu)\right)^c,\\
&&\bigcup_{\ell=0}^{l-1}  B_{\ell,1}(\nu)\bigcup  B_{\ell,5}(\nu)\bigcup B_{\ell,6}(\nu)=\bigcup_{\ell=1}^{l}\left(\underline{\mathcal{S}}_{2\ell-1}(\nu)\right)^c,\\
&&\bigcup_{\ell=-l}^{-1}  B_{\ell,2}(\nu)\bigcup  B_{\ell,3}(\nu)\bigcup B_{\ell,4}(\nu)=\bigcup_{\ell=-l+1}^{0}\left(\underline{\mathcal{S}}_{2\ell-1}(\nu)\right)^c,\\
&&\bigcup_{\ell=-\infty}^{-l-1}  B_{\ell,2}(\nu)=\bigcup_{\ell=-\infty}^{-l}\left(\underline{\mathcal{S}}_{2\ell-1}(\nu)\right)^c,
\een
 then 
\ben
\bigcup\limits_{k\in\mathbb{Z}}\left(\underline{\widetilde{\mathcal{S}}}_{2k-1}(\nu)\right)^c=\bigcup\limits_{k\in\mathbb{Z}}\left(\underline{\mathcal{S}}_{2k-1}(\nu)\right)^c.
\een 
Now the proof is completed.
\end{proof}	

\begin{remark}\label{emptyset}
	It is obvious that the partition $\nu$ of the form \eqref{presymmetry1} is $\emptyset$ if and only if $l_0=l_1=l_2=m=0$.
The partition $\nu$  of the form \eqref{presymmetry2} with $l\neq0$ can not be expressed in the form \eqref{presymmetry1}. 
\end{remark}	
On the other hand, we also have
\begin{lemma}\label{S-symmetry3}
	Let $\nu$ be a given partition. Assume that
	\ben
	\bigcup_{k\in\mathbb{Z}}\left(\underline{\widetilde{\mathcal{S}}}_{2k}(\nu)\right)^c=\bigcup_{k\in\mathbb{Z}}\left(\underline{\mathcal{S}}_{2k}(\nu)\right)^c.
	\een
	Then   $\nu$ is of the form \eqref{presymmetry1}  or \eqref{presymmetry2}.
	
\end{lemma}
\begin{proof}
If $\nu=\emptyset$,	the proof is completed by  Remark \ref{specialcase2} and  Remark  \ref{emptyset}. It remains to consider the case when $\nu\neq\emptyset$. For a given partition $\nu\neq\emptyset$, there are 3 cases as follows.

The first case is $\underline{\rho}_1(\nu)=\underline{\rho}_2(\nu)$. If   $\underline{\rho}_1(\nu)=\underline{\rho}_2(\nu)=0$, then we have $\nu=(m^m)$ with $m\in\mathbb{Z}_{\geq1}$ by Remark \ref{specialcase1} and Remark \ref{specialcase2}, which is of the form \eqref{presymmetry1} with $l_0=m\geq1$ and $l_1=l_2=0$ or of the form \eqref{presymmetry2} with $l=0$ and $m\geq1$. Then we need to consider $\underline{\rho}_1(\nu)=\underline{\rho}_2(\nu):=\ell\geq1$. In this case, it follows from  the similar argument in [\cite{Lin}, Lemmas 3.23, 3.24, 3.25] that 
 we have  either
 \ben
 \left\{
 \begin{aligned}
 	&\underline{\varepsilon}_1(\nu;\flat-1)=\flat,  \\
 	&\underline{\varepsilon}_2(\nu;+\infty)=0, \\
 	&\underline{\varepsilon}_3(\nu;+\infty)=0,\\
 	&\underline{\varepsilon}_4(\nu;\flat)=\flat.
 \end{aligned}
 \right.\;\;\forall\;1\leq \flat\leq\ell
 &\Longleftrightarrow&\left\{
 \begin{aligned}
 	&\underline{\nu^\prime}(2t)=1,\; \quad\quad\quad \,0\leq t\leq \ell-1 \\
 	&\underline{\nu^\prime}(2t)=-1,\; \quad\quad\;\, t\geq \ell\\
 	&\underline{\nu^\prime}(2t+1)=-1,  \quad t\geq0\\
 	&\underline{\nu^\prime}(-2t)=1, \;\quad\quad\;\; t\geq1\\
 	&\underline{\nu^\prime}(-2t+1)=-1,\; 1\leq t\leq \ell\\
 	&\underline{\nu^\prime}(-2t+1)=1,\; \quad t\geq \ell+1\\
 \end{aligned}
 \right.\\
&\Longleftrightarrow& \nu=(\underbrace{n+2\ell,\cdots,n+2\ell}_{n+1},\underbrace{n+2\ell-1,\cdots,n+2,n+1}_{2\ell-1}),\;n\geq0
 \een
 or
 \ben
 \left\{
 \begin{aligned}
 	&\underline{\varepsilon}_1(\nu;+\infty)=0,  \\
 	&\underline{\varepsilon}_2(\nu;\flat-1)=\flat, \\
 	&\underline{\varepsilon}_3(\nu;\flat)=\flat,\\
 	&\underline{\varepsilon}_4(\nu;+\infty)=0.
 \end{aligned}
 \right.\;\;\;\forall\;1\leq \flat\leq\ell
 &\Longleftrightarrow&	
 \left\{
 \begin{aligned}
 	&\underline{\nu^\prime}(2t)=-1,\;\quad\quad  t\geq0 \\
 	&\underline{\nu^\prime}(2t+1)=1,\;\quad 0\leq t\leq \ell-1\\
 	&\underline{\nu^\prime}(2t+1)=-1, \;\; t\geq\ell\\
 	&\underline{\nu^\prime}(-2t)=-1, \; \quad\, 1\leq t\leq \ell\\
 	&\underline{\nu^\prime}(-2t)=1,\;\quad\quad t\geq \ell+1\\
 	&\underline{\nu^\prime}(-2t+1)=1,\;\; t\geq 1\\
 \end{aligned}
 \right.\\
&\Longleftrightarrow& \nu=(\underbrace{n+2\ell,\cdots,n+2\ell}_{n},\underbrace{n+2\ell-1,\cdots,n+1,n}_{2\ell}),\;n\geq1
 \een
This implies that $\nu$ is either of the form \eqref{presymmetry1} with $l_0=n,\;l_1=l_2=\ell, \;m=n+2\ell,\; n\geq0$ , or of the form \eqref{presymmetry2} with $l=\ell,\;m=n+2\ell,\;n\geq1$.

The second case is $\underline{\rho}_1(\nu)>\underline{\rho}_2(\nu)$.
Assume that $\underline{\rho}_1(\nu)=\underline{\rho}_2(\nu)+\ell$,\; $\ell\geq1$. 
By the assumption and Remark \ref{specialcase2}, we have for any $i\in\mathbb{Z}$,
\bea\label{PT-S_0+=S_0-}
\left(\underline{\mathcal{S}}_{2i}(\nu)\right)^c=\underline{\mathcal{S}}_{2i}(\emptyset)\bigcap\left(\displaystyle\bigcup\limits_{k\in\mathbb{Z}}\left(\underline{\widetilde{\mathcal{S}}}_{2k}(\nu)\right)^c\right)=\bigcup\limits_{k\in\mathbb{Z}}\underline{\mathcal{S}}_{2i}(\emptyset)\bigcap\left(\underline{\widetilde{\mathcal{S}}}_{2k}(\nu)\right)^c.
\eea
By Lemma \ref{antidiagonal-diagonal}, one can show that
\bea\label{PT-S_0+}
&&\underline{\mathcal{S}}_{0}(\emptyset)\bigcap\left(\displaystyle\bigcup\limits_{k\in\mathbb{Z}}\left(\underline{\widetilde{\mathcal{S}}}_{2k}(\nu)\right)^c\right)\\
&=&\bigcup_{k\leq0}\left\{ \mathbf{S}_{0}(i,i-k)\,\bigg|\,0\leq i\leq \underline{\rho}_{1}(\nu)-\underline{\varepsilon}_2(\nu;-k-1)-1\right\}\nonumber\\
&&\bigcup\bigcup_{k\leq 0}\left\{ \mathbf{S}_{0}(i,i-k)\,\bigg|\,\underline{\rho}_{1}(\nu)-\underline{\varepsilon}_2(\nu;-k-1)\leq i\leq \underline{\rho}_{2}(\nu)-\underline{\varepsilon}_1(\nu;-k-1)-1\right\}\nonumber\\
&&\bigcup\bigcup_{k>0}\left\{ \mathbf{S}_{0}(i+k,i)\,\bigg|\, 0\leq i\leq \underline{\rho}_{1}(\nu)-\underline{\varepsilon}_4(\nu;k)-1\right\}\nonumber\\
&&\bigcup\bigcup_{k> 0}\left\{\mathbf{S}_{0}(i+k,i)\,\bigg|\, \underline{\rho}_{1}(\nu)-\underline{\varepsilon}_4(\nu;k)\leq i\leq \underline{\rho}_{2}(\nu)-\underline{\varepsilon}_3(\nu;k)-1\right\}.\nonumber
\eea
On the other hand, we have 
\bea\label{PT-S_0-}
\left(\underline{\mathcal{S}}_{0}(\nu)\right)^c&=&\bigcup_{k\leq0}\left\{\mathbf{S}_{0}(i,i-k)\,\bigg|\,0\leq i\leq \underline{\rho}_{1}(\nu)-1\right\}\\
&&\bigcup\bigcup_{0< k\leq\ell}\left\{ \mathbf{S}_{0}(i+k,i)\,\bigg|\,0\leq i\leq \underline{\rho}_{1}(\nu)-k-1\right\}\nonumber\\
&&\bigcup\bigcup_{k>\ell}\left\{ \mathbf{S}_{0}(i+k,i)\,\bigg|\,0\leq i\leq \underline{\rho}_{2}(\nu)-1\right\}.\nonumber
\eea
It follows from Equations \eqref{PT-S_0+},  \eqref{PT-S_0-} and \eqref{PT-S_0+=S_0-} with $i=0$ by induction on $k\leq0$ and $k>0$ that 
	\ben
	\mbox{either}\;
	\left\{
	\begin{aligned}
		&\underline{\varepsilon}_2(\nu;+\infty)=0, \\
		&\underline{\varepsilon}_4\left(\nu;\flat\right)=\flat,\\
		&\underline{\varepsilon}_4(\nu;+\infty)=\ell,
	\end{aligned}
	\right. \;\;\forall\,1\leq\flat\leq\ell,\;\;\;(*)
	\;\;\mbox{or }\;\;\;
	\left\{
	\begin{aligned}
		&\underline{\varepsilon}_2\left(\nu;+\infty\right)=0, \\
		&\underline{\varepsilon}_3(\nu;+\infty)=0, \\
		&\underline{\varepsilon}_4\left(\nu;\flat\right)=\flat,\\
		&\underline{\varepsilon}_4(\nu;+\infty)\geq\ell+1,
	\end{aligned}
	\right. \;\;\forall\,1\leq\flat\leq\ell,\;\;\;(**)
	\een
	
For the case $(*)$, we have $\underline{\rho}_{1}(\nu)=\ell$ and hence $\underline{\rho}_{2}(\nu)=0$. Then $\underline{\varepsilon}_1(\nu;+\infty)=\underline{\varepsilon}_3(\nu;+\infty)=0$. Now 
\ben
 \left\{
 \begin{aligned}
 	&\underline{\nu^\prime}(t)=-1,\quad\quad\quad\;\;  t\geq0 \\
 	&\underline{\nu^\prime}(-2t)=1, \, \quad\quad\quad t\geq1\\
 	&\underline{\nu^\prime}(-2t+1)=-1, \;\; 1\leq t\leq \ell\\
 	&\underline{\nu^\prime}(-2t+1)=1,\;\quad t\geq \ell+1\\
 \end{aligned}
 \right.\Longleftrightarrow \nu=(\underbrace{n+\ell,n+\ell,\cdots,n+\ell}_{n-\ell+1},\underbrace{n+\ell-1,\cdots,n+2,n+1}_{\ell-1}),\,n\geq\ell\geq1.
\een
Then $\nu$ is of the form \eqref{presymmetry1} with $l_0=n-\ell,\;l_1=\ell,\;l_2=0,\; m=n+\ell$, where $n\geq\ell\geq1$.

For the case $(**)$, we have $\underline{\rho}_{1}(\nu)=\underline{\varepsilon}_4(\nu;+\infty)\geq\ell+1$ and hence $\underline{\rho}_{2}(\nu)=\underline{\rho}_{1}(\nu)-\ell\geq1$. In addition to $\underline{\varepsilon}_2(\nu;+\infty)=0=\underline{\varepsilon}_3(\nu;+\infty)$ and $\underline{\varepsilon}_4(\nu;\jmath)=\jmath,\; \forall\;1\leq\jmath\leq\ell$, we will show by induction that 
 \ben
 \left\{
 \begin{aligned}
 	&\underline{\varepsilon}_1(\nu;\flat-1)=\flat, \\
 	&\underline{\varepsilon}_4(\nu;\ell+\flat)=\ell+\flat,
 \end{aligned}
 \right.\;\;\forall\;1\leq \flat\leq\underline{\rho}_{2}(\nu).\;\;\;\;\;\;\;\;\;\;(\star)
\een
We start with Equation \eqref{PT-S_0+=S_0-} with $i=-1$. One can show that
\bea\label{PT-S_-2-}
\left(\underline{\mathcal{S}}_{-2}(\nu)\right)^c&=&\bigcup_{k\leq0}\left\{\mathbf{S}_{-2}(i,i-k)\,\bigg|\,0\leq i\leq \underline{\rho}_{2}(\nu)+\ell-1\right\}\\
&&\bigcup\bigcup_{0< k\leq\ell+\underline{\varepsilon}_1(\nu;0)}\left\{ \mathbf{S}_{-2}(i+k,i)\,\bigg|\,0\leq i\leq \underline{\rho}_{2}(\nu)+\ell-k-1\right\}\nonumber\\
&&\bigcup\bigcup_{k>\ell+\underline{\varepsilon}_1(\nu;0)}\left\{ \mathbf{S}_{-2}(i+k,i)\,\bigg|\,0\leq i\leq \underline{\rho}_{2}(\nu)-\underline{\varepsilon}_1(\nu;0)-1\right\}.\nonumber
\eea
and 
\bea\label{PT-S_-2+l+1}
&&\underline{\mathcal{S}}_{-2}(\emptyset)\bigcap\left(\displaystyle\bigcup\limits_{k\leq\ell+1}\left(\underline{\widetilde{\mathcal{S}}}_{2k}(\nu)\right)^c\right)\\
&=&\bigcup_{k\leq0}\left\{\mathbf{S}_{-2}(i,i-k)\,\bigg|\,0\leq i\leq \underline{\rho}_{2}(\nu)+\ell-1\right\}\nonumber\\
&&\bigcup\bigcup_{0< k\leq\ell}\left\{ \mathbf{S}_{-2}(i+k,i)\,\bigg|\,0\leq i\leq \underline{\rho}_{2}(\nu)+\ell-k-1\right\}\nonumber\\
&&\bigcup\left\{ \mathbf{S}_{-2}(i+k,i)\,\bigg|\, 0\leq i\leq \underline{\rho}_{2}(\nu)+\ell-\underline{\varepsilon}_4(\nu;k)-1\right\}\bigg|_{k=\ell+1}\nonumber
\eea
where $\ell\leq\underline{\varepsilon}_4(\nu;\ell+1)\leq\ell+1$.
If $\underline{\varepsilon}_1(\nu;0)=0$, it follows from  Equation \eqref{PT-S_-2-}, \eqref{PT-S_-2+l+1},  \eqref{PT-S_0+=S_0-} with $i=-1$ for $k=\ell+1$ that $\underline{\varepsilon}_4(\nu;\ell+1)=\ell$.
Now we have $\ell\leq\underline{\varepsilon}_4(\nu;\ell+2)\leq\ell+1$ and hence by Lemma \ref{antidiagonal-diagonal},
\ben
\underline{\mathcal{S}}_{-2}(\emptyset)\bigcap\left(\underline{\widetilde{\mathcal{S}}}_{2(\ell+2)}(\nu)\right)^c=\left\{ \mathbf{S}_{-2}(i+k,i)\,\bigg|\, 0\leq i\leq \underline{\rho}_{2}(\nu)+\ell-\underline{\varepsilon}_4(\nu;\ell+2)-1\right\}.
\een
Then for $k=\ell+2$, we have $\underline{\varepsilon}_4(\nu;\ell+2)=\ell$. By induction on $k\geq\ell+3$ with the same argument, one can show $\underline{\varepsilon}_4(\nu;\jmath)=\ell$, for any $\jmath\geq\ell+1$. Then $\underline{\varepsilon}_4(\nu;+\infty)=\ell$ which contradicts with $\underline{\varepsilon}_4(\nu;+\infty)\geq\ell+1$. Then we have $\underline{\varepsilon}_1(\nu;0)=1$. Now it follows from  Equation \eqref{PT-S_-2-}, \eqref{PT-S_-2+l+1},  \eqref{PT-S_0+=S_0-} with $i=-1$ for $k=\ell+1$ that  $\underline{\varepsilon}_4(\nu;\ell+1)=\ell+1$. Then the statement $(\star)$ holds for $\flat=1$. Assume the statement $(\star)$ holds for $1\leq \flat\leq\widehat{\ell}\leq\underline{\rho}_{2}(\nu)-1$, we will show the statement $(\star)$ also holds for $\flat=\widehat{\ell}+1$. Now we have $\underline{\varepsilon}_1(\nu;\widehat{\ell}-1)=\widehat{\ell}$  and 
$\underline{\varepsilon}_4(\nu;\ell+\widehat{\ell})=\ell+\widehat{\ell}$ by the assumption.
By the similar argument as in the case when $\flat=1$, one can show by
Equation \eqref{PT-S_0+=S_0-} with $i=-(\widehat{\ell}+1)$ for $k\geq\ell+\widehat{\ell}+1$ that $\underline{\varepsilon}_1(\nu;\widehat{\ell})=\widehat{\ell}+1$  and 
hence $\underline{\varepsilon}_4(\nu;\ell+\widehat{\ell}+1)=\ell+\widehat{\ell}+1$. Then the statement $(\star)$  is ture for  $\flat=\widehat{\ell}+1$. Now we have 
\ben
	\left\{
	\begin{aligned}
		&\underline{\varepsilon}_1\left(\nu;\imath-1\right)=\imath, \;\;\;\forall\; 1\leq\imath\leq\underline{\rho}_{2}(\nu) \\
		&\underline{\varepsilon}_2\left(\nu;+\infty\right)=0, \\
		&\underline{\varepsilon}_3(\nu;+\infty)=0, \\
		&\underline{\varepsilon}_4\left(\nu;\jmath\right)=\jmath,\;\;\;\;\;\;\;\;\;\forall\; 1\leq\jmath\leq\underline{\rho}_{1}(\nu) 
	\end{aligned}
	\right.
	&\Longleftrightarrow&\left\{
	\begin{aligned}
		&\underline{\nu^\prime}(2t)=1,\; \quad\quad\quad \,0\leq t\leq \underline{\rho}_{2}(\nu)-1 \\
		&\underline{\nu^\prime}(2t)=-1,\; \quad\quad\;\, t\geq \underline{\rho}_{2}(\nu)\\
		&\underline{\nu^\prime}(2t+1)=-1,  \quad t\geq0\\
		&\underline{\nu^\prime}(-2t)=1, \;\quad\quad\;\; t\geq1\\
		&\underline{\nu^\prime}(-2t+1)=-1,\; 1\leq t\leq\underline{\rho}_{1}(\nu)\\
		&\underline{\nu^\prime}(-2t+1)=1,\; \quad t\geq \underline{\rho}_{1}(\nu)+1\\
	\end{aligned}
	\right.
\een
which is equivalent to 
\ben
\nu=(\underbrace{\nu_0,\nu_0,\cdots,\nu_0}_{\nu^0-\underline{\rho}_{1}(\nu)-\underline{\rho}_{2}(\nu)},\underbrace{\nu_0,\nu_0-1,\cdots,\nu_0-\underline{\rho}_{1}(\nu)+1}_{\underline{\rho}_{1}(\nu)},\underbrace{\nu_0-\underline{\rho}_{1}(\nu),\nu_0-\underline{\rho}_{1}(\nu)-1,\cdots,\nu_0-\underline{\rho}_{1}(\nu)-\underline{\rho}_{2}(\nu)+1}_{\underline{\rho}_{2}(\nu)}),
\een
where $\nu^0-\underline{\rho}_{1}(\nu)-\underline{\rho}_{2}(\nu)\geq0$, \,
$\nu_0-\underline{\rho}_{1}(\nu)-\underline{\rho}_{2}(\nu)\geq0$ and $\nu_0-\underline{\rho}_{1}(\nu)=\nu^0-\underline{\rho}_{2}(\nu)$. Then $\nu$ is of the form \eqref{presymmetry1} with $l_0=\nu^0-\underline{\rho}_{1}(\nu)-\underline{\rho}_{2}(\nu)$, \,$l_1=\underline{\rho}_{1}(\nu)$,\, $l_2=\underline{\rho}_{2}(\nu)$,\, $m=\nu_0$.

The third case is $\underline{\rho}_1(\nu)<\underline{\rho}_2(\nu)$. 
By the similar argument as in the second case, it follows from Equations \eqref{PT-S_0+=S_0-} with $i\geq0$ that we have 
\ben
\mbox{either}\;
\left\{
\begin{aligned}
	&\underline{\varepsilon}_1(\nu;\imath-1)=\imath,\;\;\forall\, 1\leq\imath\leq \underline{\rho}_2(\nu)\\
	&\underline{\varepsilon}_2(\nu;+\infty)=0, \\
	&\underline{\varepsilon}_3(\nu;+\infty)=0, \\
	&\underline{\varepsilon}_4(\nu;+\infty)=0,
\end{aligned}
\right.
\;\;\mbox{or }\;\;\;
\left\{
\begin{aligned}
	&\underline{\varepsilon}_1(\nu;\imath-1)=\imath,\;\;\forall\, 1\leq\imath\leq \underline{\rho}_2(\nu)\\
	&\underline{\varepsilon}_2(\nu;+\infty)=0, \\
	&\underline{\varepsilon}_3(\nu;+\infty)=0, \\
	&\underline{\varepsilon}_4\left(\nu;\jmath\right)=\jmath,\;\;\quad\;\;\forall\;1\leq\jmath\leq \underline{\rho}_1(\nu)
\end{aligned}
\right.
\een
Then we have 
\ben
\mbox{ either }\;\;
\left\{
\begin{aligned}
	&\underline{\nu^\prime}(2t)=1,\quad\quad\quad 0\leq t\leq \underline{\rho}_2(\nu)-1\\
	&\underline{\nu^\prime}(2t)=-1,  \quad\quad\;\, t\geq\underline{\rho}_2(\nu) \\
	&\underline{\nu^\prime}(2t+1)=-1, \;\;\,  t\geq0\\
	&\underline{\nu^\prime}(-t)=1,\quad\quad\quad t\geq 1\\
\end{aligned}
\right. \;\;
\mbox{ or }\;\;
\left\{
\begin{aligned}
	&\underline{\nu^\prime}(2t)=1,\; \quad\quad\quad \,0\leq t\leq \underline{\rho}_{2}(\nu)-1 \\
	&\underline{\nu^\prime}(2t)=-1,\; \quad\quad\;\, t\geq \underline{\rho}_{2}(\nu)\\
	&\underline{\nu^\prime}(2t+1)=-1,  \quad t\geq0\\
	&\underline{\nu^\prime}(-2t)=1, \;\quad\quad\;\; t\geq1\\
	&\underline{\nu^\prime}(-2t+1)=-1,\; 1\leq t\leq\underline{\rho}_{1}(\nu)\\
	&\underline{\nu^\prime}(-2t+1)=1,\; \quad t\geq \underline{\rho}_{1}(\nu)+1.\\
\end{aligned}
\right.
\een
Then we have either 
\ben
\nu=(\underbrace{n,n,\cdots,n}_{n},\underbrace{n,n-1,\cdots,n-\underline{\rho}_2(\nu)+1}_{\underline{\rho}_2(\nu)}),\;\;\; n\geq\underline{\rho}_2(\nu)>0=\underline{\rho}_1(\nu)
\een
or 
\ben
\nu=(\underbrace{\nu_0,\nu_0,\cdots,\nu_0}_{\nu^0-\underline{\rho}_{1}(\nu)-\underline{\rho}_{2}(\nu)},\underbrace{\nu_0,\nu_0-1,\cdots,\nu_0-\underline{\rho}_{1}(\nu)+1}_{\underline{\rho}_{1}(\nu)},\underbrace{\nu_0-\underline{\rho}_{1}(\nu),\nu_0-\underline{\rho}_{1}(\nu)-1,\cdots,\nu_0-\underline{\rho}_{1}(\nu)-\underline{\rho}_{2}(\nu)+1}_{\underline{\rho}_{2}(\nu)}),
\een
where $\nu^0-\underline{\rho}_{1}(\nu)-\underline{\rho}_{2}(\nu)\geq0$, \,
$\nu_0-\underline{\rho}_{1}(\nu)-\underline{\rho}_{2}(\nu)\geq0$ and $\nu_0-\underline{\rho}_{1}(\nu)=\nu^0-\underline{\rho}_{2}(\nu)$.
Then $\nu$ is of the form \eqref{presymmetry1} with $l_0=n,\;l_1=\underline{\rho}_1(\nu)=0,\;l_2=\underline{\rho}_2(\nu),\; m=n$,   or  $l_0=\nu^0-\underline{\rho}_{1}(\nu)-\underline{\rho}_{2}(\nu)$, \,$l_1=\underline{\rho}_{1}(\nu)$,\, $l_2=\underline{\rho}_{2}(\nu)$,\, $m=\nu_0$.

Now the proof is completed.
\end{proof}

\begin{proposition}\label{presymmetry-S}
	Let $\nu$ be a given partition. Then we have
		\ben
		\bigcup_{k\in\mathbb{Z}}\left(\underline{\widetilde{\mathcal{S}}}_{k}(\nu)\right)^c=\bigcup_{k\in\mathbb{Z}}\left(\underline{\mathcal{S}}_{k}(\nu)\right)^c\Longleftrightarrow\mbox{$\nu$ is of the form \eqref{presymmetry1}  or \eqref{presymmetry2}}.
		\een	
\end{proposition}
\begin{proof}
 By Lemma \ref{antidiagonal-diagonal}, we have 
 \ben
 \bigcup_{k\in\mathbb{Z}}\left(\underline{\widetilde{\mathcal{S}}}_{k}(\nu)\right)^c=\bigcup_{k\in\mathbb{Z}}\left(\underline{\mathcal{S}}_{k}(\nu)\right)^c\Longleftrightarrow\left\{
 \begin{aligned}
 	&\bigcup_{k\in\mathbb{Z}}\left(\underline{\widetilde{\mathcal{S}}}_{2k}(\nu)\right)^c=\bigcup_{k\in\mathbb{Z}}\left(\underline{\mathcal{S}}_{2k}(\nu)\right)^c,  \\
 	&\bigcup_{k\in\mathbb{Z}}\left(\underline{\widetilde{\mathcal{S}}}_{2k-1}(\nu)\right)^c=\bigcup_{k\in\mathbb{Z}}\left(\underline{\mathcal{S}}_{2k-1}(\nu)\right)^c.
 \end{aligned}
 \right.
 \een		
 Now the proof follows from Lemmas \ref{S-symmetry1}, \ref{S-symmetry2}, \ref{S-symmetry3}.
\end{proof}
This implies the following equivalent condition, which is  distinct from the one in the DT case.
\begin{proposition}\label{S-symmetry}
	Let  $\nu$ be a given  partition. Then  $\underline{\widetilde{\bm{\wp}}}_{\pi}(\nu)=\underline{\bm{\wp}}_{\pi}(\nu)$  holds for any pyramid partition $\pi\in\mathfrak{P}$ if and only if $\nu$ is of the form \eqref{presymmetry1} or  \eqref{presymmetry2}. 
\end{proposition}
\begin{proof}
It follows from the same argument in [\cite{Lin}, Proposition 3.27] together with Proposition \ref{presymmetry-S}.
\end{proof}	

\begin{corollary}\label{presymmetric-RPC+-}
Let  $\nu$ be a  partition of the form  \eqref{presymmetry1} or  \eqref{presymmetry2}.  Then we have $\underline{\mathfrak{RP}}_{+}(\nu)=\widetilde{\underline{\mathfrak{RP}}}_{-}(\nu)$.
\end{corollary}	

However, for any $\nu$ of the form  \eqref{presymmetry1} or  \eqref{presymmetry2}, we do not necessarily have $\underline{\mathfrak{RP}}_{+}(\nu)=\underline{\mathfrak{RP}}_{-}(\nu)$
since we do not necessarily have  $\widetilde{\mathfrak{P}}(\nu)=\mathfrak{P}(\nu)$, that is, $\underline{\widetilde{\bm{\wp}}}_{\pi}(\nu)=\underline{\bm{\wp}}_{\pi}(\nu)$  with $\pi\in\widetilde{\mathfrak{P}}(\nu)$ does not necessarily satisfy the condition $\pi_{-\nu^0}\cap \underline{\mathcal{S}}_{-\nu^0}(\nu)=\emptyset$ and $\pi_{\nu_0}\cap \underline{\mathcal{S}}_{\nu_0}(\nu)=\emptyset$. Therefore, it is natural  to find those partitions $\nu$ of the form \eqref{presymmetry1} or  \eqref{presymmetry2}  additionally satisfying $\widetilde{\mathfrak{P}}(\nu)=\mathfrak{P}(\nu)$ and hence $\underline{\mathfrak{RP}}_{+}(\nu)=\underline{\mathfrak{RP}}_{-}(\nu)$. To achieve this goal, we start with introducing and showing two restricted areas $\bigcup\limits_{k\in\mathbb{Z}}\left(\widetilde{\mathcal{T}}_{k}(\nu)\right)^c$ and $\bigcup\limits_{k\in\mathbb{Z}}\left(\mathcal{T}_{k}(\nu)\right)^c$ for any pyramid partition in $\widetilde{\mathfrak{P}}(\nu)$ and $\mathfrak{P}(\nu)$ respectively, and  further investigate the antidiagonal-diagonal correspondence for the above two restricted areas. 

Let 
\ben
&&\breve{\varepsilon}_1(\nu)=\underline{\widehat{\varepsilon}}_1(\nu;+\infty)+\left\lceil\frac{\nu^0}{2}\right\rceil,\;\;\;\;\;\; \breve{\varepsilon}_2(\nu)=\underline{\widehat{\varepsilon}}_2(\nu;+\infty)+\left\lfloor\frac{\nu^0}{2}\right\rfloor,\\
&&\breve{\varepsilon}_3(\nu)=\underline{\widehat{\varepsilon}}_3(\nu;+\infty)+\left\lfloor\frac{\nu_0}{2}\right\rfloor,\;\;\;\;\;\; \breve{\varepsilon}_4(\nu)=\underline{\widehat{\varepsilon}}_4(\nu;+\infty)+\left\lceil\frac{\nu_0}{2}\right\rceil.
\een
For a given partition $\nu$,  define for any $k\in\mathbb{Z}$,
	\ben
	&&\widetilde{\mathcal{T}}_{2k}(\nu)=\left\{
	\begin{aligned}
		&\left\{ \widetilde{\mathbf{S}}_{2k}(i,j)\,\Bigg|\, \begin{aligned}
			&i\geq\underline{\widehat{\varepsilon}}_2(\nu;+\infty) \\
			&j\geq\underline{\widehat{\varepsilon}}_1(\nu;+\infty)
		\end{aligned}\right\}\bigcup  \left\{ \widetilde{\mathbf{S}}_{2k}(i,j)\,\Bigg|\, \begin{aligned}
		&i\geq\breve{\varepsilon}_4(\nu) \\
		&j\geq\breve{\varepsilon}_3(\nu)
	\end{aligned}\right\},  \quad \mbox{if  $k<-\displaystyle\left\lfloor\frac{\nu^0}{2}\right\rfloor$},\\
	&\left\{ \widetilde{\mathbf{S}}_{2k}(i,j)\,\Bigg|\, \begin{aligned}
		&i\geq\breve{\varepsilon}_2(\nu)+k \\
		&j\geq\breve{\varepsilon}_1(\nu)+k
	\end{aligned}\right\}\bigcup  \left\{ \widetilde{\mathbf{S}}_{2k}(i,j)\,\Bigg|\, \begin{aligned}
		&i\geq\breve{\varepsilon}_4(\nu) \\
		&j\geq\breve{\varepsilon}_3(\nu)
	\end{aligned}\right\},  \quad\; \mbox{if  $-\displaystyle\left\lfloor\frac{\nu^0}{2}\right\rfloor\leq k<0$},\\
		&\left\{ \widetilde{\mathbf{S}}_{2k}(i,j)\,\Bigg|\, \begin{aligned}
			&i\geq\breve{\varepsilon}_2(\nu) \\
			&j\geq\breve{\varepsilon}_1(\nu)
		\end{aligned}\right\}\bigcup 
		\left\{ \widetilde{\mathbf{S}}_{2k}(i,j)\,\Bigg|\, \begin{aligned}
			&i\geq\breve{\varepsilon}_4(\nu)-k \\
			&j\geq\breve{\varepsilon}_3(\nu)-k
		\end{aligned}\right\},  \quad\; \mbox{if  $0\leq k\leq \displaystyle\left\lfloor\frac{\nu_0}{2}\right\rfloor$},\\
	&\left\{ \widetilde{\mathbf{S}}_{2k}(i,j)\,\Bigg|\, \begin{aligned}
		&i\geq\breve{\varepsilon}_2(\nu) \\
		&j\geq\breve{\varepsilon}_1(\nu)
	\end{aligned}\right\}\bigcup \left\{ \widetilde{\mathbf{S}}_{2k}(i,j)\,\Bigg|\, \begin{aligned}
	&i\geq\underline{\widehat{\varepsilon}}_4(\nu;+\infty) \\
	&j\geq\underline{\widehat{\varepsilon}}_3(\nu;+\infty)
\end{aligned}\right\},  \quad \mbox{if  $k> \displaystyle\left\lfloor\frac{\nu_0}{2}\right\rfloor$}.
	\end{aligned}
	\right.
	\een
	and
	\ben
	&&\widetilde{\mathcal{T}}_{2k-1}(\nu)=\left\{
	\begin{aligned}
		&\left\{ \widetilde{\mathbf{S}}_{2k-1}(i,j)\,\Bigg|\, \begin{aligned}
			&i\geq\underline{\widehat{\varepsilon}}_2(\nu;+\infty) \\
			&j\geq\underline{\widehat{\varepsilon}}_1(\nu;+\infty)
		\end{aligned}\right\}\bigcup  \left\{ \widetilde{\mathbf{S}}_{2k-1}(i,j)\,\Bigg|\, \begin{aligned}
		&i\geq\breve{\varepsilon}_4(\nu) \\
		&j\geq\breve{\varepsilon}_3(\nu)
	\end{aligned}\right\},  \quad\quad\; \mbox{if  $k\leq-\displaystyle\left\lfloor\frac{\nu^0}{2}\right\rfloor$},\\
	&\left\{ \widetilde{\mathbf{S}}_{2k-1}(i,j)\,\Bigg|\, \begin{aligned}
		&i\geq\breve{\varepsilon}_2(\nu)+k \\
		&j\geq\breve{\varepsilon}_1(\nu)+k-1
	\end{aligned}\right\}\bigcup  \left\{ \widetilde{\mathbf{S}}_{2k-1}(i,j)\,\Bigg|\, \begin{aligned}
	&i\geq\breve{\varepsilon}_4(\nu) \\
	&j\geq\breve{\varepsilon}_3(\nu)
\end{aligned}\right\},  \quad \mbox{if  $-\displaystyle\left\lfloor\frac{\nu^0}{2}\right\rfloor< k\leq0$},\\
&\left\{ \widetilde{\mathbf{S}}_{2k-1}(i,j)\,\Bigg|\, \begin{aligned}
	&i\geq\breve{\varepsilon}_2(\nu) \\
	&j\geq\breve{\varepsilon}_1(\nu)
\end{aligned}\right\}\bigcup 
\left\{ \widetilde{\mathbf{S}}_{2k-1}(i,j)\,\Bigg|\, \begin{aligned}
	&i\geq\breve{\varepsilon}_4(\nu)-k \\
	&j\geq\breve{\varepsilon}_3(\nu)-k+1
\end{aligned}\right\},  \quad \mbox{if  $0< k\leq \displaystyle\left\lfloor\frac{\nu_0}{2}\right\rfloor$},\\
&\left\{ \widetilde{\mathbf{S}}_{2k-1}(i,j)\,\Bigg|\, \begin{aligned}
	&i\geq\breve{\varepsilon}_2(\nu) \\
	&j\geq\breve{\varepsilon}_1(\nu)
\end{aligned}\right\}\bigcup \left\{ \widetilde{\mathbf{S}}_{2k-1}(i,j)\,\Bigg|\, \begin{aligned}
&i\geq\underline{\widehat{\varepsilon}}_4(\nu;+\infty) \\
&j\geq\underline{\widehat{\varepsilon}}_3(\nu;+\infty)
\end{aligned}\right\},  \quad\quad\; \mbox{if  $k> \displaystyle\left\lfloor\frac{\nu_0}{2}\right\rfloor$}.
\end{aligned}
\right.
	\een
Similarly, for any  $k\in\mathbb{Z}$ we define
	\ben
	&&\mathcal{T}_{2k}(\nu)=\left\{
	\begin{aligned}
		&\left\{ \mathbf{S}_{2k}(i,j)\,\Bigg|\, \begin{aligned}
			&i\geq\underline{\widehat{\varepsilon}}_2(\nu;+\infty) \\
			&j\geq\underline{\widehat{\varepsilon}}_1(\nu;+\infty)
		\end{aligned}\right\}\bigcup  \left\{ \mathbf{S}_{2k}(i,j)\,\Bigg|\, \begin{aligned}
		&i\geq\breve{\varepsilon}_4(\nu) \\
		&j\geq\breve{\varepsilon}_3(\nu)
	\end{aligned}\right\},  \quad \mbox{if  $k<-\displaystyle\left\lfloor\frac{\nu^0}{2}\right\rfloor$},\\
	&\left\{ \mathbf{S}_{2k}(i,j)\,\Bigg|\, \begin{aligned}
		&i\geq\breve{\varepsilon}_2(\nu)+k \\
		&j\geq\breve{\varepsilon}_1(\nu)+k
	\end{aligned}\right\}\bigcup  \left\{ \mathbf{S}_{2k}(i,j)\,\Bigg|\, \begin{aligned}
	&i\geq\breve{\varepsilon}_4(\nu) \\
	&j\geq\breve{\varepsilon}_3(\nu)
\end{aligned}\right\},  \quad\; \mbox{if  $-\displaystyle\left\lfloor\frac{\nu^0}{2}\right\rfloor\leq k<0$},\\
&\left\{ \mathbf{S}_{2k}(i,j)\,\Bigg|\, \begin{aligned}
	&i\geq\breve{\varepsilon}_2(\nu) \\
	&j\geq\breve{\varepsilon}_1(\nu)
\end{aligned}\right\}\bigcup 
\left\{ \mathbf{S}_{2k}(i,j)\,\Bigg|\, \begin{aligned}
	&i\geq\breve{\varepsilon}_4(\nu)-k \\
	&j\geq\breve{\varepsilon}_3(\nu)-k
\end{aligned}\right\},  \quad\; \mbox{if  $0\leq k\leq \displaystyle\left\lfloor\frac{\nu_0}{2}\right\rfloor$},\\
&\left\{\mathbf{S}_{2k}(i,j)\,\Bigg|\, \begin{aligned}
	&i\geq\breve{\varepsilon}_2(\nu) \\
	&j\geq\breve{\varepsilon}_1(\nu)
\end{aligned}\right\}\bigcup \left\{ \mathbf{S}_{2k}(i,j)\,\Bigg|\, \begin{aligned}
&i\geq\underline{\widehat{\varepsilon}}_4(\nu;+\infty) \\
&j\geq\underline{\widehat{\varepsilon}}_3(\nu;+\infty)
\end{aligned}\right\},  \quad \mbox{if  $k> \displaystyle\left\lfloor\frac{\nu_0}{2}\right\rfloor$}.
\end{aligned}
\right.
\een
and
\ben
&&\mathcal{T}_{2k-1}(\nu)=\left\{
\begin{aligned}
	&\left\{ \mathbf{S}_{2k-1}(i,j)\,\Bigg|\, \begin{aligned}
		&i\geq\underline{\widehat{\varepsilon}}_2(\nu;+\infty) \\
		&j\geq\underline{\widehat{\varepsilon}}_1(\nu;+\infty)
	\end{aligned}\right\}\bigcup  \left\{ \mathbf{S}_{2k-1}(i,j)\,\Bigg|\, \begin{aligned}
	&i\geq\breve{\varepsilon}_4(\nu) \\
	&j\geq\breve{\varepsilon}_3(\nu)
\end{aligned}\right\},  \quad \quad \; \mbox{if  $k\leq-\displaystyle\left\lfloor\frac{\nu^0}{2}\right\rfloor$},\\
&\left\{\mathbf{S}_{2k-1}(i,j)\,\Bigg|\, \begin{aligned}
	&i\geq\breve{\varepsilon}_2(\nu)+k \\
	&j\geq\breve{\varepsilon}_1(\nu)+k-1
\end{aligned}\right\}\bigcup  \left\{ \mathbf{S}_{2k-1}(i,j)\,\Bigg|\, \begin{aligned}
&i\geq\breve{\varepsilon}_4(\nu) \\
&j\geq\breve{\varepsilon}_3(\nu)
\end{aligned}\right\},  \quad \mbox{if  $-\displaystyle\left\lfloor\frac{\nu^0}{2}\right\rfloor< k\leq0$},\\
&\left\{\mathbf{S}_{2k-1}(i,j)\,\Bigg|\, \begin{aligned}
	&i\geq\breve{\varepsilon}_2(\nu) \\
	&j\geq\breve{\varepsilon}_1(\nu)
\end{aligned}\right\}\bigcup 
\left\{\mathbf{S}_{2k-1}(i,j)\,\Bigg|\, \begin{aligned}
	&i\geq\breve{\varepsilon}_4(\nu)-k \\
	&j\geq\breve{\varepsilon}_3(\nu)-k+1
\end{aligned}\right\},  \quad \mbox{if  $0< k\leq \displaystyle\left\lfloor\frac{\nu_0}{2}\right\rfloor$},\\
&\left\{\mathbf{S}_{2k-1}(i,j)\,\Bigg|\, \begin{aligned}
	&i\geq\breve{\varepsilon}_2(\nu) \\
	&j\geq\breve{\varepsilon}_1(\nu)
\end{aligned}\right\}\bigcup \left\{ \mathbf{S}_{2k-1}(i,j)\,\Bigg|\, \begin{aligned}
&i\geq\underline{\widehat{\varepsilon}}_4(\nu;+\infty) \\
&j\geq\underline{\widehat{\varepsilon}}_3(\nu;+\infty)
\end{aligned}\right\},  \quad \quad\; \mbox{if  $k> \displaystyle\left\lfloor\frac{\nu_0}{2}\right\rfloor$}.
\end{aligned}
\right.
\een

\begin{remark}\label{specialcase3}
By Remark \ref{specialcase2}, we have for any $k\in\mathbb{Z}$,
\ben
\widetilde{\mathcal{T}}_{k}(\emptyset)=\left\{ \widetilde{\mathbf{S}}_{k}(i,j)\,\bigg|\,i\geq0,\; j\geq 0 \right\}\quad\mbox{and}\quad
\mathcal{T}_{k}(\emptyset)=\left\{ \mathbf{S}_{k}(i,j)\,\bigg|\,i\geq0,\; j\geq 0 \right\}.
\een
\end{remark}
The following results show the restricted areas for any pyramid partition in $\widetilde{\mathfrak{P}}(\nu)$ and $\mathfrak{P}(\nu)$.
\begin{lemma}\label{restricted area1}
	If  $\pi\in\widetilde{\mathfrak{P}}(\nu)$, then  we have 
	\ben
	\widetilde{\pi}_k\subseteq\left(\widetilde{\mathcal{T}}_{k}(\nu)\right)^c, \;\;\;\;\forall\,k\in\mathbb{Z}.
	\een
	Similarly, if $\pi\in\mathfrak{P}(\nu)$, then  we have 
	\ben
	\pi_k\subseteq\left(\mathcal{T}_{k}(\nu)\right)^c, \;\;\;\;\forall\,k\in\mathbb{Z}.
	\een
\end{lemma}
\begin{proof}
Let us show the first case, the other case is similar. When  $\pi\in\widetilde{\mathfrak{P}}(\nu)$, one has been shown in Lemma \ref{both-end-empty} that
\bea\label{restricted area}
&&\left(\underline{\widetilde{\mathcal{S}}}_{k}(\nu)\right)^c=
\left\{
\begin{aligned}
	& \left\{ \widetilde{\mathbf{S}}_{k}(i,j)\,\bigg|\,i\geq\underline{\widehat{\varepsilon}}_2(\nu;+\infty),\; j\geq \underline{\widehat{\varepsilon}}_1(\nu;+\infty) \right\}^c, \;\;\;\;\;\;\;\;\;\;\;  \mbox{if  $k\leq -\nu^0$},\\
	&\left\{ \widetilde{\mathbf{S}}_{k}(i,j)\,\bigg|\,i\geq\underline{\widehat{\varepsilon}}_4(\nu;+\infty),\; j\geq \underline{\widehat{\varepsilon}}_3(\nu;+\infty)\right\}^c,  \;\; \;\; \;\; \;\; \;\; \;\, \mbox{if  $k\geq\nu_0$}.
\end{aligned}
\right.
\eea
and 
\ben
\widetilde{\pi}_k\subseteq\left(\underline{\widetilde{\mathcal{S}}}_{k}(\nu)\right)^c,\;\;\;\;\forall\,k\leq-\nu^0;\;\;\;\;\;\;\;\;     \widetilde{\pi}_{k}\subseteq \left(\underline{\widetilde{\mathcal{S}}}_{k}(\nu)\right)^c,\;\;\;\;\forall\,k\geq\nu_0.
\een

We will first assert that the antidiagonal 0-slice $\widetilde{\pi}_0$ satisfy 
\ben
\widetilde{\pi}_0\subseteq\left(\widetilde{\mathcal{T}}_{0}(\nu)\right)^c=
\left\{ \widetilde{\mathbf{S}}_{0}(i,j)\,\Bigg|\, \begin{aligned}
	&i\geq\breve{\varepsilon}_2(\nu) \\
	&j\geq\breve{\varepsilon}_1(\nu)
\end{aligned}\right\}^c\bigcap 
\left\{  \widetilde{\mathbf{S}}_{0}(i,j)\,\Bigg|\, \begin{aligned}
	&i\geq\breve{\varepsilon}_4(\nu) \\
	&j\geq\breve{\varepsilon}_3(\nu)
\end{aligned}\right\}^c.
\een
which is equivalent to 
\ben
\widetilde{\pi}_0\subseteq\left\{ \widetilde{ \mathbf{S}}_{0}(i,j)\,\Bigg|\, \begin{aligned}
	&i\geq\breve{\varepsilon}_2(\nu) \\
	&j\geq\breve{\varepsilon}_1(\nu)
\end{aligned}\right\}^c\;\;\;\;(\widehat{\star})\;\;\;\;\mbox{ and} \;\;\;\;\widetilde{\pi}_0\subseteq\left\{  \widetilde{\mathbf{S}}_{0}(i,j)\,\Bigg|\, \begin{aligned}
&i\geq\breve{\varepsilon}_4(\nu) \\
&j\geq\breve{\varepsilon}_3(\nu)
\end{aligned}\right\}^c\;\;\;\; (\widehat{\star\star}).
\een
If $(\widehat{\star})$ does not hold, then we must have  $ \widetilde{\mathbf{S}}_{0}\left(\breve{\varepsilon}_2(\nu),\breve{\varepsilon}_1(\nu)\right)\in\widetilde{\pi}_0$. It follows from the following interlacing property  
\bea\label{antidiagonal-interlacing1}
\cdots\prec\widetilde{\pi}_{-5}\prec^\prime\widetilde{\pi}_{-4}\prec\widetilde{\pi}_{-3}\prec^\prime\widetilde{\pi}_{-2}\prec\widetilde{\pi}_{-1}\prec^\prime\widetilde{\pi}_0
\eea
that 
\ben
&& \widetilde{\mathbf{S}}_{2k}\left(\breve{\varepsilon}_2(\nu)+k,\breve{\varepsilon}_1(\nu)+k\right)\in \widetilde{\pi}_{2k}, \;\;\;\;\forall\, -\left\lfloor\frac{\nu^0}{2}\right\rfloor\leq k\leq0\\
&& \widetilde{\mathbf{S}}_{2k-1}\left(\breve{\varepsilon}_2(\nu)+k,\breve{\varepsilon}_1(\nu)+k-1\right)\in \widetilde{\pi}_{2k-1}, \;\;\;\;\forall\, -\left\lceil\frac{\nu^0}{2}\right\rceil+1\leq k\leq0
\een
In particular, we have $ \widetilde{\mathbf{S}}_{-\nu^0}\left(\underline{\widehat{\varepsilon}}_2(\nu;+\infty),\underline{\widehat{\varepsilon}}_1(\nu;+\infty)\right)= \widetilde{\mathbf{S}}_{-\nu^0}\left(\breve{\varepsilon}_2(\nu)-\left\lfloor\frac{\nu^0}{2}\right\rfloor,\breve{\varepsilon}_1(\nu)-\left\lceil\frac{\nu^0}{2}\right\rceil\right)\in\widetilde{\pi}_{-\nu^0}$ which contradicts $\widetilde{\pi}_{-\nu^0}\subseteq\left(\underline{\widetilde{\mathcal{S}}}_{-\nu^0}(\nu)\right)^c$ due to \eqref{restricted area}. Then $(\widehat{\star})$ holds.
Similarly, if $(\widehat{\star\star})$ does not hold, then we have  $ \widetilde{\mathbf{S}}_{0}\left(\breve{\varepsilon}_4(\nu),\breve{\varepsilon}_3(\nu)\right)\in\widetilde{\pi}_0$.  it follows from 
\bea\label{antidiagonal-interlacing2}
\widetilde{\pi}_0\succ\widetilde{\pi}_1\succ^\prime\widetilde{\pi}_2\succ\widetilde{\pi}_3\succ^\prime\widetilde{\pi}_4\succ\widetilde{\pi}_5\succ^\prime\cdots.
\eea
that 
\ben
&&\widetilde{\mathbf{S}}_{2k}\left(\breve{\varepsilon}_4(\nu)-k,\breve{\varepsilon}_3(\nu)-k\right)\in \widetilde{\pi}_{2k}, \;\;\;\;\forall\, 0\leq k\leq\left\lfloor\frac{\nu_0}{2}\right\rfloor,\\
&&\widetilde{\mathbf{S}}_{2k-1}\left(\breve{\varepsilon}_4(\nu)-k,\breve{\varepsilon}_3(\nu)-k+1\right)\in \widetilde{\pi}_{2k-1}, \;\;\;\;\forall\, 1\leq k\leq \left\lceil\frac{\nu_0}{2}\right\rceil.
\een
Then we have 	$ \widetilde{\mathbf{S}}_{\nu_0}\left(\underline{\widehat{\varepsilon}}_4(\nu;+\infty),\underline{\widehat{\varepsilon}}_3(\nu;+\infty)\right)= \widetilde{\mathbf{S}}_{\nu_0}\left(\breve{\varepsilon}_4(\nu)-\left\lceil\frac{\nu_0}{2}\right\rceil,\breve{\varepsilon}_3(\nu)-\left\lfloor\frac{\nu_0}{2}\right\rfloor\right)\in\widetilde{\pi}_{\nu_0}$ which contradicts $\widetilde{\pi}_{\nu_0}\subseteq\left(\underline{\widetilde{\mathcal{S}}}_{\nu_0}(\nu)\right)^c$ due to \eqref{restricted area}. Then $(\widehat{\star\star})$ also holds. Now we prove $\widetilde{\pi}_0\subseteq\left(\widetilde{\mathcal{T}}_{0}(\nu)\right)^c$.

Using the same argument for  $(\widehat{\star})$, based on \eqref{restricted area}, it follows from the interlacing property \eqref{antidiagonal-interlacing1} that 
\ben
&&\widetilde{\pi}_{2k}\subseteq\left\{ \widetilde{ \mathbf{S}}_{2k}(i,j)\,\Bigg|\, \begin{aligned}
	&i\geq\breve{\varepsilon}_2(\nu)+k \\
	&j\geq\breve{\varepsilon}_1(\nu)+k
\end{aligned}\right\}^c,\;\;\;\;\;\; \forall\,-\left\lfloor\frac{\nu^0}{2}\right\rfloor\leq k\leq0\\
&&\widetilde{\pi}_{2k-1}\subseteq\left\{ \widetilde{ \mathbf{S}}_{2k-1}(i,j)\,\Bigg|\, \begin{aligned}
	&i\geq\breve{\varepsilon}_2(\nu)+k \\
	&j\geq\breve{\varepsilon}_1(\nu)+k-1
\end{aligned}\right\}^c,\;\;\;\;\;\; \forall\,-\displaystyle\left\lfloor\frac{\nu^0}{2}\right\rfloor< k\leq0
\een
Since $\widetilde{\pi}_0\subseteq\left(\widetilde{\mathcal{T}}_{0}(\nu)\right)^c$, it is clear from   $(\widehat{\star\star})$ and the interlacing property \eqref{antidiagonal-interlacing1} that 
\ben
\widetilde{\pi}_{k}\subseteq \left\{  \widetilde{\mathbf{S}}_{k}(i,j)\,\Bigg|\, \begin{aligned}
	&i\geq\breve{\varepsilon}_4(\nu) \\
	&j\geq\breve{\varepsilon}_3(\nu)
\end{aligned}\right\}^c,\;\;\;\; \forall\, k\leq0.
\een
Hence we have $\widetilde{\pi}_{k}\subseteq\left(\widetilde{\mathcal{T}}_{k}(\nu)\right)^c$ for $-\nu^0\leq k\leq0$. Similarly, we have $\widetilde{\pi}_{k}\subseteq\left(\widetilde{\mathcal{T}}_{k}(\nu)\right)^c$ for $0\leq k\leq\nu_0$. 

Since we have shown 
\ben
&&\widetilde{\pi}_{-\nu^0}\subseteq\left(\widetilde{\mathcal{T}}_{-\nu^0}(\nu)\right)^c=\left\{ \widetilde{\mathbf{S}}_{-\nu^0}(i,j)\,\Bigg|\, \begin{aligned}
	&i\geq\underline{\widehat{\varepsilon}}_2(\nu;+\infty) \\
	&j\geq\underline{\widehat{\varepsilon}}_1(\nu;+\infty)
\end{aligned}\right\}^c\bigcup  \left\{ \widetilde{\mathbf{S}}_{-\nu^0}(i,j)\,\Bigg|\, \begin{aligned}
&i\geq\breve{\varepsilon}_4(\nu) \\
&j\geq\breve{\varepsilon}_3(\nu)
\end{aligned}\right\}^c,\\
&& \widetilde{\pi}_{\nu_0}\subseteq\left(\widetilde{\mathcal{T}}_{\nu_0}(\nu)\right)^c=\left\{ \widetilde{\mathbf{S}}_{\nu_0}(i,j)\,\Bigg|\, \begin{aligned}
	&i\geq\breve{\varepsilon}_2(\nu) \\
	&j\geq\breve{\varepsilon}_1(\nu)
\end{aligned}\right\}^c\bigcup \left\{ \widetilde{\mathbf{S}}_{\nu_0}(i,j)\,\Bigg|\, \begin{aligned}
&i\geq\underline{\widehat{\varepsilon}}_4(\nu;+\infty) \\
&j\geq\underline{\widehat{\varepsilon}}_3(\nu;+\infty)
\end{aligned}\right\}^c,
 \een
 it follows from the interlacing properties \eqref{antidiagonal-interlacing1} and \eqref{antidiagonal-interlacing2} that $\widetilde{\pi}_{k}\subseteq\left(\widetilde{\mathcal{T}}_{k}(\nu)\right)^c$ for $ k<-\nu^0$ and $k>\nu_0$.

Now the proof is completed.
\end{proof}

 Actually, the above restricted areas provide the explicit description of $\widetilde{\mathfrak{P}}(\nu)$ and $\mathfrak{P}(\nu)$.
\begin{lemma}\label{PT-restricted-area}
For  any partition $\nu$, 
we have
\ben
&&\widetilde{\mathfrak{P}}(\nu)=\left\{\pi\in\mathfrak{P}\;\bigg| \;  \pi\subseteq\bigcup\limits_{k\in\mathbb{Z}}\left(\widetilde{\mathcal{T}}_{k}(\nu)\right)^c\right\},\\
&&\mathfrak{P}(\nu)=\left\{\pi\in\mathfrak{P}\;\bigg| \;  \pi\subseteq\bigcup\limits_{k\in\mathbb{Z}}\left(\mathcal{T}_{k}(\nu)\right)^c\right\}.
\een
\end{lemma}
\begin{proof}
We will show the first equation, the second equation is similar.  If $\pi\in\mathfrak{P}$ and $\pi\subseteq\bigcup\limits_{k\in\mathbb{Z}}\left(\widetilde{\mathcal{T}}_{k}(\nu)\right)^c$, it is easy to show that $\widetilde{\pi}_{-\nu^0}\cap \underline{\widetilde{\mathcal{S}}}_{-\nu^0}(\nu)=\emptyset,\; \widetilde{\pi}_{\nu_0}\cap \underline{\widetilde{\mathcal{S}}}_{\nu_0}(\nu)=\emptyset$ and hence $\pi\in\widetilde{\mathfrak{P}}(\nu)$. Now the proof is completed by Lemma \ref{restricted area1}.
\end{proof}	
	
When $\nu=\emptyset$, we have  $\widetilde{\mathfrak{P}}(\emptyset)=\mathfrak{P}(\emptyset)=\{\emptyset\}$, which contains only the pyramid partition $\emptyset$. We will concentrate on the antidiagonal-diagonal correspondence for the above two restricted areas in the case when $\nu\neq\emptyset$ as follows.   Let us begin with the following special case.

\begin{lemma}\label{PT-even-antidiagonal-diagonal}
	Assume  $\nu=(m,m-1,\cdots,2,1)$ with $m\in\mathbb{Z}_{\geq1}$. Then we  have 
	\ben
	\bigcup_{k\in\mathbb{Z}}\left(\widetilde{\mathcal{T}}_{2k}(\nu)\right)^c=\bigcup_{k\in\mathbb{Z}}\left(\mathcal{T}_{2k}(\nu)\right)^c.
	\een
\end{lemma}
\begin{proof}
We will consider the case when $m\equiv1\mbox{ (mod 2)}$, the other case is similar. Since 
\ben
\left(\widetilde{\mathcal{T}}_{2k}(\nu)\right)^c=\left\{
\begin{aligned}
	&\left\{ \widetilde{\mathbf{S}}_{2k}(i,j)\,\bigg|\, 
		i\geq0, \; j\geq\frac{m-1}{2}
	   \right\}^c,  \quad\quad\quad\quad\quad\quad\quad\quad
	   \quad\quad\quad\quad\quad \mbox{if  $k\leq-\displaystyle\frac{m+1}{2}$},\\
&\left\{ \widetilde{\mathbf{S}}_{2k}(i,j)\,\Bigg|\, \begin{aligned}
	&i\geq\frac{m-1}{2}+k \\
	&j\geq m+k
\end{aligned}\right\}^c\bigcap  \left\{ \widetilde{\mathbf{S}}_{2k}(i,j)\,\Bigg|\, \begin{aligned}
&i\geq m \\
&j\geq\frac{m-1}{2}
\end{aligned}\right\}^c,  \quad\; \mbox{if  $-\displaystyle\frac{m-1}{2}\leq k<0$},\\
&\left\{ \widetilde{\mathbf{S}}_{2k}(i,j)\,\Bigg|\, \begin{aligned}
	&i\geq\frac{m-1}{2} \\
	&j\geq m
\end{aligned}\right\}^c\bigcap 
\left\{ \widetilde{\mathbf{S}}_{2k}(i,j)\,\Bigg|\, \begin{aligned}
	&i\geq m-k \\
	&j\geq\frac{m-1}{2}-k
\end{aligned}\right\}^c,  \quad\; \mbox{if  $0\leq k\leq \displaystyle\frac{m-1}{2}$},\\
&\left\{ \widetilde{\mathbf{S}}_{2k}(i,j)\,\bigg|\, 
i\geq\frac{m-1}{2}, \; j\geq0
\right\}^c,  \quad\quad\quad\quad\quad\quad\quad\quad
\quad\quad\quad\quad\quad \mbox{if  $k\geq \displaystyle\frac{m+1}{2}$},
\end{aligned}
\right.
\een
then by Lemma \ref{antidiagonal-diagonal-set}, we have 
\ben
\bigcup_{k\in\mathbb{Z}}\left(\widetilde{\mathcal{T}}_{2k}(\nu)\right)^c
&=&\left(\bigcup_{\ell\in\mathbb{Z}}C_{\ell,1}(\nu)\right)\bigcup\left(\bigcup_{\ell=1}^{\infty}C_{\ell,2}(\nu)\right)\bigcup\left(\bigcup_{\ell=-\infty}^{-1}C_{\ell,3}(\nu)\right)\\
&&\bigcup\left(\bigcup_{k=-\infty}^{-\frac{m+1}{2}}\widehat{C}_{k,1}(\nu)\right)\bigcup\left(\bigcup_{k=-\frac{m-1}{2}}^{-1}\widehat{C}_{k,2}(\nu)\bigcup\widehat{C}_{k,3}(\nu) \bigcup\widehat{C}_{k,4}(\nu)\right)\\
&&\bigcup\left(\bigcup_{k=0}^{\frac{m-1}{2}}\widehat{C}_{k,5}(\nu)\bigcup\widehat{C}_{k,6}(\nu) \bigcup\widehat{C}_{k,7}(\nu)\right)\bigcup\left(\bigcup_{k=\frac{m+1}{2}}^{\infty}\widehat{C}_{k,8}(\nu)\right)
\een
where 
\ben
&&C_{\ell,1}(\nu)=\left(\bigcup_{k=-\frac{m-1}{2}}^{-1}\bigcup_{i=0}^{\frac{m-1}{2}+k-1}\mathbf{S}_{2\ell}(i,i-k)\right)\bigcup \left(\bigcup_{k=0}^{\frac{m-1}{2}}\bigcup_{i=0}^{\frac{m-1}{2}-k-1}\mathbf{S}_{2\ell}(i+k,i)\right),\\
&&C_{\ell,2}(\nu)=\left(\bigcup_{k=-\infty}^{-\frac{m+1}{2}}\bigcup_{i=0}^{\frac{m-1}{2}-1}\mathbf{S}_{2\ell}(i,i-k)\right)\bigcup \left(\bigcup_{k=-\frac{m-1}{2}}^{-1}\bigcup_{i=\frac{m-1}{2}+k}^{\frac{m-1}{2}-1}\mathbf{S}_{2\ell}(i,i-k)\right),\\
&&C_{\ell,3}(\nu)=\left(\bigcup_{k=0}^{\frac{m-1}{2}}\bigcup_{i=\frac{m-1}{2}-k}^{\frac{m-1}{2}-1}\mathbf{S}_{2\ell}(i+k,i)\right)\bigcup \left(\bigcup_{k=\frac{m+1}{2}}^{\infty}\bigcup_{i=0}^{\frac{m-1}{2}-1}\mathbf{S}_{2\ell}(i+k,i)\right),
\een
and
\ben
&&\widehat{C}_{k,1}(\nu)=\bigcup_{i=0}^{\frac{m-1}{2}-1}\bigcup_{\ell=0}^{\frac{m-1}{2}-i-1}\mathbf{S}_{-2\ell}(i,i-k),\;\;\;\;\;\; \widehat{C}_{k,2}(\nu)=\bigcup_{i=\frac{m-1}{2}+k}^{\frac{m-1}{2}-1}\bigcup_{\ell=0}^{m+k-i-1}\mathbf{S}_{-2\ell}(i,i-k),\\
&&\widehat{C}_{k,3}(\nu)=\bigcup_{i=\frac{m-1}{2}}^{m+k-1}\bigcup_{\ell=0}^{m-i-1}\mathbf{S}_{2\ell}(i,i-k),\;\;\;\; \;\;\;\;\;\;\;\; \widehat{C}_{k,4}(\nu)=\bigcup_{i=\frac{m-1}{2}}^{m+k-1}\bigcup_{\ell=-(m+k-i-1)}^{-1}\mathbf{S}_{2\ell}(i,i-k),\\
&&\widehat{C}_{k,5}(\nu)=\bigcup_{i=\frac{m-1}{2}-k}^{\frac{m-1}{2}-1}\bigcup_{\ell=0}^{m-k-i-1}\mathbf{S}_{2\ell}(i+k,i),\;\;\;\;\; \widehat{C}_{k,6}(\nu)=\bigcup_{i=\frac{m-1}{2}}^{m-k-1}\bigcup_{\ell=-(m-i-1)}^{0}\mathbf{S}_{2\ell}(i+k,i),\\
&&\widehat{C}_{k,7}(\nu)=\bigcup_{i=\frac{m-1}{2}}^{m-k-1}\bigcup_{\ell=1}^{m-k-i-1}\mathbf{S}_{2\ell}(i+k,i),\;\;\;\widehat{C}_{k,8}(\nu)=\bigcup_{i=0}^{\frac{m-1}{2}-1}\bigcup_{\ell=0}^{\frac{m-1}{2}-i-1}\mathbf{S}_{2\ell}(i+k,i),\\
\een
One can show that
\ben
&&\bigcup_{k=-\infty}^{-\frac{m+1}{2}}\widehat{C}_{k,1}(\nu)=\bigcup_{\ell=-\frac{m-1}{2}}^{0}C_{\ell,4}(\nu);\;\;\;\; \bigcup_{k=-\frac{m-1}{2}}^{-1}\widehat{C}_{k,2}(\nu)=\bigcup_{\ell=-\frac{m-1}{2}}^{0}C_{\ell,5}(\nu);\\
&&\bigcup_{k=-\frac{m-1}{2}}^{-1}\widehat{C}_{k,3}(\nu)=\bigcup_{\ell=0}^{\frac{m-1}{2}}C_{\ell,6}(\nu);\;\;\;\;\;\; \bigcup_{k=-\frac{m-1}{2}}^{-1}\widehat{C}_{k,4}(\nu)=\bigcup_{\ell=-\frac{m-1}{2}}^{-1}C_{\ell,7}(\nu);\\
&&\bigcup_{k=0}^{\frac{m-1}{2}}\widehat{C}_{k,5}(\nu)=\bigcup_{\ell=0}^{\frac{m-1}{2}}C_{\ell,8}(\nu);\;\;\;\;\;\;\;\;\;\;\;\;\; \bigcup_{k=0}^{\frac{m-1}{2}}\widehat{C}_{k,6}(\nu)=\bigcup_{\ell=-\frac{m-1}{2}}^{0}C_{\ell,9}(\nu);\\
&&\bigcup_{k=0}^{\frac{m-1}{2}}\widehat{C}_{k,7}(\nu)=\bigcup_{\ell=1}^{\frac{m-1}{2}}C_{\ell,10}(\nu);\;\;\;\;\;\;\;\;\;\;\;\;\; \bigcup_{k=\frac{m+1}{2}}^{\infty}\widehat{C}_{k,8}(\nu)=\bigcup_{\ell=0}^{\frac{m-1}{2}}C_{\ell,11}(\nu);
\een
where 
\ben
&&C_{\ell,4}(\nu)=\bigcup_{k=-\infty}^{-\frac{m+1}{2}}\bigcup_{i=0}^{\frac{m-1}{2}+\ell-1}\mathbf{S}_{2\ell}(i,i-k);\;\;\;\;\;\; C_{\ell,6}(\nu)=\bigcup_{i=\frac{m-1}{2}}^{m-\ell-1}\bigcup_{j=i+1}^{m-1}\mathbf{S}_{2\ell}(i,j);\\
&&C_{\ell,7}(\nu)=\bigcup_{i=\frac{m-1}{2}}^{m+\ell-2}\bigcup_{j=i+1}^{m+\ell-1}\mathbf{S}_{2\ell}(i,j); \;\;\;\;\;\;\;\,  \quad \quad  C_{\ell,9}(\nu)=\bigcup_{j=\frac{m-1}{2}}^{m+\ell-1}\bigcup_{i=j}^{m-1}\mathbf{S}_{2\ell}(i,j);\\
&& C_{\ell,10}(\nu)=\bigcup_{j=\frac{m-1}{2}}^{m-\ell-1}\bigcup_{i=j}^{m-\ell-1}\mathbf{S}_{2\ell}(i,j);\;\;\quad \quad \quad  C_{\ell,11}(\nu)=\bigcup_{k=\frac{m+1}{2}}^{\infty}\bigcup_{i=0}^{\frac{m-1}{2}-\ell-1}\mathbf{S}_{2\ell}(i+k,i);\\
&&C_{\ell,5}(\nu)=\left\{
\begin{aligned}
	&\bigcup_{i=0}^{\frac{m-1}{2}-1}\bigcup_{j=\frac{m-1}{2}}^{\frac{m-1}{2}+i}\mathbf{S}_{0}(i,j),  \;\;\qquad\qquad\qquad\qquad\qquad\qquad\qquad\qquad\;\, \mbox{if  $ \ell=0 $},\\
	&\left(\bigcup_{i=0}^{\frac{m-1}{2}+\ell}\bigcup_{j=\frac{m-1}{2}}^{\frac{m-1}{2}+i}\mathbf{S}_{2\ell}(i,j)\right)\bigcup\left(\bigcup_{i=\frac{m-1}{2}+\ell+1}^{\frac{m-1}{2}-1}\bigcup_{j=\frac{m-1}{2}}^{m+\ell-1}\mathbf{S}_{2\ell}(i,j)\right),  \;\; \mbox{if  $-\frac{m-1}{2}\leq \ell\leq-1$},
\end{aligned}
\right.\\
&&C_{\ell,8}(\nu)=\left\{
\begin{aligned}
	&\bigcup_{j=0}^{\frac{m-1}{2}-1}\bigcup_{i=\frac{m-1}{2}}^{\frac{m-1}{2}+j}\mathbf{S}_{0}(i,j),  \;\;\qquad\qquad\qquad\qquad\qquad\qquad\qquad\qquad\;\, \mbox{if  $ \ell=0 $},\\
	&\left(\bigcup_{j=0}^{\frac{m-1}{2}-\ell}\bigcup_{i=\frac{m-1}{2}}^{\frac{m-1}{2}+j}\mathbf{S}_{2\ell}(i,j)\right)\bigcup\left(\bigcup_{j=\frac{m-1}{2}-\ell+1}^{\frac{m-1}{2}-1}\bigcup_{i=\frac{m-1}{2}}^{m-\ell-1}\mathbf{S}_{2\ell}(i,j)\right),  \;\; \mbox{if  $1\leq \ell\leq\frac{m-1}{2}$},
\end{aligned}
\right.
\een
Then we have 
\ben
&&\bigcup_{k\in\mathbb{Z}}\left(\widetilde{\mathcal{T}}_{2k}(\nu)\right)^c\\
&=&\left(\bigcup_{\ell\in\mathbb{Z}}C_{\ell,1}(\nu)\right)\bigcup\left(\bigcup_{\ell=1}^{\infty}C_{\ell,2}(\nu)\right)\bigcup\left(\bigcup_{\ell=-\infty}^{-1}C_{\ell,3}(\nu)\right)\bigcup\left(\bigcup_{\ell=-\frac{m-1}{2}}^{0}C_{\ell,4}(\nu)\bigcup C_{\ell,5}(\nu)\bigcup C_{\ell,9}(\nu)\right)\\
&&\bigcup\left(\bigcup_{\ell=-\frac{m-1}{2}}^{-1}C_{\ell,7}(\nu)\right)\bigcup\left(\bigcup_{\ell=0}^{\frac{m-1}{2}}C_{\ell,6}(\nu)\bigcup C_{\ell,8}(\nu)\bigcup C_{\ell,11}(\nu)\right)\bigcup\left(\bigcup_{\ell=1}^{\frac{m-1}{2}}C_{\ell,10}(\nu)\right).
\een
Now the proof is completed since one can verify  the following equations
\ben
&&\bigcup_{\ell=\frac{m+1}{2}}^{\infty}C_{\ell,1}(\nu)\bigcup C_{\ell,2}(\nu)=\bigcup_{\ell=\frac{m+1}{2}}^{\infty}\left(\mathcal{T}_{2\ell}(\nu)\right)^c;\\
&&\bigcup_{\ell=1}^{\frac{m-1}{2}}C_{\ell,1}(\nu)\bigcup C_{\ell,2}(\nu)\bigcup C_{\ell,6}(\nu)\bigcup C_{\ell,8}(\nu)\bigcup C_{\ell,10}(\nu)\bigcup C_{\ell,11}(\nu)=\bigcup_{\ell=1}^{\frac{m-1}{2}}\left(\mathcal{T}_{2\ell}(\nu)\right)^c;\\
&&C_{0,1}(\nu)\bigcup C_{0,4}(\nu)\bigcup C_{0,5}(\nu)\bigcup C_{0,6}(\nu)\bigcup C_{0,8}(\nu)\bigcup C_{0,9}(\nu)\bigcup C_{0,11}(\nu)=\left(\mathcal{T}_{0}(\nu)\right)^c;\\
&&\bigcup_{\ell=-\frac{m-1}{2}}^{-1}C_{\ell,1}(\nu)\bigcup C_{\ell,3}(\nu)\bigcup C_{\ell,4}(\nu)\bigcup C_{\ell,5}(\nu)\bigcup C_{\ell,7}(\nu)\bigcup C_{\ell,9}(\nu)=\bigcup_{\ell=-\frac{m-1}{2}}^{-1}\left(\mathcal{T}_{2\ell}(\nu)\right)^c;\\
&&\bigcup_{\ell=-\infty}^{-\frac{m+1}{2}}C_{\ell,1}(\nu)\bigcup C_{\ell,3}(\nu)=\bigcup_{\ell=-\infty}^{-\frac{m+1}{2}}\left(\mathcal{T}_{2\ell}(\nu)\right)^c.
\een
\end{proof}

\begin{lemma}\label{PT-odd-antidiagonal-diagonal}
	Assume  $\nu=(m,m-1,\cdots,2,1)$ with $m\in\mathbb{Z}_{\geq1}$. Then we  have 
	\ben
	\bigcup_{k\in\mathbb{Z}}\left(\widetilde{\mathcal{T}}_{2k-1}(\nu)\right)^c=\bigcup_{k\in\mathbb{Z}}\left(\mathcal{T}_{2k-1}(\nu)\right)^c.
	\een
\end{lemma}
\begin{proof}
For the convenience of readers, we will show the case when $m$ is even, the other case is similar. In this case, we have
\ben
\left(\widetilde{\mathcal{T}}_{2k-1}(\nu)\right)^c=\left\{
\begin{aligned}
	&\left\{ \widetilde{\mathbf{S}}_{2k-1}(i,j)\,\bigg|\, 
	i\geq\frac{m}{2}, \; j\geq0
	\right\}^c,  \quad\quad\quad\quad\quad\quad\quad\quad
	\quad\quad\quad\quad\quad\;\; \mbox{if  $k\leq-\displaystyle\frac{m}{2}$},\\
	&\left\{ \widetilde{\mathbf{S}}_{2k-1}(i,j)\,\Bigg|\, \begin{aligned}
		&i\geq m+k \\
		&j\geq \frac{m}{2}+k-1
	\end{aligned}\right\}^c\bigcap  \left\{ \widetilde{\mathbf{S}}_{2k-1}(i,j)\,\Bigg|\, \begin{aligned}
	&i\geq \frac{m}{2} \\
	&j\geq m
\end{aligned}\right\}^c,  \quad\; \mbox{if  $-\displaystyle\frac{m}{2}<k\leq0$},\\
&\left\{ \widetilde{\mathbf{S}}_{2k-1}(i,j)\,\Bigg|\, \begin{aligned}
	&i\geq m \\
	&j\geq \frac{m}{2}
\end{aligned}\right\}^c\bigcap 
\left\{ \widetilde{\mathbf{S}}_{2k-1}(i,j)\,\Bigg|\, \begin{aligned}
	&i\geq \frac{m}{2}-k \\
	&j\geq m-k+1
\end{aligned}\right\}^c,  \quad\; \mbox{if  $0< k\leq \displaystyle\frac{m}{2}$},\\
&\left\{ \widetilde{\mathbf{S}}_{2k-1}(i,j)\,\bigg|\, 
i\geq0, \; j\geq\frac{m}{2}
\right\}^c,  \quad\quad\quad\quad\quad\quad\quad\quad
\quad\quad\quad\quad\quad\;\; \mbox{if  $k> \displaystyle\frac{m}{2}$}.
\end{aligned}
\right.
\een
By Lemma \ref{antidiagonal-diagonal-set}, we have 
\ben
&&\bigcup_{k\in\mathbb{Z}}\left(\widetilde{\mathcal{T}}_{2k-1}(\nu)\right)^c\\
&=&\left(\bigcup_{\ell=0}^{\infty}D_{\ell,1}(\nu)\right)\bigcup\left(\bigcup_{\ell=-\infty}^{-1}D_{\ell,2}(\nu)\right)\bigcup\left(\bigcup_{k=-\infty}^{-\frac{m}{2}-1}\widehat{D}_{k,1}(\nu)\right)\bigcup\left(\bigcup_{k=-\frac{m}{2}+1}^{0}\widehat{D}_{k,2}(\nu)\right)\\
&&\bigcup\left(\bigcup_{k=-\frac{m}{2}}^{-1}\widehat{D}_{k,3}(\nu)\right)\bigcup\left(\bigcup_{k=1}^{\frac{m}{2}}\widehat{D}_{k,4}(\nu)\right)\bigcup\left(\bigcup_{k=0}^{\frac{m}{2}-1}\widehat{D}_{k,5}(\nu)\right)\bigcup\left(\bigcup_{k=\frac{m}{2}+1}^{\infty}\widehat{D}_{k,6}(\nu)\right)
\een
where 
\ben
&&D_{\ell,1}(\nu)=\left(\bigcup_{k=-\frac{m}{2}}^{-1}\bigcup_{i=0}^{\frac{m}{2}+k-1}\mathbf{S}_{2\ell+1}(i,i-k)\right)\bigcup\left(\bigcup_{k=0}^{\frac{m}{2}-1}\bigcup_{i=0}^{\frac{m}{2}-1}\mathbf{S}_{2\ell+1}(i+k,i)\right)\bigcup\left(\bigcup_{k=\frac{m}{2}}^{\infty}\bigcup_{i=0}^{\frac{m}{2}-1}\mathbf{S}_{2\ell+1}(i+k,i)\right),\\
&&D_{\ell,2}(\nu)=\left(\bigcup_{k=-\infty}^{-\frac{m}{2}}\bigcup_{i=0}^{\frac{m}{2}-1}\mathbf{S}_{2\ell+1}(i,i-k)\right)\bigcup\left(\bigcup_{k=-\frac{m}{2}+1}^{0}\bigcup_{i=0}^{\frac{m}{2}-1}\mathbf{S}_{2\ell+1}(i,i-k)\right)\bigcup\left(\bigcup_{k=1}^{\frac{m}{2}}\bigcup_{i=0}^{\frac{m}{2}-k-1}\mathbf{S}_{2\ell+1}(i+k,i)\right),\\
\een
and 
\ben
&&\widehat{D}_{k,1}(\nu)= \bigcup_{i=0}^{\frac{m}{2}-2}\bigcup_{\ell=0}^{\frac{m}{2}-i-2}\mathbf{S}_{2\ell+1}(i,i-k),\;\;\;\;\;\;\;\;\;\;\, \widehat{D}_{k,2}(\nu)=\bigcup_{i=\frac{m}{2}}^{m+k-1}\bigcup_{\ell=-(m-i)}^{-1}\mathbf{S}_{2\ell+1}(i,i-k),\\
&&\widehat{D}_{k,3}(\nu)= \bigcup_{i=\frac{m}{2}+k}^{m+k-1}\bigcup_{\ell=0}^{m+k-i-1}\mathbf{S}_{2\ell+1}(i,i-k),\;\;\;\; \widehat{D}_{k,4}(\nu)=\bigcup_{i=\frac{m}{2}-k}^{m-k-1}\bigcup_{\ell=-(m-k-i)}^{-1}\mathbf{S}_{2\ell+1}(i+k,i),\\
&&\widehat{D}_{k,5}(\nu)=\bigcup_{i=\frac{m}{2}}^{m-k-1}\bigcup_{\ell=0}^{m-i-1}\mathbf{S}_{2\ell+1}(i+k,i),\;\;\;\;\;\;\;\; \widehat{D}_{k,6}(\nu)=\bigcup_{i=0}^{\frac{m}{2}-2}\bigcup_{\ell=1}^{\frac{m}{2}-i-1}\mathbf{S}_{-2\ell+1}(i+k,i).
\een
One can show
\ben
&&\bigcup_{k=-\infty}^{-\frac{m}{2}-1}\widehat{D}_{k,1}(\nu)=\bigcup_{\ell=0}^{\frac{m}{2}-1}D_{\ell,3}(\nu);\;\;\; \bigcup_{k=-\frac{m}{2}+1}^{0}\widehat{D}_{k,2}(\nu)=\bigcup_{\ell=-\frac{m}{2}}^{-1}D_{\ell,4}(\nu);\\
&&\bigcup_{k=-\frac{m}{2}}^{-1}\widehat{D}_{k,3}(\nu)=\bigcup_{\ell=0}^{\frac{m}{2}-1}D_{\ell,5}(\nu);\;\;\;\; \bigcup_{k=1}^{\frac{m}{2}}\widehat{D}_{k,4}(\nu)=\bigcup_{\ell=-\frac{m}{2}}^{-1}D_{\ell,6}(\nu);\\
&&\bigcup_{k=0}^{\frac{m}{2}-1}\widehat{D}_{k,5}(\nu)=\bigcup_{\ell=0}^{\frac{m}{2}-1}D_{\ell,7}(\nu);\;\;\;\;\;\; \bigcup_{k=\frac{m}{2}+1}^{\infty}\widehat{D}_{k,6}(\nu)=\bigcup_{\ell=-\frac{m}{2}}^{-1}D_{\ell,8}(\nu),
\een
where
\ben
&&D_{\ell,3}(\nu)=\bigcup_{k=-\infty}^{-\frac{m}{2}-1}\bigcup_{i=0}^{\frac{m}{2}-\ell-2}\mathbf{S}_{2\ell+1}(i,i-k);\;\;\;\;\; D_{\ell,4}(\nu)=\bigcup_{i=\frac{m}{2}}^{m+\ell}\bigcup_{j=i}^{m-1}\mathbf{S}_{2\ell+1}(i,j);\\
&&D_{\ell,5}(\nu)=\left(\bigcup_{i=0}^{\frac{m}{2}-\ell-2}\bigcup_{j=\frac{m}{2}}^{\frac{m}{2}+i}\mathbf{S}_{2\ell+1}(i,j)\right)\bigcup\left(\bigcup_{i=\frac{m}{2}-\ell-1}^{\frac{m}{2}-1}\bigcup_{j=\frac{m}{2}}^{m-\ell-1}\mathbf{S}_{2\ell+1}(i,j)\right)\bigcup\left(\bigcup_{i=\frac{m}{2}}^{m-\ell-2}\bigcup_{j=i+1}^{m-\ell-1}\mathbf{S}_{2\ell+1}(i,j)\right);\\
&&D_{\ell,6}(\nu)=\left(\bigcup_{j=0}^{\frac{m}{2}+\ell-1}\bigcup_{i=\frac{m}{2}}^{\frac{m}{2}+j}\mathbf{S}_{2\ell+1}(i,j)\right)\bigcup\left(\bigcup_{j=\frac{m}{2}+\ell}^{\frac{m}{2}-1}\bigcup_{i=\frac{m}{2}}^{m+\ell}\mathbf{S}_{2\ell+1}(i,j)\right)\bigcup\left(\bigcup_{j=\frac{m}{2}}^{m+\ell-1}\bigcup_{i=j+1}^{m+\ell}\mathbf{S}_{2\ell+1}(i,j)\right);\\
&&D_{\ell,7}(\nu)=\bigcup_{j=\frac{m}{2}}^{m-\ell-1}\bigcup_{i=j}^{m-1}\mathbf{S}_{2\ell+1}(i,j);\;\;\;\;\;\;\;\;\;\;\;\;\;\; D_{\ell,8}(\nu)=\bigcup_{k=\frac{m}{2}+1}^{\infty}\bigcup_{i=0}^{\frac{m}{2}+\ell-1}\mathbf{S}_{2\ell+1}(i+k,i).
\een
Now we have
\ben
&&\bigcup_{k\in\mathbb{Z}}\left(\widetilde{\mathcal{T}}_{2k-1}(\nu)\right)^c\\
&=&\left(\bigcup_{\ell=0}^{\infty}D_{\ell,1}(\nu)\right)\bigcup\left(\bigcup_{\ell=-\infty}^{-1}D_{\ell,2}(\nu)\right)\bigcup\left(\bigcup_{\ell=0}^{\frac{m}{2}-1}D_{\ell,3}(\nu)\bigcup D_{\ell,5}(\nu)\bigcup D_{\ell,7}(\nu) \right)\\
&&\bigcup\left(\bigcup_{\ell=-\frac{m}{2}}^{-1}D_{\ell,4}(\nu)\bigcup D_{\ell,6}(\nu)\bigcup D_{\ell,8}(\nu)\right).
\een
Then the proof is completed as one can show the following equations
\ben
&&\bigcup_{\ell=\frac{m}{2}}^{\infty}D_{\ell,1}(\nu)=\bigcup_{\ell=\frac{m}{2}+1}^{\infty}\left(\mathcal{T}_{2\ell-1}(\nu)\right)^c,\\
&&\bigcup_{\ell=0}^{\frac{m}{2}-1}D_{\ell,1}(\nu)\bigcup D_{\ell,3}(\nu)\bigcup D_{\ell,5}(\nu)\bigcup D_{\ell,7}(\nu)=\bigcup_{\ell=1}^{\frac{m}{2}}\left(\mathcal{T}_{2\ell-1}(\nu)\right)^c,\\
&&\bigcup_{\ell=-\frac{m}{2}}^{-1}D_{\ell,2}(\nu)\bigcup D_{\ell,4}(\nu)\bigcup D_{\ell,6}(\nu)\bigcup D_{\ell,8}(\nu)=\bigcup_{\ell=-\frac{m}{2}+1}^{0}\left(\mathcal{T}_{2\ell-1}(\nu)\right)^c,\\
&&\bigcup_{\ell=-\infty}^{-\frac{m}{2}-1}D_{\ell,2}(\nu)=\bigcup_{\ell=-\infty}^{-\frac{m}{2}}\left(\mathcal{T}_{2\ell-1}(\nu)\right)^c.
\een
\end{proof}

\begin{lemma}\label{PT-antidiagonal-diagonal}
	Assume  $\nu=(m,m-1,\cdots,2,1)$ with $m\in\mathbb{Z}_{\geq1}$. Then we  have 
	\ben
	\bigcup_{k\in\mathbb{Z}}\left(\widetilde{\mathcal{T}}_{k}(\nu)\right)^c=\bigcup_{k\in\mathbb{Z}}\left(\mathcal{T}_{k}(\nu)\right)^c.
	\een
\end{lemma}
\begin{proof}
It follows from Lemma \ref{PT-even-antidiagonal-diagonal} and Lemma \ref{PT-odd-antidiagonal-diagonal}.	
\end{proof}
 
Next, we will show	if $\underline{\widetilde{\bm{\wp}}}_{\pi}(\nu)=\underline{\bm{\wp}}_{\pi}(\nu)$ with $\underline{\bm{\wp}}_{\pi}(\nu)_{-\nu^0}=\underline{\bm{\wp}}_{\pi}(\nu)_{\nu_0}=\emptyset$ holds for
any pyramid partition $\pi\in\widetilde{\mathfrak{P}}(\nu)$ where $\nu\neq\emptyset$, then we must have
$\nu=(m,m-1,\cdots,2,1)$  where  $m$ is the length of $\nu$.

\begin{lemma}\label{T-equal-1}
	Let $\nu\neq\emptyset$ be a partition. Assume that
	\ben
	\bigcup_{k\in\mathbb{Z}}\left(\widetilde{\mathcal{T}}_{2k}(\nu)\right)^c=\bigcup_{k\in\mathbb{Z}}\left(\mathcal{T}_{2k}(\nu)\right)^c.
	\een
	Then we have
	\ben
	\nu^0-\nu_0\equiv0\mbox{ (mod 2)}.
	\een
\end{lemma}
\begin{proof}
We will prove that 	$\nu^0-\nu_0\equiv1\mbox{ (mod 2)}$ does not hold. We consider the following   two cases.\\
(i) If $\nu_0\equiv1\mbox{ (mod 2)}$ and $\nu^0\equiv0\mbox{ (mod 2)}$, then  $\nu_0\geq1$ and $\nu^0\geq2$. There are 4 subcases.  

$(a)$ If $\breve{\varepsilon}_1(\nu)\geq\breve{\varepsilon}_2(\nu)$ and $\breve{\varepsilon}_3(\nu)\geq\breve{\varepsilon}_4(\nu)$, then we have 
\ben
\underline{\widehat{\varepsilon}}_1(\nu;+\infty)\geq\underline{\widehat{\varepsilon}}_2(\nu;+\infty)\geq0;\quad\quad \underline{\widehat{\varepsilon}}_3(\nu;+\infty)\geq\underline{\widehat{\varepsilon}}_4(\nu;+\infty)+1\geq1.
\een
This implies that $\underline{\widehat{\varepsilon}}_1(\nu;+\infty)=\underline{\rho}_{2}(\nu)-\underline{\varepsilon}_1(\nu;+\infty)=0$ and hence 	$\underline{\widehat{\varepsilon}}_2(\nu;+\infty)=\underline{\rho}_{1}(\nu)-\underline{\varepsilon}_2(\nu;+\infty)=0$.
In particular, we have 	$\breve{\varepsilon}_1(\nu)=\breve{\varepsilon}_2(\nu)=\displaystyle\frac{\nu^0}{2}$.
By the assumption and Remark \ref{specialcase3}, we have 
\bea\label{criteria1}
\left(\mathcal{T}_{0}(\nu)\right)^c=\mathcal{T}_{0}(\emptyset)\bigcap\left(\bigcup_{k\in\mathbb{Z}}\left(\widetilde{\mathcal{T}}_{2k}(\nu)\right)^c\right)=\bigcup_{k\in\mathbb{Z}}\left(\mathcal{T}_{0}(\emptyset)\bigcap\left(\widetilde{\mathcal{T}}_{2k}(\nu)\right)^c\right).
\eea
In this subcase, we have 
\bea\label{T0-diagonal++}
\left(\mathcal{T}_{0}(\nu)\right)^c&=&\bigg[\bigcup_{k\leq-(\breve{\varepsilon}_1(\nu)-\breve{\varepsilon}_2(\nu))}\left\{ \mathbf{S}_{0}(i,i-k)\,\bigg|\, 0\leq i\leq \breve{\varepsilon}_2(\nu)-1 \right\}\\
&&\bigcup\bigcup_{-(\breve{\varepsilon}_1(\nu)-\breve{\varepsilon}_2(\nu))<k\leq0}\left\{ \mathbf{S}_{0}(i,i-k)\,\bigg|\, 0\leq i\leq \breve{\varepsilon}_1(\nu)+k-1 \right\}\nonumber\\
&&\bigcup\bigcup_{k>0}\left\{ \mathbf{S}_{0}(i+k,i)\,\bigg|\, 0\leq i\leq \breve{\varepsilon}_1(\nu)-1 \right\}\bigg]\nonumber\\
&\displaystyle\bigcap&\bigg[\bigcup_{k\leq-(\breve{\varepsilon}_3(\nu)-\breve{\varepsilon}_4(\nu))}\left\{ \mathbf{S}_{0}(i,i-k)\,\bigg|\, 0\leq i\leq \breve{\varepsilon}_4(\nu)-1 \right\}\nonumber\\
&&\bigcup\bigcup_{-(\breve{\varepsilon}_3(\nu)-\breve{\varepsilon}_4(\nu))<k\leq0}\left\{ \mathbf{S}_{0}(i,i-k)\,\bigg|\, 0\leq i\leq \breve{\varepsilon}_3(\nu)+k-1 \right\}\nonumber\\
&&\bigcup\bigcup_{k>0}\left\{ \mathbf{S}_{0}(i+k,i)\,\bigg|\, 0\leq i\leq \breve{\varepsilon}_3(\nu)-1 \right\}\bigg].\nonumber
\eea
By Lemma \ref{antidiagonal-diagonal}, one can show  that 	
\bea\label{T0even-antidiagonal++}
&&\mathcal{T}_{0}(\emptyset)\bigcap\left(\bigcup_{k\in\mathbb{Z}}\left(\widetilde{\mathcal{T}}_{2k}(\nu)\right)^c\right)\\
&=&\bigcup_{k>\left\lfloor\frac{\nu_0}{2}\right\rfloor}\left[\left\{ \mathbf{S}_{0}(i+k,i)\,\bigg|\, 0\leq i\leq \breve{\varepsilon}_1(\nu)-1 \right\}\bigcap\left\{ \mathbf{S}_{0}(i+k,i)\,\bigg|\, 0\leq i\leq \underline{\widehat{\varepsilon}}_3(\nu;+\infty)-1 \right\}\right]\nonumber\\
&\displaystyle\bigcup&\bigcup_{0\leq k\leq \left\lfloor\frac{\nu_0}{2}\right\rfloor}\left[ \left\{ \mathbf{S}_{0}(i+k,i)\,\bigg|\, 0\leq i\leq \breve{\varepsilon}_1(\nu)-1 \right\}\bigcap\left\{ \mathbf{S}_{0}(i+k,i)\,\bigg|\, 0\leq i\leq \breve{\varepsilon}_3(\nu)-k-1 \right\}\right]\nonumber\\
&\displaystyle\bigcup&\bigcup_{-\left\lfloor\frac{\nu^0}{2}\right\rfloor\leq k<0}\left[ \left\{ \mathbf{S}_{0}(i,i-k)\,\bigg|\, 0\leq i\leq \breve{\varepsilon}_1(\nu)+k-1 \right\}\bigcap\left\{ \mathbf{S}_{0}(i,i-k)\,\bigg|\, 0\leq i\leq \breve{\varepsilon}_3(\nu)-1 \right\}\right]\nonumber\\
&\displaystyle\bigcup&\bigcup_{ k<-\left\lfloor\frac{\nu^0}{2}\right\rfloor}\left[ \left\{ \mathbf{S}_{0}(i+k,i)\,\bigg|\, 0\leq i\leq \underline{\widehat{\varepsilon}}_1(\nu;+\infty)-1 \right\}\bigcap\left\{ \mathbf{S}_{0}(i+k,i)\,\bigg|\, 0\leq i\leq \breve{\varepsilon}_3(\nu)-1 \right\}\right]\nonumber
\eea
It follows from Equations \eqref{criteria1}, \eqref{T0-diagonal++}, and \eqref{T0even-antidiagonal++} for $k<0$ small enough that 
\ben
\min\{\breve{\varepsilon}_2(\nu)-1,\breve{\varepsilon}_4(\nu)-1\}
=\min\{\underline{\widehat{\varepsilon}}_1(\nu;+\infty)-1,\breve{\varepsilon}_3(\nu)-1\}
\een
which is a contradiction since   $\breve{\varepsilon}_2(\nu), \breve{\varepsilon}_3(\nu), \breve{\varepsilon}_4(\nu)\geq1$ but $\underline{\widehat{\varepsilon}}_1(\nu;+\infty)-1=-1$.

$(b)$ If $\breve{\varepsilon}_1(\nu)<\breve{\varepsilon}_2(\nu)$ and $\breve{\varepsilon}_3(\nu)\geq\breve{\varepsilon}_4(\nu)$, then we have 
\ben
\underline{\widehat{\varepsilon}}_2(\nu;+\infty)>\underline{\widehat{\varepsilon}}_1(\nu;+\infty)\geq0;\quad\quad \underline{\widehat{\varepsilon}}_3(\nu;+\infty)\geq\underline{\widehat{\varepsilon}}_4(\nu;+\infty)+1\geq1.
\een
This implies that $\underline{\widehat{\varepsilon}}_4(\nu;+\infty)=\underline{\rho}_{1}(\nu)-\underline{\varepsilon}_4(\nu;+\infty)=0$ and 	$\underline{\widehat{\varepsilon}}_1(\nu;+\infty)=\underline{\rho}_{2}(\nu)-\underline{\varepsilon}_1(\nu;+\infty)=0$.
In this subcase, we have 
\bea\label{T0-diagonal-+}
\left(\mathcal{T}_{0}(\nu)\right)^c&=&\bigg[\bigcup_{k\leq0}\left\{ \mathbf{S}_{0}(i,i-k)\,\bigg|\, 0\leq i\leq \breve{\varepsilon}_2(\nu)-1 \right\}\\
&&\bigcup\bigcup_{0<k\leq\breve{\varepsilon}_2(\nu)-\breve{\varepsilon}_1(\nu)}\left\{ \mathbf{S}_{0}(i+k,i)\,\bigg|\, 0\leq i\leq \breve{\varepsilon}_2(\nu)-k-1 \right\}\nonumber\\
&&\bigcup\bigcup_{k>\breve{\varepsilon}_2(\nu)-\breve{\varepsilon}_1(\nu)}\left\{ \mathbf{S}_{0}(i+k,i)\,\bigg|\, 0\leq i\leq \breve{\varepsilon}_1(\nu)-1 \right\}\bigg]\nonumber\\
&\displaystyle\bigcap&\bigg[\bigcup_{k\leq-(\breve{\varepsilon}_3(\nu)-\breve{\varepsilon}_4(\nu))}\left\{ \mathbf{S}_{0}(i,i-k)\,\bigg|\, 0\leq i\leq \breve{\varepsilon}_4(\nu)-1 \right\}\nonumber\\
&&\bigcup\bigcup_{-(\breve{\varepsilon}_3(\nu)-\breve{\varepsilon}_4(\nu))<k\leq0}\left\{ \mathbf{S}_{0}(i,i-k)\,\bigg|\, 0\leq i\leq \breve{\varepsilon}_3(\nu)+k-1 \right\}\nonumber\\
&&\bigcup\bigcup_{k>0}\left\{ \mathbf{S}_{0}(i+k,i)\,\bigg|\, 0\leq i\leq \breve{\varepsilon}_3(\nu)-1 \right\}\bigg]\nonumber
\eea
and 
\bea\label{T0even-antidiagonal-+}
&&\mathcal{T}_{0}(\emptyset)\bigcap\left(\bigcup_{k\in\mathbb{Z}}\left(\widetilde{\mathcal{T}}_{2k}(\nu)\right)^c\right)\\
&=&\bigcup_{k>\left\lfloor\frac{\nu_0}{2}\right\rfloor}\left[\left\{ \mathbf{S}_{0}(i+k,i)\,\bigg|\, 0\leq i\leq \breve{\varepsilon}_2(\nu)-1 \right\}\bigcap\left\{ \mathbf{S}_{0}(i+k,i)\,\bigg|\, 0\leq i\leq \underline{\widehat{\varepsilon}}_3(\nu;+\infty)-1 \right\}\right]\nonumber\\
&\displaystyle\bigcup&\bigcup_{0\leq k\leq \left\lfloor\frac{\nu_0}{2}\right\rfloor}\left[ \left\{ \mathbf{S}_{0}(i+k,i)\,\bigg|\, 0\leq i\leq \breve{\varepsilon}_2(\nu)-1 \right\}\bigcap\left\{ \mathbf{S}_{0}(i+k,i)\,\bigg|\, 0\leq i\leq \breve{\varepsilon}_3(\nu)-k-1 \right\}\right]\nonumber\\
&\displaystyle\bigcup&\bigcup_{-\left\lfloor\frac{\nu^0}{2}\right\rfloor\leq k<0}\left[ \left\{ \mathbf{S}_{0}(i,i-k)\,\bigg|\, 0\leq i\leq \breve{\varepsilon}_2(\nu)+k-1 \right\}\bigcap\left\{ \mathbf{S}_{0}(i,i-k)\,\bigg|\, 0\leq i\leq \breve{\varepsilon}_3(\nu)-1 \right\}\right]\nonumber\\
&\displaystyle\bigcup&\bigcup_{ k<-\left\lfloor\frac{\nu^0}{2}\right\rfloor}\left[ \left\{ \mathbf{S}_{0}(i+k,i)\,\bigg|\, 0\leq i\leq \underline{\widehat{\varepsilon}}_2(\nu;+\infty)-1 \right\}\bigcap\left\{ \mathbf{S}_{0}(i+k,i)\,\bigg|\, 0\leq i\leq \breve{\varepsilon}_3(\nu)-1 \right\}\right].\nonumber
\eea

If $\nu_0=1$, then we have $\underline{\varepsilon}_3(\nu;+\infty)=0=\underline{\varepsilon}_4(\nu;+\infty)$ by Remark \ref{bounded} and hence  $\underline{\widehat{\varepsilon}}_1(\nu;+\infty)=\underline{\widehat{\varepsilon}}_2(\nu;+\infty)=0$, which contradicts $\underline{\widehat{\varepsilon}}_2(\nu;+\infty)>\underline{\widehat{\varepsilon}}_1(\nu;+\infty)$ by assumption. 

If $\nu_0\geq3$, it follows from Equations \eqref{criteria1}, \eqref{T0-diagonal-+}, \eqref{T0even-antidiagonal-+} for the case $k=1$ that 
\ben
\min\{ \breve{\varepsilon}_2(\nu)-2,  \breve{\varepsilon}_3(\nu)-1\}=\min\{\breve{\varepsilon}_2(\nu)-1,  \breve{\varepsilon}_3(\nu)-2\}
\een
where $\breve{\varepsilon}_2(\nu), \breve{\varepsilon}_3(\nu)\geq2$. This implies that $\breve{\varepsilon}_2(\nu)=\breve{\varepsilon}_3(\nu)$. Similarly, for $k<0$ small enough, we have
\ben
\min\{ \breve{\varepsilon}_2(\nu)-1,  \breve{\varepsilon}_4(\nu)-1\}=\min\{\underline{\widehat{\varepsilon}}_2(\nu;+\infty)-1,  \breve{\varepsilon}_3(\nu)-1\}.
\een
Since $\breve{\varepsilon}_3(\nu)=\breve{\varepsilon}_2(\nu)>\underline{\widehat{\varepsilon}}_2(\nu;+\infty)$, then we have $\breve{\varepsilon}_4(\nu)=\underline{\widehat{\varepsilon}}_2(\nu;+\infty)$. But this is a contradiction due to $\breve{\varepsilon}_4(\nu)=\frac{\nu_0+1}{2}$ and $\underline{\widehat{\varepsilon}}_2(\nu;+\infty)=\underline{\rho}_{1}(\nu)-\underline{\varepsilon}_2(\nu;+\infty)\leq\underline{\rho}_{1}(\nu)=\underline{\varepsilon}_4(\nu;+\infty)\leq \frac{\nu_0-1}{2}$ by Remark \ref{bounded}.

$(c)$ If $\breve{\varepsilon}_1(\nu)\geq\breve{\varepsilon}_2(\nu)$ and $\breve{\varepsilon}_3(\nu)<\breve{\varepsilon}_4(\nu)$, then we have 
\ben
\underline{\widehat{\varepsilon}}_1(\nu;+\infty)\geq\underline{\widehat{\varepsilon}}_2(\nu;+\infty)\geq0;\quad\quad \underline{\widehat{\varepsilon}}_4(\nu;+\infty)\geq\underline{\widehat{\varepsilon}}_3(\nu;+\infty)\geq0.
\een
In this subcase, we have 
\bea\label{T0-diagonal+-}
\left(\mathcal{T}_{0}(\nu)\right)^c&=&\bigg[\bigcup_{k\leq-(\breve{\varepsilon}_1(\nu)-\breve{\varepsilon}_2(\nu))}\left\{ \mathbf{S}_{0}(i,i-k)\,\bigg|\, 0\leq i\leq \breve{\varepsilon}_2(\nu)-1 \right\}\\
&&\bigcup\bigcup_{-(\breve{\varepsilon}_1(\nu)-\breve{\varepsilon}_2(\nu))<k\leq0}\left\{ \mathbf{S}_{0}(i,i-k)\,\bigg|\, 0\leq i\leq \breve{\varepsilon}_1(\nu)+k-1 \right\}\nonumber\\
&&\bigcup\bigcup_{k>0}\left\{ \mathbf{S}_{0}(i+k,i)\,\bigg|\, 0\leq i\leq \breve{\varepsilon}_1(\nu)-1 \right\}\bigg]\nonumber\\
&\displaystyle\bigcap&\bigg[\bigcup_{k\leq0}\left\{ \mathbf{S}_{0}(i,i-k)\,\bigg|\, 0\leq i\leq \breve{\varepsilon}_4(\nu)-1 \right\}\nonumber\\
&&\bigcup\bigcup_{0<k\leq\breve{\varepsilon}_4(\nu)-\breve{\varepsilon}_3(\nu)}\left\{ \mathbf{S}_{0}(i+k,i)\,\bigg|\, 0\leq i\leq \breve{\varepsilon}_4(\nu)-k-1 \right\}\nonumber\\
&&\bigcup\bigcup_{k>\breve{\varepsilon}_4(\nu)-\breve{\varepsilon}_3(\nu)}\left\{ \mathbf{S}_{0}(i+k,i)\,\bigg|\, 0\leq i\leq \breve{\varepsilon}_3(\nu)-1 \right\}\bigg]\nonumber
\eea
and	
\bea\label{T0even-antidiagonal+-}
&&\mathcal{T}_{0}(\emptyset)\bigcap\left(\bigcup_{k\in\mathbb{Z}}\left(\widetilde{\mathcal{T}}_{2k}(\nu)\right)^c\right)\\
&=&\bigcup_{k>\left\lfloor\frac{\nu_0}{2}\right\rfloor}\left[\left\{ \mathbf{S}_{0}(i+k,i)\,\bigg|\, 0\leq i\leq \breve{\varepsilon}_1(\nu)-1 \right\}\bigcap\left\{ \mathbf{S}_{0}(i+k,i)\,\bigg|\, 0\leq i\leq \underline{\widehat{\varepsilon}}_4(\nu;+\infty)-1 \right\}\right]\nonumber\\
&\displaystyle\bigcup&\bigcup_{0\leq k\leq \left\lfloor\frac{\nu_0}{2}\right\rfloor}\left[ \left\{ \mathbf{S}_{0}(i+k,i)\,\bigg|\, 0\leq i\leq \breve{\varepsilon}_1(\nu)-1 \right\}\bigcap\left\{ \mathbf{S}_{0}(i+k,i)\,\bigg|\, 0\leq i\leq \breve{\varepsilon}_4(\nu)-k-1 \right\}\right]\nonumber\\
&\displaystyle\bigcup&\bigcup_{-\left\lfloor\frac{\nu^0}{2}\right\rfloor\leq k<0}\left[ \left\{ \mathbf{S}_{0}(i,i-k)\,\bigg|\, 0\leq i\leq \breve{\varepsilon}_1(\nu)+k-1 \right\}\bigcap\left\{ \mathbf{S}_{0}(i,i-k)\,\bigg|\, 0\leq i\leq \breve{\varepsilon}_4(\nu)-1 \right\}\right]\nonumber\\
&\displaystyle\bigcup&\bigcup_{ k<-\left\lfloor\frac{\nu^0}{2}\right\rfloor}\left[ \left\{ \mathbf{S}_{0}(i+k,i)\,\bigg|\, 0\leq i\leq \underline{\widehat{\varepsilon}}_1(\nu;+\infty)-1 \right\}\bigcap\left\{ \mathbf{S}_{0}(i+k,i)\,\bigg|\, 0\leq i\leq \breve{\varepsilon}_4(\nu)-1 \right\}\right].\nonumber
\eea

If $\nu_0=1$, we have $\underline{\widehat{\varepsilon}}_1(\nu;+\infty)=\underline{\widehat{\varepsilon}}_2(\nu;+\infty)=0$ and hence $\breve{\varepsilon}_1(\nu)=\breve{\varepsilon}_2(\nu)=\frac{\nu^0}{2}$. For $k=-\frac{\nu^0}{2}$, it follows from Equations 
\eqref{criteria1}, \eqref{T0-diagonal+-}, \eqref{T0even-antidiagonal+-} that 
\ben
\min\left\{\breve{\varepsilon}_1(\nu)-\frac{\nu^0}{2}-1,\breve{\varepsilon}_4(\nu)-1\right\}=\min\{\breve{\varepsilon}_2(\nu)-1,\breve{\varepsilon}_4(\nu)-1\}
\een
which is a contradiction due to $\breve{\varepsilon}_2(\nu), \breve{\varepsilon}_4(\nu)\geq1$ and $\breve{\varepsilon}_1(\nu)-\frac{\nu^0}{2}-1=-1$.

If $\nu_0\geq3$ and $\breve{\varepsilon}_4(\nu)-\breve{\varepsilon}_3(\nu)>\frac{\nu_0+1}{2}$, then $\underline{\widehat{\varepsilon}}_4(\nu;+\infty)>\breve{\varepsilon}_3(\nu)$.  It follows from Equations \eqref{criteria1}, \eqref{T0-diagonal+-}, \eqref{T0even-antidiagonal+-} for $\frac{\nu_0+1}{2}< k\leq\breve{\varepsilon}_4(\nu)-\breve{\varepsilon}_3(\nu)$ that 
\ben
\min\{\breve{\varepsilon}_1(\nu)-1, \underline{\widehat{\varepsilon}}_4(\nu;+\infty)-1\}=\min\{\breve{\varepsilon}_1(\nu)-1,\breve{\varepsilon}_4(\nu)-k-1\}.
\een
Since $0\leq\breve{\varepsilon}_3(\nu)-1\leq\breve{\varepsilon}_4(\nu)-k-1<\underline{\widehat{\varepsilon}}_4(\nu;+\infty)-1$, then the above equality implies $\breve{\varepsilon}_3(\nu)\geq\breve{\varepsilon}_1(\nu)$.
Otherwise, if $\breve{\varepsilon}_3(\nu)<\breve{\varepsilon}_1(\nu)$, then  $\min\{\breve{\varepsilon}_1(\nu)-1, \underline{\widehat{\varepsilon}}_4(\nu;+\infty)-1\}=\breve{\varepsilon}_3(\nu)-1$  for $k=\breve{\varepsilon}_4(\nu)-\breve{\varepsilon}_3(\nu)$, which is a contradiction. Then $\breve{\varepsilon}_4(\nu)>\underline{\widehat{\varepsilon}}_4(\nu;+\infty)>\breve{\varepsilon}_3(\nu)\geq\breve{\varepsilon}_1(\nu)\geq\breve{\varepsilon}_2(\nu)$. Similarly, for $k<0$ small enough, we have 
\ben
\breve{\varepsilon}_2(\nu)-1=\min\{\breve{\varepsilon}_2(\nu)-1, \breve{\varepsilon}_4(\nu)-1\}=\min\{\underline{\widehat{\varepsilon}}_1(\nu;+\infty)-1,\breve{\varepsilon}_4(\nu)-1\}=\underline{\widehat{\varepsilon}}_1(\nu;+\infty)-1.
\een
Then $\underline{\rho}_{1}(\nu)-\underline{\varepsilon}_4(\nu;+\infty)=\underline{\widehat{\varepsilon}}_4(\nu;+\infty)>\breve{\varepsilon}_1(\nu)=\underline{\widehat{\varepsilon}}_1(\nu;+\infty)+\frac{\nu^0}{2}=\breve{\varepsilon}_2(\nu)+\frac{\nu^0}{2}=\underline{\rho}_{1}(\nu)-\underline{\varepsilon}_2(\nu;+\infty)+\nu^0$. This implies 
$\underline{\varepsilon}_2(\nu;+\infty)>\underline{\varepsilon}_4(\nu;+\infty)+\nu^0\geq\nu^0$ which contradicts $\underline{\varepsilon}_2(\nu;+\infty)\leq \frac{\nu^0}{2}-1$ by Remark \ref{bounded}.

If $\nu_0\geq3$ and $\breve{\varepsilon}_4(\nu)-\breve{\varepsilon}_3(\nu)=\frac{\nu_0+1}{2}$, then $\underline{\widehat{\varepsilon}}_4(\nu;+\infty)=\breve{\varepsilon}_3(\nu)\geq1$ and hence $\underline{\rho}_{1}(\nu)=\underline{\varepsilon}_2(\nu;+\infty)$. \\ If $\breve{\varepsilon}_1(\nu)-\breve{\varepsilon}_2(\nu)<\frac{\nu^0}{2}$,
then $\underline{\widehat{\varepsilon}}_1(\nu;+\infty)<\breve{\varepsilon}_2(\nu)$.  It follows from Equations \eqref{criteria1}, \eqref{T0-diagonal+-}, \eqref{T0even-antidiagonal+-} for $-\frac{\nu^0}{2}\leq k\leq-(\breve{\varepsilon}_1(\nu)-\breve{\varepsilon}_2(\nu))-1$ that 
\ben
\min\{\breve{\varepsilon}_1(\nu)+k-1,\breve{\varepsilon}_4(\nu)-1\}=\min\{\breve{\varepsilon}_2(\nu)-1,\breve{\varepsilon}_4(\nu)-1\}
\een	
As 	$\underline{\widehat{\varepsilon}}_1(\nu;+\infty)-1\leq\breve{\varepsilon}_1(\nu)+k-1\leq\breve{\varepsilon}_2(\nu)-2$ and $\breve{\varepsilon}_2(\nu), \breve{\varepsilon}_4(\nu)\geq1$, then 
$\underline{\widehat{\varepsilon}}_1(\nu;+\infty)\geq\breve{\varepsilon}_4(\nu)$	by the above equality. Now $\underline{\rho}_{2}(\nu)-\underline{\varepsilon}_1(\nu;+\infty)=\underline{\widehat{\varepsilon}}_1(\nu;+\infty)\geq\breve{\varepsilon}_4(\nu)=\breve{\varepsilon}_3(\nu)+\frac{\nu_0+1}{2}=\underline{\rho}_{2}(\nu)-\underline{\varepsilon}_3(\nu;+\infty)+\nu_0$. Then $\underline{\varepsilon}_3(\nu;+\infty)\geq\underline{\varepsilon}_1(\nu;+\infty)+\nu_0\geq\nu_0$ which contradicts $\underline{\varepsilon}_3(\nu;+\infty)\leq\frac{\nu_0-1}{2}$ by Remark \ref{bounded}. \\ If $\breve{\varepsilon}_1(\nu)-\breve{\varepsilon}_2(\nu)\geq\frac{\nu^0}{2}$, then  $\underline{\widehat{\varepsilon}}_1(\nu;+\infty)\geq\breve{\varepsilon}_2(\nu)\geq1$ and hence $\underline{\rho}_{2}(\nu)=\underline{\varepsilon}_3(\nu;+\infty)$. Then by Remark \ref{bounded}, we have $\frac{\nu^0}{2}-1\geq\underline{\varepsilon}_2(\nu;+\infty)=\underline{\rho}_{1}(\nu)\geq\underline{\widehat{\varepsilon}}_4(\nu;+\infty)=\breve{\varepsilon}_3(\nu)\geq\frac{\nu_0-1}{2}\geq\underline{\varepsilon}_3(\nu;+\infty)=\underline{\rho}_{2}(\nu)\geq\underline{\widehat{\varepsilon}}_1(\nu;+\infty)\geq\breve{\varepsilon}_2(\nu)=\frac{\nu^0}{2}$, which leads to a contradiction.
	
If $\nu_0\geq3$ and $\breve{\varepsilon}_4(\nu)-\breve{\varepsilon}_3(\nu)\leq\frac{\nu_0-1}{2}$, then	$\breve{\varepsilon}_3(\nu)\geq\underline{\widehat{\varepsilon}}_4(\nu;+\infty)+1$. It follows from Equations \eqref{criteria1}, \eqref{T0-diagonal+-}, \eqref{T0even-antidiagonal+-}  for $k\geq\frac{\nu_0+1}{2}$ that 
%for $\breve{\varepsilon}_4(\nu)-\breve{\varepsilon}_3(\nu)+1\leq k\leq\frac{\nu_0-1}{2}$ that
%\ben
%\min\{\breve{\varepsilon}_1(\nu)-1,\breve{\varepsilon}_4(\nu)-k-1\}=\min\{\breve{\varepsilon}_1(\nu)-1,\breve{\varepsilon}_3(\nu)-1\}
%\een
%Since	$0\leq\underline{\widehat{\varepsilon}}_4(\nu;+\infty)\leq\breve{\varepsilon}_4(\nu)-k-1\leq\breve{\varepsilon}_3(\nu)-2$ and $\breve{\varepsilon}_1(\nu), \breve{\varepsilon}_3(\nu)\geq1$, then 
%$\underline{\widehat{\varepsilon}}_4(\nu;+\infty)\geq\breve{\varepsilon}_1(\nu)-1$	by the above equality. 		
\ben
\min\{\breve{\varepsilon}_1(\nu)-1,\underline{\widehat{\varepsilon}}_4(\nu;+\infty)-1\}=\min\{\breve{\varepsilon}_1(\nu)-1,\breve{\varepsilon}_3(\nu)-1\}
\een	
This implies that $\underline{\widehat{\varepsilon}}_4(\nu;+\infty)-1\geq\breve{\varepsilon}_1(\nu)-1$	due to $\breve{\varepsilon}_3(\nu)-1>\underline{\widehat{\varepsilon}}_4(\nu;+\infty)-1$. Then $\underline{\widehat{\varepsilon}}_4(\nu;+\infty)\geq\breve{\varepsilon}_1(\nu)\geq1$ and hence $\underline{\rho}_{1}(\nu)=\underline{\varepsilon}_2(\nu;+\infty)$. Now $\frac{\nu^0}{2}=\breve{\varepsilon}_2(\nu)\leq\breve{\varepsilon}_1(\nu)\leq\underline{\widehat{\varepsilon}}_4(\nu;+\infty)\leq\underline{\rho}_{1}(\nu)=\underline{\varepsilon}_2(\nu;+\infty)$ which contradicts $\underline{\varepsilon}_2(\nu;+\infty)\leq\frac{\nu^0}{2}-1$ by Remark \ref{bounded}.
	
%If $\nu_0\geq3$ and $\breve{\varepsilon}_4(\nu)-\breve{\varepsilon}_3(\nu)=\frac{\nu_0-1}{2}$, then	$\breve{\varepsilon}_3(\nu)=\underline{\widehat{\varepsilon}}_4(\nu;+\infty)+1$.	

$(d)$ If $\breve{\varepsilon}_1(\nu)<\breve{\varepsilon}_2(\nu)$ and $\breve{\varepsilon}_3(\nu)<\breve{\varepsilon}_4(\nu)$, then we have 	
\ben
\underline{\widehat{\varepsilon}}_2(\nu;+\infty)>\underline{\widehat{\varepsilon}}_1(\nu;+\infty)\geq0;\quad\quad \underline{\widehat{\varepsilon}}_4(\nu;+\infty)\geq\underline{\widehat{\varepsilon}}_3(\nu;+\infty)\geq0.
\een
This implies that $\underline{\widehat{\varepsilon}}_4(\nu;+\infty)=\underline{\widehat{\varepsilon}}_3(\nu;+\infty)=0$.
In this subcase, we have 
\bea\label{T0-diagonal--}
\left(\mathcal{T}_{0}(\nu)\right)^c&=&\bigg[\bigcup_{k\leq0}\left\{ \mathbf{S}_{0}(i,i-k)\,\bigg|\, 0\leq i\leq \breve{\varepsilon}_2(\nu)-1 \right\}\\
&&\bigcup\bigcup_{0<k\leq\breve{\varepsilon}_2(\nu)-\breve{\varepsilon}_1(\nu)}\left\{ \mathbf{S}_{0}(i+k,i)\,\bigg|\, 0\leq i\leq \breve{\varepsilon}_2(\nu)-k-1 \right\}\nonumber\\
&&\bigcup\bigcup_{k>\breve{\varepsilon}_2(\nu)-\breve{\varepsilon}_1(\nu)}\left\{ \mathbf{S}_{0}(i+k,i)\,\bigg|\, 0\leq i\leq \breve{\varepsilon}_1(\nu)-1 \right\}\bigg]\nonumber\\
&\displaystyle\bigcap&\bigg[\bigcup_{k\leq0}\left\{ \mathbf{S}_{0}(i,i-k)\,\bigg|\, 0\leq i\leq \breve{\varepsilon}_4(\nu)-1 \right\}\nonumber\\
&&\bigcup\bigcup_{0<k\leq\breve{\varepsilon}_4(\nu)-\breve{\varepsilon}_3(\nu)}\left\{ \mathbf{S}_{0}(i+k,i)\,\bigg|\, 0\leq i\leq \breve{\varepsilon}_4(\nu)-k-1 \right\}\nonumber\\
&&\bigcup\bigcup_{k>\breve{\varepsilon}_4(\nu)-\breve{\varepsilon}_3(\nu)}\left\{ \mathbf{S}_{0}(i+k,i)\,\bigg|\, 0\leq i\leq \breve{\varepsilon}_3(\nu)-1 \right\}\bigg]\nonumber
\eea	
and 
\bea\label{T0even-antidiagonal--}
&&\mathcal{T}_{0}(\emptyset)\bigcap\left(\bigcup_{k\in\mathbb{Z}}\left(\widetilde{\mathcal{T}}_{2k}(\nu)\right)^c\right)\\
&=&\bigcup_{k>\left\lfloor\frac{\nu_0}{2}\right\rfloor}\left[\left\{ \mathbf{S}_{0}(i+k,i)\,\bigg|\, 0\leq i\leq \breve{\varepsilon}_2(\nu)-1 \right\}\bigcap\left\{ \mathbf{S}_{0}(i+k,i)\,\bigg|\, 0\leq i\leq \underline{\widehat{\varepsilon}}_4(\nu;+\infty)-1 \right\}\right]\nonumber\\
&\displaystyle\bigcup&\bigcup_{0\leq k\leq \left\lfloor\frac{\nu_0}{2}\right\rfloor}\left[ \left\{ \mathbf{S}_{0}(i+k,i)\,\bigg|\, 0\leq i\leq \breve{\varepsilon}_2(\nu)-1 \right\}\bigcap\left\{ \mathbf{S}_{0}(i+k,i)\,\bigg|\, 0\leq i\leq \breve{\varepsilon}_4(\nu)-k-1 \right\}\right]\nonumber\\
&\displaystyle\bigcup&\bigcup_{-\left\lfloor\frac{\nu^0}{2}\right\rfloor\leq k<0}\left[ \left\{ \mathbf{S}_{0}(i,i-k)\,\bigg|\, 0\leq i\leq \breve{\varepsilon}_2(\nu)+k-1 \right\}\bigcap\left\{ \mathbf{S}_{0}(i,i-k)\,\bigg|\, 0\leq i\leq \breve{\varepsilon}_4(\nu)-1 \right\}\right]\nonumber\\
&\displaystyle\bigcup&\bigcup_{ k<-\left\lfloor\frac{\nu^0}{2}\right\rfloor}\left[ \left\{ \mathbf{S}_{0}(i+k,i)\,\bigg|\, 0\leq i\leq \underline{\widehat{\varepsilon}}_2(\nu;+\infty)-1 \right\}\bigcap\left\{ \mathbf{S}_{0}(i+k,i)\,\bigg|\, 0\leq i\leq \breve{\varepsilon}_4(\nu)-1 \right\}\right].\nonumber
\eea

If $\nu_0=1$, then $\underline{\widehat{\varepsilon}}_2(\nu;+\infty)=\underline{\widehat{\varepsilon}}_1(\nu;+\infty)=0$, which contradicts $\underline{\widehat{\varepsilon}}_2(\nu;+\infty)>\underline{\widehat{\varepsilon}}_1(\nu;+\infty)$.

If $\nu_0\geq3$, then  it follows from Equations \eqref{criteria1}, \eqref{T0-diagonal--}, \eqref{T0even-antidiagonal--}  for $k>0$ large enough that 
\ben
\min\{\breve{\varepsilon}_2(\nu)-1,\underline{\widehat{\varepsilon}}_4(\nu;+\infty)-1\}=\min\{\breve{\varepsilon}_1(\nu)-1,\breve{\varepsilon}_3(\nu)-1\}
\een	
which is a contradiction due to $\breve{\varepsilon}_1(\nu),\breve{\varepsilon}_2(\nu),\breve{\varepsilon}_3(\nu)\geq1$ but $\underline{\widehat{\varepsilon}}_4(\nu;+\infty)-1=-1$.\\
(ii) If $\nu_0\equiv0\mbox{ (mod 2)}$ and $\nu^0\equiv1\mbox{ (mod 2)}$, then  $\nu_0\geq2$ and $\nu^0\geq1$. There are also 4 subcases.  

$(e)$ If $\breve{\varepsilon}_1(\nu)>\breve{\varepsilon}_2(\nu)$ and $\breve{\varepsilon}_3(\nu)\geq\breve{\varepsilon}_4(\nu)$, then we have 
\ben
\underline{\widehat{\varepsilon}}_1(\nu;+\infty)\geq\underline{\widehat{\varepsilon}}_2(\nu;+\infty)\geq0;\quad\quad \underline{\widehat{\varepsilon}}_3(\nu;+\infty)\geq\underline{\widehat{\varepsilon}}_4(\nu;+\infty)\geq0.
\een
In this subcase, it also follows from Equations \eqref{criteria1}, \eqref{T0-diagonal++}, \eqref{T0even-antidiagonal++} for $k>0$ large enough that 
\ben
\min\{\breve{\varepsilon}_1(\nu)-1,\breve{\varepsilon}_3(\nu)-1\}
=\min\{\breve{\varepsilon}_1(\nu)-1, \underline{\widehat{\varepsilon}}_3(\nu;+\infty)-1\}
\een
This implies $\underline{\widehat{\varepsilon}}_3(\nu;+\infty)\geq\breve{\varepsilon}_1(\nu)$ since $\breve{\varepsilon}_3(\nu)>\underline{\widehat{\varepsilon}}_3(\nu;+\infty)$ and $\breve{\varepsilon}_1(\nu)\geq1$. Then $\underline{\widehat{\varepsilon}}_1(\nu;+\infty)=0$ and hence $\underline{\widehat{\varepsilon}}_2(\nu;+\infty)=0$. Then $\breve{\varepsilon}_1(\nu)-\breve{\varepsilon}_2(\nu)=1$.

If $\nu^0=1$, then we have $\underline{\varepsilon}_1(\nu;+\infty)=0=\underline{\varepsilon}_2(\nu;+\infty)$ by Remark \ref{bounded} and hence  $\underline{\widehat{\varepsilon}}_3(\nu;+\infty)=\underline{\widehat{\varepsilon}}_4(\nu;+\infty)=0$, which contradicts $\underline{\widehat{\varepsilon}}_3(\nu;+\infty)\geq\breve{\varepsilon}_1(\nu)\geq1$.

If  $\nu^0\geq3$,  it  follows from Equations \eqref{criteria1}, \eqref{T0-diagonal++}, \eqref{T0even-antidiagonal++} for $k<0$ small enough that 
\ben
\min\{\breve{\varepsilon}_2(\nu)-1,\breve{\varepsilon}_4(\nu)-1\}
=\min\{\underline{\widehat{\varepsilon}}_1(\nu;+\infty)-1,\breve{\varepsilon}_3(\nu)-1\}
\een
which leads to a contradiction as $\breve{\varepsilon}_2(\nu),\breve{\varepsilon}_3(\nu),\breve{\varepsilon}_4(\nu)\geq1$ and $\underline{\widehat{\varepsilon}}_1(\nu;+\infty)-1=-1$.

$(f)$ If $\breve{\varepsilon}_1(\nu)\leq\breve{\varepsilon}_2(\nu)$ and $\breve{\varepsilon}_3(\nu)\geq\breve{\varepsilon}_4(\nu)$, then we have 
\ben
\underline{\widehat{\varepsilon}}_2(\nu;+\infty)\geq\underline{\widehat{\varepsilon}}_1(\nu;+\infty)+1\geq1;\quad\quad \underline{\widehat{\varepsilon}}_3(\nu;+\infty)\geq\underline{\widehat{\varepsilon}}_4(\nu;+\infty)\geq0.
\een	
Then $\underline{\widehat{\varepsilon}}_4(\nu;+\infty)=0$. In this subcase, it also follows from Equations \eqref{criteria1}, \eqref{T0-diagonal-+}, \eqref{T0even-antidiagonal-+} for $k>0$ large enough that 
\ben
\min\{ \breve{\varepsilon}_1(\nu)-1,  \breve{\varepsilon}_3(\nu)-1\}=\min\{\breve{\varepsilon}_2(\nu)-1,  \underline{\widehat{\varepsilon}}_3(\nu;+\infty)-1\}.
\een

If $\breve{\varepsilon}_1(\nu)=\breve{\varepsilon}_2(\nu)$, then $\underline{\widehat{\varepsilon}}_2(\nu;+\infty)=\underline{\widehat{\varepsilon}}_1(\nu;+\infty)+1$. It follows from the above equality that $\underline{\widehat{\varepsilon}}_3(\nu;+\infty)\geq\breve{\varepsilon}_2(\nu)$ due to $\breve{\varepsilon}_3(\nu)\geq\underline{\widehat{\varepsilon}}_3(\nu;+\infty)$. Since $\underline{\widehat{\varepsilon}}_3(\nu;+\infty)\geq\breve{\varepsilon}_2(\nu)\geq1$, we have $\nu^0\geq3$ and  $\underline{\widehat{\varepsilon}}_1(\nu;+\infty)=0$. Then $\underline{\widehat{\varepsilon}}_2(\nu;+\infty)=1$ and $\breve{\varepsilon}_2(\nu)\geq2$. It follows from Equations \eqref{criteria1}, \eqref{T0-diagonal-+}, \eqref{T0even-antidiagonal-+} for $k<0$ small enough that 
\ben
\min\{ \breve{\varepsilon}_2(\nu)-1,  \breve{\varepsilon}_4(\nu)-1\}=\min\{  \underline{\widehat{\varepsilon}}_2(\nu;+\infty)-1,\breve{\varepsilon}_3(\nu)-1\}=0.
\een
This implies $\breve{\varepsilon}_4(\nu)=1$, i.e., $\nu_0=2$. By Remark \ref{bounded}, we have $\underline{\widehat{\varepsilon}}_3(\nu;+\infty)=0$ which is a contradiction.

If $\breve{\varepsilon}_1(\nu)<\breve{\varepsilon}_2(\nu)$, then $\underline{\widehat{\varepsilon}}_2(\nu;+\infty)>\underline{\widehat{\varepsilon}}_1(\nu;+\infty)+1$. As above, we have $\breve{\varepsilon}_3(\nu)\geq\breve{\varepsilon}_1(\nu)=\underline{\widehat{\varepsilon}}_3(\nu;+\infty)$. Since $\underline{\widehat{\varepsilon}}_3(\nu;+\infty)=\breve{\varepsilon}_1(\nu)\geq1$, then $\nu^0\geq3$ and  $\underline{\widehat{\varepsilon}}_1(\nu;+\infty)=0$. It follows from Equations \eqref{criteria1}, \eqref{T0-diagonal-+}, \eqref{T0even-antidiagonal-+} for $k=1$  that 
\ben
\min\{ \breve{\varepsilon}_2(\nu)-2,  \breve{\varepsilon}_3(\nu)-1\}=\min\{  \breve{\varepsilon}_2(\nu)-1,\breve{\varepsilon}_3(\nu)-2\}
\een
which implies $\breve{\varepsilon}_2(\nu)=\breve{\varepsilon}_3(\nu)$.
Then  $\breve{\varepsilon}_2(\nu)=\breve{\varepsilon}_3(\nu)=\underline{\widehat{\varepsilon}}_3(\nu;+\infty)+\frac{\nu_0}{2}=\breve{\varepsilon}_1(\nu)+\frac{\nu_0}{2}=\frac{\nu^0+1}{2}+\frac{\nu_0}{2}$. Now  $\underline{\widehat{\varepsilon}}_2(\nu;+\infty)=\frac{\nu_0}{2}+1$ which contradicts $\frac{\nu_0}{2}\geq\underline{\varepsilon}_4(\nu;+\infty)=\underline{\rho}_{1}(\nu)\geq\underline{\widehat{\varepsilon}}_2(\nu;+\infty)$
by Remark \ref{bounded}.

$(g)$ If $\breve{\varepsilon}_1(\nu)>\breve{\varepsilon}_2(\nu)$ and $\breve{\varepsilon}_3(\nu)<\breve{\varepsilon}_4(\nu)$, then we have 
\ben
\underline{\widehat{\varepsilon}}_1(\nu;+\infty)\geq\underline{\widehat{\varepsilon}}_2(\nu;+\infty)\geq0;\quad\quad \underline{\widehat{\varepsilon}}_4(\nu;+\infty)\geq\underline{\widehat{\varepsilon}}_3(\nu;+\infty)+1\geq1.
\een	
Then $\underline{\widehat{\varepsilon}}_2(\nu;+\infty)=0$.
In this subcase, we also have Equations \eqref{criteria1}, \eqref{T0-diagonal+-}, \eqref{T0even-antidiagonal+-} by the  assumption.

If $\breve{\varepsilon}_4(\nu)-\breve{\varepsilon}_3(\nu)<\frac{\nu_0}{2}$, then $\underline{\widehat{\varepsilon}}_4(\nu;+\infty)<\breve{\varepsilon}_3(\nu)$. Now it follows from Equations \eqref{criteria1}, \eqref{T0-diagonal+-}, \eqref{T0even-antidiagonal+-} for $\breve{\varepsilon}_4(\nu)-\breve{\varepsilon}_3(\nu)+1\leq k\leq \frac{\nu_0}{2}$ that 
\ben
\min\{\breve{\varepsilon}_1(\nu)-1,\breve{\varepsilon}_3(\nu)-1\}=\min\{\breve{\varepsilon}_1(\nu)-1,\breve{\varepsilon}_4(\nu)-k-1\}.
\een
This implies $\underline{\widehat{\varepsilon}}_4(\nu;+\infty)\geq\breve{\varepsilon}_1(\nu)$  since $\underline{\widehat{\varepsilon}}_4(\nu;+\infty)-1\leq\breve{\varepsilon}_4(\nu)-k-1\leq\breve{\varepsilon}_3(\nu)-2$ and $\underline{\widehat{\varepsilon}}_4(\nu;+\infty)<\breve{\varepsilon}_3(\nu)$.
If $0\leq\frac{\nu^0-1}{2}<\breve{\varepsilon}_1(\nu)-\breve{\varepsilon}_2(\nu)$, then $\underline{\widehat{\varepsilon}}_1(\nu;+\infty)+1>\breve{\varepsilon}_2(\nu)$.  It follows from Equations \eqref{criteria1}, \eqref{T0-diagonal+-}, \eqref{T0even-antidiagonal+-} for $-(\breve{\varepsilon}_1(\nu)-\breve{\varepsilon}_2(\nu))\leq k\leq -\frac{\nu^0+1}{2}$ that 
\ben
\;\;\;\;\breve{\varepsilon}_1(\nu)+k-1=\min\{\breve{\varepsilon}_1(\nu)+k-1,\breve{\varepsilon}_4(\nu)-1\}=\min\{\underline{\widehat{\varepsilon}}_1(\nu;+\infty)-1,\breve{\varepsilon}_4(\nu)-1\}=\underline{\widehat{\varepsilon}}_1(\nu;+\infty)-1,
\een
where we use $\breve{\varepsilon}_2(\nu)-1\leq\breve{\varepsilon}_1(\nu)+k-1\leq\underline{\widehat{\varepsilon}}_1(\nu;+\infty)-1\leq\breve{\varepsilon}_1(\nu)-1\leq\underline{\widehat{\varepsilon}}_4(\nu;+\infty)-1\leq\breve{\varepsilon}_4(\nu)-1$.
Then we have $-k=\breve{\varepsilon}_1(\nu)-\breve{\varepsilon}_2(\nu)=\frac{\nu^0+1}{2}$. Now $\underline{\widehat{\varepsilon}}_4(\nu;+\infty)\geq\breve{\varepsilon}_1(\nu)=\breve{\varepsilon}_2(\nu)+\frac{\nu^0+1}{2}=\nu^0$ which contradicts $\underline{\widehat{\varepsilon}}_4(\nu;+\infty)\leq\underline{\rho}_{1}(\nu)=\underline{\varepsilon}_2(\nu;+\infty)\leq\frac{\nu^0-1}{2}$ by Remark \ref{bounded}.\\
If  $\breve{\varepsilon}_1(\nu)-\breve{\varepsilon}_2(\nu)\leq\frac{\nu^0-1}{2}$, then $\underline{\widehat{\varepsilon}}_1(\nu;+\infty)+1\leq\breve{\varepsilon}_2(\nu)$.  It follows from Equations \eqref{criteria1}, \eqref{T0-diagonal+-}, \eqref{T0even-antidiagonal+-} for $k<0$ small enough that 
\ben
\min\{\breve{\varepsilon}_2(\nu)-1,\breve{\varepsilon}_4(\nu)-1\}=\min\{\underline{\widehat{\varepsilon}}_1(\nu;+\infty)-1,\breve{\varepsilon}_4(\nu)-1\}.
\een
Then  $\underline{\widehat{\varepsilon}}_1(\nu;+\infty)\geq\breve{\varepsilon}_4(\nu)$ since $0\leq\underline{\widehat{\varepsilon}}_1(\nu;+\infty)<\breve{\varepsilon}_2(\nu)$ and $\breve{\varepsilon}_4(\nu)\geq1$. Now we have $\underline{\widehat{\varepsilon}}_1(\nu;+\infty)\geq\breve{\varepsilon}_4(\nu)=\underline{\widehat{\varepsilon}}_4(\nu;+\infty)+\frac{\nu_0}{2}\geq\breve{\varepsilon}_1(\nu)+\frac{\nu_0}{2}>\underline{\widehat{\varepsilon}}_1(\nu;+\infty)$, which is a contradiction.

If $\breve{\varepsilon}_4(\nu)-\breve{\varepsilon}_3(\nu)=\frac{\nu_0}{2}$, then $\underline{\widehat{\varepsilon}}_4(\nu;+\infty)=\breve{\varepsilon}_3(\nu)$. \\If $\breve{\varepsilon}_1(\nu)-\breve{\varepsilon}_2(\nu)
>\frac{\nu^0+1}{2}$, then $\underline{\widehat{\varepsilon}}_1(\nu;+\infty)>\breve{\varepsilon}_2(\nu)$. By Equations \eqref{criteria1}, \eqref{T0-diagonal+-}, \eqref{T0even-antidiagonal+-} for $k<0$ small enough,  we have $\underline{\widehat{\varepsilon}}_1(\nu;+\infty)\geq\breve{\varepsilon}_4(\nu)$. Then $\underline{\rho}_{2}(\nu)-\underline{\varepsilon}_1(\nu;+\infty)\geq\underline{\varepsilon}_4(\nu;+\infty)+\frac{\nu_0}{2}=\breve{\varepsilon}_3(\nu)+\frac{\nu_0}{2}=\underline{\rho}_{2}(\nu)-\underline{\varepsilon}_3(\nu;+\infty)+\nu_0$. Now $\underline{\varepsilon}_3(\nu;+\infty)\geq\underline{\varepsilon}_1(\nu;+\infty)+\nu_0\geq\nu_0$, which contradicts $\underline{\varepsilon}_3(\nu;+\infty)\leq\frac{\nu_0}{2}$ by Remark \ref{bounded}. \\If $\breve{\varepsilon}_1(\nu)-\breve{\varepsilon}_2(\nu)
=\frac{\nu^0+1}{2}$, then $\underline{\widehat{\varepsilon}}_1(\nu;+\infty)=\breve{\varepsilon}_2(\nu)=\frac{\nu^0-1}{2}$. Since $\underline{\widehat{\varepsilon}}_4(\nu;+\infty)\geq1$, then $\nu^0\geq3$ and hence $\underline{\widehat{\varepsilon}}_1(\nu;+\infty)\geq1$. Then $\underline{\widehat{\varepsilon}}_3(\nu;+\infty)=0$. Now $\frac{\nu^0-1}{2}\geq\underline{\varepsilon}_2(\nu;+\infty)=\underline{\rho}_{1}(\nu)\geq\underline{\widehat{\varepsilon}}_4(\nu;+\infty)=\breve{\varepsilon}_3(\nu)=\frac{\nu_0}{2}$ which contradicts $\frac{\nu_0}{2}-1\geq\underline{\varepsilon}_3(\nu;+\infty)=\underline{\rho}_{2}(\nu)\geq\underline{\widehat{\varepsilon}}_1(\nu;+\infty)=\frac{\nu^0-1}{2}$ by Remark \ref{bounded}. \\If  $\breve{\varepsilon}_1(\nu)-\breve{\varepsilon}_2(\nu)\leq\frac{\nu^0-1}{2}$, then $\underline{\widehat{\varepsilon}}_1(\nu;+\infty)+1\leq\breve{\varepsilon}_2(\nu)$. Similar as above, we have $\underline{\widehat{\varepsilon}}_1(\nu;+\infty)\geq\breve{\varepsilon}_4(\nu)$ which leads to a contradiction again.

If $\breve{\varepsilon}_4(\nu)-\breve{\varepsilon}_3(\nu)>\frac{\nu_0}{2}$, then $\underline{\widehat{\varepsilon}}_4(\nu;+\infty)>\breve{\varepsilon}_3(\nu)$. It follows from Equations \eqref{criteria1}, \eqref{T0-diagonal+-}, \eqref{T0even-antidiagonal+-} for $k>0$ large enough that
\ben
\min\{\breve{\varepsilon}_1(\nu)-1,\breve{\varepsilon}_3(\nu)-1\}=\min\{\breve{\varepsilon}_1(\nu)-1,\underline{\widehat{\varepsilon}}_4(\nu;+\infty)-1\}.
\een
This implies $\breve{\varepsilon}_3(\nu)\geq\breve{\varepsilon}_1(\nu)$.
Then $\underline{\widehat{\varepsilon}}_4(\nu;+\infty)>\breve{\varepsilon}_1(\nu)\geq1$ and hence $\nu^0\geq3$. It follows from Equations \eqref{criteria1}, \eqref{T0-diagonal+-}, \eqref{T0even-antidiagonal+-} for $k<0$ small enough that 
\ben
\min\{\breve{\varepsilon}_2(\nu)-1,\breve{\varepsilon}_4(\nu)-1\}=\min\{\underline{\widehat{\varepsilon}}_1(\nu;+\infty)-1,\breve{\varepsilon}_4(\nu)-1\}=\underline{\widehat{\varepsilon}}_1(\nu;+\infty)-1.
\een
Then we have $\breve{\varepsilon}_4(\nu)>\breve{\varepsilon}_2(\nu)=\underline{\widehat{\varepsilon}}_1(\nu;+\infty)$. Then  $\breve{\varepsilon}_1(\nu)-\breve{\varepsilon}_2(\nu)
=\frac{\nu^0+1}{2}$ and $\underline{\widehat{\varepsilon}}_1(\nu;+\infty)=\frac{\nu^0-1}{2}\geq1$.
Then $\underline{\widehat{\varepsilon}}_3(\nu;+\infty)=0$. Now $\frac{\nu^0-1}{2}\geq\underline{\varepsilon}_2(\nu;+\infty)=\underline{\rho}_{1}(\nu)\geq\underline{\widehat{\varepsilon}}_4(\nu;+\infty)>\breve{\varepsilon}_3(\nu)=\frac{\nu_0}{2}>\frac{\nu_0}{2}-1\geq\underline{\varepsilon}_3(\nu;+\infty)=\underline{\rho}_{2}(\nu)\geq\underline{\widehat{\varepsilon}}_1(\nu;+\infty)=\frac{\nu^0-1}{2}$ by Remark \ref{bounded}, which is again a contradiction.

$(h)$ If $\breve{\varepsilon}_1(\nu)\leq\breve{\varepsilon}_2(\nu)$ and $\breve{\varepsilon}_3(\nu)<\breve{\varepsilon}_4(\nu)$, then we have 
\ben
\underline{\widehat{\varepsilon}}_2(\nu;+\infty)\geq\underline{\widehat{\varepsilon}}_1(\nu;+\infty)+1\geq1;\quad\quad \underline{\widehat{\varepsilon}}_4(\nu;+\infty)\geq\underline{\widehat{\varepsilon}}_3(\nu;+\infty)+1\geq1.
\een	
The  first inequality above implies $\underline{\widehat{\varepsilon}}_4(\nu;+\infty)=0$ which contradicts with the second inequality.

Now the proof is completed.	
\end{proof}

\begin{lemma}\label{T-equal-2}
	Let $\nu\neq\emptyset$ be a partition. Assume that
	\ben
	\bigcup_{k\in\mathbb{Z}}\left(\widetilde{\mathcal{T}}_{2k}(\nu)\right)^c=\bigcup_{k\in\mathbb{Z}}\left(\mathcal{T}_{2k}(\nu)\right)^c.
	\een
	Then we have
	\ben
     \nu=(m,m-1,\cdots,2,1).
	\een
where $m\in\mathbb{Z}_{\geq1}$ is the length of $\nu$.
\end{lemma}
\begin{proof}
By Lemma \ref{T-equal-1}, we have $\nu^0-\nu_0\equiv0\mbox{ (mod 2)}.$ There are two cases as follows.\\
(I)  If $\nu_0\equiv0\mbox{ (mod 2)}$ and $\nu^0\equiv0\mbox{ (mod 2)}$, then we have $\nu_0, \nu^0\geq2$. There are 4 subcases.  

$(\widetilde{a})$ If $\breve{\varepsilon}_1(\nu)\geq\breve{\varepsilon}_2(\nu)$ and $\breve{\varepsilon}_3(\nu)\geq\breve{\varepsilon}_4(\nu)$, then we have 
\ben
\underline{\widehat{\varepsilon}}_1(\nu;+\infty)\geq\underline{\widehat{\varepsilon}}_2(\nu;+\infty)\geq0;\quad\quad \underline{\widehat{\varepsilon}}_3(\nu;+\infty)\geq\underline{\widehat{\varepsilon}}_4(\nu;+\infty)\geq0.
\een
In this subcase, we have Equations \eqref{criteria1}, \eqref{T0-diagonal++},  \eqref{T0even-antidiagonal++} by the  assumption. For $k>0$ large enough, we have
\ben
\min\{\breve{\varepsilon}_1(\nu)-1,\breve{\varepsilon}_3(\nu)-1\}=\min\{\breve{\varepsilon}_1(\nu)-1, \underline{\widehat{\varepsilon}}_3(\nu;+\infty)-1\}.
\een
Then $\breve{\varepsilon}_1(\nu)\leq \underline{\widehat{\varepsilon}}_3(\nu;+\infty)$ due to $\underline{\widehat{\varepsilon}}_3(\nu;+\infty)<\breve{\varepsilon}_3(\nu)$. Notice that $\breve{\varepsilon}_1(\nu),\breve{\varepsilon}_2(\nu),\breve{\varepsilon}_4(\nu)\geq1$ and $\breve{\varepsilon}_3(\nu)\geq2$.

If $\breve{\varepsilon}_1(\nu)=\breve{\varepsilon}_2(\nu)$ and $0\leq\breve{\varepsilon}_3(\nu)-\breve{\varepsilon}_4(\nu)\leq1$, it follows from Equations \eqref{criteria1}, \eqref{T0-diagonal++},  \eqref{T0even-antidiagonal++} for $k=-1$ that
\ben
\min\{\breve{\varepsilon}_2(\nu)-1,\breve{\varepsilon}_4(\nu)-1\}=\min\{\breve{\varepsilon}_1(\nu)-2,\breve{\varepsilon}_3(\nu)-1\}=\breve{\varepsilon}_1(\nu)-2
\een
which is a contradiction since $\breve{\varepsilon}_4(\nu)-1\geq\breve{\varepsilon}_3(\nu)-2\geq\underline{\widehat{\varepsilon}}_3(\nu;+\infty)-1\geq\breve{\varepsilon}_1(\nu)-1=\breve{\varepsilon}_2(\nu)-1$.

If $\breve{\varepsilon}_1(\nu)=\breve{\varepsilon}_2(\nu)$ and $\breve{\varepsilon}_3(\nu)-\breve{\varepsilon}_4(\nu)\geq2$, it follows from Equations \eqref{criteria1}, \eqref{T0-diagonal++},  \eqref{T0even-antidiagonal++} for $k=-1$ that
\ben
\min\{\breve{\varepsilon}_2(\nu)-1,\breve{\varepsilon}_3(\nu)-2\}=\min\{\breve{\varepsilon}_1(\nu)-2,\breve{\varepsilon}_3(\nu)-1\}=\breve{\varepsilon}_1(\nu)-2
\een
which is again a contradiction as above.

If $\breve{\varepsilon}_1(\nu)>\breve{\varepsilon}_2(\nu)$, then $\underline{\widehat{\varepsilon}}_1(\nu;+\infty)\geq\underline{\widehat{\varepsilon}}_2(\nu;+\infty)+1\geq1$ and hence $\underline{\widehat{\varepsilon}}_3(\nu;+\infty)=0$. This  contradicts $1\leq\breve{\varepsilon}_1(\nu)\leq \underline{\widehat{\varepsilon}}_3(\nu;+\infty)$.

$(\widetilde{b})$ If $\breve{\varepsilon}_1(\nu)\geq\breve{\varepsilon}_2(\nu)$ and $\breve{\varepsilon}_3(\nu)<\breve{\varepsilon}_4(\nu)$, then we have 
\ben
\underline{\widehat{\varepsilon}}_1(\nu;+\infty)\geq\underline{\widehat{\varepsilon}}_2(\nu;+\infty)\geq0;\quad\quad \underline{\widehat{\varepsilon}}_4(\nu;+\infty)\geq\underline{\widehat{\varepsilon}}_3(\nu;+\infty)+1\geq1.
\een
Then $\underline{\widehat{\varepsilon}}_2(\nu;+\infty)=0$. In this subcase, we have  Equations 
\eqref{criteria1}, \eqref{T0-diagonal+-}, \eqref{T0even-antidiagonal+-} by the assumption.

If $\breve{\varepsilon}_4(\nu)-\breve{\varepsilon}_3(\nu)<\frac{\nu_0}{2}$, then $\underline{\widehat{\varepsilon}}_4(\nu;+\infty)<\breve{\varepsilon}_3(\nu)$. It follows from Equations 
\eqref{criteria1}, \eqref{T0-diagonal+-}, \eqref{T0even-antidiagonal+-} for $\breve{\varepsilon}_4(\nu)-\breve{\varepsilon}_3(\nu)+1\leq k\leq\frac{\nu_0}{2}$ that 
\ben
\min\{\breve{\varepsilon}_1(\nu)-1,\breve{\varepsilon}_3(\nu)-1\}=\min\{\breve{\varepsilon}_1(\nu)-1,\breve{\varepsilon}_4(\nu)-k-1\}
\een
This implies $\underline{\widehat{\varepsilon}}_4(\nu;+\infty)\geq\breve{\varepsilon}_1(\nu)$ due to $\underline{\widehat{\varepsilon}}_4(\nu;+\infty)-1\leq\breve{\varepsilon}_4(\nu)-k-1\leq\breve{\varepsilon}_3(\nu)-2$. For $k<0$ small enough, we have
\ben
\breve{\varepsilon}_2(\nu)-1=\min\{\breve{\varepsilon}_2(\nu)-1,\breve{\varepsilon}_4(\nu)-1\}=\min\{\underline{\widehat{\varepsilon}}_1(\nu;+\infty)-1,\breve{\varepsilon}_4(\nu)-1\}=\underline{\widehat{\varepsilon}}_1(\nu;+\infty)-1
\een
Then $\underline{\widehat{\varepsilon}}_1(\nu;+\infty)=\breve{\varepsilon}_2(\nu)=\frac{\nu^0}{2}$ and $\breve{\varepsilon}_1(\nu)=\nu^0$. Now $\nu^0\leq\underline{\widehat{\varepsilon}}_4(\nu;+\infty)\leq\underline{\rho}_{1}(\nu)=\underline{\varepsilon}_2(\nu;+\infty)\leq\frac{\nu^0}{2}-1$ by Remark \ref{bounded}, which is a contradiction.

If $\breve{\varepsilon}_4(\nu)-\breve{\varepsilon}_3(\nu)>\frac{\nu_0}{2}$, then $\underline{\widehat{\varepsilon}}_4(\nu;+\infty)>\breve{\varepsilon}_3(\nu)$. Similarly it follows from Equations 
\eqref{criteria1}, \eqref{T0-diagonal+-}, \eqref{T0even-antidiagonal+-} for $\frac{\nu_0}{2}< k\leq\breve{\varepsilon}_4(\nu)-\breve{\varepsilon}_3(\nu)$ and $k<0$ small enough that $\breve{\varepsilon}_3(\nu)\geq\breve{\varepsilon}_1(\nu)$ and $\underline{\widehat{\varepsilon}}_1(\nu;+\infty)=\breve{\varepsilon}_2(\nu)=\frac{\nu^0}{2}$.
Now $\nu^0=\breve{\varepsilon}_1(\nu)\leq\breve{\varepsilon}_3(\nu)<\underline{\widehat{\varepsilon}}_4(\nu;+\infty)\leq \underline{\rho}_{1}(\nu)=\underline{\varepsilon}_2(\nu;+\infty)\leq\frac{\nu^0}{2}-1$, which is a contradiction.

If $\breve{\varepsilon}_4(\nu)-\breve{\varepsilon}_3(\nu)=\frac{\nu_0}{2}$, then $\underline{\widehat{\varepsilon}}_4(\nu;+\infty)=\breve{\varepsilon}_3(\nu)$. \\
If $\breve{\varepsilon}_1(\nu)-\breve{\varepsilon}_2(\nu)>\frac{\nu^0}{2}$, then $\underline{\widehat{\varepsilon}}_1(\nu;+\infty)>\breve{\varepsilon}_2(\nu)\geq1$ and hence $\underline{\widehat{\varepsilon}}_3(\nu;+\infty)=0$. Then $\frac{\nu_0}{2}=\breve{\varepsilon}_3(\nu)=\underline{\widehat{\varepsilon}}_4(\nu;+\infty)\leq\underline{\rho}_{1}(\nu)=\underline{\varepsilon}_2(\nu;+\infty)\leq\frac{\nu^0}{2}-1$, which contradicts $\frac{\nu^0}{2}=\breve{\varepsilon}_2(\nu)<\underline{\widehat{\varepsilon}}_1(\nu;+\infty)\leq\underline{\rho}_{2}(\nu)=\underline{\varepsilon}_3(\nu;+\infty)\leq\frac{\nu_0}{2}-1$ by Remark \ref{bounded}. \\ If $\breve{\varepsilon}_1(\nu)-\breve{\varepsilon}_2(\nu)<\frac{\nu^0}{2}$, then $\underline{\widehat{\varepsilon}}_1(\nu;+\infty)<\breve{\varepsilon}_2(\nu)$. It follows from Equations 
\eqref{criteria1}, \eqref{T0-diagonal+-}, \eqref{T0even-antidiagonal+-} for   $k<0$ small enough that $\underline{\widehat{\varepsilon}}_1(\nu;+\infty)\geq\breve{\varepsilon}_4(\nu)\geq1$. Then $\underline{\widehat{\varepsilon}}_3(\nu;+\infty)=0$.  By Remark \ref{bounded},  we have $\frac{\nu_0}{2}-1\geq\underline{\varepsilon}_3(\nu;+\infty)=\underline{\rho}_{2}(\nu)\geq\underline{\widehat{\varepsilon}}_1(\nu;+\infty)\geq\breve{\varepsilon}_4(\nu)\geq\underline{\widehat{\varepsilon}}_4(\nu;+\infty)+\frac{\nu_0}{2}=\breve{\varepsilon}_3(\nu)+\frac{\nu_0}{2}=\nu_0$, which is a contradiction. If $\breve{\varepsilon}_1(\nu)-\breve{\varepsilon}_2(\nu)=\frac{\nu^0}{2}$, then $\underline{\widehat{\varepsilon}}_1(\nu;+\infty)=\breve{\varepsilon}_2(\nu)=\frac{\nu^0}{2}\geq1$. Then $\underline{\widehat{\varepsilon}}_3(\nu;+\infty)=0$. Now $\frac{\nu_0}{2}=\breve{\varepsilon}_3(\nu)=\underline{\widehat{\varepsilon}}_4(\nu;+\infty)\leq\underline{\rho}_{1}(\nu)=\underline{\varepsilon}_2(\nu;+\infty)\leq\frac{\nu^0}{2}-1<\frac{\nu^0}{2}=\breve{\varepsilon}_2(\nu)=\underline{\widehat{\varepsilon}}_1(\nu;+\infty)\leq\underline{\rho}_{2}(\nu)=\underline{\varepsilon}_3(\nu;+\infty)\leq\frac{\nu_0}{2}-1$ leads to a contradiction.

$(\widetilde{c})$ If $\breve{\varepsilon}_1(\nu)<\breve{\varepsilon}_2(\nu)$ and $\breve{\varepsilon}_3(\nu)\leq\breve{\varepsilon}_4(\nu)$, then we have 	
\ben
\underline{\widehat{\varepsilon}}_2(\nu;+\infty)\geq\underline{\widehat{\varepsilon}}_1(\nu;+\infty)+1\geq1;\quad\quad \underline{\widehat{\varepsilon}}_4(\nu;+\infty)\geq\underline{\widehat{\varepsilon}}_3(\nu;+\infty)\geq0.
\een
This implies that $\underline{\widehat{\varepsilon}}_4(\nu;+\infty)=\underline{\widehat{\varepsilon}}_3(\nu;+\infty)=0$ and hence $\breve{\varepsilon}_3(\nu)=\breve{\varepsilon}_4(\nu)$. In this subcase, we have Equations  \eqref{criteria1}, \eqref{T0-diagonal--}, \eqref{T0even-antidiagonal--}   by the assumption.  For $k<0$ small enough, we have $\breve{\varepsilon}_4(\nu)\leq\underline{\widehat{\varepsilon}}_2(\nu;+\infty)<\breve{\varepsilon}_2(\nu)$.
Since $\breve{\varepsilon}_2(\nu)-\breve{\varepsilon}_1(\nu)\geq1$ and $\breve{\varepsilon}_3(\nu)=\breve{\varepsilon}_4(\nu)$, it follows from Equations  \eqref{criteria1}, \eqref{T0-diagonal--}, \eqref{T0even-antidiagonal--}   for $k=1$, 
\ben
\breve{\varepsilon}_4(\nu)-2=\min\{\breve{\varepsilon}_2(\nu)-1,\breve{\varepsilon}_4(\nu)-2\}=\min\{\breve{\varepsilon}_2(\nu)-2,\breve{\varepsilon}_3(\nu)-1\}=\breve{\varepsilon}_3(\nu)-1
\een
which is a contradiction.

$(\widetilde{d})$ If $\breve{\varepsilon}_1(\nu)<\breve{\varepsilon}_2(\nu)$ and $\breve{\varepsilon}_3(\nu)>\breve{\varepsilon}_4(\nu)$, then we have 
\ben
\underline{\widehat{\varepsilon}}_2(\nu;+\infty)\geq\underline{\widehat{\varepsilon}}_1(\nu;+\infty)+1\geq1;\quad\quad \underline{\widehat{\varepsilon}}_3(\nu;+\infty)\geq\underline{\widehat{\varepsilon}}_4(\nu;+\infty)+1\geq1.
\een
Then $\underline{\widehat{\varepsilon}}_1(\nu;+\infty)=0=\underline{\widehat{\varepsilon}}_4(\nu;+\infty)$. In this subcase,  we have Equations  \eqref{criteria1}, \eqref{T0-diagonal-+}, \eqref{T0even-antidiagonal-+} by the assumption. For $k=1$, we have $\breve{\varepsilon}_2(\nu)=\breve{\varepsilon}_3(\nu)$. 

If  $\breve{\varepsilon}_2(\nu)-\breve{\varepsilon}_1(\nu)<\frac{\nu_0}{2}$, it follows from Equations   \eqref{criteria1}, \eqref{T0-diagonal-+}, \eqref{T0even-antidiagonal-+}  for $\breve{\varepsilon}_2(\nu)-\breve{\varepsilon}_1(\nu)+1\leq k\leq\frac{\nu_0}{2}$ that
\ben
\breve{\varepsilon}_1(\nu)-1=\min\{\breve{\varepsilon}_1(\nu)-1,\breve{\varepsilon}_3(\nu)-1\}=\min\{\breve{\varepsilon}_2(\nu)-1,\breve{\varepsilon}_3(\nu)-k-1\}=\breve{\varepsilon}_3(\nu)-k-1
\een
Then  $k=\breve{\varepsilon}_2(\nu)-\breve{\varepsilon}_1(\nu)+1=\frac{\nu_0}{2}$ and $\underline{\widehat{\varepsilon}}_3(\nu;+\infty)=\breve{\varepsilon}_1(\nu)\geq1$. Then $\underline{\widehat{\varepsilon}}_1(\nu;+\infty)=0$ and $\frac{\nu_0}{2}-1=\breve{\varepsilon}_2(\nu)-\breve{\varepsilon}_1(\nu)=\underline{\widehat{\varepsilon}}_2(\nu;+\infty)$. Similarly it follows from Equations   \eqref{criteria1}, \eqref{T0-diagonal-+}, \eqref{T0even-antidiagonal-+}  for $k<0$ small enough that
$\underline{\widehat{\varepsilon}}_2(\nu;+\infty)=\breve{\varepsilon}_4(\nu)=\frac{\nu_0}{2}$. This leads to a contradiction.

If $\breve{\varepsilon}_2(\nu)-\breve{\varepsilon}_1(\nu)>\frac{\nu_0}{2}$, it follows from Equations  \eqref{criteria1}, \eqref{T0-diagonal-+}, \eqref{T0even-antidiagonal-+}  for $\frac{\nu_0}{2}+1\leq k\leq\breve{\varepsilon}_2(\nu)-\breve{\varepsilon}_1(\nu)$  and  $k<0$ small enough that $\frac{\nu_0}{2}+1=\breve{\varepsilon}_2(\nu)-\breve{\varepsilon}_1(\nu)=\underline{\widehat{\varepsilon}}_2(\nu;+\infty)=\breve{\varepsilon}_4(\nu)=\frac{\nu_0}{2}$, which is a contradiction.

If $\breve{\varepsilon}_2(\nu)-\breve{\varepsilon}_1(\nu)=\frac{\nu_0}{2}$, then  $\underline{\widehat{\varepsilon}}_2(\nu;+\infty)=\breve{\varepsilon}_1(\nu)=\frac{\nu^0}{2}$. It follows from Equations   \eqref{criteria1}, \eqref{T0-diagonal-+}, \eqref{T0even-antidiagonal-+}  for $k>\frac{\nu_0}{2}$ that $\underline{\widehat{\varepsilon}}_3(\nu;+\infty)=\breve{\varepsilon}_1(\nu)=\frac{\nu^0}{2}$.  Then $\breve{\varepsilon}_3(\nu)-\breve{\varepsilon}_4(\nu)=\frac{\nu^0}{2}$.
Then it follows from Equations   \eqref{criteria1}, \eqref{T0-diagonal-+}, \eqref{T0even-antidiagonal-+}  for $k<-\frac{\nu^0}{2}$ that $\underline{\widehat{\varepsilon}}_2(\nu;+\infty)=\breve{\varepsilon}_4(\nu)=\frac{\nu_0}{2}$. Then $\nu_0=\nu^0$. Since $\frac{\nu^0}{2}=\underline{\widehat{\varepsilon}}_3(\nu;+\infty)\leq\underline{\rho}_{2}(\nu)=\underline{\varepsilon}_1(\nu;+\infty)\leq\frac{\nu^0}{2}$ and $\frac{\nu_0}{2}=\underline{\widehat{\varepsilon}}_2(\nu;+\infty)\leq\underline{\rho}_{1}(\nu)=\underline{\varepsilon}_4(\nu;+\infty)\leq\frac{\nu_0}{2}$, then 
\ben
	\left\{
	\begin{aligned}
		&\underline{\varepsilon}_1(\nu;+\infty)=\frac{\nu^0}{2},  \\
		&\underline{\varepsilon}_2(\nu;+\infty)=0, \\
		&\underline{\varepsilon}_3(\nu;+\infty)=0,\\
		&\underline{\varepsilon}_4(\nu;+\infty)=\frac{\nu_0}{2},\\
		&\nu_0=\nu^0.
	\end{aligned}
	\right. &\Longleftrightarrow&	\left\{
	\begin{aligned}
		&\underline{\varepsilon}_1(\nu;\flat-1)=\flat,  \\
		&\underline{\varepsilon}_2(\nu;+\infty)=0, \\
		&\underline{\varepsilon}_3(\nu;+\infty)=0,\\
		&\underline{\varepsilon}_4(\nu;+\flat)=\flat.
	\end{aligned}
	\right. \;\;\forall\;\;1\leq \flat\leq\frac{\nu^0}{2}=\frac{\nu_0}{2}
	\een
	which is equivalent to 
	\bea\label{even-equivalence}
		\left\{
	 	\begin{aligned}
	 		&\underline{\nu^\prime}(2t)=1,\;\;\;\;\;\quad\quad\;\;\,  0\leq t\leq \frac{\nu^0}{2}-1\\
	 		&\underline{\nu^\prime}(2t)=-1,  \;\,\quad\quad\quad   t\geq \frac{\nu^0}{2}\\
	 		&\underline{\nu^\prime}(2t+1)=-1,   \;\;\; \quad     t\geq 0\\
	 		&\underline{\nu^\prime}(-2t)=1,\;\;\;\;\;\;\quad\quad   t\geq 1\\
	 		&\underline{\nu^\prime}(-2t+1)=-1,\,\quad  1\leq t\leq \frac{\nu_0}{2}\\
	 		&\underline{\nu^\prime}(-2t+1)=1, \quad\quad    t\geq \frac{\nu_0}{2}+1\\
	 		&\nu_0=\nu^0
	 	\end{aligned}
	 	\right. \;\;\; \Longleftrightarrow \nu=(m,m-1,\cdots,2,1)
\eea
where $m=\nu_0=\nu^0$ is the length of $\nu$, and  Equation \eqref{criteria1} is satisfied in this case.\\
(II)  If $\nu_0\equiv1\mbox{ (mod 2)}$ and $\nu^0\equiv1\mbox{ (mod 2)}$, then we have $\nu_0, \nu^0\geq1$. There are 4 subcases.  

$(\widetilde{e})$ If  $\breve{\varepsilon}_1(\nu)>\breve{\varepsilon}_2(\nu)$ and $\breve{\varepsilon}_3(\nu)\geq\breve{\varepsilon}_4(\nu)$, then we have 
\ben
\underline{\widehat{\varepsilon}}_1(\nu;+\infty)\geq\underline{\widehat{\varepsilon}}_2(\nu;+\infty)\geq0;\quad\quad \underline{\widehat{\varepsilon}}_3(\nu;+\infty)\geq\underline{\widehat{\varepsilon}}_4(\nu;+\infty)+1\geq1.
\een
Then $\underline{\widehat{\varepsilon}}_1(\nu;+\infty)=\underline{\widehat{\varepsilon}}_2(\nu;+\infty)=0$. Now we have Equations \eqref{criteria1}, \eqref{T0-diagonal++},  \eqref{T0even-antidiagonal++} by the  assumption. 

Since $\underline{\widehat{\varepsilon}}_3(\nu;+\infty)\geq1$, then $\nu^0\geq3$. It follows from Equations \eqref{criteria1}, \eqref{T0-diagonal++},  \eqref{T0even-antidiagonal++} for $k<0$ small enough
\ben
\min\{\breve{\varepsilon}_2(\nu)-1, \breve{\varepsilon}_4(\nu)-1\}=\min\{\underline{\widehat{\varepsilon}}_2(\nu;+\infty)-1,\breve{\varepsilon}_3(\nu)-1\}
\een
which is a contradiction due to $\breve{\varepsilon}_2(\nu),\breve{\varepsilon}_3(\nu),\breve{\varepsilon}_4(\nu)\geq1$ and $\underline{\widehat{\varepsilon}}_2(\nu;+\infty)-1=-1$.

$(\widetilde{f})$ If $\breve{\varepsilon}_1(\nu)\leq\breve{\varepsilon}_2(\nu)$ and $\breve{\varepsilon}_3(\nu)<\breve{\varepsilon}_4(\nu)$, then we have 	
\ben
\underline{\widehat{\varepsilon}}_2(\nu;+\infty)\geq\underline{\widehat{\varepsilon}}_1(\nu;+\infty)+1\geq1;\quad\quad \underline{\widehat{\varepsilon}}_4(\nu;+\infty)\geq\underline{\widehat{\varepsilon}}_3(\nu;+\infty)\geq0.
\een
Then $\underline{\widehat{\varepsilon}}_4(\nu;+\infty)=\underline{\widehat{\varepsilon}}_3(\nu;+\infty)=0.$ Now we have Equations \eqref{criteria1}, \eqref{T0-diagonal--},  \eqref{T0even-antidiagonal--} by the  assumption. 

Since $\underline{\widehat{\varepsilon}}_2(\nu;+\infty)\geq1$, then $\nu_0\geq3$. It follows from Equations \eqref{criteria1}, \eqref{T0-diagonal--},  \eqref{T0even-antidiagonal--} for $k>0$ large  enough
\ben
\min\{\breve{\varepsilon}_3(\nu)-1, \breve{\varepsilon}_1(\nu)-1\}=\min\{\underline{\widehat{\varepsilon}}_4(\nu;+\infty)-1,\breve{\varepsilon}_2(\nu)-1\}
\een
which is a contradiction due to $\breve{\varepsilon}_1(\nu),\breve{\varepsilon}_2(\nu),\breve{\varepsilon}_3(\nu)\geq1$ and $\underline{\widehat{\varepsilon}}_4(\nu;+\infty)-1=-1$.

$(\widetilde{g})$ If $\breve{\varepsilon}_1(\nu)\leq\breve{\varepsilon}_2(\nu)$ and $\breve{\varepsilon}_3(\nu)\geq\breve{\varepsilon}_4(\nu)$, then we have 
\ben
\underline{\widehat{\varepsilon}}_2(\nu;+\infty)\geq\underline{\widehat{\varepsilon}}_1(\nu;+\infty)+1\geq1;\quad\quad \underline{\widehat{\varepsilon}}_3(\nu;+\infty)\geq\underline{\widehat{\varepsilon}}_4(\nu;+\infty)+1\geq1.
\een
Then $\underline{\widehat{\varepsilon}}_4(\nu;+\infty)=\underline{\widehat{\varepsilon}}_1(\nu;+\infty)=0$ and $\nu_0\geq3$. Now we have Equations \eqref{criteria1}, \eqref{T0-diagonal-+},  \eqref{T0even-antidiagonal-+}. 

If $\frac{\nu_0-1}{2}<\breve{\varepsilon}_2(\nu)-\breve{\varepsilon}_1(\nu)$, it follows from Equations \eqref{criteria1}, \eqref{T0-diagonal-+},  \eqref{T0even-antidiagonal-+}  for $k=1$ that 
$\breve{\varepsilon}_2(\nu)=\breve{\varepsilon}_3(\nu)$. For $\frac{\nu_0+1}{2}\leq k\leq\breve{\varepsilon}_2(\nu)-\breve{\varepsilon}_1(\nu)$, one can show that $\frac{\nu_0+1}{2}=\breve{\varepsilon}_2(\nu)-\breve{\varepsilon}_1(\nu)$ and $\underline{\widehat{\varepsilon}}_3(\nu;+\infty)=\breve{\varepsilon}_1(\nu)$. Then $\frac{\nu_0+1}{2}=\breve{\varepsilon}_3(\nu)-\underline{\widehat{\varepsilon}}_3(\nu;+\infty)=\frac{\nu_0-1}{2}$, which is a contradiction.

If $\frac{\nu_0-1}{2}>\breve{\varepsilon}_2(\nu)-\breve{\varepsilon}_1(\nu)=0$, it follows from Equations \eqref{criteria1}, \eqref{T0-diagonal-+},  \eqref{T0even-antidiagonal-+}  for $k>0$ large enough that $\underline{\widehat{\varepsilon}}_3(\nu;+\infty)\geq\breve{\varepsilon}_2(\nu)$. Combined with $\breve{\varepsilon}_2(\nu)\geq\underline{\widehat{\varepsilon}}_2(\nu;+\infty)\geq1$,  we have $\nu^0\geq3$. \\If $\breve{\varepsilon}_3(\nu)-\breve{\varepsilon}_4(\nu)\geq1$,  it follows from Equations \eqref{criteria1}, \eqref{T0-diagonal-+},  \eqref{T0even-antidiagonal-+}  for $k=-1$  that
$\breve{\varepsilon}_2(\nu)=\breve{\varepsilon}_3(\nu)$, which contradicts $\breve{\varepsilon}_3(\nu)>\underline{\widehat{\varepsilon}}_3(\nu;+\infty)\geq\breve{\varepsilon}_2(\nu)$.\\
 If $\breve{\varepsilon}_3(\nu)-\breve{\varepsilon}_4(\nu)=0$, then $\underline{\widehat{\varepsilon}}_3(\nu;+\infty)=1$ which contradicts 
$\underline{\widehat{\varepsilon}}_3(\nu;+\infty)\geq\breve{\varepsilon}_2(\nu)=\breve{\varepsilon}_1(\nu)=\frac{\nu^0+1}{2}\geq2$.

If $\frac{\nu_0-1}{2}>\breve{\varepsilon}_2(\nu)-\breve{\varepsilon}_1(\nu)>0$,  it follows from Equations \eqref{criteria1}, \eqref{T0-diagonal-+},  \eqref{T0even-antidiagonal-+}  for $k=1$ and $\breve{\varepsilon}_2(\nu)-\breve{\varepsilon}_1(\nu)+1\leq k\leq\frac{\nu_0-1}{2}$ that $\breve{\varepsilon}_2(\nu)=\breve{\varepsilon}_3(\nu)$ and $\underline{\widehat{\varepsilon}}_2(\nu;+\infty)=\frac{\nu_0-1}{2}$. And for $k<0$ small enough, we have $\underline{\widehat{\varepsilon}}_2(\nu;+\infty)=\breve{\varepsilon}_4(\nu)=\frac{\nu_0+1}{2}$. This leads to a contradiction.

If $\breve{\varepsilon}_2(\nu)-\breve{\varepsilon}_1(\nu)=\frac{\nu_0-1}{2}$, it follows from Equations \eqref{criteria1}, \eqref{T0-diagonal-+},  \eqref{T0even-antidiagonal-+}  for $k=1$ and $k\geq\frac{\nu_0+1}{2}$ that $\breve{\varepsilon}_2(\nu)=\breve{\varepsilon}_3(\nu)$ and $\underline{\widehat{\varepsilon}}_3(\nu;+\infty)=\breve{\varepsilon}_1(\nu)=\frac{\nu^0+1}{2}$. 
%And for $k<0$ small enough, we have $\underline{\widehat{\varepsilon}}_2(\nu;+\infty)=\breve{\varepsilon}_4(\nu)=\frac{\nu_0+1}{2}$. 
Now we have $\frac{\nu^0+1}{2}=\underline{\widehat{\varepsilon}}_3(\nu;+\infty)
\leq\underline{\rho}_{2}(\nu)=\underline{\varepsilon}_1(\nu;+\infty)\leq\frac{\nu^0-1}{2}$ by Remark \ref{bounded}, which is  a contradiction.

$(\widetilde{h})$ If $\breve{\varepsilon}_1(\nu)>\breve{\varepsilon}_2(\nu)$ and $\breve{\varepsilon}_3(\nu)<\breve{\varepsilon}_4(\nu)$, then we have 
\ben
\underline{\widehat{\varepsilon}}_1(\nu;+\infty)\geq\underline{\widehat{\varepsilon}}_2(\nu;+\infty)\geq0;\quad\quad \underline{\widehat{\varepsilon}}_4(\nu;+\infty)\geq\underline{\widehat{\varepsilon}}_3(\nu;+\infty)\geq0.
\een
Now we have Equations  \eqref{criteria1}, \eqref{T0-diagonal+-},  \eqref{T0even-antidiagonal+-} by the assumption.

If $\breve{\varepsilon}_1(\nu)-\breve{\varepsilon}_2(\nu)>\frac{\nu^0+1}{2}$, then $\underline{\widehat{\varepsilon}}_1(\nu;+\infty)>\breve{\varepsilon}_2(\nu)$ and hence $\underline{\widehat{\varepsilon}}_3(\nu;+\infty)=0$. It follows from Equations  \eqref{criteria1}, \eqref{T0-diagonal+-},  \eqref{T0even-antidiagonal+-}  for $-(\breve{\varepsilon}_1(\nu)-\breve{\varepsilon}_2(\nu))\leq k\leq-\frac{\nu^0+1}{2}$ that $\breve{\varepsilon}_2(\nu)\geq\breve{\varepsilon}_4(\nu)$. By Remark \ref{bounded}, we have $\frac{\nu_0-1}{2}\geq\underline{\varepsilon}_3(\nu;+\infty)=\underline{\rho}_{2}(\nu)\geq\underline{\widehat{\varepsilon}}_1(\nu;+\infty)>\breve{\varepsilon}_2(\nu)\geq\breve{\varepsilon}_4(\nu)\geq\frac{\nu_0+1}{2}$
, which is a contradiction.

If $\breve{\varepsilon}_1(\nu)-\breve{\varepsilon}_2(\nu)\leq \frac{\nu^0-1}{2}$, then $\breve{\varepsilon}_2(\nu)-1\geq\underline{\widehat{\varepsilon}}_1(\nu;+\infty)$. It follows from Equations  \eqref{criteria1}, \eqref{T0-diagonal+-},  \eqref{T0even-antidiagonal+-}  for $k<0$ small enough that  $\underline{\widehat{\varepsilon}}_1(\nu;+\infty)\geq\breve{\varepsilon}_4(\nu)\geq1$, which implies $\underline{\widehat{\varepsilon}}_3(\nu;+\infty)=0$ and $\nu_0\geq3$.
For $k>0$ large enough, one can show $\breve{\varepsilon}_3(\nu)=\underline{\widehat{\varepsilon}}_4(\nu;+\infty)$. Now by Remark \ref{bounded}, we have  $\frac{\nu_0-1}{2}\geq\underline{\varepsilon}_3(\nu;+\infty)=\underline{\rho}_{2}(\nu)\geq\underline{\widehat{\varepsilon}}_1(\nu;+\infty)\geq\breve{\varepsilon}_4(\nu)=\underline{\widehat{\varepsilon}}_4(\nu;+\infty)+\frac{\nu_0+1}{2}=\breve{\varepsilon}_3(\nu)+\frac{\nu_0+1}{2}=\nu_0$, which is a contradiction.

If $\breve{\varepsilon}_1(\nu)-\breve{\varepsilon}_2(\nu)=\frac{\nu^0+1}{2}$, then $\underline{\widehat{\varepsilon}}_1(\nu;+\infty)=\breve{\varepsilon}_2(\nu)$. We will show $\breve{\varepsilon}_4(\nu)-\breve{\varepsilon}_3(\nu)= \frac{\nu_0+1}{2}$ as follows.
 If $\breve{\varepsilon}_4(\nu)-\breve{\varepsilon}_3(\nu)\leq \frac{\nu_0-1}{2}$, then $\breve{\varepsilon}_3(\nu)-1\geq\underline{\widehat{\varepsilon}}_4(\nu;+\infty)$ and $\nu_0\geq3$. It follows from  \eqref{criteria1}, \eqref{T0-diagonal+-},  \eqref{T0even-antidiagonal+-} for $k>0$ large enough that $\underline{\widehat{\varepsilon}}_4(\nu;+\infty)\geq\breve{\varepsilon}_1(\nu)$. Now we have $\underline{\rho}_{1}(\nu)-\underline{\varepsilon}_4(\nu;+\infty)=\underline{\widehat{\varepsilon}}_4(\nu;+\infty)\geq\breve{\varepsilon}_1(\nu)=\breve{\varepsilon}_2(\nu)+\frac{\nu^0+1}{2}=\underline{\widehat{\varepsilon}}_2(\nu;+\infty)+\nu^0=\underline{\rho}_{1}(\nu)-\underline{\varepsilon}_2(\nu;+\infty)+\nu^0$. Then $\underline{\varepsilon}_2(\nu;+\infty)\geq\underline{\varepsilon}_4(\nu;+\infty)+\nu^0\geq\nu^0$, which contradicts $\underline{\varepsilon}_2(\nu;+\infty)\leq\frac{\nu^0-1}{2}$ by Remark \ref{bounded}. If $\breve{\varepsilon}_4(\nu)-\breve{\varepsilon}_3(\nu)> \frac{\nu_0+1}{2}$, then $\breve{\varepsilon}_3(\nu)<\underline{\widehat{\varepsilon}}_4(\nu;+\infty)$ and hence $\underline{\widehat{\varepsilon}}_2(\nu;+\infty)=0$. It follows from Equations  \eqref{criteria1}, \eqref{T0-diagonal+-},  \eqref{T0even-antidiagonal+-} for $k>0$ large enough that $\breve{\varepsilon}_3(\nu)\geq\breve{\varepsilon}_1(\nu)$. By Remark \ref{bounded}, we have $\frac{\nu^0-1}{2}\geq\underline{\varepsilon}_2(\nu;+\infty)=\underline{\rho}_{1}(\nu)\geq\underline{\widehat{\varepsilon}}_4(\nu;+\infty)>\breve{\varepsilon}_3(\nu)\geq\breve{\varepsilon}_1(\nu)=\breve{\varepsilon}_2(\nu)+\frac{\nu^0+1}{2}=\nu^0$
 , which is a contradiction. Then we have $\breve{\varepsilon}_4(\nu)-\breve{\varepsilon}_3(\nu)= \frac{\nu_0+1}{2}$ and hence $\underline{\widehat{\varepsilon}}_4(\nu;+\infty)=\breve{\varepsilon}_3(\nu)$. Since $\underline{\rho}_1(\nu)=\max\left\{\underline{\varepsilon}_2(\nu;+\infty),\; \underline{\varepsilon}_4(\nu;+\infty)\right\}$ and $\underline{\varepsilon}_2(\nu;+\infty),\; \underline{\varepsilon}_4(\nu;+\infty)\geq0$, then $\underline{\rho}_1(\nu)\leq\underline{\varepsilon}_2(\nu;+\infty)+ \underline{\varepsilon}_4(\nu;+\infty)$. Similarly, we have $\underline{\rho}_2(\nu)\leq\underline{\varepsilon}_1(\nu;+\infty)+ \underline{\varepsilon}_3(\nu;+\infty)$. Then we have 
\ben
&&\frac{\nu^0-1}{2}\leq\breve{\varepsilon}_2(\nu)=\underline{\widehat{\varepsilon}}_1(\nu;+\infty)=\underline{\rho}_2(\nu)-\underline{\varepsilon}_1(\nu;+\infty)\leq\underline{\varepsilon}_3(\nu;+\infty)\leq\frac{\nu_0-1}{2},\\
&&\frac{\nu_0-1}{2}\leq\breve{\varepsilon}_3(\nu)=\underline{\widehat{\varepsilon}}_4(\nu;+\infty)=\underline{\rho}_1(\nu)-\underline{\varepsilon}_4(\nu;+\infty)\leq\underline{\varepsilon}_2(\nu;+\infty)\leq\frac{\nu^0-1}{2},
\een
by Remark \ref{bounded}. Then we have
\ben
\left\{
\begin{aligned}
	&\underline{\varepsilon}_1(\nu;+\infty)=0,  \\
	&\underline{\varepsilon}_2(\nu;+\infty)=\frac{\nu^0-1}{2}, \\
	&\underline{\varepsilon}_3(\nu;+\infty)=\frac{\nu_0-1}{2},\\
	&\underline{\varepsilon}_4(\nu;+\infty)=0,\\
	&\nu_0=\nu^0.
\end{aligned}
\right. &\Longleftrightarrow&	\left\{
\begin{aligned}
	&\underline{\varepsilon}_1(\nu;+\infty)=0,  \\
	&\underline{\varepsilon}_2(\nu;\flat-1)=\flat, \\
	&\underline{\varepsilon}_3(\nu;\flat)=\flat,\\
	&\underline{\varepsilon}_4(\nu;+\infty)=0.
\end{aligned}
\right. \;\;\forall\;\;1\leq \flat\leq\frac{\nu^0-1}{2}=\frac{\nu_0-1}{2}
\een
which is equivalent to 
\bea\label{odd-equivalence}
\left\{
\begin{aligned}
	&\underline{\nu^\prime}(2t)=-1,   \;\;\;\;\;\; \quad \;\; t\geq 0\\
	&\underline{\nu^\prime}(2t+1)=1,\;\;\;\;\;\;\;\;\, 0\leq t\leq \frac{\nu^0-3}{2}\\
	&\underline{\nu^\prime}(2t+1)=-1,  \;\,\quad \; t\geq \frac{\nu^0-1}{2}\\
	&\underline{\nu^\prime}(-2t)=-1,\,\quad\quad\; 1\leq t\leq \frac{\nu_0-1}{2}\\
	&\underline{\nu^\prime}(-2t)=1,\;\;\;\;\, \quad\quad\; t\geq \frac{\nu_0+1}{2}\\
	&\underline{\nu^\prime}(-2t+1)=1, \quad\quad  t\geq 1\\
	&\nu_0=\nu^0
\end{aligned}
\right.\;\;\;
\Longleftrightarrow \nu=(m,m-1,\cdots,2,1)
\eea
where $m=\nu_0=\nu^0$ is the length of $\nu$. Notice that  Equation \eqref{criteria1} is satisfied in this case.

Now the proof is completed.
\end{proof}

\begin{proposition}\label{uniqueness-symmetric restricted area}
	Let $\nu\neq\emptyset$ be a partition. Then we have
	\ben
	\bigcup_{k\in\mathbb{Z}}\left(\widetilde{\mathcal{T}}_{k}(\nu)\right)^c=\bigcup_{k\in\mathbb{Z}}\left(\mathcal{T}_{k}(\nu)\right)^c\Longleftrightarrow\nu=(m,m-1,\cdots,2,1),
	\een
	where $m\in\mathbb{Z}_{\geq1}$ is the length of $\nu$.
\end{proposition}
\begin{proof}
	 By Lemma \ref{antidiagonal-diagonal}, we have 
	 \ben
	 	\bigcup_{k\in\mathbb{Z}}\left(\widetilde{\mathcal{T}}_{k}(\nu)\right)^c=\bigcup_{k\in\mathbb{Z}}\left(\mathcal{T}_{k}(\nu)\right)^c\Longleftrightarrow\left\{
	 \begin{aligned}
	 	&	\bigcup_{k\in\mathbb{Z}}\left(\widetilde{\mathcal{T}}_{2k}(\nu)\right)^c=\bigcup_{k\in\mathbb{Z}}\left(\mathcal{T}_{2k}(\nu)\right)^c,  \\
	 	&	\bigcup_{k\in\mathbb{Z}}\left(\widetilde{\mathcal{T}}_{2k-1}(\nu)\right)^c=\bigcup_{k\in\mathbb{Z}}\left(\mathcal{T}_{2k-1}(\nu)\right)^c.
	 \end{aligned}
	 \right.
	 \een		
Now it follows from Lemmas \ref{PT-antidiagonal-diagonal}, \ref{T-equal-1} and \ref{T-equal-2}.
\end{proof}
\begin{remark}\label{0-slice}
In the proof of Lemmas \ref{T-equal-1} and \ref{T-equal-2}, combined with Lemma  \ref{PT-antidiagonal-diagonal}, we actually show 
\ben
\left(\mathcal{T}_{0}(\nu)\right)^c=\mathcal{T}_{0}(\emptyset)\bigcap\left(\bigcup_{k\in\mathbb{Z}}\left(\widetilde{\mathcal{T}}_{2k}(\nu)\right)^c\right)\Longleftrightarrow \nu=(m,m-1,\cdots,2,1).
\een
\end{remark}
Now we have 
\begin{lemma}\label{antidiagonal-diagonal-restriction-unique1}
	Assume  $\nu=(m,m-1,\cdots,2,1)$ with $m\in\mathbb{Z}_{\geq1}$. Then we  have $\widetilde{\mathfrak{P}}(\nu)=\mathfrak{P}(\nu)$.
\end{lemma}
\begin{proof}
 If  $\pi\in\widetilde{\mathfrak{P}}(\nu)$, it follows from the assumption, Lemma \ref{restricted area1} and Proposition \ref{uniqueness-symmetric restricted area} that
\ben
 \pi=\bigcup_{k\in\mathbb{Z}}\widetilde{\pi}_k\subseteq\bigcup_{k\in\mathbb{Z}}\left(\widetilde{\mathcal{T}}_{k}(\nu)\right)^c=\bigcup_{k\in\mathbb{Z}}\left(\mathcal{T}_{k}(\nu)\right)^c.
\een
Since $ \pi=\bigcup\limits_{k\in\mathbb{Z}}\pi_k$, then  for any $k\in\mathbb{Z}$, we have	$\pi_k\subseteq\left(\mathcal{T}_{k}(\nu)\right)^c$. 
When $\nu=(m,m-1,\cdots,2,1)$, we have
\ben
&&\mathcal{T}_{-\nu^0}(\nu)=\mathcal{S}_{-\nu^0}(\nu)=\left\{
\begin{aligned}
	&\left\{ \mathbf{S}_{-\nu^0}(i,j)\,\bigg|\,i\geq\frac{m}{2},\; j\geq 0 \right\}, \;\;\;\;\;\;\;\;\;\;\;  \mbox{if  $\nu^0=m\equiv0 \mbox{ (mod 2)}$},  \\
	&\left\{ \mathbf{S}_{-\nu^0}(i,j)\,\bigg|\,i\geq0,\; j\geq \frac{m-1}{2} \right\}, \;\;\;\;\;  \mbox{if  $\nu^0=m\equiv1 \mbox{ (mod 2)}$},  
\end{aligned}
\right.\\
&&\mathcal{T}_{\nu_0}(\nu)=\mathcal{S}_{\nu_0}(\nu)=\left\{
\begin{aligned}
	&\left\{ \mathbf{S}_{\nu_0}(i,j)\,\bigg|\,i\geq0,\; j\geq \frac{m}{2} \right\}, \;\;\;\;\;\;\;\;\;\;\;  \mbox{if  $\nu_0=m\equiv0 \mbox{ (mod 2)}$},  \\
	&\left\{ \mathbf{S}_{\nu_0}(i,j)\,\bigg|\,i\geq\frac{m-1}{2},\; j\geq 0 \right\}, \;\;\;\;\;  \mbox{if  $\nu_0=m\equiv1 \mbox{ (mod 2)}$}.  
\end{aligned}
\right.
\een
Then we have 
\ben
&& \pi_{-\nu^0}\subseteq\left(\mathcal{T}_{-\nu^0}(\nu)\right)^c=\left(\mathcal{S}_{-\nu^0}(\nu)\right)^c\Longrightarrow \pi_{-\nu^0}\cap\mathcal{S}_{-\nu^0}(\nu)=\emptyset, \\
&&\pi_{\nu_0}\subseteq\left(\mathcal{T}_{\nu_0}(\nu)\right)^c=\left(\mathcal{S}_{\nu_0}(\nu)\right)^c\Longrightarrow \pi_{\nu_0}\cap\mathcal{S}_{\nu_0}(\nu)=\emptyset.
\een
This implies that $\pi\in\mathfrak{P}(\nu)$. Then we have $\widetilde{\mathfrak{P}}(\nu)\subseteq\mathfrak{P}(\nu)$. Similarly, we also have $\mathfrak{P}(\nu)\subseteq\widetilde{\mathfrak{P}}(\nu)$.

Now the proof is completed.
\end{proof}
Conversely, we have 
\begin{lemma}\label{antidiagonal-diagonal-restriction-unique2}
	Let $\nu\neq\emptyset$ be a  partition. If $\widetilde{\mathfrak{P}}(\nu)=\mathfrak{P}(\nu)$,  then  $\nu=(m,m-1,\cdots,2,1)$ with $m\in\mathbb{Z}_{\geq1}$.
\end{lemma}
\begin{proof}
If $\nu\neq(m,m-1,\cdots,2,1)$ where $m\in\mathbb{Z}_{\geq1}$, then by Remark \ref{0-slice} one  has
\ben
\left(\mathcal{T}_{0}(\nu)\right)^c\neq\mathcal{T}_{0}(\emptyset)\bigcap\left(\bigcup_{k\in\mathbb{Z}}\left(\widetilde{\mathcal{T}}_{2k}(\nu)\right)^c\right).
\een
Then there are two possible cases as follows.

$(1)$ There is a brick $[B]$ such that $[B]\in\left(\mathcal{T}_{0}(\nu)\right)^c$ and $[B]\notin\mathcal{T}_{0}(\emptyset)\bigcap\left(\bigcup\limits_{k\in\mathbb{Z}}\left(\widetilde{\mathcal{T}}_{2k}(\nu)\right)^c\right)$.

Assume   $[B]= \mathbf{S}_{0}(i_0,j_0)$ where $i_0, j_0\in\mathbb{Z}_{\geq0}$. Since $[B]\in\mathcal{T}_{0}(\emptyset)$, then $[B]\notin\bigcup\limits_{k\in\mathbb{Z}}\left(\widetilde{\mathcal{T}}_{2k}(\nu)\right)^c$. Now we  construct a set of bricks $\pi=\bigcup\limits_{k\in\mathbb{Z}}\eta_k$  where for any $k\in\mathbb{Z}$,
\ben
&&\eta_{2k}=
\left\{ \mathbf{S}_{2k}(i,j)\,\bigg|\,0\leq i\leq i_0-|k|, \; 0\leq j\leq j_0-|k| \right\}
%=
%\left\{
%\begin{aligned}
%	&\left\{ \mathbf{S}_{2k}(i,j)\,\bigg|\,0\leq i\leq i_0+k, \; 0\leq j\leq j_0+k \right\}, \;\;\;\;\;\;\;\;\;\;\;  \mbox{if  $k\leq0$},  \\
%	&\left\{ \mathbf{S}_{2k}(i,j)\,\bigg|\,0\leq i\leq i_0-k, \; 0\leq j\leq j_0-k \right\}, \;\;\;\;\;\;\;\;\;\;\;  \mbox{if  $k>0$},   
%\end{aligned}
%\right.
\\
&&\eta_{2k-1}=
\left\{ \mathbf{S}_{2k-1}(i,j)\,\bigg|\,0\leq i\leq i_0-|k|, \; 0\leq j\leq j_0-|k-1| \right\}.
%=\left\{
%\begin{aligned}
%	&\left\{ \mathbf{S}_{2k-1}(i,j)\,\bigg|\,0\leq i\leq i_0+k, \; 0\leq j\leq j_0+k-1 \right\}, \;\;\;\;\;\;\;\;\;\;\;  \mbox{if  $k\leq0$},  \\
%	&\left\{ \mathbf{S}_{2k-1}(i,j)\,\bigg|\,0\leq i\leq i_0-k, \; 0\leq j\leq j_0-k+1 \right\}, \;\;\;\;\;\;\;\;\;\;\;  \mbox{if  $k>0$},   
%\end{aligned}
%\right.
\een
It is easy to show that $\pi\in\mathfrak{P}$ and  $\pi_0=\eta_0\subseteq\left(\mathcal{T}_{0}(\nu)\right)^c$. And we have 
\ben
&&\pi_{-\nu^0}=\eta_{-\nu^0}=\left\{ \mathbf{S}_{-\nu^0}(i,j)\,\bigg|\,0\leq i\leq i_0-\left\lfloor\frac{\nu^0}{2}\right\rfloor, \; 0\leq j\leq j_0-\left\lceil\frac{\nu^0}{2}\right\rceil \right\},\\
&&\pi_{\nu_0}=\eta_{\nu_0}=\left\{ \mathbf{S}_{\nu_0}(i,j)\,\bigg|\,0\leq i\leq i_0-\left\lceil\frac{\nu_0}{2}\right\rceil, \; 0\leq j\leq j_0-\left\lfloor\frac{\nu_0}{2}\right\rfloor \right\}.
\een
Since $\pi_0=\eta_0\subseteq\left(\mathcal{T}_{0}(\nu)\right)^c\subseteq\left\{ \mathbf{S}_{0}(i,j)\,\Bigg|\, \begin{aligned}
&i\geq\breve{\varepsilon}_2(\nu) \\
&j\geq\breve{\varepsilon}_1(\nu)
\end{aligned}\right\}^c$, then we have $0\leq i_0<\breve{\varepsilon}_2(\nu)$ or $0\leq j_0<\breve{\varepsilon}_1(\nu)$. 
This implies that $\pi_{-\nu^0}\cap \underline{\mathcal{S}}_{-\nu^0}(\nu)=\emptyset$ by \eqref{restricted area}. Similarly, we have 
$\pi_{\nu_0}\cap \underline{\mathcal{S}}_{\nu_0}(\nu)=\emptyset$. Then $\pi\in\mathfrak{P}(\nu)=\widetilde{\mathfrak{P}}(\nu)$. By Lemma 
\ref{restricted area1}, we have $[B]\in\pi=\bigcup\limits_{k\in\mathbb{Z}}	\widetilde{\pi}_k=\bigcup\limits_{k\in\mathbb{Z}}\left(\widetilde{\mathcal{T}}_{k}(\nu)\right)^c$. In addition, by using Lemma  \ref{diagonal-antidiagonal} for $[B]= \mathbf{S}_{0}(i_0,j_0)$, we have  $[B]\in\bigcup\limits_{k\in\mathbb{Z}}\left(\widetilde{\mathcal{T}}_{2k}(\nu)\right)^c$ which leads to a contradiction.

$(2)$ There is a brick $[B]$ such that $[B]\in\mathcal{T}_{0}(\emptyset)\bigcap\left(\bigcup\limits_{k\in\mathbb{Z}}\left(\widetilde{\mathcal{T}}_{2k}(\nu)\right)^c\right)$ and $[B]\notin\left(\mathcal{T}_{0}(\nu)\right)^c$.

Now  $[B]\in\mathcal{T}_{0}(\emptyset)$ and $[B]\in\bigcup\limits_{k\in\mathbb{Z}}\left(\widetilde{\mathcal{T}}_{2k}(\nu)\right)^c$. Then there exists $k_0\in\mathbb{Z}$ such that $[B]\in\left(\widetilde{\mathcal{T}}_{2k_0}(\nu)\right)^c$. Assume $[B]=\widetilde{\mathbf{S}}_{2k_0}(i_{k_0},j_{k_0})$ where $i_{k_0},j_{k_0}\in\mathbb{Z}_{\geq0}$. There are 4 cases: $(i)$ $2k_0\geq\nu_0$; $(ii)$ $0\leq2k_0<\nu_0$; $(iii)$ $-\nu^0\leq2k_0<0$; $(iv)$ $2k_0<-\nu^0$. We will consider the first two cases, the other cases are similar.

$(i)$ If $2k_0\geq\nu_0$,  we have $\left(\widetilde{\mathcal{T}}_{2k_0}(\nu)\right)^c=\left\{ \widetilde{\mathbf{S}}_{2k_0}(i,j)\,\Bigg|\, \begin{aligned}
&i\geq\underline{\widehat{\varepsilon}}_4(\nu;+\infty) \\
&j\geq\underline{\widehat{\varepsilon}}_3(\nu;+\infty)
\end{aligned}\right\}^c \bigcap  \left\{ \widetilde{\mathbf{S}}_{2k_0}(i,j)\,\Bigg|\, \begin{aligned}
&i\geq\breve{\varepsilon}_2(\nu) \\
&j\geq\breve{\varepsilon}_1(\nu)
\end{aligned}\right\}^c$.  We construct a set of bricks $\pi=\bigcup\limits_{k\in\mathbb{Z}}\eta_k$ where 
\ben
&&\eta_{2k}=\left\{ \widetilde{\mathbf{S}}_{2k}(i,j)\,\bigg|\,0\leq i\leq i_{k_0}-k+k_0, \; 0\leq j\leq j_{k_0}-k+k_0 
\right\},\;\;\;\; \mbox{ if $k> k_0$},\\
&&\eta_{2k-1}=\left\{ \widetilde{\mathbf{S}}_{2k-1}(i,j)\,\bigg|\,0\leq i\leq i_{k_0}-k+k_0, \; 0\leq j\leq j_{k_0}-k+k_0 +1
\right\},\;\;\;\; \mbox{ if $k> k_0$},\\
&&\eta_{k}=\left\{ \widetilde{\mathbf{S}}_{k}(i,j)\,\bigg|\,0\leq i\leq i_{k_0}, \; 0\leq j\leq j_{k_0}
\right\},\;\;\;\; \mbox{ if $0\leq k\leq 2k_0$},\\
&&\eta_{2k}=
\left\{ \widetilde{\mathbf{S}}_{2k}(i,j)\,\bigg|\,0\leq i\leq i_{k_0}+k, \; 0\leq j\leq j_{k_0}+k \right\},\;\;\;\;  \mbox{ if $ k<0$},\\
&&\eta_{2k-1}=
\left\{ \widetilde{\mathbf{S}}_{2k-1}(i,j)\,\bigg|\,0\leq i\leq  i_{k_0}+k, \; 0\leq j\leq j_{k_0}+k-1 \right\}. \;\;\;\;  \mbox{ if $ k\leq0$}.
\een
One can show that $\pi\in\mathfrak{P}$.  
Since $\widetilde{\pi}_{2k_0}=\eta_{2k_0}\subseteq\left(\widetilde{\mathcal{T}}_{2k_0}(\nu)\right)^c$ and  $\widetilde{\pi}_{\nu_0}=\eta_{\nu_0}$, then $\widetilde{\pi}_{\nu_0}\cap \underline{\widetilde{\mathcal{S}}}_{\nu_0}(\nu)=\emptyset$ and we have $0\leq i_{k_0}<\breve{\varepsilon}_2(\nu)$ or $0\leq j_{k_0}<\breve{\varepsilon}_1(\nu)$. This implies $\widetilde{\pi}_{-\nu^0}\cap \underline{\widetilde{\mathcal{S}}}_{-\nu^0}(\nu)=\emptyset$. Then $\pi\in\widetilde{\mathfrak{P}}(\nu)=\mathfrak{P}(\nu)$. By Lemma 
\ref{restricted area1}, we have $[B]\in\pi=\bigcup\limits_{k\in\mathbb{Z}}	\pi_k\subseteq\bigcup\limits_{k\in\mathbb{Z}}\left(\mathcal{T}_{k}(\nu)\right)^c$. Combined with  $[B]\in\mathcal{T}_{0}(\emptyset)$, we have  $[B]\in\mathcal{T}_{0}(\emptyset)\cap\left(\bigcup\limits_{k\in\mathbb{Z}}\left(\mathcal{T}_{k}(\nu)\right)^c\right)=\left(\mathcal{T}_{0}(\nu)\right)^c$, which is a contradiction.

$(ii)$  If $0\leq2k_0<\nu_0$, we have 
$\left(\widetilde{\mathcal{T}}_{2k_0}(\nu)\right)^c=\left\{ \widetilde{\mathbf{S}}_{2k_0}(i,j)\,\Bigg|\, \begin{aligned}
&i\geq\breve{\varepsilon}_4(\nu)-k_0 \\
&j\geq\breve{\varepsilon}_3(\nu)-k_0
\end{aligned}\right\}^c \bigcap  \left\{ \widetilde{\mathbf{S}}_{2k_0}(i,j)\,\Bigg|\, \begin{aligned}
&i\geq\breve{\varepsilon}_2(\nu) \\
&j\geq\breve{\varepsilon}_1(\nu)
\end{aligned}\right\}^c$.
Here we construct the same set of bricks $\pi=\bigcup\limits_{k\in\mathbb{Z}}\eta_k$ in $(i)$. As above, one can show that $\pi\in\mathfrak{P}$ with $\widetilde{\pi}_{2k_0}=\eta_{2k_0}\subseteq\left(\widetilde{\mathcal{T}}_{2k_0}(\nu)\right)^c$ and $\widetilde{\pi}_{-\nu^0}\cap \underline{\widetilde{\mathcal{S}}}_{-\nu^0}(\nu)=\emptyset$. And we have $0\leq i_{k_0}<\breve{\varepsilon}_4(\nu)-k_0$ or $0\leq j_{k_0}<\breve{\varepsilon}_3(\nu)-k_0$. Hence  $\widetilde{\pi}_{\nu_0}\cap \underline{\widetilde{\mathcal{S}}}_{\nu_0}(\nu)=\emptyset$ follows from
\ben
\widetilde{\pi}_{\nu_0}=\eta_{\nu_0}=\left\{ \mathbf{S}_{\nu_0}(i,j)\,\bigg|\,0\leq i\leq i_{k_0}-\left\lceil\frac{\nu_0}{2}\right\rceil+k_0, \; 0\leq j\leq j_{k_0}-\left\lfloor\frac{\nu_0}{2}\right\rfloor+k_0 \right\}.
\een 
Now we have  $\pi\in\widetilde{\mathfrak{P}}(\nu)=\mathfrak{P}(\nu)$ which leads to a contradiction as in $(i)$.

Now the proof is completed.
\end{proof}
In summary, we have
\begin{proposition}\label{unique reverse symmetric interlacing}
	Let $\nu\neq\emptyset$ be a  partition. Then  $\underline{\widetilde{\bm{\wp}}}_{\pi}(\nu)=\underline{\bm{\wp}}_{\pi}(\nu)$ with $\underline{\bm{\wp}}_{\pi}(\nu)_{-\nu^0}=\underline{\bm{\wp}}_{\pi}(\nu)_{\nu_0}=\emptyset$ holds for any  $\pi\in \widetilde{\mathfrak{P}}(\nu)$  if and only if $\nu=(m,m-1,\cdots,2,1)$ where $m$ is the length of $\nu$.
\end{proposition}
\begin{proof}
Since 	$\nu=(m,m-1,\cdots,2,1)$ is of the form \eqref{presymmetry1} with $l_0=0$, $l_1=l_2=\frac{m}{2}$ if $m$ is even, or of the form \eqref{presymmetry2} with $m=2l+1$ if $m$ is odd,
 the proof follows from Proposition \ref{S-symmetry} and Lemma \ref{antidiagonal-diagonal-restriction-unique1}. 

Conversely,  by the  assumption we have $\widetilde{\mathfrak{P}}(\nu)\subseteq\mathfrak{P}(\nu)$. From  the definition of $\widetilde{\mathfrak{P}}(\nu)$ and $\mathfrak{P}(\nu)$ for a fixed partition $\nu$, since we have the same antidiagonal-diagonal correspondence in Lemmas \ref{antidiagonal-diagonal} and \ref{diagonal-antidiagonal},
together with comparing  the definitions of  $\underline{\widetilde{\mathcal{S}}}_{k}(\nu)$ and $\underline{\mathcal{S}}_{k}(\nu)$, one should also have $\mathfrak{P}(\nu)\subseteq\widetilde{\mathfrak{P}}(\nu)$. Then we have $\widetilde{\mathfrak{P}}(\nu)=\mathfrak{P}(\nu)$ and hence the proof is completed by Lemma \ref{antidiagonal-diagonal-restriction-unique2}.
\end{proof}	

%\begin{proposition}
%	Let $\nu\neq\emptyset$ be a  partition. Then  $\underline{\widetilde{\bm{\wp}}}_{\pi}(\nu)=\underline{\bm{\wp}}_{\pi}(\nu)$ with $\widetilde{\mathfrak{P}}(\nu)=\mathfrak{P}(\nu)$ holds for any pyramid  partition $\pi\in \widetilde{\mathfrak{P}}(\nu)$ if and only if $\nu=(m,m-1,\cdots,2,1)$ for some $m\in\mathbb{Z}_{\geq1}$.
%\end{proposition}
%\begin{proof}

%\end{proof}

\begin{corollary}\label{sets-RPC-equal}
Let $\nu=(m,m-1,\cdots,2,1)$ with $m\in\mathbb{Z}_{\geq1}$. 
	Then  $\underline{\mathfrak{RP}}_{+}(\nu)=\underline{\mathfrak{RP}}_{-}(\nu)=\widetilde{\underline{\mathfrak{RP}}}_{-}(\nu)$.
\end{corollary}
\begin{proof}
It follows from Definition \ref{sets-RPC}, Lemma \ref{antidiagonal-diagonal-restriction-unique1} and   Proposition \ref{unique reverse symmetric interlacing}.
\end{proof}

\subsection{Restricted pyramid configurations with non-symmetric interlacing property}
In the above subsection, we obtain a unique class of restricted pyramid configurations $\underline{\mathfrak{RP}}_{+}(\nu)$ with symmetric interlacing property of reverse type $\nu$ where $\nu=(m,m-1,\cdots,2,1)$ with $m\in\mathbb{Z}_{\geq1}$ are $\mathbb{Z}_2\times\mathbb{Z}_2$-nonmultiregular. Next, we  plan to study the set of restricted pyramid configurations $\underline{\mathfrak{RP}}_{+}(\nu)$ with non-symmetric interlacing property where $\nu$ is $\mathbb{Z}_2\times\mathbb{Z}_2$-multiregular. We  will  consider $\nu=(m^m)$ with $m\in2\mathbb{Z}_{\geq1}$ which are $\mathbb{Z}_2\times\mathbb{Z}_2$-multiregular and of the form \eqref{presymmetry1} or \eqref{presymmetry2}. Other cases will be addressed in the future.
We will present the  antidiagonal-diagonal correspondence for $\underline{\mathfrak{RP}}_{+}((m^m))$ in the PT side, and deal with the case for $\mathfrak{RP}_{+}((m^m))$  in the DT side in Section 5.2 where  $m\in2\mathbb{Z}_{\geq1}$.

By the definition of $\widetilde{\mathcal{T}}_{k}((m^m))$, it follows from  Lemma \ref{antidiagonal-diagonal-set} and Remark \ref{specialcase1} that  we have the following  antidiagonal-diagonal correspondence for the restricted area.
\begin{lemma}\label{PT-antidiagonal-diagonal-multi}
	Assume  $\nu=(m^m)$ with $m\in\mathbb{Z}_{\geq1}$. If $m\equiv0 \mbox{ (mod 2)}$, then we  have 
	\ben
	\bigcup_{k\in\mathbb{Z}}\left(\widetilde{\mathcal{T}}_{k}(\nu)\right)^c
=\bigcup_{k\in\mathbb{Z}}\left\{ \mathbf{S}_{k}(i,j)\,\bigg|\,0\leq i\leq \frac{m}{2}-1,\; 0\leq j\leq \frac{m}{2}-1\right\}.
	\een
\end{lemma}

\begin{lemma}\label{PT-antidiagonal-diagonal-nonmulti}
	Assume  $\nu=(m^m)$ with $m\in\mathbb{Z}_{\geq1}$. If $m\equiv1 \mbox{ (mod 2)}$, then we  have 
	\ben
	\bigcup_{k\in\mathbb{Z}}\left(\widetilde{\mathcal{T}}_{k}(\nu)\right)^c&=&\bigcup_{k=1}^{\infty}\left\{ \mathbf{S}_{k}(i,j)\,\bigg|\,0\leq i\leq \frac{m-3}{2},\; 0\leq j\leq \frac{m-1}{2}\right\}\\
&\displaystyle\bigcup&\left\{ \mathbf{S}_{0}(i,j)\,\bigg|\,0\leq i\leq \frac{m-1}{2},\; 0\leq j\leq \frac{m-1}{2}\right\}\\
&\displaystyle\bigcup&\bigcup_{k=-\infty}^{-1}\left\{ \mathbf{S}_{k}(i,j)\,\bigg|\,0\leq i\leq \frac{m-1}{2},\; 0\leq j\leq \frac{m-3}{2}\right\}.
	\een
\end{lemma}
Then it follows from Remark \ref{specialcase-set},  Lemma \ref{PT-restricted-area} and Lemma \ref{PT-antidiagonal-diagonal-multi} that
\begin{lemma}\label{PT-RPC+specialcase2}
Assume  $\nu=(m^m)$ with $\bar{m}=\frac{m}{2}\in \mathbb{Z}_{\geq1}$.  Then we have
\ben
\underline{\mathfrak{RP}}_{+}(\nu)=\widetilde{\mathfrak{P}}(\nu)=\left\{\pi\in\mathfrak{P}\;\bigg| \;  \pi_k\subseteq\left\{ \mathbf{S}_{k}(i,j)\,\bigg|\,0\leq i\leq \bar{m}-1,\; 0\leq j\leq \bar{m}-1\right\},\;\forall\; k\in\mathbb{Z}\right\}.
\een
\end{lemma}

\section{The 1-leg PT $\mathbb{Z}_2\times\mathbb{Z}_2$-vertex}
We formulate the vertex operator products for  generating functions of 
restricted pyramid configurations $Z_{	\underline{\mathfrak{RP}}_{+}(\nu)}$ and $Z_{\underline{\mathfrak{RP}}_{-}(\nu)}$ in Section 4.1. The antidiagonal-diagonal correspondence for restricted pyramid configurations shows they are equal when  $\nu=(m,m-1,\cdots,2,1)$ with $m\in\mathbb{Z}_{\geq1}$. As in the DT side, under this special  partition $\nu$, we establish the connection between 1-leg PT $\mathbb{Z}_2\times\mathbb{Z}_2$-vertex $W_{\emptyset\emptyset\nu}^{\mathbb{Z}_2\times\mathbb{Z}_2}$ (resp. 1-leg PT $\mathbb{Z}_4$-vertex $W_{\emptyset\emptyset\nu}^{\mathbb{Z}4}$) and $Z_{	\underline{\mathfrak{RP}}_{+}(\nu)}$ (resp. $Z_{\underline{\mathfrak{RP}}_{-}(\nu)}$) in Section 4.2 (resp. Section 4.3) to find the relation between $W_{\emptyset\emptyset\nu}^{\mathbb{Z}_2\times\mathbb{Z}_2}$ and $W_{\emptyset\emptyset\nu}^{\mathbb{Z}4}$ in Section 4.4. We present the explicit formula for this special class of 1-leg PT $\mathbb{Z}_2\times\mathbb{Z}_2$-vertex $W_{\emptyset\emptyset\nu}^{\mathbb{Z}_2\times\mathbb{Z}_2}$  in Section 4.5.

\subsection{The antidiagonal-diagonal correspondence for restricted pyramid configurations}
Let $\mathbb{Z}_2\times\mathbb{Z}_2=\{0,b,c,a\}$.
We have  generating functions of restricted pyramid configurations as follows.
\begin{definition}\label{GFs-RPC}
	For any partition $\nu\neq\emptyset$, define	
	\ben
	&&Z_{	\underline{\mathfrak{RP}}_{+}(\nu)}=\sum_{\bm{\wp}\in	\underline{\mathfrak{RP}}_{+}(\nu)}\prod_{g\in\mathbb{Z}_2\times\mathbb{Z}_2}q_{g}^{|\bm{\wp}|_g},\\
	&&Z_{\underline{\mathfrak{RP}}_{-}(\nu)}=\sum_{\bm{\wp}\in	\underline{\mathfrak{RP}}_{-}(\nu)}\prod_{g\in\mathbb{Z}_2\times\mathbb{Z}_2}q_{g}^{|\bm{\wp}|_g},\\
	&&Z_{\widetilde{\underline{\mathfrak{RP}}}_{-}(\nu)}=\sum_{\bm{\wp}\in	\widetilde{\underline{\mathfrak{RP}}}_{-}(\nu)}\prod_{g\in\mathbb{Z}_2\times\mathbb{Z}_2}q_{g}^{|\bm{\wp}|_g},
	\een
	where $|\bm{\wp}|_g:=|K_{\mathfrak{P}}^{-1}(g)\cap\bm{\wp}|$ is the number of bricks colored $g$ in $\bm{\wp}$.
\end{definition}
We next describe the vertex operator products for $Z_{	\underline{\mathfrak{RP}}_{+}(\nu)}$ and $Z_{\underline{\mathfrak{RP}}_{-}(\nu)}$.
According to the coloring of bricks in the antidiagonal slices  of   $\underline{\widetilde{\bm{\wp}}}_{\pi}(\nu)$ in  $\underline{\mathfrak{RP}}_{+}(\nu)$, we define for any  $-\nu^0+1\leq k\leq \nu_0$, 
\bea\label{PT-RPC+coloring}
\underline{Q}_{k,\nu}=\begin{cases}
	Q_{0c},\quad   \mbox{if $k\equiv0$ (mod 2) and $\underline{\mho}(k,\nu)\equiv0$ (mod 2)}; \\
	Q_{c0},\quad   \mbox{if $k\equiv0$ (mod 2) and $\underline{\mho}(k,\nu)\equiv1$ (mod 2)}; \\
	Q_{ba},\quad   \mbox{if $k\equiv1$ (mod 2), $k>0$, $\underline{\mho}(k,\nu)\equiv0$ (mod 2)}; \\
	Q_{ba},\quad   \mbox{if $k\equiv1$ (mod 2), $k<0$, $\underline{\mho}(k,\nu)\equiv1$ (mod 2)}; \\
	Q_{ab},\quad   \mbox{if $k\equiv1$ (mod 2), $k>0$, $\underline{\mho}(k,\nu)\equiv1$ (mod 2)}; \\
	Q_{ab},\quad   \mbox{if $k\equiv1$ (mod 2), $k<0$, $\underline{\mho}(k,\nu)\equiv0$ (mod 2)}.
\end{cases}
\eea
where
\ben
\underline{\mho}(k,\nu)=\begin{cases}
	\underline{\rho}_1(\nu)+\underline{\rho}_2(\nu)-\underline{\varepsilon}_{1}\left(\nu;\displaystyle-\frac{k}{2}-1\right)-\underline{\varepsilon}_2\left(\nu;\displaystyle-\frac{k}{2}-1\right),\quad\quad\quad  \mbox{if $k\equiv0$ (mod 2) and $k\leq0$}; \\
	\underline{\rho}_1(\nu)+\underline{\rho}_2(\nu)-\underline{\varepsilon}_{1}\left(\nu;-\displaystyle\frac{k+1}{2}\right)-\underline{\varepsilon}_2\left(\nu;-\displaystyle\frac{k+1}{2}-1\right),\quad \, \mbox{if $k\equiv1$ (mod 2) and $k<0$}; \\
	\underline{\rho}_1(\nu)+\underline{\rho}_2(\nu)-\underline{\varepsilon}_{3}\left(\nu;\displaystyle\frac{k}{2}\right)-\underline{\varepsilon}_4\left(\nu;\displaystyle\frac{k}{2}\right),\quad\quad\quad\quad\quad\quad\quad\quad  \mbox{if $k\equiv0$ (mod 2) and $k>0$}; \\
	\underline{\rho}_1(\nu)+\underline{\rho}_2(\nu)-\underline{\varepsilon}_{3}\left(\nu;\displaystyle\frac{k+1}{2}-1\right)-\underline{\varepsilon}_4\left(\nu;\displaystyle\frac{k+1}{2}\right),\quad \quad\quad \mbox{if $k\equiv1$ (mod 2) and $k>0$}.
\end{cases}
\een
is employed to determine  the color of the origin of the 2D Young diagram $\underline{\widetilde{\bm{\wp}}}_{\pi}(\nu)_k$. Similarly, we define the following weight operators used  in the DT side 
\ben
\widehat{Q}_{k}=\begin{cases}
	Q_{0},\quad   \mbox{if $k\equiv0$ (mod 4)}; \\
	Q_{b},\quad  \mbox{if $k\equiv1$ (mod 4)}; \\
	Q_{c},\quad  \mbox{if $k\equiv2$ (mod 4)}; \\
	Q_{a},\quad  \mbox{if $k\equiv3$ (mod 4)}
\end{cases}
\een
for describing the coloring of bricks in the diagonal slices  of   $\widetilde{\bm{\wp}}_{\pi}(\nu)$ in  $\underline{\mathfrak{RP}}_{-}(\nu)$. Now we have

\begin{lemma}\label{reverse-RPC+-}
	For any partition $\nu\neq\emptyset$,  we have
	\\
	(i) if $\nu_0\equiv0\; \mbox{(mod 2)}$ and $\nu^0\equiv0\; \mbox{(mod 2)}$, 
	\ben
	&&Z_{\underline{\mathfrak{RP}}_{+}(\nu)}=\left\langle\emptyset\,\left|\; \mathop{\overrightarrow{\prod}}\limits_{-\frac{\nu_0}{2}\leq t\leq \frac{\nu^0}{2}-1} \underline{Q}_{-2t,\nu}\Gamma_{\underline{\nu^\prime}(2t)}^\prime(1)\underline{Q}_{-2t-1,\nu}\Gamma_{\underline{\nu^\prime}(2t+1)}(1)\,\right|\,\emptyset\right\rangle,\\
	&&Z_{\underline{\mathfrak{RP}}_{-}(\nu)}=\left\langle\emptyset\,\left|\; \mathop{\overrightarrow{\prod}}\limits_{-\frac{\nu_0}{2}\leq t\leq \frac{\nu^0}{2}-1} \widehat{Q}_{-2t}\Gamma_{\underline{\nu^\prime}(2t)}^\prime(1)\widehat{Q}_{-2t-1}\Gamma_{\underline{\nu^\prime}(2t+1)}(1)\,\right|\,\emptyset\right\rangle.
	\een
	(ii) if $\nu_0\equiv0\; \mbox{(mod 2)}$ and $\nu^0\equiv1\; \mbox{(mod 2)}$, 
	\ben
	&&Z_{\underline{\mathfrak{RP}}_{+}(\nu)}=\left\langle\emptyset\,\left|\; \left(\mathop{\overrightarrow{\prod}}\limits_{-\frac{\nu_0}{2}\leq t\leq \frac{\nu^0-1}{2}-1} \underline{Q}_{-2t,\nu}\Gamma_{\underline{\nu^\prime}(2t)}^\prime(1)\underline{Q}_{-2t-1,\nu}\Gamma_{\underline{\nu^\prime}(2t+1)}(1)\right)\underline{Q}_{1-\nu^0,\nu}\Gamma_{\underline{\nu^\prime}(\nu^0-1)}^\prime(1)\,\right|\,\emptyset\right\rangle,\\
	&&Z_{\underline{\mathfrak{RP}}_{-}(\nu)}=\left\langle\emptyset\,\left|\; \left(\mathop{\overrightarrow{\prod}}\limits_{-\frac{\nu_0}{2}\leq t\leq \frac{\nu^0-1}{2}-1} \widehat{Q}_{-2t}\Gamma_{\underline{\nu^\prime}(2t)}^\prime(1)\widehat{Q}_{-2t-1}\Gamma_{\underline{\nu^\prime}(2t+1)}(1)\right)\widehat{Q}_{1-\nu^0}\Gamma_{\underline{\nu^\prime}(\nu^0-1)}^\prime(1)\,\right|\,\emptyset\right\rangle.
	\een
	(iii) if $\nu_0\equiv1\; \mbox{(mod 2)}$ and $\nu^0\equiv0\; \mbox{(mod 2)}$, 
	\ben
	&&Z_{\underline{\mathfrak{RP}}_{+}(\nu)}=\left\langle\emptyset\,\left|\; \underline{Q}_{\nu_0,\nu}\Gamma_{\underline{\nu^\prime}(-\nu_0)}(1)\left(\mathop{\overrightarrow{\prod}}\limits_{-\frac{\nu_0-1}{2}\leq t\leq \frac{\nu^0}{2}-1} \underline{Q}_{-2t,\nu}\Gamma_{\underline{\nu^\prime}(2t)}^\prime(1)\underline{Q}_{-2t-1,\nu}\Gamma_{\underline{\nu^\prime}(2t+1)}(1)\right)\,\right|\,\emptyset\right\rangle,\\
	&&Z_{\underline{\mathfrak{RP}}_{-}(\nu)}=\left\langle\emptyset\,\left|\; \widehat{Q}_{\nu_0}\Gamma_{\underline{\nu^\prime}(-\nu_0)}(1)\left(\mathop{\overrightarrow{\prod}}\limits_{-\frac{\nu_0-1}{2}\leq t\leq \frac{\nu^0}{2}-1} \widehat{Q}_{-2t}\Gamma_{\underline{\nu^\prime}(2t)}^\prime(1)\widehat{Q}_{-2t-1}\Gamma_{\underline{\nu^\prime}(2t+1)}(1)\right)\,\right|\,\emptyset\right\rangle.
	\een
	(iv) if $\nu_0\equiv1\; \mbox{(mod 2)}$ and $\nu^0\equiv1\; \mbox{(mod 2)}$, 
	\ben
	&&Z_{\underline{\mathfrak{RP}}_{+}(\nu)}=\left\langle\emptyset\,\left|\; \mathop{\overrightarrow{\prod}}\limits_{-\frac{\nu_0-1}{2}\leq t\leq \frac{\nu^0-1}{2}}\underline{Q}_{-2t+1,\nu}\Gamma_{\underline{\nu^\prime}(2t-1)}(1) \underline{Q}_{-2t,\nu}\Gamma_{\underline{\nu^\prime}(2t)}^\prime(1)\,\right|\,\emptyset\right\rangle,\\
	&&Z_{\underline{\mathfrak{RP}}_{-}(\nu)}=\left\langle\emptyset\,\left|\; \mathop{\overrightarrow{\prod}}\limits_{-\frac{\nu_0-1}{2}\leq t\leq \frac{\nu^0-1}{2}}\widehat{Q}_{-2t+1}\Gamma_{\underline{\nu^\prime}(2t-1)}(1) \widehat{Q}_{-2t}\Gamma_{\underline{\nu^\prime}(2t)}^\prime(1)\,\right|\,\emptyset\right\rangle.
	\een
\end{lemma}

\begin{proof}
It follows from Definition \ref{sets-RPC},  Lemma \ref{PT-RPC-interlacing} and Lemma  \ref{reverse-RPC1} by using the interlacing property of slices $\{\widetilde{\underline{\bm{\wp}}}_{\pi}(\nu)_k\,|\,k\in\mathbb{Z}\}$ (resp. $\{\underline{\bm{\wp}}_{\pi}(\nu)_k\,|\,k\in\mathbb{Z}\}$) and the color assignments of bricks in  $\widetilde{\underline{\bm{\wp}}}_{\pi}(\nu)_k$  (resp. $\underline{\bm{\wp}}_{\pi}(\nu)_k$) for each $k\in\mathbb{Z}$.
\end{proof}

The antidiagonal-diagonal correspondence shown in Section 3 implies the following relation.
\begin{lemma}\label{RPC+RPC-relation}
	Assume  $\nu=(m,m-1,\cdots,2,1)$ with $m\in\mathbb{Z}_{\geq1}$. Then we have
	\ben
	Z_{\underline{\mathfrak{RP}}_{+}(\nu)}=Z_{\underline{\mathfrak{RP}}_{-}(\nu)}.
	\een
\end{lemma}	
\begin{proof}
It follows from Definition \ref{GFs-RPC} and Corollary \ref{sets-RPC-equal}.
\end{proof}

\subsection{1-leg PT $\mathbb{Z}_{2}\times\mathbb{Z}_{2}$-vertex and restricted pyramid configurations}

According to the $\mathbb{Z}_2\times\mathbb{Z}_2$-coloring of boxes in reverse plane partitions of shape $\nu$, we define operators
\bea\label{PT-Z2Z2coloring}
\breve{Q}_{k,\nu}=\begin{cases}
	Q_{0c},\quad  \mbox{if $k\equiv0$ (mod 2) and $|\nu|_k\equiv 0$ (mod 2)}; \\
	Q_{c0},\quad  \mbox{if $k\equiv0$ (mod 2)  and $|\nu|_k\equiv 1$ (mod 2)}; \\
	Q_{ab},\quad  \mbox{if $k\equiv1$ (mod 2),  $k>0$ and $|\nu|_k\equiv 0$ (mod 2)}; \\
	Q_{ab},\quad  \mbox{if $k\equiv1$ (mod 2), $k<0$ and $|\nu|_k\equiv 1$ (mod 2)}; \\
	Q_{ba},\quad  \mbox{if $k\equiv1$ (mod 2), $k>0$ and $|\nu|_k\equiv 1$ (mod 2)}; \\
	Q_{ba},\quad  \mbox{if $k\equiv1$ (mod 2), $k<0$ and $|\nu|_k\equiv 0$ (mod 2)}.
\end{cases}
\eea
where $-\nu^0+1\leq k\leq \nu_0$ and  $|\nu|_k=|\{(i,j)\in\nu\,|\, i-j=k)\}|$. Now we have the   vertex operator product for 1-leg PT $\mathbb{Z}_{2}\times\mathbb{Z}_{2}$-vertex $W_{\emptyset\emptyset\nu}^{\mathbb{Z}_2\times\mathbb{Z}_2}$ as follows.
\begin{lemma}\label{PT-Z2Z2}
	For any partition $\nu\neq\emptyset$, we have
	\ben
	W_{\emptyset\emptyset\nu}^{\mathbb{Z}_2\times\mathbb{Z}_2}(q_0,q_b,q_c,q_a)=\left\langle\emptyset\,\left|\; \mathop{\overrightarrow{\prod}}\limits_{-\nu_0\leq t\leq \nu^0-1}  \breve{Q}_{-t,\nu}\Gamma_{\underline{\nu^\prime}(t)}(1)\,\right|\,\emptyset\right\rangle.
	\een
\end{lemma}
\begin{proof}
	It follows from the color assignment $\{\breve{Q}_{k,\nu}\,|\,-\nu^0+1\leq k\leq \nu_0\}$  and the interlacing property  of the first reverse type $\nu$ for reverse plane partitions of shape $\nu$ in the definition of the 1-leg PT $\mathbb{Z}_2\times\mathbb{Z}_2$-vertex $W_{\emptyset\emptyset\nu}^{\mathbb{Z}_2\times\mathbb{Z}_2}$  by using the similar argument in the proof of [\cite{Zhang}, Theorem 5.22].
\end{proof}	
\begin{remark}\label{general-Z2Z2-reverse-RPC+}
As in the DT side, one can establish the connection between 
$Z_{\underline{\mathfrak{RP}}_{+}(\nu)}$ and  $W_{\emptyset\emptyset\nu}^{\mathbb{Z}_{2}\times\mathbb{Z}_{2}}$ by comparing operators $\underline{Q}_{k,\nu}$ with $\breve{Q}_{k,\nu}$ for any $-\nu^0+1\leq k\leq \nu_0$ and applying  $\Gamma_{\pm}(1)=\Gamma_{\pm}^\prime(1)E_{\pm}(1)$ in Lemma \ref{vertex-exchange1} using the vertex operator methods of Okounkov-Reshetikhin-Vafa and Bryan-Young.
\end{remark}
As in the DT side, if  $\nu=(m,m-1,\cdots,2,1)$ with $m\in\mathbb{Z}_{\geq1}$, we have more detailed vertex operator products for $W_{\emptyset\emptyset\nu}^{\mathbb{Z}_{2}\times\mathbb{Z}_{2}}$ and $Z_{\underline{\mathfrak{RP}}_{+}(\nu)}$ in the following.

\begin{lemma}\label{PT-weight-operator1}
	Assume  $\nu=(m,m-1,\cdots,2,1)$ with $m\in\mathbb{Z}_{\geq1}$.
	Then we have
	\ben
	&&\mbox{(i) if  $m\equiv0$  (mod 4) and $-m+1\leq k\leq m$, }\;\;\;\;
	\breve{Q}_{k,\nu}=\begin{cases}
		Q_{0c},\quad  \mbox{if $k\equiv0$ (mod 4)}; \\
		Q_{ab},\quad  \mbox{if $k\equiv1$ (mod 4)}; \\
		Q_{c0},\quad  \mbox{if $k\equiv2$ (mod 4)}; \\
		Q_{ba},\quad  \mbox{if $k\equiv3$ (mod 4)}.
	\end{cases}\\
	&&\mbox{(ii) if  $m\equiv1$  (mod 4) and $-m+1\leq k\leq m$, }\;\;\;
\breve{Q}_{k,\nu}=\begin{cases}
		Q_{c0},\quad  \mbox{if $k\equiv0$ (mod 4)}; \\
		Q_{ab},\quad  \mbox{if $k\equiv1$ (mod 4)}; \\
		Q_{0c},\quad  \mbox{if $k\equiv2$ (mod 4)}; \\
		Q_{ba},\quad  \mbox{if $k\equiv3$ (mod 4)}.
	\end{cases}\\
	&&\mbox{(iii) if  $m\equiv2$  (mod 4) and $-m+1\leq k\leq m$, }\;\;
	\breve{Q}_{k,\nu}=\begin{cases}
		Q_{c0},\quad  \mbox{if $k\equiv0$ (mod 4)}; \\
		Q_{ba},\quad  \mbox{if $k\equiv1$ (mod 4)}; \\
		Q_{0c},\quad  \mbox{if $k\equiv2$ (mod 4)}; \\
		Q_{ab},\quad  \mbox{if $k\equiv3$ (mod 4)}.
	\end{cases}\\
	&&\mbox{(iv) if  $m\equiv3$  (mod 4) and $-m+1\leq k\leq m$, }\;\;\,
\breve{Q}_{k,\nu}=\begin{cases}
		Q_{0c},\quad  \mbox{if $k\equiv0$ (mod 4)}; \\
		Q_{ba},\quad  \mbox{if $k\equiv1$ (mod 4)}; \\
		Q_{c0},\quad  \mbox{if $k\equiv2$ (mod 4)}; \\
		Q_{ab},\quad  \mbox{if $k\equiv3$ (mod 4)}.
	\end{cases}
	\een

\end{lemma}
\begin{proof}
It follows from \eqref{PT-Z2Z2coloring} by the direct computation.	
\end{proof}

\begin{lemma}\label{PT-weight-operator2}
	Assume  $\nu=(m,m-1,\cdots,2,1)$ with $m\in\mathbb{Z}_{\geq1}$.
	Then for  $-m+1\leq k\leq m$, we have
	\ben
	\underline{Q}_{k,\nu}=
	\begin{cases}\medskip 
		\breve{Q}_{k,\nu} ,\quad\quad\quad\quad\quad \mbox{if $m\equiv0$ (mod 4) or  $m\equiv3$ (mod 4)}; \\ \medskip 
		\breve{Q}_{k,\nu}\bigg|_{0\leftrightarrow c, a\leftrightarrow b},\quad\;\, \mbox{if $m\equiv1$ (mod 4) or  $m\equiv2$ (mod 4)},
	\end{cases}
	\een
	where $\breve{Q}_{k,\nu}\bigg|_{0\leftrightarrow c, a\leftrightarrow b}$ denotes both exchanges of variables $0, c$ and of variables $a, b$  in operators $\breve{Q}_{k,\nu}$.
	
\end{lemma}	
\begin{proof}
When $\nu=(m,m-1,\cdots,2,1)$, we have
\bea\label{PT-v-color1}
|\nu|_k=\begin{cases}
		\displaystyle\frac{m+1}{2}-\left\lceil\frac{|k|}{2}\right\rceil, \quad\quad\quad \;\;  \mbox{if $m\equiv1$ (mod 2) and $-m+1\leq k\leq m$};\\
	\displaystyle\frac{m}{2}-\left\lfloor\frac{|k|}{2}\right\rfloor,\quad\quad\quad\quad \;\quad   \mbox{if $m\equiv0$ (mod 2) and $-m+1\leq k\leq m$}.
\end{cases}
\eea
and 
\bea\label{PT-v-color2}
\underline{\mho}(k,\nu)=\begin{cases}
	\displaystyle m-\left\lceil\frac{|k|}{2}\right\rceil,\quad\quad\quad\quad \;\quad \; \; \mbox{if $m\equiv0$ (mod 2) and $-m+1\leq k\leq m$}; \\
	\displaystyle m-1-\left\lfloor\frac{|k|}{2}\right\rfloor, \quad\quad\quad\quad \,  \mbox{if $m\equiv1$ (mod 2) and $-m+1\leq k\leq m$}.
\end{cases}
\eea
Now the proof follows from \eqref{PT-v-color1} and \eqref{PT-v-color2} by  comparing \eqref{PT-RPC+coloring} with \eqref{PT-Z2Z2coloring}.
	%\ben
	%\underline{\mho}(k,\nu)-|\nu|_k \equiv\begin{cases}
		%0 \mbox{ (mod 2)},\quad\quad\;\;  \mbox{if $m\equiv0$ (mod 4) or  $m\equiv3$ (mod 4)}; \\
		%1 \mbox{ (mod 2)},\quad \quad\;\;  \mbox{if $m\equiv1$ (mod 4) or  $m\equiv2$ (mod 4)}.
	%\end{cases}
	%\een
\end{proof}

\begin{lemma}\label{PT-Z2Z2-0}
	Assume  $\nu=(m,m-1,\cdots,2,1)$ with $m\in\mathbb{Z}_{\geq1}$.
	Then we have\\
	(i) if $m\equiv0\; \mbox{(mod 2)}$, 
	\ben
	W_{\emptyset\emptyset\nu}^{\mathbb{Z}_{2}\times\mathbb{Z}_{2}}(q_0,q_b,q_c,q_a)
	=
	\left\langle\emptyset\,\left|\, \prod_{i=1}^{\frac{m}{2}}Q_{0c}\Gamma_{+}(1)Q_{ba}\Gamma_{-}(1)Q_{c0}\Gamma_{+}(1)Q_{ab}\Gamma_{-}(1)\, \right|\,\emptyset\right\rangle,
	\een
	(ii) if $m\equiv1\; \mbox{(mod 2)}$, 
	\ben
    W_{\emptyset\emptyset\nu}^{\mathbb{Z}_{2}\times\mathbb{Z}_{2}}(q_0,q_b,q_c,q_a)=
	\left\langle\emptyset\,\left|\, \left(\prod_{i=1}^{\frac{m-1}{2}}Q_{ab}\Gamma_{+}(1)Q_{c0}\Gamma_{-}(1)Q_{ba}\Gamma_{+}(1)Q_{0c}\Gamma_{-}(1)\right)\cdot Q_{ab}\Gamma_{+}(1)Q_{c0}\Gamma_{-}(1)\, \right|\,\emptyset\right\rangle.
	\een
\end{lemma}
\begin{proof}
It follows from  Lemma \ref{PT-Z2Z2} and  Lemma \ref{PT-weight-operator1} together with two equivalences \eqref{even-equivalence} and \eqref{odd-equivalence}.
\end{proof}
%\begin{remark}
%	leftmost operator $Q$ does not  affect the 	
%\end{remark}	
	
\begin{lemma}\label{PT-RPC+}
	Assume  $\nu=(m,m-1,\cdots,2,1)$ with $m\in\mathbb{Z}_{\geq1}$.
	Then we have\\
	(i) if $m\equiv0\; \mbox{(mod 4)}$, 
	\ben
	Z_{\underline{\mathfrak{RP}}_{+}(\nu)}
	=\left\langle\emptyset\,\left|\, \prod_{i=1}^{\frac{m}{2}}Q_{0c}\Gamma_{+}^\prime(1)Q_{ba}\Gamma_{-}(1)Q_{c0}\Gamma_{+}^\prime(1)Q_{ab}\Gamma_{-}(1)\, \right|\,\emptyset\right\rangle,
	\een
	(ii) if $m\equiv1\; \mbox{(mod 4)}$, 
	\ben
    \quad\quad\quad Z_{\underline{\mathfrak{RP}}_{+}(\nu)}
	=
	\left\langle\emptyset\,\left|\, \left(\prod_{i=1}^{\frac{m-1}{2}}Q_{ba}\Gamma_{+}(1)Q_{0c}\Gamma_{-}^\prime(1)Q_{ab}\Gamma_{+}(1)Q_{c0}\Gamma_{-}^\prime(1)\right)\cdot Q_{ba}\Gamma_{+}(1)Q_{0c}\Gamma_{-}^\prime(1)\, \right|\,\emptyset\right\rangle,
	\een
	(iii) if $m\equiv2\; \mbox{(mod 4)}$, 
	\ben
	Z_{\underline{\mathfrak{RP}}_{+}(\nu)}
	=\left\langle\emptyset\,\left|\, \prod_{i=1}^{\frac{m}{2}}Q_{c0}\Gamma_{+}^\prime(1)Q_{ab}\Gamma_{-}(1)Q_{0c}\Gamma_{+}^\prime(1)Q_{ba}\Gamma_{-}(1)\, \right|\,\emptyset\right\rangle,
	\een
	(iv) if $m\equiv3\; \mbox{(mod 4)}$, 
	\ben
	 \quad\quad\quad Z_{\underline{\mathfrak{RP}}_{+}(\nu)}
	 =
	 \left\langle\emptyset\,\left|\, \left(\prod_{i=1}^{\frac{m-1}{2}}Q_{ab}\Gamma_{+}(1)Q_{c0}\Gamma_{-}^\prime(1)Q_{ba}\Gamma_{+}(1)Q_{0c}\Gamma_{-}^\prime(1)\right)\cdot Q_{ab}\Gamma_{+}(1)Q_{c0}\Gamma_{-}^\prime(1)\, \right|\,\emptyset\right\rangle.
	\een
\end{lemma}
\begin{proof}
It follows from Lemma \ref{reverse-RPC+-}, Lemma \ref{PT-weight-operator1}, Lemma \ref{PT-weight-operator2} and  two equivalences \eqref{even-equivalence}, \eqref{odd-equivalence}.
\end{proof}

To establish the relation between  $W_{\emptyset\emptyset\nu}^{\mathbb{Z}_{2}\times\mathbb{Z}_{2}}$ and $Z_{\underline{\mathfrak{RP}}_{+}(\nu)}$, we need the following two lemmas.
\begin{lemma}\label{RPC+E-move-1}
	Assume  $\{z_1,z_2,z_3,z_4\}=\{0,a,b,c\}$  and $l\in\mathbb{Z}_{\geq1}$. Let $q=q_aq_bq_cq_0$.  Then 
	\ben
	&&\prod_{i=1}^{l}Q_{z_1z_2}\Gamma_{+}(1)Q_{z_3z_4}\Gamma_{-}(1)Q_{z_2z_1}\Gamma_{+}(1)Q_{z_4z_3}\Gamma_{-}(1)\\
	&=&\mathbf{M}_2(q_{z_3}q_{z_4},q;2l)\cdot\left(\prod_{i=1}^{l}Q_{z_1z_2}\Gamma_{+}^\prime(1)Q_{z_3z_4}\Gamma_{-}(1)Q_{z_2z_1}\Gamma_{+}^\prime(1)Q_{z_4z_3}\Gamma_{-}(1)\right)\\
	&&\cdot\prod_{i=1}^{l}E_{+}\left(q^{i-1}\sqrt{qq_{z_3}q_{z_4}}\right)E_{+}\left(q^{i-1}\sqrt{q_{z_3}q_{z_4}}\right).
	\een	
\end{lemma}
\begin{proof}
It follows from Lemmas \ref{vertex-exchange1} and \ref{vertex-exchange2} by applying $\Gamma_{+}(1)=\Gamma_{+}^\prime(1)E_{+}(1)$  and then moving all $E_{+}$-operators to the right handside.		
\end{proof}

\begin{lemma}\label{RPC+E-move-2}
	Assume  $\{z_1,z_2,z_3,z_4\}=\{0,a,b,c\}$  and $l\in\mathbb{Z}_{\geq0}$. Let $q=q_aq_bq_cq_0$.  Then 
	\ben
	&&\left(\prod_{i=1}^{l}Q_{z_1z_2}\Gamma_{+}(1)Q_{z_3z_4}\Gamma_{-}(1)Q_{z_2z_1}\Gamma_{+}(1)Q_{z_4z_3}\Gamma_{-}(1)\right)\cdot Q_{z_1z_2}\Gamma_{+}(1)Q_{z_3z_4}\Gamma_{-}(1)\\
	&=&\mathbf{M}_2(q_{z_3}q_{z_4},q;2l+1)\cdot\prod_{i=1}^{l+1}E_{-}\left(q^{i-1}\sqrt{q}\right)\cdot\prod_{i=1}^{l}E_{-}\left(q^{i}\right)\\
	&&\cdot\left(\prod_{i=1}^{l}Q_{z_1z_2}\Gamma_{+}(1)Q_{z_3z_4}\Gamma_{-}^\prime(1)Q_{z_2z_1}\Gamma_{+}(1)Q_{z_4z_3}\Gamma_{-}^\prime(1)\right)\cdot Q_{z_1z_2}\Gamma_{+}(1)Q_{z_3z_4}\Gamma_{-}^\prime(1).
	\een	
	
\end{lemma}
\begin{proof}
It follows from Lemmas \ref{vertex-exchange1} and \ref{vertex-exchange2} by applying $\Gamma_{-}(1)=\Gamma_{-}^\prime(1)E_{-}(1)$  and then moving all   $E_{-}$-operators to the   left handside.	
\end{proof}
Now we have
\begin{lemma}\label{PT-Z2Z2-RPC+relation}
	Assume  $\nu=(m,m-1,\cdots,2,1)$ with $m\in\mathbb{Z}_{\geq1}$. Let $q=q_aq_bq_cq_0$. Then we have  \\
	(i) if $m\equiv0\; \mbox{(mod 4)}$,
	\ben
	W_{\emptyset\emptyset\nu}^{\mathbb{Z}_{2}\times\mathbb{Z}_{2}}(q_0,q_b,q_c,q_a)
	=\mathbf{M}_2(q_{a}q_{b},q;m)\cdot Z_{\underline{\mathfrak{RP}}_{+}(\nu)},
	\een	
	(ii) if $m\equiv1\; \mbox{(mod 4)}$,
	\ben
	W_{\emptyset\emptyset\nu}^{\mathbb{Z}_{2}\times\mathbb{Z}_{2}}(q_0,q_b,q_c,q_a)
	=\mathbf{M}_2(q_{0}q_{c},q;m)\cdot\left( Z_{\underline{\mathfrak{RP}}_{+}(\nu)}\bigg|_{q_0\leftrightarrow q_c,\, q_a\leftrightarrow q_b}\right),
	\een
	(iii) if $m\equiv2\; \mbox{(mod 4)}$,
	\ben
	W_{\emptyset\emptyset\nu}^{\mathbb{Z}_{2}\times\mathbb{Z}_{2}}(q_0,q_b,q_c,q_a)
	=\mathbf{M}_2(q_{a}q_{b},q;m)\cdot\left( Z_{\underline{\mathfrak{RP}}_{+}(\nu)}\bigg|_{q_0\leftrightarrow q_c,\, q_a\leftrightarrow q_b}\right),
	\een
	(iv) if $m\equiv3\; \mbox{(mod 4)}$,
	\ben
	W_{\emptyset\emptyset\nu}^{\mathbb{Z}_{2}\times\mathbb{Z}_{2}}(q_0,q_b,q_c,q_a)
	=\mathbf{M}_2(q_{0}q_{c},q;m)\cdot Z_{\underline{\mathfrak{RP}}_{+}(\nu)}.
	\een	
\end{lemma}	
\begin{proof}
It follows from Lemma \ref{RPC+E-move-1}, Lemma \ref{RPC+E-move-2} and Equations \eqref{E-left/right} by comparing the vertex operator  expression for $W_{\emptyset\emptyset\nu}^{\mathbb{Z}_{2}\times\mathbb{Z}_{2}}$ in Lemma \ref{PT-Z2Z2-0} with the vertex operator  expression $Z_{\underline{\mathfrak{RP}}_{+}(\nu)}$ for Lemma \ref{PT-RPC+}.
\end{proof}

\subsection{1-leg PT $\mathbb{Z}_{4}$-vertex and restricted pyramid configurations}
In this subsection, we will establish the connection between 1-leg PT $\mathbb{Z}_4$-vertex $	W_{\emptyset\emptyset\nu}^{\mathbb{Z}_4}$ and  $Z_{\underline{\mathfrak{RP}}_{-}(\nu)}$.
For this purpose, as in the DT case, it is convenient to identify their variables by 
 \ben
 \tilde{q}_0=q_0,\;\; \tilde{q}_1=q_b, \;\;  \tilde{q}_2=q_c,\;\; \tilde{q}_3=q_a
 \een
 and accordingly  identify operators $Q_0, Q_1, Q_2, Q_3$ (whose subscripts in $\{0,1,2,3\}=\mathbb{Z}_4$)  with operators $Q_0, Q_b, Q_c, Q_a$  (whose subscripts in $\{0,b,c,a\}=\mathbb{Z}_2\times\mathbb{Z}_2$) respectively.
 With this convention, we can also use the  weight operators $\widehat{Q}_{k}$
 for counting the $\mathbb{Z}_4$-colored reverse plane partitions.
As in the proof of [\cite{Zhang}, Theorem 5.22], we have
\begin{lemma}\label{PT-Z4}
	For any partition $\nu\neq\emptyset$, we have
	\ben
	W_{\emptyset\emptyset\nu}^{\mathbb{Z}_4}(q_0,q_b,q_c,q_a)=\left\langle\emptyset\,\left|\; \mathop{\overrightarrow{\prod}}\limits_{-\nu_0\leq t\leq \nu^0-1}  \widehat{Q}_{-t}\Gamma_{\underline{\nu^\prime}(t)}(1)\,\right|\,\emptyset\right\rangle.
	\een
\end{lemma}
As in the DT side, if  $\nu=(m,m-1,\cdots,2,1)$ with $m\in\mathbb{Z}_{\geq1}$, we have more detailed vertex operator products for $W_{\emptyset\emptyset\nu}^{\mathbb{Z}_{4}}$ and $Z_{\underline{\mathfrak{RP}}_{-}(\nu)}$ as  follows.
\begin{lemma}\label{PT-Z4-RPC-}
	Assume  $\nu=(m,m-1,\cdots,2,1)$ with $m\in\mathbb{Z}_{\geq1}$.
	Then we have\\
	(i) if $m\equiv0\; \mbox{(mod 4)}$, 
	\ben
	W_{\emptyset\emptyset\nu}^{\mathbb{Z}_4}(q_0,q_b,q_c,q_a)
	&=&\left\langle\emptyset\,\left|\, \prod_{i=1}^{\frac{m}{2}}Q_{0}\Gamma_{+}(1)Q_{a}\Gamma_{-}(1)Q_{c}\Gamma_{+}(1)Q_{b}\Gamma_{-}(1)\, \right|\,\emptyset\right\rangle,\\
	Z_{\underline{\mathfrak{RP}}_{-}(\nu)}
	&=&\left\langle\emptyset\,\left|\, \prod_{i=1}^{\frac{m}{2}}Q_{0}\Gamma_{+}^\prime(1)Q_{a}\Gamma_{-}(1)Q_{c}\Gamma_{+}^\prime(1)Q_{b}\Gamma_{-}(1)\, \right|\,\emptyset\right\rangle,
	\een
	(ii) if $m\equiv1\; \mbox{(mod 4)}$, 
	\ben
	 W_{\emptyset\emptyset\nu}^{\mathbb{Z}_4}(q_0,q_b,q_c,q_a)
	&=&
	\left\langle\emptyset\,\left|\, \left(\prod_{i=1}^{\frac{m-1}{2}}Q_{b}\Gamma_{+}(1)Q_{0}\Gamma_{-}(1)Q_{a}\Gamma_{+}(1)Q_{c}\Gamma_{-}(1)\right)\cdot Q_{b}\Gamma_{+}(1)Q_{0}\Gamma_{-}(1)\, \right|\,\emptyset\right\rangle,\\
	Z_{\underline{\mathfrak{RP}}_{-}(\nu)}
	&=&
	\left\langle\emptyset\,\left|\, \left(\prod_{i=1}^{\frac{m-1}{2}}Q_{b}\Gamma_{+}(1)Q_{0}\Gamma_{-}^\prime(1)Q_{a}\Gamma_{+}(1)Q_{c}\Gamma_{-}^\prime(1)\right)\cdot Q_{b}\Gamma_{+}(1)Q_{0}\Gamma_{-}^\prime(1)\, \right|\,\emptyset\right\rangle,
	\een
	(iii) if $m\equiv2\; \mbox{(mod 4)}$, 
	\ben
	W_{\emptyset\emptyset\nu}^{\mathbb{Z}_4}(q_0,q_b,q_c,q_a)
	&=&\left\langle\emptyset\,\left|\, \prod_{i=1}^{\frac{m}{2}}Q_{c}\Gamma_{+}(1)Q_{b}\Gamma_{-}(1)Q_{0}\Gamma_{+}(1)Q_{a}\Gamma_{-}(1)\, \right|\,\emptyset\right\rangle,\\
	Z_{\underline{\mathfrak{RP}}_{-}(\nu)}
	&=&\left\langle\emptyset\,\left|\, \prod_{i=1}^{\frac{m}{2}}Q_{c}\Gamma_{+}^\prime(1)Q_{b}\Gamma_{-}(1)Q_{0}\Gamma_{+}^\prime(1)Q_{a}\Gamma_{-}(1)\, \right|\,\emptyset\right\rangle,
	\een
	(iv) if $m\equiv3\; \mbox{(mod 4)}$, 
	\ben
	 W_{\emptyset\emptyset\nu}^{\mathbb{Z}_4}(q_0,q_b,q_c,q_a)
	&=&
	\left\langle\emptyset\,\left|\, \left(\prod_{i=1}^{\frac{m-1}{2}}Q_{a}\Gamma_{+}(1)Q_{c}\Gamma_{-}(1)Q_{b}\Gamma_{+}(1)Q_{0}\Gamma_{-}(1)\right)\cdot Q_{a}\Gamma_{+}(1)Q_{c}\Gamma_{-}(1)\, \right|\,\emptyset\right\rangle,\\
	Z_{\underline{\mathfrak{RP}}_{-}(\nu)}
	&=&
	\left\langle\emptyset\,\left|\, \left(\prod_{i=1}^{\frac{m-1}{2}}Q_{a}\Gamma_{+}(1)Q_{c}\Gamma_{-}^\prime(1)Q_{b}\Gamma_{+}(1)Q_{0}\Gamma_{-}^\prime(1)\right)\cdot Q_{a}\Gamma_{+}(1)Q_{c}\Gamma_{-}^\prime(1)\, \right|\,\emptyset\right\rangle.
	\een
\end{lemma}
\begin{proof}
Combined with two equivalences \eqref{even-equivalence} and \eqref{odd-equivalence}, it follows from Lemma \ref{reverse-RPC+-} and  Lemma \ref{PT-Z4}. 
\end{proof}

To establish the relation between  $W_{\emptyset\emptyset\nu}^{\mathbb{Z}_{4}}$ and $Z_{\underline{\mathfrak{RP}}_{-}(\nu)}$, we need the following two results.

\begin{lemma}\label{RPC-E-move-1}
	Assume  $\{z_1,z_2,z_3,z_4\}=\{0,a,b,c\}$ and $l\in\mathbb{Z}_{\geq1}$. Let $q=q_aq_bq_cq_0$. Then 
	\ben
	&&\prod_{i=1}^l Q_{z_1}\Gamma_{+}(1)Q_{z_2}\Gamma_{-}(1)Q_{z_3}\Gamma_{+}(1)Q_{z_4}\Gamma_{-}(1)\\
	&=&\widehat{\mathbf{M}}_2(q_{z_2},q;l)\cdot\widehat{\mathbf{M}}_2(q_{z_4},q;l)\cdot\widehat{\mathbf{M}}_2(qq_{z_1}^{-1},q;l)\cdot\widehat{\mathbf{M}}_2(qq_{z_3}^{-1},q;l-1)\\
	&&\cdot\left(\prod_{i=1}^l Q_{z_1}\Gamma^\prime_{+}(1)Q_{z_2}\Gamma_{-}(1)Q_{z_3}\Gamma_{+}^\prime(1)Q_{z_4}\Gamma_{-}(1)\right)\cdot\prod_{i=1}^{l}E_{+}\left(q^{i-1}q_{z_2}q_{z_3}q_{z_4}\right)E_{+}\left(q^{i-1}q_{z_4}\right).
	\een

\end{lemma}
\begin{proof}
It follows from the similar argument in the proof of Lemma \ref{RPC+E-move-1}.
\end{proof}

\begin{lemma}\label{RPC-E-move-2}
	Assume  $\{z_1,z_2,z_3,z_4\}=\{0,a,b,c\}$  and $l\in\mathbb{Z}_{\geq0}$. Let $q=q_aq_bq_cq_0$. Then  
	\ben
	&&\left(\prod_{i=1}^l Q_{z_1}\Gamma_{+}(1)Q_{z_2}\Gamma_{-}(1)Q_{z_3}\Gamma_{+}(1)Q_{z_4}\Gamma_{-}(1)\right)\cdot Q_{z_1}\Gamma_{+}(1)Q_{z_2}\Gamma_{-}(1)\\
	&=&\widehat{\mathbf{M}}_2(q_{z_2},q;l+1)\cdot\widehat{\mathbf{M}}_2(q_{z_4},q;l)\cdot\widehat{\mathbf{M}}_2(qq_{z_1}^{-1},q;l)\cdot\widehat{\mathbf{M}}_2(qq_{z_3}^{-1},q;l)\cdot\prod_{i=1}^{l+1}E_{-}(q^{i-1}q_{z_1}q_{z_2})\cdot\prod_{i=1}^lE_{-}(q^i)\\
	&&\cdot\left(\prod_{i=1}^l Q_{z_1}\Gamma_{+}(1)Q_{z_2}\Gamma^\prime_{-}(1)Q_{z_3}\Gamma_{+}(1)Q_{z_4}\Gamma_{-}^\prime(1)\right)
	\cdot Q_{z_1}\Gamma_{+}(1)Q_{z_2}\Gamma^\prime_{-}(1).
	\een
\end{lemma}
\begin{proof}
It follows from the similar argument in the proof of Lemma \ref{RPC+E-move-2}.
\end{proof}

Now we have
\begin{lemma}\label{PT-Z4-RPC-relation}
	Assume  $\nu=(m,m-1,\cdots,2,1)$ with $m\in\mathbb{Z}_{\geq1}$. Let $q=q_aq_bq_cq_0$. Then we have   \\
	(i) if $m\equiv0\; \mbox{(mod 4)}$,
	\ben
	Z_{\underline{\mathfrak{RP}}_{-}(\nu)}
	=\frac{W^{\mathbb{Z}_4}_{\emptyset\emptyset\nu}(q_0,q_b,q_c,q_a)}{\widehat{\mathbf{M}}_2\left(q_{a},q;\frac{m}{2}\right)\cdot\widehat{\mathbf{M}}_2\left(q_{b},q;\frac{m}{2}\right)\cdot\widehat{\mathbf{M}}_2\left(qq_{0}^{-1},q;\frac{m}{2}\right)\cdot\widehat{\mathbf{M}}_2\left(qq_{c}^{-1},q;\frac{m}{2}-1\right)},
	\een
	(ii) if $m\equiv1\; \mbox{(mod 4)}$,
		\ben
		Z_{\underline{\mathfrak{RP}}_{-}(\nu)}
		=\frac{W^{\mathbb{Z}_4}_{\emptyset\emptyset\nu}(q_0,q_b,q_c,q_a)}{\widehat{\mathbf{M}}_2\left(qq_{a}^{-1},q;\frac{m-1}{2}\right)\cdot\widehat{\mathbf{M}}_2\left(qq_{b}^{-1},q;\frac{m-1}{2}\right)\cdot\widehat{\mathbf{M}}_2\left(q_{c},q;\frac{m-1}{2}\right)\cdot\widehat{\mathbf{M}}_2\left(q_{0},q;\frac{m+1}{2}\right)},
		\een	
	(iii) if $m\equiv2\; \mbox{(mod 4)}$,
		\ben
		Z_{\underline{\mathfrak{RP}}_{-}(\nu)}
		=\frac{W^{\mathbb{Z}_4}_{\emptyset\emptyset\nu}(q_0,q_b,q_c,q_a)}{\widehat{\mathbf{M}}_2\left(q_{a},q;\frac{m}{2}\right)\cdot\widehat{\mathbf{M}}_2\left(q_{b},q;\frac{m}{2}\right)\cdot\widehat{\mathbf{M}}_2\left(qq_{c}^{-1},q;\frac{m}{2}\right)\cdot\widehat{\mathbf{M}}_2\left(qq_{0}^{-1},q;\frac{m}{2}-1\right)},
		\een		
	(iv) if  $m\equiv3\; \mbox{(mod 4)}$,
		\ben
		Z_{\underline{\mathfrak{RP}}_{-}(\nu)}
		=\frac{W^{\mathbb{Z}_4}_{\emptyset\emptyset\nu}(q_0,q_b,q_c,q_a)}{\widehat{\mathbf{M}}_2\left(qq_{a}^{-1},q;\frac{m-1}{2}\right)\cdot\widehat{\mathbf{M}}_2\left(qq_{b}^{-1},q;\frac{m-1}{2}\right)\cdot\widehat{\mathbf{M}}_2\left(q_{0},q;\frac{m-1}{2}\right)\cdot\widehat{\mathbf{M}}_2\left(q_{c},q;\frac{m+1}{2}\right)}.
		\een	
\end{lemma}

\begin{proof}
It follows from Lemma \ref{RPC-E-move-1}, Lemma \ref{RPC-E-move-2} and Equations \eqref{E-left/right} by comparing two vertex operator  expressions for $W_{\emptyset\emptyset\nu}^{\mathbb{Z}_4}$ and $Z_{\underline{\mathfrak{RP}}_{-}(\nu)}$  in Lemma \ref{PT-Z4-RPC-}.
\end{proof}
\subsection{1-leg PT $\mathbb{Z}_2\times\mathbb{Z}_2$-vertex and 1-leg PT $\mathbb{Z}_{4}$-vertex}
Based on the results in Sections 4.1, 4.2, 4.3, we have the following connection between 1-leg PT $\mathbb{Z}_2\times\mathbb{Z}_2$-vertex and 1-leg PT $\mathbb{Z}_{4}$-vertex for  1-leg partitions $\nu=(m,m-1,\cdots,2,1)$ with $m\in\mathbb{Z}_{\geq1}$.

\begin{theorem}\label{PT-Z2Z2-Z4-relation}
	Assume  $\nu=(m,m-1,\cdots,2,1)$ with $m\in\mathbb{Z}_{\geq1}$. Let $q=q_aq_bq_cq_0$. Then we have  \\
	(i) if $m\equiv0\; \mbox{(mod 4)}$,
	\ben
	&&W_{\nu\emptyset\emptyset}^{\mathbb{Z}_{2}\times\mathbb{Z}_{2}}(q_0,q_b,q_c,q_a)=
	W^{\mathbb{Z}_4}_{\emptyset\emptyset\nu}(q_0,q_c,q_a,q_b)\cdot\Phi_1(q_0,q_c,q_a,q_b;m),\\
	&&W_{\emptyset\nu\emptyset}^{\mathbb{Z}_{2}\times\mathbb{Z}_{2}}(q_0,q_b,q_c,q_a)= W^{\mathbb{Z}_4}_{\emptyset\emptyset\nu}(q_0,q_a,q_b,q_c)\cdot\Phi_1(q_0,q_a,q_b,q_c;m),\\
	&&W_{\emptyset\emptyset\nu}^{\mathbb{Z}_{2}\times\mathbb{Z}_{2}}(q_0,q_b,q_c,q_a)
	= W^{\mathbb{Z}_4}_{\emptyset\emptyset\nu}(q_0,q_b,q_c,q_a)
	\cdot\Phi_1(q_0,q_b,q_c,q_a;m),
	\een	
	(ii) if $m\equiv1\; \mbox{(mod 4)}$,
	\ben
	&&W_{\nu\emptyset\emptyset}^{\mathbb{Z}_{2}\times\mathbb{Z}_{2}}(q_0,q_b,q_c,q_a)=W^{\mathbb{Z}_4}_{\emptyset\emptyset\nu}(q_a,q_b,q_0,q_c)\cdot\Phi_2(q_0,q_c,q_a,q_b;m),\\
	&&W_{\emptyset\nu\emptyset}^{\mathbb{Z}_{2}\times\mathbb{Z}_{2}}(q_0,q_b,q_c,q_a)=W^{\mathbb{Z}_4}_{\emptyset\emptyset\nu}(q_b,q_c,q_0,q_a)\cdot\Phi_2(q_0,q_a,q_b,q_c;m),\\
	&&W_{\emptyset\emptyset\nu}^{\mathbb{Z}_{2}\times\mathbb{Z}_{2}}(q_0,q_b,q_c,q_a)=W^{\mathbb{Z}_4}_{\emptyset\emptyset\nu}(q_c,q_a,q_0,q_b)\cdot\Phi_2(q_0,q_b,q_c,q_a;m),
	\een	
	(iii) if $m\equiv2\; \mbox{(mod 4)}$,
		\ben
		&&W_{\nu\emptyset\emptyset}^{\mathbb{Z}_{2}\times\mathbb{Z}_{2}}(q_0,q_b,q_c,q_a)=
		W^{\mathbb{Z}_4}_{\emptyset\emptyset\nu}(q_a,q_b,q_0,q_c)\cdot\Phi_1(q_0,q_c,q_a,q_b;m),\\
		&&W_{\emptyset\nu\emptyset}^{\mathbb{Z}_{2}\times\mathbb{Z}_{2}}(q_0,q_b,q_c,q_a)= W^{\mathbb{Z}_4}_{\emptyset\emptyset\nu}(q_b,q_c,q_0,q_a)\cdot\Phi_1(q_0,q_a,q_b,q_c;m),\\
		&&W_{\emptyset\emptyset\nu}^{\mathbb{Z}_{2}\times\mathbb{Z}_{2}}(q_0,q_b,q_c,q_a)
		= W^{\mathbb{Z}_4}_{\emptyset\emptyset\nu}(q_c,q_a,q_0,q_b)
		\cdot\Phi_1(q_0,q_b,q_c,q_a;m),
		\een	
	(iv) if $m\equiv3\; \mbox{(mod 4)}$,
		\ben
		&&W_{\nu\emptyset\emptyset}^{\mathbb{Z}_{2}\times\mathbb{Z}_{2}}(q_0,q_b,q_c,q_a)=W^{\mathbb{Z}_4}_{\emptyset\emptyset\nu}(q_0,q_c,q_a,q_b)\cdot\Phi_2(q_0,q_c,q_a,q_b;m),\\
		&&W_{\emptyset\nu\emptyset}^{\mathbb{Z}_{2}\times\mathbb{Z}_{2}}(q_0,q_b,q_c,q_a)=W^{\mathbb{Z}_4}_{\emptyset\emptyset\nu}(q_0,q_a,q_b,q_c)\cdot\Phi_2(q_0,q_a,q_b,q_c;m),\\
		&&W_{\emptyset\emptyset\nu}^{\mathbb{Z}_{2}\times\mathbb{Z}_{2}}(q_0,q_b,q_c,q_a)=W^{\mathbb{Z}_4}_{\emptyset\emptyset\nu}(q_0,q_b,q_c,q_a)\cdot\Phi_2(q_0,q_b,q_c,q_a;m),
		\een	
	where 
	\ben
	&&\Phi_1(q_0,q_b,q_c,q_a;m)=\frac{\mathbf{M}_2(q_{a}q_{b},q;m)}{\widehat{\mathbf{M}}_2\left(q_{a},q;\frac{m}{2}\right)\cdot\widehat{\mathbf{M}}_2\left(q_{b},q;\frac{m}{2}\right)\cdot\widehat{\mathbf{M}}_2\left(qq_{0}^{-1},q;\frac{m}{2}\right)\cdot\widehat{\mathbf{M}}_2\left(qq_{c}^{-1},q;\frac{m}{2}-1\right)},\\
	&&\Phi_2(q_0,q_b,q_c,q_a;m)=\frac{\mathbf{M}_2(q_{0}q_{c},q;m)}{\widehat{\mathbf{M}}_2\left(qq_{a}^{-1},q;\frac{m-1}{2}\right)\cdot\widehat{\mathbf{M}}_2\left(qq_{b}^{-1},q;\frac{m-1}{2}\right)\cdot\widehat{\mathbf{M}}_2\left(q_{0},q;\frac{m-1}{2}\right)\cdot\widehat{\mathbf{M}}_2\left(q_{c},q;\frac{m+1}{2}\right)}.
	\een
\end{theorem}
\begin{proof}
It follows from Lemma \ref{RPC+RPC-relation}, Lemma \ref{PT-Z2Z2-RPC+relation}, Lemma \ref{PT-Z4-RPC-relation} and Remark \ref{PT-vertex-symmetry}.
\end{proof}

\subsection{An explicit formula for a class of 1-leg PT $\mathbb{Z}_2\times\mathbb{Z}_2$-vertex}
By substituting the computation of  $W^{\mathbb{Z}_4}_{\emptyset\emptyset\nu}$ in [\cite{Zhang}, Theorem 5.22] into Theorem \ref{PT-Z2Z2-Z4-relation}, we have the following explicit formula for 1-leg PT $\mathbb{Z}_2\times\mathbb{Z}_2$-vertex  when 1-leg partition is chosen to be $\nu=(m,m-1,\cdots,2,1)$ with $m\in\mathbb{Z}_{\geq1}$.

\begin{theorem}\label{PT-Z2Z2-1-leg-special case}
	Assume  $\nu=(m,m-1,\cdots,2,1)$ with $m\in\mathbb{Z}_{\geq1}$. Let $q=q_aq_bq_cq_0$.  Then we have
	 \\
	 (i) if $m\equiv0\; \mbox{(mod 2)}$,
	\ben
	&&W_{\nu\emptyset\emptyset}^{\mathbb{Z}_{2}\times\mathbb{Z}_{2}}(q_0,q_b,q_c,q_a)=\Upsilon_1(q_0,q_c,q_a,q_b;m),\\
	&&W_{\emptyset\nu\emptyset}^{\mathbb{Z}_{2}\times\mathbb{Z}_{2}}(q_0,q_b,q_c,q_a)=\Upsilon_1(q_0,q_a,q_b,q_c;m),\\ 
	&&W_{\emptyset\emptyset\nu}^{\mathbb{Z}_{2}\times\mathbb{Z}_{2}}(q_0,q_b,q_c,q_a)=\Upsilon_1(q_0,q_b,q_c,q_a;m),
	\een	
	 (ii) if $m\equiv1\; \mbox{(mod 2)}$,
	\ben
	&&W_{\nu\emptyset\emptyset}^{\mathbb{Z}_{2}\times\mathbb{Z}_{2}}(q_0,q_b,q_c,q_a)=\Upsilon_2(q_0,q_c,q_a,q_b;m),\\
	&&W_{\emptyset\nu\emptyset}^{\mathbb{Z}_{2}\times\mathbb{Z}_{2}}(q_0,q_b,q_c,q_a)=\Upsilon_2(q_0,q_a,q_b,q_c;m),\\ 
	&&W_{\emptyset\emptyset\nu}^{\mathbb{Z}_{2}\times\mathbb{Z}_{2}}(q_0,q_b,q_c,q_a)=\Upsilon_2(q_0,q_b,q_c,q_a;m),
	\een	
	where 
	\ben
	&&\Upsilon_1(q_0,q_b,q_c,q_a;m)=\frac{\mathbf{M}_2(q_{a}q_{b},q;m)}{\mathbf{M}_2\left(-q_{a},q;\frac{m}{2}\right)\cdot\mathbf{M}_2\left(-q_{b},q;\frac{m}{2}\right)\cdot\mathbf{M}_2\left(-qq_{0}^{-1},q;\frac{m}{2}\right)\cdot\mathbf{M}_2\left(-qq_{c}^{-1},q;\frac{m}{2}-1\right)},\\
	&&\Upsilon_2(q_0,q_b,q_c,q_a;m)=\frac{\mathbf{M}_2(q_{0}q_{c},q;m)}{\mathbf{M}_2\left(-qq_{a}^{-1},q;\frac{m-1}{2}\right)\cdot\mathbf{M}_2\left(-qq_{b}^{-1},q;\frac{m-1}{2}\right)\cdot\mathbf{M}_2\left(-q_{0},q;\frac{m-1}{2}\right)\cdot\mathbf{M}_2\left(-q_{c},q;\frac{m+1}{2}\right)}.
	\een	
\end{theorem}
\begin{proof}
When $\nu=(m,m-1,\cdots,2,1)$,  it follows from   [\cite{Zhang}, Theorem 5.22] and the computation of $H_{\nu}$ (see its definition in Section 5.2) in the proof of [\cite{Lin}, Lemma 4.34] that  
\ben
	&&W^{\mathbb{Z}_4}_{\emptyset\emptyset\nu}(q_0,q_b,q_c,q_a)\\&=&
	\begin{cases}
		\mathbf{M}_2\left(q_a,q;\frac{m}{2}\right)\cdot\mathbf{M}_2\left(q_b,q;\frac{m}{2}\right)\cdot\mathbf{M}_2\left(qq_0^{-1},q;\frac{m}{2}\right)\cdot\mathbf{M}_2\left(qq_c^{-1},q;\frac{m}{2}-1\right),\quad \quad\;\; \mbox{if $m\equiv0$ (mod 4)}; \\
		\mathbf{M}_2\left(q_0,q;\frac{m+1}{2}\right)\cdot\mathbf{M}_2\left(qq_a^{-1},q;\frac{m-1}{2}\right)\cdot\mathbf{M}_2\left(qq_b^{-1},q;\frac{m-1}{2}\right)\cdot\mathbf{M}_2\left(q_c,q;\frac{m-1}{2}\right),\;  \mbox{if $m\equiv1$ (mod 4)}; \\
		\mathbf{M}_2\left(q_a,q;\frac{m}{2}\right)\cdot\mathbf{M}_2\left(q_b,q;\frac{m}{2}\right)\cdot\mathbf{M}_2\left(qq_0^{-1},q;\frac{m}{2}-1\right)\cdot\mathbf{M}_2\left(qq_c^{-1},q;\frac{m}{2}\right),\quad\quad\;\;  \mbox{if $m\equiv2$ (mod 4)}; \\
	  \mathbf{M}_2\left(q_0,q;\frac{m-1}{2}\right)\cdot\mathbf{M}_2\left(qq_a^{-1},q;\frac{m-1}{2}\right)\cdot\mathbf{M}_2\left(qq_b^{-1},q;\frac{m-1}{2}\right)\cdot\mathbf{M}_2\left(q_c,q;\frac{m+1}{2}\right),\;  \mbox{if $m\equiv3$ (mod 4)}.
	\end{cases}
\een
Now the proof follows from the above result and Theorem \ref{PT-Z2Z2-Z4-relation}.
\end{proof}

\section{The  DT/PT $\mathbb{Z}_2\times\mathbb{Z}_2$-vertex correspondence}
 We will show two special classes of 1-leg DT/PT $\mathbb{Z}_2\times\mathbb{Z}_2$-vertex correspondence. One class is for  $\mathbb{Z}_2\times\mathbb{Z}_2$-nonmultiregular 1-leg partitions  $\nu=(m,m-1,\cdots,2,1)$ with $m\in\mathbb{Z}_{\geq1}$,  another class is for  $\mathbb{Z}_2\times\mathbb{Z}_2$-multiregular 1-leg partitions  $\nu=(m^m)$ with $m\in2\mathbb{Z}_{\geq1}$. In the latter case, we establish the connection between 1-leg DT $\mathbb{Z}_2\times\mathbb{Z}_2$-vertex and 2-leg DT $\mathbb{Z}_4$-vertex for the first time, see Theorem \ref{DT-Z2Z2-1leg-Z4-2leg}, Remarks \ref{DT-Z2Z2-1leg-Z4-2leg-22} and Remark \ref{DT-Z2Z2-1leg-Z4-2leg-reduced}. Based on these two classes of correspondence, we propose some conjectures for the DT/PT $\mathbb{Z}_2\times\mathbb{Z}_2$-vertex correspondence in the 1-leg case and the  full 3-leg case.

\subsection{A class of   DT/PT $\mathbb{Z}_2\times\mathbb{Z}_2$-vertex correspondence in the nonmultiregular case}
Suppose the 1-leg partition is  $\nu=(m,m-1,\cdots,2,1)$ with $m\in\mathbb{Z}_{\geq1}$, comparing 1-leg DT $\mathbb{Z}_2\times\mathbb{Z}_2$-vertex in Theorem \ref{DT-Z2Z2-1-leg-special case} with 1-leg PT $\mathbb{Z}_2\times\mathbb{Z}_2$-vertex in Theorem  \ref{PT-Z2Z2-1-leg-special case} shows the following correspondence.
\begin{theorem}\label{DT-PT-Z2Z2-relation1}
	Assume  $\nu=(m,m-1,\cdots,2,1)$ with $m\in\mathbb{Z}_{\geq1}$. Let $q=q_aq_bq_cq_0$.  Then we have
    \ben
    &&\frac{V_{\nu\emptyset\emptyset}^{\mathbb{Z}_2\times\mathbb{Z}_2}(q_0,q_b,q_c,q_a)}{V_{\emptyset\emptyset\emptyset}^{\mathbb{Z}_2\times\mathbb{Z}_2}(q_0,q_b,q_c,q_a)}=W_{\nu\emptyset\emptyset}^{\mathbb{Z}_2\times\mathbb{Z}_2}(q_0,q_b,q_c,q_a)\cdot\widetilde{\mathcal{O}}(q_0,q_c,q_a,q_b;m),\\
    &&\frac{V_{\emptyset\nu\emptyset}^{\mathbb{Z}_2\times\mathbb{Z}_2}(q_0,q_b,q_c,q_a)}{V_{\emptyset\emptyset\emptyset}^{\mathbb{Z}_2\times\mathbb{Z}_2}(q_0,q_b,q_c,q_a)}=W_{\emptyset\nu\emptyset}^{\mathbb{Z}_2\times\mathbb{Z}_2}(q_0,q_b,q_c,q_a)\cdot\widetilde{\mathcal{O}}(q_0,q_a,q_b,q_c;m),\\
    &&\frac{V_{\emptyset\emptyset\nu}^{\mathbb{Z}_2\times\mathbb{Z}_2}(q_0,q_b,q_c,q_a)}{V_{\emptyset\emptyset\emptyset}^{\mathbb{Z}_2\times\mathbb{Z}_2}(q_0,q_b,q_c,q_a)}=W_{\emptyset\emptyset\nu}^{\mathbb{Z}_2\times\mathbb{Z}_2}(q_0,q_b,q_c,q_a)\cdot\widetilde{\mathcal{O}}(q_0,q_b,q_c,q_a;m),
    \een
	where 
	\ben
	\widetilde{\mathcal{O}}(q_0,q_b,q_c,q_a;m)=\left(\frac{V_{\emptyset\emptyset\emptyset}^{\mathbb{Z}_2\times\mathbb{Z}_2}(q_0,q_b,q_c,q_a)\cdot V_{\emptyset\emptyset\emptyset}^{\mathbb{Z}_2\times\mathbb{Z}_2}(q_c,q_a,q_0,q_b)}{V_{\emptyset\emptyset\emptyset}^{\mathbb{Z}_2\times\mathbb{Z}_2}(q_b,q_c,q_a,q_0)\cdot V_{\emptyset\emptyset\emptyset}^{\mathbb{Z}_2\times\mathbb{Z}_2}(q_a,q_0,q_b,q_c)}\right)^{(-1)^m\cdot\lceil\frac{m}{2}\rceil}
	\een	
\end{theorem}
\begin{proof}
One can show that if $m\equiv0\; \mbox{(mod 2)}$, we have 
\ben
\frac{\Upsilon_0(q_0,q_b,q_c,q_a;m)}{\Upsilon_1(q_0,q_b,q_c,q_a;m)}=\left[\frac{(-qq_a^{-1};q)_{\infty}}{(-q_a;q)_{\infty}}\cdot\frac{(-qq_b^{-1};q)_{\infty}}{(-q_b;q)_{\infty}}\cdot\frac{(-q_c;q)_{\infty}}{(-qq_c^{-1};q)_{\infty}}\cdot\frac{(-q_0;q)_{\infty}}{(-qq_0^{-1};q)_{\infty}}\cdot\frac{(q_aq_b;q)_{\infty}^2}{(q(q_aq_b)^{-1};q)_{\infty}^2}\right]^\frac{m}{2}
\een	
and if $m\equiv1\; \mbox{(mod 2)}$, we have 
\ben
\frac{\Upsilon_0(q_0,q_b,q_c,q_a;m)}{\Upsilon_2(q_0,q_b,q_c,q_a;m)}=\left[\frac{(-q_a;q)_{\infty}}{(-qq_a^{-1};q)_{\infty}}\cdot\frac{(-q_b;q)_{\infty}}{(-qq_b^{-1};q)_{\infty}}\cdot\frac{(-qq_c^{-1};q)_{\infty}}{(-q_c;q)_{\infty}}\cdot\frac{(-qq_0^{-1};q)_{\infty}}{(-q_0;q)_{\infty}}\cdot\frac{(q(q_aq_b)^{-1};q)_{\infty}^2}{(q_aq_b;q)_{\infty}^2}\right]^{\frac{m+1}{2}}.
\een	
Now the proof follows from Theorems \ref{Z2Z2-nolegs},  \ref{DT-Z2Z2-1-leg-special case}, \ref{PT-Z2Z2-1-leg-special case} and Remarks \ref{DT-vertex-symmetry}, \ref{PT-vertex-symmetry}.
\end{proof}

\subsection{A class  of   DT/PT $\mathbb{Z}_2\times\mathbb{Z}_2$-vertex correspondence in the multiregular case}
In this subsection, we will consider the 1-leg partition $\nu=(m^m)$ with $m\in2\mathbb{Z}_{\geq1}$ and start with the computation of 1-leg PT $\mathbb{Z}_2\times\mathbb{Z}_2$-vertex as follows.
To state our results explicitly,
we need to introduce the following symmetric functions as in [\cite{Mac}, I-\S3-Example 23] and [\cite{Mac}, I-\S5-Example 23]. Let 
\ben
\mathbf{x}=(x_1, x_2, x_3,\cdots),\;\;\;\mathbf{y}=(y_1, y_2, y_3,\cdots)
\een
be  two infinite sequences of independent variables.
Let $e_{r}(\mathbf{x}/\mathbf{y})$ be defined by 
\ben
\sum_{r=0}^\infty e_{r}(\mathbf{x}/\mathbf{y})t^r=\prod_{i=1}^\infty(1+x_it)\prod_{j=0}^\infty(1+y_jt)^{-1}.
\een 
Then we have for any $r\geq0$,
\ben
e_{r}(\mathbf{x}/\mathbf{y})=\sum_{i+j=r}(-1)^je_{i}(\mathbf{x})h_j(\mathbf{y}).
\een
For any two partitions $\lambda\supseteq\mu$, we define 
\ben
s_{\lambda/\mu}(\mathbf{x}/\mathbf{y})=\det(e_{\lambda_i^\prime-\mu^\prime_j-i+j}(\mathbf{x}/\mathbf{y})).
\een
Then $s_{\lambda/\mu}(\mathbf{x}/\mathbf{y})$ is symmetric in each set of variables ($\mathbf{x}$ or  $\mathbf{y}$) separately. By [\cite{Mac}, I-(5.10)],
we have $s_{\lambda/\mu}(\mathbf{x},\mathbf{y})=\sum\limits_{\nu}s_{\lambda/\nu}(\mathbf{x})s_{\nu/\mu}(\mathbf{y})=\sum\limits_{\nu}s_{\lambda/\nu}(\mathbf{y})s_{\nu/\mu}(\mathbf{x})$. As in [\cite{Mac}, I-\S3/\S5-Example 23], one can show
\bea
&&\label{relatve-Schur}s_{\lambda/\mu}(\mathbf{x}/\mathbf{y})=\omega_{\mathbf{y}}(s_{\lambda/\mu}(\mathbf{x},\mathbf{y}))\bigg|_{\mathbf{y}\to-\mathbf{y}}=\sum\limits_{\nu}s_{\lambda/\nu^\prime}(\mathbf{x})s_{\nu/\mu^\prime}(-\mathbf{y})=\sum\limits_{\nu}s_{\lambda^\prime/\nu^\prime}(-\mathbf{y})s_{\nu/\mu}(\mathbf{x}),\\
&&s_{\lambda/\mu}(\mathbf{y}/\mathbf{x})=(-1)^{|\lambda|-|\mu|}s_{\lambda^\prime/\mu^\prime}(\mathbf{x}/\mathbf{y}),\label{variables-exchange}\\
&&s_{\lambda/\mu}(t\mathbf{x}/t\mathbf{y})=t^{|\lambda|-|\mu|}s_{\lambda/\mu}(\mathbf{x}/\mathbf{y})\label{homogeneity},\\
%&&\omega_{\mathbf{y}}(s_{\lambda/\mu}(\mathbf{x}/-\mathbf{y}))=s_{\lambda/\mu}(\mathbf{x},\mathbf{y}),\label{involution}\\
&&s_{\lambda/\mu}(\mathbf{x}\cup\{x_0\}/\mathbf{y}\cup\{y_0\})=s_{\lambda/\mu}(\mathbf{x}/\mathbf{y})\label{cancellation}
\eea
where  we assume  $x_0=y_0$ in the last equation, and $\omega_{\mathbf{y}}$ is the involution in the ring of symmetric functions with respect to variables $\mathbf{y}$, see [\cite{Mac}, I-(2.7)]. 
In addition to four infinite sequences $\mathbf{x}_1, \mathbf{y}_1, \mathbf{x}_2, \mathbf{y}_2$ defined in Introduction, we also need the following two infinite sequences of variables:
\ben
&&\mathbf{q}_{\bullet}=(1, q_a, q_aq_c, q_aq_bq_c, q, qq_a, qq_aq_c, qq_aq_bq_c, \cdots),\\
&&\overline{\mathbf{q}_{\bullet}}=(1, q_b, q_bq_c, q_aq_bq_c, q, qq_b, qq_bq_c, qq_aq_bq_c, \cdots),
\een
where  $q=q_aq_bq_cq_0$. 

We first establish the connection between $	W_{\emptyset\emptyset(m^m)}^{\mathbb{Z}_{2}\times\mathbb{Z}_{2}}$
and $Z_{\underline{\mathfrak{RP}}_{+}((m^m))}$ in the following.

\begin{lemma}\label{PT-Z2Z2-RPC+relation2}
	Assume $\nu=(m^m)$   with  $\bar{m}=\frac{m}{2}\in \mathbb{Z}_{\geq1}$.   Let  $q=q_aq_bq_cq_0$. Then we have 
	\ben
	W_{\emptyset\emptyset\nu}^{\mathbb{Z}_{2}\times\mathbb{Z}_{2}}(q_0,q_b,q_c,q_a)
	=\left(\prod_{i=0}^{\bar{m}-1}\prod_{j=0}^{\bar{m}-1}\frac{1}{1-q^{i+j+1}q_aq_b}\cdot\frac{1}{1-q^{i+j}q_0q_c}\right)\cdot Z_{\underline{\mathfrak{RP}}_{+}(\nu)}.
	\een
\end{lemma}
\begin{proof}
It follows from Remark \ref{specialcase1}, Lemma \ref{reverse-RPC+-}  and Lemma \ref{PT-Z2Z2} that
\ben
&&Z_{\underline{\mathfrak{RP}}_{+}(\nu)}=
\left\langle\emptyset\,\left| \, \prod_{i=1}^{\bar{m}}Q_{0c}\Gamma^\prime_{+}(1)Q_{ba}\Gamma_{+}(1)\cdot\prod_{i=1}^{\bar{m}}Q_{0c}\Gamma^\prime_{-}(1)Q_{ab}\Gamma_{-}(1)\, \right|\,\emptyset\right\rangle,\\
&&W_{\emptyset\emptyset\nu}^{\mathbb{Z}_{2}\times\mathbb{Z}_{2}}(q_0,q_b,q_c,q_a)
=
\left\langle\emptyset\,\left|\, \prod_{i=1}^{\bar{m}}Q_{0c}\Gamma_{+}(1)Q_{ba}\Gamma_{+}(1)\cdot\prod_{i=1}^{\bar{m}}Q_{0c}\Gamma_{-}(1)Q_{ab}\Gamma_{-}(1)\, \right|\,\emptyset\right\rangle.
\een
Now the proof is completed by the similar argument in Lemma \ref{PT-Z2Z2-RPC+relation}.
\end{proof}
By the antidiagonal-diagonal correspondence for $\underline{\mathfrak{RP}}_{+}(\nu)$, we  can compute $Z_{\underline{\mathfrak{RP}}_{+}(\nu)}$ directly through the vertex operator method without connecting to the PT $\mathbb{Z}_4$-vertex in the following.

\begin{lemma}\label{RPC+special case2}
		Assume $\nu=(m^m)$   with  $\bar{m}=\frac{m}{2}\in \mathbb{Z}_{\geq1}$.   Then we have 
	\ben
	Z_{\underline{\mathfrak{RP}}_{+}(\nu)}=
	\sum_{\eta\subseteq(\bar{m}^{\bar{m}})} s_{\eta}(\mathbf{x}_{1}/\mathbf{y}_1)\cdot s_{\eta}(\mathbf{x}_{2}/\mathbf{y}_2).
	\een		
	
\end{lemma}	

\begin{proof}
By the interlacing property \eqref{diagonal-interlacing} of any pyramid partition, it follows from Lemma \ref{PT-RPC+specialcase2}  that each $\pi\in\widetilde{\mathfrak{P}}(\nu)=\underline{\mathfrak{RP}}_{+}(\nu)$ is determined by its diagonal $0$-slice $\pi_0\subseteq(\bar{m}^{\bar{m}})$. Then we have 
	\ben
	Z_{\underline{\mathfrak{RP}}_{+}(\nu)}&=&\sum_{\eta\subseteq(\bar{m}^{\bar{m}})}	\left\langle\emptyset\,\bigg|\, \prod_{i=1}^{\infty}Q_{0}\Gamma^\prime_{+}(1)Q_{a}\Gamma_{+}(1)Q_{c}\Gamma^\prime_{+}(1)Q_{b}\Gamma_{+}(1)\, \bigg|\,\eta\right\rangle\\
	&&\quad\quad\cdot\left\langle\eta\,\bigg|\, \prod_{i=1}^{\infty}Q_{0}\Gamma_{-}^\prime(1)Q_{a}\Gamma_{-}(1)Q_{c}\Gamma_{-}^\prime(1)Q_{b}\Gamma_{-}(1)\, \bigg|\,\emptyset\right\rangle.
	\een
Now we have for any $\eta\subseteq(\bar{m}^{\bar{m}})$,
\ben
&&\left\langle\emptyset\,\bigg|\, \prod_{i=1}^{\infty}Q_{0}\Gamma^\prime_{+}(1)Q_{a}\Gamma_{+}(1)Q_{c}\Gamma^\prime_{+}(1)Q_{b}\Gamma_{+}(1)\, \bigg|\,\eta\right\rangle\\
&=&\left\langle\emptyset\,\bigg|\, \prod_{i=1}^{\infty}\Gamma^\prime_{+}(q^{i-1}q_aq_bq_c)\Gamma_{+}(q^{i-1}q_bq_c)\Gamma^\prime_{+}(q^{i-1}q_b)\Gamma_{+}(q^{i-1})\, \bigg|\,\eta\right\rangle\\
&=&\left\langle\emptyset\,\bigg|\, \left(\prod_{i=0}^{\infty}\Gamma_{+}(q^{i}q_aq_bq_c)\Gamma_{+}(q^{i}q_bq_c)\Gamma_{+}(q^{i}q_b)\Gamma_{+}(q^{i})\right)\cdot\prod_{i=0}^{\infty}\left(E_{+}(q^{i}q_aq_bq_c)\right)^{-1}\left(E_{+}(q^{i}q_b)\right)^{-1}\, \bigg|\,\eta\right\rangle\\
&=&\sum_{\mu_1}s_{\eta^\prime/\mu_1^\prime}\left(q_0^{-1}\mathbf{x}_1, -q_0^{-1}\mathbf{x}_1\right)\left\langle\emptyset\,\bigg|\, \prod_{i=0}^{\infty}\Gamma_{+}(q^{i}q_aq_bq_c)\Gamma_{+}(q^{i}q_bq_c)\Gamma_{+}(q^{i}q_b)\Gamma_{+}(q^{i})\, \bigg|\,\mu_1\right\rangle\\
&=&\sum_{\mu_1}s_{\eta^\prime/\mu_1^\prime}\left(q_0^{-1}\mathbf{x}_1, -q_0^{-1}\mathbf{x}_1\right)s_{\mu_1}(\overline{\mathbf{q}
	_{\bullet}})\\
&=&s_{\eta^\prime}\left(q_0^{-1}\mathbf{x}_1, -q_0^{-1}\mathbf{x}_1/-\overline{\mathbf{q}
	_{\bullet}}\right)\\
&=&s_{\eta^\prime}\left(q_0^{-1}\mathbf{x}_1/q_0^{-1}\mathbf{y}_1\right)\\
&=&q_0^{-|\eta|}s_{\eta^\prime}(\mathbf{x}_{1}/\mathbf{y}_1)
\een
where the first equation is obtained by moving all  $Q_*$-operators to the left handside, the second equation is derived by  Lemma \ref{vertex-exchange1} with  $\Gamma^\prime_{+}(1)=\Gamma_{+}(1)(E_{+}(1))^{-1}$, the third and fourth equations hold by Corollary \ref{vertex-operator-action2} and [\cite{BCY}, Lemma 27] respectively, and the last three equations are achieved by Equations \eqref{relatve-Schur}, \eqref{cancellation}, and \eqref{homogeneity} respectively.

Similarly, we have 
\ben
\left\langle\eta\,\bigg|\, \prod_{i=1}^{\infty}Q_{0}\Gamma_{-}^\prime(1)Q_{a}\Gamma_{-}(1)Q_{c}\Gamma_{-}^\prime(1)Q_{b}\Gamma_{-}(1)\, \bigg|\,\emptyset\right\rangle=q_0^{|\eta|}s_{\eta^\prime}(\mathbf{x}_{2}/\mathbf{y}_2).
\een
Now the proof is completed.
\end{proof}
Now it follows from Lemma \ref{PT-Z2Z2-RPC+relation2} and Lemma \ref{RPC+special case2} that
\begin{theorem}\label{PT-Z2Z2-1-leg-specialcase2}
	Assume $\nu=(m^m)$   with  $\bar{m}=\frac{m}{2}\in \mathbb{Z}_{\geq1}$.  Let  $q=q_aq_bq_cq_0$. Then we have 
	\ben
	\;\;W_{\emptyset\emptyset\nu}^{\mathbb{Z}_{2}\times\mathbb{Z}_{2}}(q_0,q_b,q_c,q_a)
	=\left(\prod_{i=0}^{\bar{m}-1}\prod_{j=0}^{\bar{m}-1}\frac{1}{1-q^{i+j+1}q_aq_b}\cdot\frac{1}{1-q^{i+j}q_0q_c}\right)\sum_{\eta\subseteq(\bar{m}^{\bar{m}})} s_{\eta}(\mathbf{x}_{1}/\mathbf{y}_1)\cdot s_{\eta}(\mathbf{x}_{2}/\mathbf{y}_2).
	\een
\end{theorem}	
Next, it remains to compute 1-leg DT $\mathbb{Z}_2\times\mathbb{Z}_2$-vertex with 1-leg partition $\nu=(m^m)$ where $m\in2\mathbb{Z}_{\geq1}$. We first show the following relation between $V_{\emptyset\emptyset(m^m)}^{\mathbb{Z}_{2}\times\mathbb{Z}_{2}}$ and $Z_{\mathfrak{RP}_{+}((m^m))}$ by [\cite{Lin}, Remark 4.6].

\begin{lemma}\label{DT-Z2Z2-RPC+relation2}
		Assume $\nu=(m^m)$   with  $\bar{m}=\frac{m}{2}\in \mathbb{Z}_{\geq1}$.   Let  $q=q_aq_bq_cq_0$.  Then we have 
	\ben
	V_{\emptyset\emptyset\nu}^{\mathbb{Z}_{2}\times\mathbb{Z}_{2}}(q_0,q_b,q_c,q_a)=\frac{\mathbf{M}(q^mq_aq_b,q)\cdot\mathbf{M}(q^{m-1}q_0q_c,q)}{\prod\limits_{i=1}^{\bar{m}}(q^iq_aq_b;q)_{\infty}^2\cdot(q^{i-1}q_0q_c;q)_{\infty}^2}\cdot\left( Z_{\mathfrak{RP}_{+}(\nu)}\bigg|_{q_a\leftrightarrow q_b}\right).
	\een
	
\end{lemma}

\begin{proof}
	It follows from [\cite{Lin}, Lemma 4.1 and  Lemma 4.4] that 
	\ben
	V_{\emptyset\emptyset\nu}^{\mathbb{Z}_{2}\times\mathbb{Z}_{2}}(q_0,q_b,q_c,q_a)
	&=&\bigg\langle\emptyset\,\bigg|\,\left(\prod_{i=1}^\infty Q_{0c}\Gamma_{+}(1)Q_{ab}\Gamma_{+}(1)\right)\cdot\left(\prod_{i=1}^\frac{m}{2} Q_{0c}\Gamma_{-}(1)Q_{ba}\Gamma_{-}(1)\right)\\
	&&\quad\quad\cdot\left(\prod_{i=1}^\frac{m}{2} Q_{0c}\Gamma_{+}(1)Q_{ab}\Gamma_{+}(1)\right)\cdot\left(\prod_{i=1}^\infty Q_{0c}\Gamma_{-}(1)Q_{ba}\Gamma_{-}(1)\right)\, \bigg|\,\emptyset\bigg\rangle,
	\een
	and
	\ben
	Z_{\mathfrak{RP}_{+}(\nu)}
	&=&\bigg\langle\emptyset\,\bigg|\,\left(\prod_{i=1}^\infty Q_{0c}\Gamma^\prime_{+}(1)Q_{ba}\Gamma_{+}(1)\right) \cdot\left(\prod_{i=1}^\frac{m}{2} Q_{0c}\Gamma_{-}^\prime(1)Q_{ab}\Gamma_{-}(1)\right)\\
	&&\quad\quad\cdot\left(\prod_{i=1}^\frac{m}{2} Q_{0c}\Gamma^\prime_{+}(1)Q_{ba}\Gamma_{+}(1)\right)\cdot\left(\prod_{i=1}^\infty Q_{0c}\Gamma^\prime_{-}(1)Q_{ab}\Gamma_{-}(1)\right)\, \bigg|\,\emptyset\bigg\rangle.
	\een
Now the proof follows from the similar argument in [\cite{Lin}, Lemma 4.23].
\end{proof}

To study the antidiagonal-diagonal correspondence for $\mathfrak{RP}_{+}((m^m))$, we define the set of restricted pyramid configurations with respect to  2-leg partitions $((\bar{m}^{\bar{m}}),(\bar{m}^{\bar{m}}),\emptyset)$ with $\bar{m}=\frac{m}{2}\in \mathbb{Z}_{\geq1}$  by
\bea\label{RPC-2-leg}
\quad\quad\quad\widetilde{\mathfrak{RP}}_{-}((\bar{m}^{\bar{m}}),(\bar{m}^{\bar{m}}),\emptyset)=\left\{\bigcup_{k\in\mathbb{Z}}\left\{ \mathbf{S}_{k}(i,j)\,\big|\,0\leq i\leq \bar{m}-1,\; 0\leq j\leq \bar{m}-1\right\}^c\cap\pi_k\bigg|\,\pi\in\mathfrak{P}\right\}
\eea
and its generating function by
\ben
Z_{\widetilde{\mathfrak{RP}}_{-}((\bar{m}^{\bar{m}}),(\bar{m}^{\bar{m}}),\emptyset)}=\sum_{\bm{\wp}\in	\widetilde{\mathfrak{RP}}_{-}((\bar{m}^{\bar{m}}),(\bar{m}^{\bar{m}}),\emptyset)}\prod_{g\in\mathbb{Z}_2\times\mathbb{Z}_2}q_{g}^{|\bm{\wp}|_g}
\een
where  $|\bm{\wp}|_g$ is defined in Definition \ref{GFs-RPC}. Actually, we have the following 
\begin{lemma}\label{RPC+RPC-relation-special case2}
	Assume $\nu=(m^m)$  with  $\bar{m}=\frac{m}{2}\in \mathbb{Z}_{\geq1}$.   Then we have 
\ben
Z_{\mathfrak{RP}_{+}(\nu)}=Z_{\widetilde{\mathfrak{RP}}_{-}((\bar{m}^{\bar{m}}),(\bar{m}^{\bar{m}}),\emptyset)}.
\een

\end{lemma}

\begin{proof}
When $\nu=(m^m)$, one can show
\ben	\bigcup_{k\in\mathbb{Z}}\left(\widetilde{\mathcal{S}}_{k}(\nu)\right)^c=\bigcup_{k\in\mathbb{Z}}\left\{ \mathbf{S}_{k}(i,j)\,\big|\,0\leq i\leq \bar{m}-1,\; 0\leq j\leq \bar{m}-1\right\}.
\een	
By  intersecting the complement  of both sides of  the above equality with any pyramid partition  $\pi=\bigcup\limits_{k\in\mathbb{Z}}\widetilde{\pi}_{k}=\bigcup\limits_{k\in\mathbb{Z}}\pi_{k}\in\mathfrak{P}$, we have 
\ben	\widetilde{\bm{\wp}}_{\pi}(\nu)=\bigcup_{k\in\mathbb{Z}}\widetilde{\mathcal{S}}_{k}(\nu)\cap\widetilde{\pi}_{k}=\bigcup_{k\in\mathbb{Z}}\left\{ \mathbf{S}_{k}(i,j)\,\big|\,0\leq i\leq \bar{m}-1,\; 0\leq j\leq \bar{m}-1\right\}^c\cap\pi_k
\een	
Now the proof is completed.
\end{proof}	

To calculate $Z_{\widetilde{\mathfrak{RP}}_{-}((\bar{m}^{\bar{m}}),(\bar{m}^{\bar{m}}),\emptyset)}$, we try to find the connection between $Z_{\widetilde{\mathfrak{RP}}_{-}((\bar{m}^{\bar{m}}),(\bar{m}^{\bar{m}}),\emptyset)}$ and some DT $\mathbb{Z}_4$-vertex with legs.  Let us introduce some  notations  slightly different from those in [\cite{BCY}, Section 3.4] as follows.
Let $\mathbf{\tilde{q}}_0=1$.  For any $t\in\mathbb{Z}$,  we define $\mathbf{\tilde{q}}_t$  recursively by $\mathbf{\tilde{q}}_t=\tilde{q}_{-t}\cdot\mathbf{\tilde{q}}_{t-1}$. Then 
\ben
\{\cdots,\mathbf{\tilde{q}}_{-2},\mathbf{\tilde{q}}_{-1},\mathbf{\tilde{q}}_0,\mathbf{\tilde{q}}_1,\mathbf{\tilde{q}}_2,\cdots\}=\{\cdots,\tilde{q}_0^{-1}\tilde{q}_{1}^{-1},\tilde{q}_0^{-1},1,\tilde{q}_{-1},\tilde{q}_{-1}\tilde{q}_{-2},\cdots\}.
\een
And for any partition $\eta=(\eta_0,\eta_1,\eta_2,\cdots)$, we define
\ben
\mathbf{\tilde{q}}_{\bullet-\eta}=\{\mathbf{\tilde{q}}_{-\eta_0},\mathbf{\tilde{q}}_{1-\eta_1},\mathbf{\tilde{q}}_{2-\eta_2},\mathbf{\tilde{q}}_{3-\eta_3},\cdots\}.
\een
Let $\tilde{q}=\tilde{q}_0 \tilde{q}_1\cdots\tilde{q}_{n-1}$.  For any $k\in\mathbb{Z}$ and  partitions $\lambda$ and $\nu$, set
\ben
&& \tilde{q}^{-A_{\lambda}}:=\prod_{k=0}^{n-1} \tilde{q}_k^{-A_{\lambda}(k,n)},\;\;\;\; A_{\lambda}(k,n):=\sum_{(i,j)\in\lambda}\left\lfloor\frac{i+k}{n}\right\rfloor,\\
&&|\nu|_{\overline{k}}:=\left|\{(i,j)\in\nu\,|\, i-j\equiv k\; (\mathrm{mod}\; n)\}\right|,\\
&&h^k_\nu(i,j):=\mbox{ the number of boxes of color $\overline{k}\in\mathbb{Z}_n$ in the $(i,j)$-hook of $\nu$},\\
&&O_\nu:=\prod_{k=0}^{n-1}V_{\emptyset\emptyset\emptyset}^{\mathbb{Z}_n}(\tilde{q}_k,\tilde{q}_{k+1},\cdots,\tilde{q}_{n+k-1})^{-2|\nu|_{\overline{-k}}+|\nu|_{\overline{-k+1}}+|\nu|_{\overline{-k-1}}},\\
&&H_{\nu}:=\prod_{(i,j)\in\nu}\frac{1}{1-\prod\limits_{k=0}^{n-1}\tilde{q}_k^{h^k_\nu(i,j)}}.
\een
Actually, we establish the connection between $Z_{\widetilde{\mathfrak{RP}}_{-}((\bar{m}^{\bar{m}}),(\bar{m}^{\bar{m}}),\emptyset)}$ and 2-leg DT $\mathbb{Z}_4$-vertex.

\begin{lemma}\label{RPC-Z4-2-legs}
Let $q=q_aq_bq_cq_0$.  For any $\bar{m}\in\mathbb{Z}_{\geq1}$, we have 
\ben
&&Z_{\widetilde{\mathfrak{RP}}_{-}((\bar{m}^{\bar{m}}),(\bar{m}^{\bar{m}}),\emptyset)}\\
&=&\widehat{\mathbf{M}}(q_a,q)\cdot\widehat{\mathbf{M}}(q_b,q)\cdot\widehat{\mathbf{M}}(q_c,q)\cdot\widehat{\mathbf{M}}(q_aq_bq_c,q)\\
&&\cdot\sum_{\eta_1,\eta_2}s_{(\bar{m}^{\bar{m}})/\eta_1^\prime}(\mathbf{x}_{1}, -\mathbf{x}_1)\cdot s_{(\bar{m}^{\bar{m}})/\eta_2^\prime}(\mathbf{x}_{2},-\mathbf{x}_2)\cdot q^{A_{\eta_2^\prime}}\cdot \overline{q^{A_{\eta_1^\prime}}}\cdot q_0^{|\eta_1|}\cdot V_{\eta_2^\prime\eta_1\emptyset}^{\mathbb{Z}_{4}}(q_0,q_b,q_c,q_a).
\een
where $q^{A_{\lambda}}:=q_0^{-A_{\lambda}(0,4)}\cdot q_b^{-A_{\lambda}(1,4)}\cdot q_c^{-A_{\lambda}(2,4)}\cdot q_a^{-A_{\lambda}(3,4)}$ and the overline
 denotes the exchange of variables $q_a\leftrightarrow q_b$ in our case. 
\end{lemma}

\begin{proof}
It is shown in 	[\cite{BCY}, Proposition 8] with our notation that the   formula for  DT $\mathbb{Z}_n$-vertex is
\bea\label{DT-Zn-formula}
V_{\lambda\mu\nu}^{\mathbb{Z}_n}(\tilde{q}_0,\tilde{q}_1,\cdots,\tilde{q}_{n-1})=\tilde{q}^{-A_{\lambda}}\cdot\overline{\tilde{q}^{-A_{\mu^\prime}}}\cdot \tilde{q}_0^{-|\mu|}\left\langle\lambda^\prime\,\left|\; \overrightarrow{\prod_{t\in\mathbb{Z}}}\Gamma_{\nu^\prime(t)}(\mathbf{\tilde{q}}_{t}^{-\nu^\prime(t)})\,\right|\,\mu\right\rangle.
\eea
where  the overline denotes the exchange of variables $\tilde{q}_k\leftrightarrow\tilde{q}_{-k}$ with subscript in $\mathbb{Z}_n$.

Following the similar argument  in the proof of [\cite{BCY}, Proposition 8] for $n=4$ with the convention that $\tilde{q}_0=q_0,\; \tilde{q}_1=q_b, \;  \tilde{q}_2=q_c,\; \tilde{q}_3=q_a$ and  their corresponding weight operators identified in Section 4.3, we have	
	
\ben
Z_{\widetilde{\mathfrak{RP}}_{-}((\bar{m}^{\bar{m}}),(\bar{m}^{\bar{m}}),\emptyset)}&=&q^{\mathrm{II}((\bar{m}^{\bar{m}}),(\bar{m}^{\bar{m}}),\emptyset)}\cdot q^{-A_{(\bar{m}^{\bar{m}})}}\cdot \overline{q^{-A_{(\bar{m}^{\bar{m}})}}}\cdot q_0^{-\bar{m}^2}\\
&&\cdot\bigg\langle(\bar{m}^{\bar{m}})\,\bigg|\, \prod_{i=-\infty}^{-1}\Gamma^\prime_{+}(q^{-i})\Gamma_{+}(q^{-i}q_a^{-1})\Gamma^\prime_{+}(q^{-i}(q_aq_c)^{-1})\Gamma_{+}(q^{-i}(q_aq_bq_c)^{-1})\\
&&\quad\quad\quad\cdot\prod_{i=0}^{\infty}\Gamma^\prime_{-}(q^{i})\Gamma_{-}(q^{i}q_a)\Gamma^\prime_{-}(q^{i}q_aq_c)\Gamma_{-}(q^{i}q_aq_bq_c) \bigg|\,(\bar{m}^{\bar{m}})\bigg\rangle
\een
where $\mathrm{II}((\bar{m}^{\bar{m}}),(\bar{m}^{\bar{m}}),\emptyset)=\{(i,j,k)\in\mathbb{Z}_{\geq0}^3\,|\,(j,k)\in(\bar{m}^{\bar{m}}) \}\cap\{(i,j,k)\in\mathbb{Z}_{\geq0}^3\,|\,(k,i)\in(\bar{m}^{\bar{m}}) \}$ is the set of boxes belonging to two legs with the same cross-section $(\bar{m}^{\bar{m}})$ in the first and second nonnegative directions, and $q^{\mathrm{II}((\bar{m}^{\bar{m}}),(\bar{m}^{\bar{m}}),\emptyset)}$ is the product of weights of boxes in $\mathrm{II}((\bar{m}^{\bar{m}}),(\bar{m}^{\bar{m}}),\emptyset)$. More precisely,  by the direct computation we have
\ben
q^{\mathrm{II}((\bar{m}^{\bar{m}}),(\bar{m}^{\bar{m}}),\emptyset)}=\begin{cases}
	q^{\frac{\bar{m}^3}{4}},\quad \quad\quad\quad\quad\quad\;\; \mbox{if $\bar{m}\equiv0$ (mod 4)}; \\
	q_0^{\bar{m}}\cdot q^{\frac{\bar{m}(\bar{m}^2-1)}{4}},\quad \quad\;\; \mbox{if $\bar{m}\equiv1$ (mod 2)}; \\
q_0^{\bar{m}}\cdot q_c^{-\bar{m}}\cdot q^{\frac{\bar{m}^3}{4}},\quad\quad  \mbox{if $m\equiv2$ (mod 4)}.
\end{cases}
\een
and 
\ben
q^{-A_{(\bar{m}^{\bar{m}})}}\cdot \overline{q^{-A_{(\bar{m}^{\bar{m}})}}}=\begin{cases}
	q_0^{\bar{m}^2}\cdot q^{-\frac{\bar{m}^3}{4}},\quad \quad\quad\quad\quad\quad\;\; \mbox{if $\bar{m}\equiv0$ (mod 4)}; \\
	q_0^{\bar{m}(\bar{m}-1)}\cdot q^{-\frac{\bar{m}(\bar{m}^2-1)}{4}},\quad \quad\;\; \mbox{if $\bar{m}\equiv1$ (mod 2)}; \\
	q_0^{\bar{m}(\bar{m}-1)}\cdot q_c^{\bar{m}}\cdot q^{-\frac{\bar{m}^3}{4}},\quad\quad\;\;  \mbox{if $m\equiv2$ (mod 4)}.
\end{cases}
\een
Then we have for any $\bar{m}\in\mathbb{Z}_{\geq1}$,
\ben
q^{\mathrm{II}((\bar{m}^{\bar{m}}),(\bar{m}^{\bar{m}}),\emptyset)}\cdot q^{-A_{(\bar{m}^{\bar{m}})}}\cdot \overline{q^{-A_{(\bar{m}^{\bar{m}})}}}\cdot q_0^{-\bar{m}^2}=1.
\een
On the other hand, by  Lemma \ref{vertex-exchange1} with  $\Gamma^\prime_{\pm}(1)=\Gamma_{\pm}(1)(E_{\pm}(1))^{-1}$, we have
\ben
&&\prod_{i=-\infty}^{-1}\Gamma^\prime_{+}(q^{-i})\Gamma_{+}(q^{-i}q_a^{-1})\Gamma^\prime_{+}(q^{-i}(q_aq_c)^{-1})\Gamma_{+}(q^{-i}(q_aq_bq_c)^{-1})\\
&&\cdot\prod_{i=0}^{\infty}\Gamma^\prime_{-}(q^{i})\Gamma_{-}(q^{i}q_a)\Gamma^\prime_{-}(q^{i}q_aq_c)\Gamma_{-}(q^{i}q_aq_bq_c)\\
&=& \widehat{\mathbf{M}}(q_a,q)\cdot\widehat{\mathbf{M}}(q_b,q)\cdot\widehat{\mathbf{M}}(q_c,q)\cdot\widehat{\mathbf{M}}(q_aq_bq_c,q)\cdot\prod_{i=0}^\infty (E_{-}(q^{i}))^{-1} (E_{-}(q^{i}q_aq_c))^{-1}\\
&&\cdot\prod_{i=-\infty}^{-1}\Gamma_{+}(q^{-i})\Gamma_{+}(q^{-i}q_a^{-1})\Gamma_{+}(q^{-i}(q_aq_c)^{-1})\Gamma_{+}(q^{-i}(q_aq_bq_c)^{-1})\\
&&\cdot\prod_{i=0}^{\infty}\Gamma_{-}(q^{i})\Gamma_{-}(q^{i}q_a)\Gamma_{-}(q^{i}q_aq_c)\Gamma_{-}(q^{i}q_aq_bq_c)\cdot\prod_{i=1}^\infty (E_{+}(q^{i}))^{-1} (E_{+}(q^{i}(q_aq_c)^{-1}))^{-1}.
\een
Combined with the above results, it follows from  Corollary \ref{vertex-operator-action2} that
\ben
Z_{\widetilde{\mathfrak{RP}}_{-}((\bar{m}^{\bar{m}}),(\bar{m}^{\bar{m}}),\emptyset)}&=&\bigg\langle(\bar{m}^{\bar{m}})\,\bigg|\, \prod_{i=-\infty}^{-1}\Gamma^\prime_{+}(q^{-i})\Gamma_{+}(q^{-i}q_a^{-1})\Gamma^\prime_{+}(q^{-i}(q_aq_c)^{-1})\Gamma_{+}(q^{-i}(q_aq_bq_c)^{-1})\\
&&\quad\quad\quad\cdot\prod_{i=0}^{\infty}\Gamma^\prime_{-}(q^{i})\Gamma_{-}(q^{i}q_a)\Gamma^\prime_{-}(q^{i}q_aq_c)\Gamma_{-}(q^{i}q_aq_bq_c) \bigg|\,(\bar{m}^{\bar{m}})\bigg\rangle\\
&=&\widehat{\mathbf{M}}(q_a,q)\cdot\widehat{\mathbf{M}}(q_b,q)\cdot\widehat{\mathbf{M}}(q_c,q)\cdot\widehat{\mathbf{M}}(q_aq_bq_c,q)\\
&&\cdot\sum_{\eta_1,\eta_2}s_{(\bar{m}^{\bar{m}})/\eta_1^\prime}(\mathbf{x}_{1}, -\mathbf{x}_1)\cdot s_{(\bar{m}^{\bar{m}})/\eta_2^\prime}(\mathbf{x}_{2},-\mathbf{x}_2)\\
&&\cdot\bigg\langle\eta_2\,\bigg|\, \prod_{i=-\infty}^{-1}\Gamma_{+}(q^{-i})\Gamma_{+}(q^{-i}q_a^{-1})\Gamma_{+}(q^{-i}(q_aq_c)^{-1})\Gamma_{+}(q^{-i}(q_aq_bq_c)^{-1})\\
&&\quad\quad\quad\cdot\prod_{i=0}^{\infty}\Gamma_{-}(q^{i})\Gamma_{-}(q^{i}q_a)\Gamma_{-}(q^{i}q_aq_c)\Gamma_{-}(q^{i}q_aq_bq_c) \bigg|\,\eta_1\bigg\rangle.
\een
Now the proof is completed by Equation \eqref{DT-Zn-formula} with $n=4$ as follow, that is
\ben
&&V_{\eta_2^\prime\eta_1\emptyset}^{\mathbb{Z}_{4}}(q_0,q_b,q_c,q_a)\\
&=&q^{-A_{\eta_2^\prime}}\cdot \overline{q^{-A_{\eta_1^\prime}}}\cdot q_0^{-|\eta_1|}\cdot\bigg\langle\eta_2\,\bigg|\, \prod_{i=-\infty}^{-1}\Gamma_{+}(q^{-i})\Gamma_{+}(q^{-i}q_a^{-1})\Gamma_{+}(q^{-i}(q_aq_c)^{-1})\Gamma_{+}(q^{-i}(q_aq_bq_c)^{-1})\\
&&\quad\quad\quad\quad\quad\quad\quad\quad\quad\quad\quad\quad\cdot\prod_{i=0}^{\infty}\Gamma_{-}(q^{i})\Gamma_{-}(q^{i}q_a)\Gamma_{-}(q^{i}q_aq_c)\Gamma_{-}(q^{i}q_aq_bq_c) \bigg|\,\eta_1\bigg\rangle.
\een
\end{proof}

For the first time we  establish the connection between 1-leg DT $\mathbb{Z}_2\times\mathbb{Z}_2$-vertex and 2-leg DT $\mathbb{Z}_4$-vertex  in the following special case.

\begin{theorem}\label{DT-Z2Z2-1leg-Z4-2leg}
Assume $\nu=(m^m)$   with  $\bar{m}=\frac{m}{2}\in \mathbb{Z}_{\geq1}$.   Let  $q=q_aq_bq_cq_0$.  Then we have
\ben
&&V_{\emptyset\emptyset\nu}^{\mathbb{Z}_{2}\times\mathbb{Z}_{2}}(q_0,q_b,q_c,q_a)\\
&=&\Phi_3(q_0,q_b,q_c,q_a;m)\\
&&\cdot\sum_{\eta_1,\eta_2}\left[s_{(\bar{m}^{\bar{m}})/\eta_1^\prime}(\mathbf{x}_{1}, -\mathbf{x}_1)\cdot s_{(\bar{m}^{\bar{m}})/\eta_2^\prime}(\mathbf{x}_{2},-\mathbf{x}_2)\cdot q^{A_{\eta_2^\prime}}\cdot \overline{q^{A_{\eta_1^\prime}}}\cdot q_0^{|\eta_1|}\right]_{q_a\leftrightarrow q_b}\cdot V_{\eta_2^\prime\eta_1\emptyset}^{\mathbb{Z}_{4}}(q_0,q_a,q_c,q_b)
\een
where
\ben
\Phi_3(q_0,q_b,q_c,q_a;m)=\displaystyle\frac{\mathbf{M}(q^mq_aq_b,q)\cdot\mathbf{M}(q^{m-1}q_0q_c,q)\cdot\widehat{\mathbf{M}}(q_a,q)\cdot\widehat{\mathbf{M}}(q_b,q)\cdot\widehat{\mathbf{M}}(q_c,q)\cdot\widehat{\mathbf{M}}(q_aq_bq_c,q)}{\prod\limits_{i=1}^{\bar{m}}(q^iq_aq_b;q)_{\infty}^2\cdot(q^{i-1}q_0q_c;q)_{\infty}^2}.
\een
\end{theorem}

\begin{proof}
It follows from  Lemma \ref{DT-Z2Z2-RPC+relation2}, Lemma \ref{RPC+RPC-relation-special case2} and Lemma \ref{RPC-Z4-2-legs}.
\end{proof}

\begin{remark}\label{DT-Z2Z2-1leg-Z4-2leg-22}
By substituting $m=2$ into Lemma \ref{DT-Z2Z2-1leg-Z4-2leg}, we have
	\ben
	V_{\emptyset\emptyset(2^2)}^{\mathbb{Z}_{2}\times\mathbb{Z}_{2}}(q_0,q_b,q_c,q_a)=q_0\cdot\Phi_3(q_0,q_b,q_c,q_a;2)\cdot  V_{(1)(1)\emptyset}^{\mathbb{Z}_{4}}(q_0,q_a,q_c,q_b). 
	\een
\end{remark}

Now we have 
\begin{theorem}\label{DT-Z2Z2-1-leg-specialcase2}
Assume $\nu=(m^m)$   with  $\bar{m}=\frac{m}{2}\in \mathbb{Z}_{\geq1}$.   Let  $q=q_aq_bq_cq_0$.  Then we have	
\ben
\frac{V_{\emptyset\emptyset\nu}^{\mathbb{Z}_{2}\times\mathbb{Z}_{2}}(q_0,q_b,q_c,q_a)}{V_{\emptyset\emptyset\emptyset}^{\mathbb{Z}_{2}\times\mathbb{Z}_{2}}(q_0,q_b,q_c,q_a)}=\left(\prod_{i=0}^{\bar{m}-1}\prod_{j=0}^{\bar{m}-1}\frac{1}{1-q^{i+j+1}q_aq_b}\cdot\frac{1}{1-q^{i+j}q_0q_c}\right)\sum_{\eta} s_{(\bar{m}^{\bar{m}})/\eta}(\mathbf{x}_{1}/\mathbf{y}_1)\cdot s_{(\bar{m}^{\bar{m}})/\eta}(\mathbf{x}_{2}/\mathbf{y}_2).
\een		
\end{theorem}	
\begin{proof}
	It is shown in 	[\cite{BCY}, Theorem 12] with our notation that 
	\bea\label{DT-Zn-explicit formula}
	&&V_{\lambda\mu\nu}^{\mathbb{Z}_n}(\tilde{q}_0,\tilde{q}_1,\cdots,\tilde{q}_{n-1})\\
	&=&V_{\emptyset\emptyset\emptyset}^{\mathbb{Z}_n}(\tilde{q}_0,\tilde{q}_1,\cdots,\tilde{q}_{n-1})\cdot\tilde{q}^{-A_{\lambda}}\cdot\overline{\tilde{q}^{-A_{\mu^\prime}}}\cdot H_{\nu}\cdot O_{\nu^\prime}\cdot\sum_{\eta} \tilde{q}_0^{-|\eta|}\cdot s_{\lambda^\prime/\eta}(\mathbf{\tilde{q}}_{\bullet-\nu})\cdot \overline{s_{\mu/\eta}\left(\mathbf{\tilde{q}}_{\bullet-\nu^\prime}\right)}.\nonumber
	\eea
	Using Equation \eqref{DT-Zn-explicit formula} with $n=4$ and $\tilde{q}_0=q_0,\; \tilde{q}_1=q_b, \;  \tilde{q}_2=q_c,\; \tilde{q}_3=q_a$, we have 
	\bea\label{DT-Z2Z2-simplification1}
	&&\sum_{\eta_1,\eta_2}s_{(\bar{m}^{\bar{m}})/\eta_1^\prime}(\mathbf{x}_{1}, -\mathbf{x}_1)\cdot s_{(\bar{m}^{\bar{m}})/\eta_2^\prime}(\mathbf{x}_{2},-\mathbf{x}_2)\cdot q^{A_{\eta_2^\prime}}\cdot \overline{q^{A_{\eta_1^\prime}}}\cdot q_0^{|\eta_1|}\cdot V_{\eta_2^\prime\eta_1\emptyset}^{\mathbb{Z}_{4}}(q_0,q_b,q_c,q_a)\\
	&=&V^{\mathbb{Z}_4}_{\emptyset\emptyset\emptyset}(q_0,q_b,q_c,q_a)\cdot\sum_{\eta_1,\eta_2}s_{(\bar{m}^{\bar{m}})/\eta_1^\prime}(\mathbf{x}_{1}, -\mathbf{x}_1)\cdot s_{(\bar{m}^{\bar{m}})/\eta_2^\prime}(\mathbf{x}_{2},-\mathbf{x}_2)\cdot \sum_{\eta}  s_{\eta_2/\eta}(\mathbf{q}_{\bullet})\cdot s_{\eta_1/\eta}\left(q_0\overline{\mathbf{q}_{\bullet}}\right)\nonumber\\
	&=&V^{\mathbb{Z}_4}_{\emptyset\emptyset\emptyset}(q_0,q_b,q_c,q_a)\cdot\sum_{\eta} s_{(\bar{m}^{\bar{m}})/\eta^\prime}(\mathbf{x}_{1}, -\mathbf{x}_1/-q_0\overline{\mathbf{q}_{\bullet}})\cdot s_{(\bar{m}^{\bar{m}})/\eta^\prime}(\mathbf{x}_{2},-\mathbf{x}_2/-\mathbf{q}_{\bullet})\nonumber\\
	&=&V^{\mathbb{Z}_4}_{\emptyset\emptyset\emptyset}(q_0,q_b,q_c,q_a)\cdot\sum_{\eta} s_{(\bar{m}^{\bar{m}})/\eta}(\mathbf{x}_{1}/\mathbf{y}_1)\cdot s_{(\bar{m}^{\bar{m}})/\eta}(\mathbf{x}_{2}/\mathbf{y}_2)\nonumber
	\eea
	where we use Equation \eqref{relatve-Schur} in the second equality and apply Equation \eqref{cancellation} in the last equality.
	In addition,  by Equation \eqref{homogeneity} and Equation \eqref{variables-exchange} we have 
	\bea\label{DT-Z2Z2-simplification2}
	&&\left[\sum_{\eta} s_{(\bar{m}^{\bar{m}})/\eta}(\mathbf{x}_{1}/\mathbf{y}_1)\cdot s_{(\bar{m}^{\bar{m}})/\eta}(\mathbf{x}_{2}/\mathbf{y}_2)\right]_{q_a\leftrightarrow q_b}\\
	&=&\sum_{\eta} s_{(\bar{m}^{\bar{m}})/\eta}(-q_0\mathbf{y}_{2}/-q_0\mathbf{x}_2)\cdot s_{(\bar{m}^{\bar{m}})/\eta}(-q_0^{-1}\mathbf{y}_{1}/-q_0^{-1}\mathbf{x}_1)\nonumber\\
	&=&\sum_{\eta} s_{(\bar{m}^{\bar{m}})/\eta}(\mathbf{y}_{2}/\mathbf{x}_2)\cdot s_{(\bar{m}^{\bar{m}})/\eta}(\mathbf{y}_{1}/\mathbf{x}_1)\nonumber\\
	&=&\sum_{\eta} s_{(\bar{m}^{\bar{m}})/\eta^\prime}(\mathbf{x}_{1}/\mathbf{y}_1)\cdot s_{(\bar{m}^{\bar{m}})/\eta^\prime}(\mathbf{x}_{2}/\mathbf{y}_2)\nonumber\\
	&=&\sum_{\eta} s_{(\bar{m}^{\bar{m}})/\eta}(\mathbf{x}_{1}/\mathbf{y}_1)\cdot s_{(\bar{m}^{\bar{m}})/\eta}(\mathbf{x}_{2}/\mathbf{y}_2).\nonumber
	\eea
	Since we have the following relation shown in [\cite{Lin}, Remark 4.33],
	\ben
	V_{\emptyset\emptyset\emptyset}^{\mathbb{Z}_{2}\times\mathbb{Z}_{2}}(q_0,q_b,q_c,q_a)
	= V^{\mathbb{Z}_4}_{\emptyset\emptyset\emptyset}(q_0,q_b,q_c,q_a)\cdot\widehat{\mathbf{M}}(q_a,q)\cdot\widehat{\mathbf{M}}(q_b,q)\cdot\widehat{\mathbf{M}}(q_c,q)\cdot\widehat{\mathbf{M}}(q_aq_bq_c,q)\cdot \widetilde{\mathbf{M}}(q_aq_b,q),
	\een	
	one can show that 
	\bea\label{DT-Z2Z2-simplification3}
	\quad\Phi_3(q_0,q_b,q_c,q_a;m)=\frac{V_{\emptyset\emptyset\emptyset}^{\mathbb{Z}_{2}\times\mathbb{Z}_{2}}(q_0,q_b,q_c,q_a)}{V^{\mathbb{Z}_4}_{\emptyset\emptyset\emptyset}(q_0,q_b,q_c,q_a)}\cdot\left(\prod_{i=0}^{\bar{m}-1}\prod_{j=0}^{\bar{m}-1}\frac{1}{1-q^{i+j+1}q_aq_b}\cdot\frac{1}{1-q^{i+j}q_0q_c}\right).
	\eea
	Notice that $V^{\mathbb{Z}_4}_{\emptyset\emptyset\emptyset}(q_0,q_b,q_c,q_a)$ is a symmetric function with respect to variables $q_a$ and $q_b$. Then the proof follows from Lemma \ref{DT-Z2Z2-1leg-Z4-2leg} together with Equations \eqref{DT-Z2Z2-simplification1}, \eqref{DT-Z2Z2-simplification2} and \eqref{DT-Z2Z2-simplification3}.
\end{proof}
\begin{remark}\label{DT-Z2Z2-1leg-Z4-2leg-reduced}
	When $\nu=(m^m)$ with  $\bar{m}=\frac{m}{2}\in \mathbb{Z}_{\geq1}$, it follows from Equations \eqref{DT-Z2Z2-simplification1}, \eqref{DT-Z2Z2-simplification2},  \eqref{DT-Z2Z2-simplification3}  that
	\ben
	\frac{V_{\emptyset\emptyset\nu}^{\mathbb{Z}_{2}\times\mathbb{Z}_{2}}(q_0,q_b,q_c,q_a)}{V_{\emptyset\emptyset\emptyset}^{\mathbb{Z}_{2}\times\mathbb{Z}_{2}}(q_0,q_b,q_c,q_a)}
	&=&\prod_{i=0}^{\bar{m}-1}\prod_{j=0}^{\bar{m}-1}\frac{1}{1-q^{i+j+1}q_aq_b}\cdot\frac{1}{1-q^{i+j}q_0q_c}\\
	&&\cdot\sum_{\eta_1,\eta_2}s_{(\bar{m}^{\bar{m}})/\eta_1^\prime}(\mathbf{x}_{1}, -\mathbf{x}_1)\cdot s_{(\bar{m}^{\bar{m}})/\eta_2^\prime}(\mathbf{x}_{2},-\mathbf{x}_2)\cdot q^{A_{\eta_2^\prime}}\cdot \overline{q^{A_{\eta_1^\prime}}}\cdot q_0^{|\eta_1|}\\
	&&\cdot \frac{V_{\eta_2^\prime\eta_1\emptyset}^{\mathbb{Z}_{4}}(q_0,q_b,q_c,q_a)}{V^{\mathbb{Z}_4}_{\emptyset\emptyset\emptyset}(q_0,q_b,q_c,q_a)}.
	\een
\end{remark}

In conclusion, when $\nu=(m^m)$ with  $m\in 2\mathbb{Z}_{\geq1}$, we show the following class of 1-leg DT/PT $\mathbb{Z}_2\times\mathbb{Z}_2$-vertex correspondence by combining  Theorems \ref{PT-Z2Z2-1-leg-specialcase2},  \ref{DT-Z2Z2-1-leg-specialcase2} and Remarks \ref{DT-vertex-symmetry}, \ref{PT-vertex-symmetry}.

\begin{theorem}\label{DT-PT-Z2Z2-relation2}
Assume $\nu=(m^m)$ with  $m\in 2\mathbb{Z}_{\geq1}$. Then we have
\ben
&&\frac{V_{\nu\emptyset\emptyset}^{\mathbb{Z}_2\times\mathbb{Z}_2}(q_0,q_b,q_c,q_a)}{V_{\emptyset\emptyset\emptyset}^{\mathbb{Z}_2\times\mathbb{Z}_2}(q_0,q_b,q_c,q_a)}=W_{\nu\emptyset\emptyset}^{\mathbb{Z}_2\times\mathbb{Z}_2}(q_0,q_b,q_c,q_a),\\
&&\frac{V_{\emptyset\nu\emptyset}^{\mathbb{Z}_2\times\mathbb{Z}_2}(q_0,q_b,q_c,q_a)}{V_{\emptyset\emptyset\emptyset}^{\mathbb{Z}_2\times\mathbb{Z}_2}(q_0,q_b,q_c,q_a)}=W_{\emptyset\nu\emptyset}^{\mathbb{Z}_2\times\mathbb{Z}_2}(q_0,q_b,q_c,q_a),\\
&&
\frac{V_{\emptyset\emptyset\nu}^{\mathbb{Z}_{2}\times\mathbb{Z}_{2}}(q_0,q_b,q_c,q_a)}{V_{\emptyset\emptyset\emptyset}^{\mathbb{Z}_{2}\times\mathbb{Z}_{2}}(q_0,q_b,q_c,q_a)}=W_{\emptyset\emptyset\nu}^{\mathbb{Z}_{2}\times\mathbb{Z}_{2}}(q_0,q_b,q_c,q_a).
\een
\end{theorem}

\begin{proof}
It remains to show that 
\ben
\sum_{\eta} s_{(\bar{m}^{\bar{m}})/\eta}(\mathbf{x}_{1}/\mathbf{y}_1)\cdot s_{(\bar{m}^{\bar{m}})/\eta}(\mathbf{x}_{2}/\mathbf{y}_2)=\sum_{\widehat{\eta}\subseteq(\bar{m}^{\bar{m}})} s_{\widehat{\eta}}(\mathbf{x}_{1}/\mathbf{y}_1)\cdot s_{\widehat{\eta}}(\mathbf{x}_{2}/\mathbf{y}_2),
\een
which is eqivalent to
\bea\label{final-check}
\sum_{\eta}s_{(\bar{m}^{\bar{m}})/\eta}(\mathbf{x}_{1},\mathbf{y}_1)\cdot s_{(\bar{m}^{\bar{m}})/\eta}(\mathbf{x}_{2},\mathbf{y}_2)=\sum_{\widehat{\eta}\subseteq(\bar{m}^{\bar{m}})} s_{\widehat{\eta}}(\mathbf{x}_{1},\mathbf{y}_1)\cdot s_{\widehat{\eta}}(\mathbf{x}_{2},\mathbf{y}_2)
\eea	
by Equation \eqref{relatve-Schur}. Since there is a bijection between the set of skew  diagrams $(\bar{m}^{\bar{m}})-\eta$ and the set of Young diagrams  $\widehat{\eta}$  through $\widehat{\eta}_{\bar{m}+1-i}=\bar{m}-\eta_{i}$ for  $1\leq i\leq\bar{m}$, one can show Equation \eqref{final-check} by using the definition of the (skew) Schur functions in terms of semistandard Young tableau of shape $(\bar{m}^{\bar{m}})-\eta$ and shape  $\widehat{\eta}$ (see [\cite{Mac}, (5.12)] or [\cite{Stanley}, Definition 7.10.1]) together with their symmetries in variables.

 Now the proof is completed.
\end{proof}

\subsection{The  DT/PT $\mathbb{Z}_2\times\mathbb{Z}_2$-vertex correspondence conjecture}
Based on the two classes of 1-leg DT/PT $\mathbb{Z}_2\times\mathbb{Z}_2$-vertex correspondence in Sections 5.1 and 5.2, we propose the following two conjectures, which are  similar to 1-leg DT/PT $\mathbb{Z}_n$-vertex correspondences by comparing [\cite{Zhang}, Theorem 5.22 and Remark 5.23] with [\cite{BCY}, Theorem 12] in the multiregular and nonmultiregular cases.

\begin{conjecture}\label{conj1}
	Given any partition $\nu\neq\emptyset$,  we have 
	\ben
	&&\frac{V_{\nu\emptyset\emptyset}^{\mathbb{Z}_2\times\mathbb{Z}_2}(q_0,q_b,q_c,q_a)}{V_{\emptyset\emptyset\emptyset}^{\mathbb{Z}_2\times\mathbb{Z}_2}(q_0,q_b,q_c,q_a)}=W_{\nu\emptyset\emptyset}^{\mathbb{Z}_2\times\mathbb{Z}_2}(q_0,q_b,q_c,q_a)\cdot\widetilde{\mathcal{O}}_{\nu^\prime}(q_0,q_c,q_a,q_b),\\
	&&\frac{V_{\emptyset\nu\emptyset}^{\mathbb{Z}_2\times\mathbb{Z}_2}(q_0,q_b,q_c,q_a)}{V_{\emptyset\emptyset\emptyset}^{\mathbb{Z}_2\times\mathbb{Z}_2}(q_0,q_b,q_c,q_a)}=W_{\emptyset\nu\emptyset}^{\mathbb{Z}_2\times\mathbb{Z}_2}(q_0,q_b,q_c,q_a)\cdot\widetilde{\mathcal{O}}_{\nu^\prime}(q_0,q_a,q_b,q_c),\\
	&&\frac{V_{\emptyset\emptyset\nu}^{\mathbb{Z}_2\times\mathbb{Z}_2}(q_0,q_b,q_c,q_a)}{V_{\emptyset\emptyset\emptyset}^{\mathbb{Z}_2\times\mathbb{Z}_2}(q_0,q_b,q_c,q_a)}=W_{\emptyset\emptyset\nu}^{\mathbb{Z}_2\times\mathbb{Z}_2}(q_0,q_b,q_c,q_a)\cdot\widetilde{\mathcal{O}}_{\nu^\prime}(q_0,q_b,q_c,q_a),
	\een
	where for any partition $\eta$,
	\ben
	\widetilde{\mathcal{O}}_{\eta}(q_0,q_b,q_c,q_a)=\prod_{k=0}^3\left(V_{\emptyset\emptyset\emptyset}^{\mathbb{Z}_2\times\mathbb{Z}_2}\left(\tilde{q}_{k},\tilde{q}_{k+1},\tilde{q}_{k+2},\tilde{q}_{k+3}\right)\right)^{-\llbracket\eta\rrbracket_{k}+\llbracket\eta\rrbracket_{k+1}-\llbracket\eta\rrbracket_{k+2}+\llbracket\eta\rrbracket_{k+3}}
	\een	
	with  the subscripts of $\llbracket\eta\rrbracket_\bullet$ and  $\tilde{q}_\bullet$  belonging to $\mathbb{Z}_4=\{0,1,2,3\}$ such that $\tilde{q}_0=q_0,\; \tilde{q}_1=q_b, \;  \tilde{q}_2=q_c$,\; $\tilde{q}_3=q_a$ and  $\llbracket\eta\rrbracket_0=|\eta|_{0},\; \llbracket\eta\rrbracket_1=|\eta|_{b},\;\llbracket\eta\rrbracket_2=|\eta|_{c},\; \llbracket\eta\rrbracket_3=|\eta|_{a}$.
\end{conjecture}

\begin{conjecture}\label{conj2}
	If  $\nu\neq\emptyset$ is  $\mathbb{Z}_2\times\mathbb{Z}_2$-multiregular, we have 
	\ben
	&&\frac{V_{\nu\emptyset\emptyset}^{\mathbb{Z}_2\times\mathbb{Z}_2}(q_0,q_b,q_c,q_a)}{V_{\emptyset\emptyset\emptyset}^{\mathbb{Z}_2\times\mathbb{Z}_2}(q_0,q_b,q_c,q_a)}=W_{\nu\emptyset\emptyset}^{\mathbb{Z}_2\times\mathbb{Z}_2}(q_0,q_b,q_c,q_a),\\
	&&\frac{V_{\emptyset\nu\emptyset}^{\mathbb{Z}_2\times\mathbb{Z}_2}(q_0,q_b,q_c,q_a)}{V_{\emptyset\emptyset\emptyset}^{\mathbb{Z}_2\times\mathbb{Z}_2}(q_0,q_b,q_c,q_a)}=W_{\emptyset\nu\emptyset}^{\mathbb{Z}_2\times\mathbb{Z}_2}(q_0,q_b,q_c,q_a),\\
	&&\frac{V_{\emptyset\emptyset\nu}^{\mathbb{Z}_2\times\mathbb{Z}_2}(q_0,q_b,q_c,q_a)}{V_{\emptyset\emptyset\emptyset}^{\mathbb{Z}_2\times\mathbb{Z}_2}(q_0,q_b,q_c,q_a)}=W_{\emptyset\emptyset\nu}^{\mathbb{Z}_2\times\mathbb{Z}_2}(q_0,q_b,q_c,q_a).
	\een
	
\end{conjecture}
Actually, we have the following evidences for 1-leg DT/PT $\mathbb{Z}_2\times\mathbb{Z}_2$-vertex correspondence.

\begin{corollary}\label{Evidences}
	Conjecture \ref{conj1} holds for any $\nu=(m,m-1,\cdots,2,1)$ with $m\in\mathbb{Z}_{\geq1}$ and any  $\nu=(m^m)$ with  $m\in 2\mathbb{Z}_{\geq1}$.
	Conjecture \ref{conj2} holds for any  $\nu=(m^m)$ with  $m\in 2\mathbb{Z}_{\geq1}$.
\end{corollary}

Due to the symmetries of the full 3-leg the DT/PT $\mathbb{Z}_2\times\mathbb{Z}_2$-vertex in Remark \ref{DT-vertex-symmetry}/\ref{PT-vertex-symmetry}, we propose the following conjectures in the general case.
\begin{conjecture}\label{conj3}
	For any triple of partitions $(\lambda_1,\lambda_2,\lambda_3)\neq(\emptyset,\emptyset,\emptyset)$,  we have 
	\ben
	\frac{V_{\lambda\mu\nu}^{\mathbb{Z}_2\times\mathbb{Z}_2}(q_0,q_b,q_c,q_a)}{V_{\emptyset\emptyset\emptyset}^{\mathbb{Z}_2\times\mathbb{Z}_2}(q_0,q_b,q_c,q_a)}=W_{\lambda\mu\nu}^{\mathbb{Z}_2\times\mathbb{Z}_2}(q_0,q_b,q_c,q_a)\cdot\widetilde{\mathcal{O}}_{\lambda\mu\nu}(q_0,q_b,q_c,q_a)
	\een
	where 
	\ben
	\widetilde{\mathcal{O}}_{\lambda\mu\nu}(q_0,q_b,q_c,q_a)=\widetilde{\mathcal{O}}_{\lambda^\prime}(q_0,q_c,q_a,q_b)\cdot\widetilde{\mathcal{O}}_{\mu^\prime}(q_0,q_a,q_b,q_c)\cdot\widetilde{\mathcal{O}}_{\nu^\prime}(q_0,q_b,q_c,q_a).
	\een
	with the notation $\widetilde{\mathcal{O}}_{\eta}(q_0,q_b,q_c,q_a)$ defined in Conjecture \ref{conj1}.
\end{conjecture}

\begin{conjecture}\label{conj4}
	Let $\lambda,\mu,\nu$ be three $\mathbb{Z}_2\times\mathbb{Z}_2$-multiregular partitions with $(\lambda,\mu,\nu)\neq(\emptyset,\emptyset,\emptyset)$. Then 
	\ben
	\frac{V_{\lambda\mu\nu}^{\mathbb{Z}_2\times\mathbb{Z}_2}(q_0,q_b,q_c,q_a)}{V_{\emptyset\emptyset\emptyset}^{\mathbb{Z}_2\times\mathbb{Z}_2}(q_0,q_b,q_c,q_a)}=W_{\lambda\mu\nu}^{\mathbb{Z}_2\times\mathbb{Z}_2}(q_0,q_b,q_c,q_a).
	\een
\end{conjecture}

\section{Future work}

For the 1-leg DT/PT $\mathbb{Z}_2\times\mathbb{Z}_2$-vertex, we have obtained their explicit formulas and  correspondences in two classes of 1-leg partitions where we  find the relation between 1-leg DT $\mathbb{Z}_2\times\mathbb{Z}_2$-vertex and 2-leg DT $\mathbb{Z}_4$-vertex suggested in [\cite{Lin}] for   1-leg partitions $\nu=(m^m)$ with $m\in2\mathbb{Z}_{\geq1}$.  It is also expected  to find the possible connection between  1-leg PT $\mathbb{Z}_2\times\mathbb{Z}_2$-vertex  with 2-leg  PT $\mathbb{Z}_4$-vertex in such a case. Moreover, it is interesting to figure out whether all the other 1-leg DT/PT $\mathbb{Z}_2\times\mathbb{Z}_2$-vertex can be connected to the 2-leg or 3-leg DT/PT $\mathbb{Z}_4$-vertex.  On the other hand, as in the case of the DT/PT $\mathbb{Z}_n$-vertex ($n\geq1$)  [\cite{JWY,Lin0}], one could  find the similar graphical condensation recurrences for the DT/PT $\mathbb{Z}_2\times\mathbb{Z}_2$-vertex, which is important for reducing the 3-leg DT/PT $\mathbb{Z}_2\times\mathbb{Z}_2$-vertex to a linear combination of 1-leg DT/PT $\mathbb{Z}_2\times\mathbb{Z}_2$-vertex. Combined with the graphical condensation recurrences of the DT/PT  $\mathbb{Z}_2\times\mathbb{Z}_2$-vertex/$\mathbb{Z}_4$-vertex,  there is  an additional problem (also mentioned in  [\cite{Lin}]) whether the full 3-leg DT/PT $\mathbb{Z}_2\times\mathbb{Z}_2$-vertex can be determined by the 1-leg DT/PT $\mathbb{Z}_4$-vertex.
One can start with the case of other 1-leg partitions of the form \eqref{presymmetry1} or \eqref{presymmetry2} to consider the above problems. These calculations may bring new evidences or further modifications  for our DT/PT  $\mathbb{Z}_2\times\mathbb{Z}_2$-vertex correspondence conjectures.

As an application of DT/PT $\mathbb{Z}_2\times\mathbb{Z}_2$-vertex vertex correspondence, for any hard Lefschetz toric Calabi-Yau 3-orbifold $\mathcal{X}$ with   $\mathbb{Z}_2\times\mathbb{Z}_2$-singularities, it is also interesting to derive the DT/PT orbifold topological vertex formalism of $\mathcal{X}$ together with their correspondence, where the hard Lefschetz orbifold DT/PT correspondence  in the multiregular case is shown in [\cite{BCR}, Theorem A] without employing the tool of  the topological vertex.

\end{document}